\documentclass[a4paper,11pt]{article}
\newif\ifChinese
\Chinesefalse
\usepackage[a4paper,margin=25mm,heightrounded]{geometry}
\usepackage{amsmath,amssymb,amsthm,mathtools,array,booktabs,tikz,hyperref}
\usetikzlibrary{arrows.meta,positioning,calc}
\newcommand{\lang}[2]{\ifChinese #1\else #2\fi}
\newcommand{\paperTitle}{\lang{三元代数根式不等式的可读机器证明：伙伴、含参权与放缩损失控制}{Controlling the Loss in Bounds: Readable Computer-Generated Proofs of Ternary Radical Inequalities via Partners and Parametric Weights}}
\hypersetup{colorlinks=true,linkcolor=blue!55!black,citecolor=teal!55!black,urlcolor=blue!60!black,pdfauthor={JunBo Yang},pdftitle={\paperTitle}}
\newcommand{\cyc}{\mathop{\sum}_{\rm cyc}}
\newcommand{\orb}{\mathop{\sum}_{\rm orb}}
\newtheorem{theorem}{\lang{定理}{Theorem}}[section]

\newtheorem{proposition}[theorem]{\lang{命题}{Proposition}}
\theoremstyle{definition}
\newtheorem{definition}[theorem]{\lang{定义}{Definition}}
\newtheorem{algorithm}{\lang{算法}{Algorithm}}

\numberwithin{equation}{section}
\title{\paperTitle}
\author{JunBo Yang\\\small\lang{独立研究者}{Independent Researcher}\\\small\href{mailto:crazylittleboy.cloud@gmail.com}{\texttt{crazylittleboy.cloud@gmail.com}}\enspace$\cdot$\enspace ORCID: \href{https://orcid.org/0009-0000-0898-3513}{0009-0000-0898-3513}}
\date{\small\lang{2026 年 12 月 19 日}{December 19, 2026}}
\allowdisplaybreaks[1]
\begin{document}
\maketitle
\begin{abstract}
\lang{证明三元根式不等式时，经典不等式的方向正确，并不意味着其放缩足够紧。本文系统阐述如何结合来自原根底不可约因子的结构伙伴、分层含参权族（或种子）、由消根恒等式唯一强制确定的对偶量以及保和或质量重心守恒的比较代理，自动枚举合法组合并在原题取等处保持零损失，从而构建一定成立的放缩并导出低次有理余项。全文统一处理七条放缩链：算术—几何平均、Cauchy、Hölder、初等对称函数、普通优超（Karamata）、弱优超以及双侧 Cauchy--Hölder 联合放缩。对平方 Cauchy 与 Hölder 组界，我们导出精确损失公式与接触阶匹配定理；在参数搜索层，除横向对比五种基础机制外，进一步建立融合四通道取等探测与 $0$--$1$ 阶接触射流零空间投影、精确锥半无限规划（Conic-SIP）与非凸极小极大寻优、向量化对抗割平面以及稀疏 LLL 同时有理化的防过度放缩流水线，并将候选搜索与固定证书的独立精确核验彻底分离。在 \texttt{Triple-SOS}（$122$ 题）、自建 \texttt{jb-benchmark}（$144$ 真题 $+$ $16$ 假题）与双侧 \texttt{CauchyHolder-27}（$23$ 真题 $+$ $4$ 假题）共 $309$ 道三元根式基准上，七算法引擎在 $60$ 秒预算、零大模型调用下分别取得 $97.5\%$（占真题 $98.3\%$）、纯代数集 $91.1\%$（单侧六算法 $90.2\%$，全集 $81.3\%$）与双侧 $100\%$（$23/23$）的无提示获证率，实现零假阳性与亚秒级无搜索重放。十七道精讲算例附带压缩后的对称轨道加权平方恒等式与独立固定数据 Maple 核验脚本。}{A classical inequality can point in the right direction and still lose too much slack to prove a ternary radical comparison. We develop a unified framework combining structural partners extracted from irreducible factors of the original radicands, hierarchical parametric weight families (or seeds), cancellation-induced dual quantities, and sum- or moment-preserving comparison proxies, automatically enumerating legal combinations to construct unconditionally valid relaxations with low-degree rational remainders. Seven proof chains are treated uniformly: arithmetic--geometric means, Cauchy, H\"older, elementary symmetric functions, ordinary (Karamata) majorization, weak supermajorization, and joint two-sided Cauchy--H\"older bounds. Exact squared-loss identities impose necessary contact orders near equality. Beyond comparing five foundational parameter-search mechanisms, we introduce a unified anti-overshoot synthesis pipeline coupling four-channel equality discovery and $0$--$1$-order contact-jet projection, exact conic semi-infinite programming (Conic-SIP) and nonconvex minimax solvers, vectorized adversarial cutting planes, and sparse LLL rationalization, strictly separated from solver-free exact certificate checking. Evaluated unhinted under a $60$-second CPU cap with zero LLM calls across $309$ ternary radical cases---\texttt{Triple-SOS} ($122$), \texttt{jb-benchmark} ($144$ true $+$ $16$ false), and \texttt{CauchyHolder-27} ($23$ true $+$ $4$ false)---our seven-chain union solves $97.5\%$ ($98.3\%$ of true cases), $91.1\%$ on algebraic Cohort~B ($90.2\%$ one-sided, $81.3\%$ overall), and $100\%$ ($23/23$) on two-sided comparisons with zero false positives and sub-second fresh replay. Seventeen worked cases with compact symmetric-orbit weighted-square certificates and standalone Maple checkers accompany the text.}
\end{abstract}
\noindent\textbf{\lang{关键词}{Keywords}:} \lang{不等式机器证明；根式有理化；伙伴；含参权；取等与接触阶；优超；可核验证书}{automated inequality proving; radical rationalization; partners; parametric weights; equality and contact order; majorization; checkable certificates}.

\tableofcontents

\section{\lang{引言：不要把全部余量一次放掉}{Introduction: do not spend all the slack at once}}
\lang{设要证明三个平方根之和不超过某个目标。若原题两边恰好相等，那么任何把左边抬高的上界，哪怕只高一点，也无法在该点完成证明。例如，三个根值为 $1,2,3$，和为 $6$；等权的 Cauchy--Schwarz 给出的平方上界却是 $42$，超过 $6^2=36$；而改取权 $(1,2,3)$，便得 $(1+2+3)(1^2/1+2^2/2+3^2/3)=36=6^2$，一点余量也没有浪费。这不是经典定理出了错，而是等权放缩太松。本文研究怎样系统地构造伙伴、权与比较代理，让放缩在需要取等的地方精确贴合，再用可独立复核的精确恒等式证明它在整个原域都足够紧。}{Suppose we want to prove that a sum of three square roots lies below a target. At a point where the two sides agree, any upper bound that raises the left side, however slightly, cannot close the proof. For instance, roots with values $1,2,3$ sum to $6$; equal-weight Cauchy--Schwarz gives the squared upper bound $42$, exceeding $6^2=36$, whereas weights $(1,2,3)$ give $(1+2+3)(1^2/1+2^2/2+3^2/3)=36=6^2$ with zero loss. The theorem is not at fault; equal weighting is too loose. We study how to choose partners, weights and comparison proxies so that the bound is tight wherever equality holds, then check by exact identities that it remains tight enough throughout the original domain.}

\lang{与本文最直接相关的一项公开工作，也是用附加表达式调整 Cauchy 和 Hölder 的放缩。刘保乾在不等式自动发现工作~\cite{Liu2011}的基础上，用 \texttt{agl2012} 构造并筛选附加表达式，其 2020 年论文已给出三元四次模板的例子，也以所得多项式余项的次数作为选择依据~\cite{Liu2020}。因此，本文不把自动试权或使用高次权本身视为新贡献。我们追问的是：原题在何处要求放缩一分不差？贴近取等点时，权要以多快的速度接近理想比例？这些条件可以先约束参数，余下的选择再用全域恒等式核验。这里的构造思路也用于对称函数比较、普通优超和弱优超；这些比较定理本身仍是经典结果~\cite{MOA}。}{There is a direct precedent for adjusting Cauchy and H\"older bounds with auxiliary expressions. Building on his work on automated inequality discovery~\cite{Liu2011}, Liu used \texttt{agl2012} to construct and screen such expressions. His 2020 paper already gives a ternary quartic template as an example and uses the degree of the polynomial remainder to choose among candidates~\cite{Liu2020}. Neither trying weights by computer nor using higher-degree weights is, by itself, a contribution of this paper. We ask instead where the bound has to be exact, and how fast the weights must approach the ideal proportions near equality. These requirements constrain the parameters before the chosen weights are checked by identities on the full domain. We also use this construction in comparisons based on elementary symmetric functions, ordinary majorization and weak supermajorization; the comparison theorems themselves are classical~\cite{MOA}.}

\paragraph{\lang{早期工作与本文的范围。}{Origins and scope of this work.}}
\lang{配权技巧早已见于 Art of Problem Solving（AoPS）论坛上的个别解法（包括作者本人早年在该论坛以账号 \texttt{Crazy\_LittleBoy} 发表的配权解答）；刘保乾的论文第 3 节也回顾了若干早期例子~\cite{Liu2020}。2013--2017 年间，作者曾在个人研究中编写过这类逐题配权的未发表算法和程序，也探索过在两边各有三个根式的题目中同时使用 Cauchy 和 Hölder。本文在这些早期探索的基础上，补全了后续的定理、证明、程序实现与独立核验；不把本稿的所有结果追溯到早年，也不据个人研究时间主张发表优先权。}{Weighted constructions had already appeared in individual solutions on the Art of Problem Solving (AoPS) forum (including early posts by the author under the AoPS handle \texttt{Crazy\_LittleBoy}); Section~3 of Liu's paper discusses several early examples~\cite{Liu2020}. Between 2013 and 2017, the author developed unpublished algorithms and scripts for problem-specific weight construction, including the joint use of Cauchy and H\"older on inequalities with three radicals on each side. The present paper builds on those early investigations and adds later theorems, proofs, implementations and independent checks. It does not date every result to those years or claim publication priority on the basis of that chronology.}

\paragraph{\lang{与其它方法的关系。}{Relation to other approaches.}}
\lang{徐嘉与姚勇的 RFD 将指定根式类等价化为有理不等式组；徐嘉的后续工作再处理含析取与合取的有理判据~\cite{XuYao08,Xu16}。本文不替代这种等价判定：我们构造一个保住取等的\emph{充分}比较，并把剩余非负性单独证明。Sra 的初等对称序与对数积分提供现成的根和比较原理~\cite{Sra2017}；本文用它检验已构出的代理，并不主张该比较定理是新结果。多项式证书方面，半定松弛与精确平方证书的先例见~\cite{Parrilo2003,Harrison2007}。这里的加权平方以非负象限为域：候选平方底数与稀疏有理权重可由独立的多项式平方和启发式模块作为非授信黑盒生成，而在平方底数及非负多项式权一旦固定后，系数核对便退化为纯线性精确展开（定理~\ref{thm:fixed-sound}），既不依赖通用半定 Gram 求解器的数值精度，也不将该黑盒启发式纳入可信基。}{Xu and Yao's RFD gives equivalent rational tests for specified classes of radical inequalities; Xu's later work addresses rational conditions involving conjunctions and disjunctions~\cite{XuYao08,Xu16}. We do not replace these decision procedures: we construct a \emph{sufficient} comparison that preserves equality and prove the residual nonnegativity separately. Sra's elementary-symmetric order and logarithmic integral provide an existing root-sum comparison principle~\cite{Sra2017}; we apply it to a constructed proxy, not as a new comparison theorem. For polynomial certificates, see~\cite{Parrilo2003,Harrison2007} for precedents in semidefinite relaxation and exact square certificates. Our weighted squares apply on the nonnegative orthant: candidate squared bases and sparse rational weights may be proposed by an independent symbolic sum-of-squares heuristic module treated strictly as an untrusted black box; once the squared polynomials and nonnegative polynomial weights are fixed, verifying the identity reduces to exact linear expansion (Theorem~\ref{thm:fixed-sound}), neither relying on numerical semidefinite Gram solvers nor placing the heuristic proposer inside the trusted kernel.}

\lang{得到有理余项以后，还有一个独立问题：怎样把非负性写成读者能核对的恒等式？排序后用相邻差换元，沿用杨路的差分代换思想~\cite{YangSDS2006}；陈胜利与黄方剑对三元对称式的 Schur 分拆则提供了多项式可读证明的一条相关路线~\cite{ChenHuang2006}。两者和本文的构权处在不同层次：它们处理多项式，本文先处理如何从根式得到适合核验的多项式。根式方程也可交给实代数判定~\cite{Collins75,bpr,xia-yang}，但判定为真不等于已经给出本文所追求的短证明链。}{Once the rational remainder is known, a separate question remains: how can its nonnegativity be written as an identity a reader can check? Replacing sorted variables by adjacent differences follows Yang's difference substitution~\cite{YangSDS2006}. Chen and Huang's Schur decomposition of symmetric ternary forms gives another route to readable polynomial proofs~\cite{ChenHuang2006}. These methods address the polynomial stage; our starting question is how to obtain a suitable polynomial from the radicals. Real algebraic decision methods also apply to formulations with root equations~\cite{Collins75,bpr,xia-yang}, but a truth verdict does not by itself give the short chain sought here.}

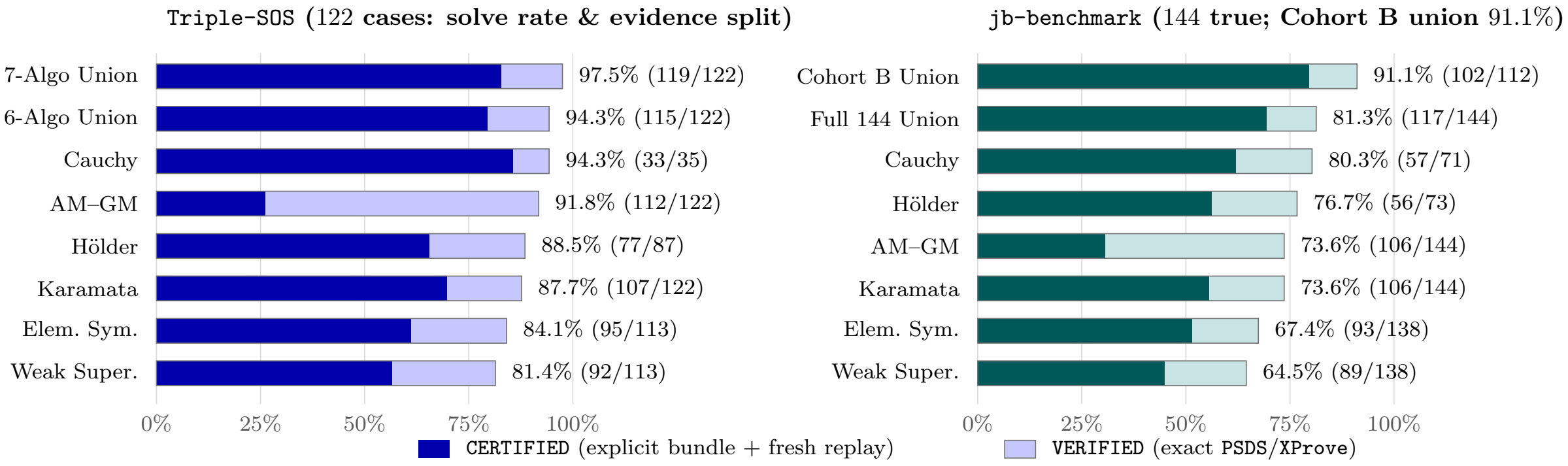
\begin{figure}[ht]
\centering
\resizebox{\linewidth}{!}{%
\begin{tikzpicture}[font=\scriptsize]
  % Left panel: Triple-SOS (122 cases)
  \begin{scope}[xshift=0cm]
    \node[anchor=south west, font=\footnotesize\bfseries] at (0, 4.85)
      {\texttt{Triple-SOS} ($122$ \lang{题：适用域获证率与证据分层}{cases: solve rate \& evidence split})};
    \foreach \pct/\x in {0/0, 25/1.35, 50/2.70, 75/4.05, 100/5.40} {
      \draw[black!15] (\x, 0.15) -- (\x, 4.70);
      \node[anchor=north, text=black!65] at (\x, 0.15) {\pct\%};
    }
    % Rows: y, label, cert_pct, total_pct, txt
    \foreach \y/\lbl/\cp/\tp/\txt in {
      4.40/{\lang{7 算法总并集}{7-Algo Union}}/82.8/97.5/{97.5\% (119/122)},
      3.85/{\lang{6 单侧并集}{6-Algo Union}}/79.5/94.3/{94.3\% (115/122)},
      3.30/{\lang{加权 Cauchy}{Cauchy}}/85.7/94.3/{94.3\% (33/35)},
      2.75/{\lang{AM--GM 均值}{AM--GM}}/26.2/91.8/{91.8\% (112/122)},
      2.20/{\lang{加权 H\"older}{H\"older}}/65.5/88.5/{88.5\% (77/87)},
      1.65/{\lang{普通优超}{Karamata}}/69.7/87.7/{87.7\% (107/122)},
      1.10/{\lang{初等对称}{Elem.\ Sym.}}/61.1/84.1/{84.1\% (95/113)},
      0.55/{\lang{弱优超}{Weak Super.}}/56.6/81.4/{81.4\% (92/113)}
    } {
      \node[anchor=east] at (-0.10, \y) {\lbl};
      \fill[blue!22] (0, \y-0.16) rectangle ({0.054*\tp}, \y+0.16);
      \fill[blue!68!black] (0, \y-0.16) rectangle ({0.054*\cp}, \y+0.16);
      \draw[black!55] (0, \y-0.16) rectangle ({0.054*\tp}, \y+0.16);
      \node[anchor=west, font=\scriptsize] at ({0.054*\tp+0.08}, \y) {\txt};
    }
  \end{scope}

  % Right panel: jb-benchmark (144 true cases)
  \begin{scope}[xshift=10.65cm]
    \node[anchor=south west, font=\footnotesize\bfseries] at (0, 4.85)
      {\texttt{jb-benchmark} ($144$ \lang{真题；纯代数 Cohort B 并集 $91.1\%$}{true; Cohort B union $91.1\%$})};
    \foreach \pct/\x in {0/0, 25/1.35, 50/2.70, 75/4.05, 100/5.40} {
      \draw[black!15] (\x, 0.15) -- (\x, 4.70);
      \node[anchor=north, text=black!65] at (\x, 0.15) {\pct\%};
    }
    \foreach \y/\lbl/\cp/\tp/\txt in {
      4.40/{\lang{Cohort B 并集}{Cohort B Union}}/79.5/91.1/{91.1\% (102/112)},
      3.85/{\lang{全集总并集}{Full 144 Union}}/69.4/81.3/{81.3\% (117/144)},
      3.30/{\lang{加权 Cauchy}{Cauchy}}/62.0/80.3/{80.3\% (57/71)},
      2.75/{\lang{加权 H\"older}{H\"older}}/56.2/76.7/{76.7\% (56/73)},
      2.20/{\lang{AM--GM 均值}{AM--GM}}/30.6/73.6/{73.6\% (106/144)},
      1.65/{\lang{普通优超}{Karamata}}/55.6/73.6/{73.6\% (106/144)},
      1.10/{\lang{初等对称}{Elem.\ Sym.}}/51.4/67.4/{67.4\% (93/138)},
      0.55/{\lang{弱优超}{Weak Super.}}/44.9/64.5/{64.5\% (89/138)}
    } {
      \node[anchor=east] at (-0.10, \y) {\lbl};
      \fill[teal!22] (0, \y-0.16) rectangle ({0.054*\tp}, \y+0.16);
      \fill[teal!70!black] (0, \y-0.16) rectangle ({0.054*\cp}, \y+0.16);
      \draw[black!55] (0, \y-0.16) rectangle ({0.054*\tp}, \y+0.16);
      \node[anchor=west, font=\scriptsize] at ({0.054*\tp+0.08}, \y) {\txt};
    }
  \end{scope}

  % Legend
  \fill[blue!68!black] (3.4, -0.55) rectangle (3.8, -0.32);
  \node[anchor=west] at (3.88, -0.43) {\texttt{CERTIFIED}\lang{（显式证书束 + 新进程无搜索重放）}{ (explicit bundle + fresh replay)}};
  \fill[blue!22] (11.0, -0.55) rectangle (11.4, -0.32);
  \draw[black!55] (11.0, -0.55) rectangle (11.4, -0.32);
  \node[anchor=west] at (11.48, -0.43) {\texttt{VERIFIED}\lang{（精确 \texttt{PSDS}/\texttt{XProve} 判定）}{ (exact \texttt{PSDS}/\texttt{XProve})}};
\end{tikzpicture}%
}
\caption{\lang{单算法与多算法并集在 \texttt{Triple-SOS} 及 \texttt{jb-benchmark} 上的适用域获证率与 \texttt{CERTIFIED}/\texttt{VERIFIED} 构成直观对比。}{Visual comparison of applicable solve rates and \texttt{CERTIFIED} versus \texttt{VERIFIED} breakdown across individual algorithms and their unions on \texttt{Triple-SOS} and \texttt{jb-benchmark}.}}
\label{fig:bench-bars}
\end{figure}

\paragraph{\lang{本文的主要贡献。}{Main contributions.}}
\begin{enumerate}
\item \lang{\textbf{不可约因子伙伴、分层含参权与合法组合自动枚举，以及七条恒成立放缩链。} 第~\ref{sec:defs} 节严格区分来自原根底不可约分解的结构伙伴 $\pi_i\in\Pi(F)$ 与消根恒等式强制确定的对偶量，界定六层含参权族的全域量词语义，并给出四重守卫的合法组合自动枚举算法（算法~\ref{alg:enum-combos}）；第~\ref{sec:chains} 节（命题~\ref{prop:always-valid-relaxation}、表~\ref{tab:methods-summary}）统一阐明七条经典放缩如何构造恒成立中间界与低次有理余项（含四类守恒 Karamata 运输与单二次根式的免分号对偶夹逼）。}{\textbf{Irreducible-factor partners, parametric weight families, automatic legal enumeration, and seven always-valid chains.} Section~\ref{sec:defs} separates structural partners $\pi_i\in\Pi(F)$ drawn from irreducible radicand factors from cancellation-induced duals, formalizes six-tier parametric weight families, and gives a four-guard automatic enumeration algorithm (Algorithm~\ref{alg:enum-combos}); Section~\ref{sec:chains} (Proposition~\ref{prop:always-valid-relaxation}, Table~\ref{tab:methods-summary}) shows how all seven chains yield unconditional relaxations and rational remainders, including four conservative Karamata transports and sign-free dual bracketing.}
\item \lang{\textbf{精确平方及高次幂损失与模板障碍。} 定理~\ref{thm:contact} 与命题~\ref{prop:mth-contact} 导出平方及一般 $m$ 次根组界（Cauchy 与 Hölder）的精确相对损失下界及由原题接触阶强制的权份额匹配阶；命题~\ref{prop:contact-rows} 将其化为指定数域内的线性参数方程。命题~\ref{prop:chen-degree} 与第~\ref{sec:chen-sf} 节在算例 C3 上证明两类一次权的障碍并给出二次构造；附录命题~\ref{prop:sf} 证明某些题不存在单组全域有理对称函数权，但分片权可证同一原式。}{\textbf{Exact squared and $m$th-power losses and template obstructions.} Theorem~\ref{thm:contact} and Proposition~\ref{prop:mth-contact} derive sharp relative loss lower bounds for squared and general $m$th-root Cauchy and H\"older bounds and the resulting necessary contact orders on weight shares; Proposition~\ref{prop:contact-rows} converts these into linear equations over a declared field. Proposition~\ref{prop:chen-degree} and Section~\ref{sec:chen-sf} prove linear-weight obstructions on Case C3 in two certificate languages and give quadratic constructions. Appendix Proposition~\ref{prop:sf} proves a structural obstruction to single global rational symmetric-function weights where piecewise weights succeed.}
\item \lang{\textbf{防过度放缩统一参数搜索、双侧联合算法与搜索—核验分离。} 第~\ref{sec:search}--\ref{sec:parameter-search} 节将候选生成与独立固定证书核验彻底分离（算法~\ref{alg:synth}、定理~\ref{thm:fixed-sound}、图~\ref{fig:pipeline}），在五种基础机制之上建立融合接触射流消元、精确锥半无限规划（Conic-SIP）显式上镜图模型、非凸/双凸极小极大求解、对抗割平面与 LLL 有理化的防过冲流水线（第~\ref{sec:anti-overshoot} 节，算法~\ref{alg:anti-overshoot}）及完整双侧 Cauchy--Hölder 联合架构（第~\ref{sec:joint-ch-alg} 节，算法~\ref{alg:cauchy-holder}）。}{\textbf{Anti-overshoot unified parameter search, the joint Cauchy--H\"older algorithm, and search--check separation.} Sections~\ref{sec:search}--\ref{sec:parameter-search} separate candidate synthesis from exact checking of fixed certificates (Algorithm~\ref{alg:synth}, Theorem~\ref{thm:fixed-sound}, Figure~\ref{fig:pipeline}), unify the five foundational mechanisms into a four-stage anti-overshoot pipeline with explicit Conic-SIP epigraph models, contact-jet projection, nonconvex/biconvex minimax solvers, adversarial cutting planes, and LLL rationalization (Section~\ref{sec:anti-overshoot}, Algorithm~\ref{alg:anti-overshoot}), and detail the joint two-sided Cauchy--H\"older architecture (Section~\ref{sec:joint-ch-alg}, Algorithm~\ref{alg:cauchy-holder}).}
\item \lang{\textbf{大规模多算法基准评测与跨范式文献对照。} 第~\ref{sec:benchmarks} 节在 \texttt{Triple-SOS}（$122$ 题）、\texttt{jb-benchmark}（$144+16$ 题）与 \texttt{CauchyHolder-27}（$23+4$ 题）上系统评估七个算法的独立与并集表现、证据等级与互补边界（图~\ref{fig:bench-bars}，含双侧轮换难例 \texttt{GrotexQuiz(233)} 的无提示双排序锥显式权解），并与 RFD、SimplexM、SMT/CAS 基线及 LIPS、Ineq-Comp、IneqAgent 等公开结果作透明对照（表~\ref{tab:bench-7algos}--\ref{tab:lit-comparison}）。}{\textbf{Large-scale multi-algorithm benchmark evaluation and cross-paradigm comparison.} Section~\ref{sec:benchmarks} evaluates all seven algorithms and their union across \texttt{Triple-SOS} ($122$), \texttt{jb-benchmark} ($144+16$), and \texttt{CauchyHolder-27} ($23+4$), analyzing complementarity and failure boundaries (Figure~\ref{fig:bench-bars}, including the explicit unhinted two-cone weights for \texttt{GrotexQuiz(233)}) alongside published results from RFD, SimplexM, SMT/CAS tactics, LIPS, Ineq-Comp, and IneqAgent (Tables~\ref{tab:bench-7algos}--\ref{tab:lit-comparison}).}
\item \lang{\textbf{十七道完整算例、紧凑对称轨道平方证书与全覆盖独立复核脚本。} 第~\ref{sec:examples}--\ref{sec:hard-worked} 节与附录~\ref{app:certs} 完整展示十七道代表与高难算例（其中 C3 对称函数余项与 C4 分母根式余项更新为大幅压缩的对称轨道加权平方恒等式，C17 无提示自动恢复精确调和左权），两个零求解器依赖的附属 Maple 脚本覆盖 C2、C3（双路线）、C4、C6、C7、C10、C13--C17 及 \texttt{GrotexQuiz(233)} 的固定代数证书复核。}{\textbf{Seventeen worked cases, compact symmetric-orbit square certificates, and comprehensive standalone checkers.} Sections~\ref{sec:examples}--\ref{sec:hard-worked} and Appendix~\ref{app:certs} trace seventeen worked cases end-to-end---featuring compact symmetric-orbit weighted-square identities on Cases~C3 and~C4 and automatic unhinted recovery of the exact harmonic left weights on Case~C17---accompanied by two solver-free Maple scripts verifying the fixed certificates across C2, C3 (both routes), C4, C6, C7, C10, C13--C17, and \texttt{GrotexQuiz(233)}.}
\end{enumerate}

\paragraph{\lang{阅读路线。}{Reading guide.}}
\lang{第~\ref{sec:prelim} 节先约定符号并逐项写出六条经典工具；不熟悉轮换和或优超的读者可从这里开始。第~\ref{sec:defs} 节定义不可约因子结构伙伴、消根对偶量、分层含参权族与合法组合自动枚举（算法~\ref{alg:enum-combos}、表~\ref{tab:methods-summary}）；随后第~\ref{sec:axis} 节用轴插值走完第一份完整证明，第~\ref{sec:framework}--\ref{sec:chains} 节导出精确损失并并列展示七条恒成立放缩到有理余项的证明链。第~\ref{sec:search}--\ref{sec:parameter-search} 节讨论固定核验、五种基础参数搜索、防过度放缩统一流水线与双侧联合算法；第~\ref{sec:benchmarks} 节报告三个大规模基准上的实测结果与文献对比。后半部分（第~\ref{sec:examples}--\ref{sec:hard-worked} 节）可借助表~\ref{tab:case-overview} 按方法选读；第~\ref{sec:proof-reading}--\ref{sec:conclusion} 节总结可读性、Lean 形式化边界与开放问题。各题出处见附录~\ref{app:case-sources}，数组定理证明、搜索细则、补充例、完整证书与实验口径分别汇总于附录~\ref{app:rules}--\ref{app:evidence}。}{Section~\ref{sec:prelim} introduces notation and states the six classical rules term by term. Section~\ref{sec:defs} defines irreducible-factor structural partners, cancellation duals, hierarchical parametric weight families, and automatic legal enumeration (Algorithm~\ref{alg:enum-combos}, Table~\ref{tab:methods-summary}). Section~\ref{sec:axis} then walks through a complete proof by axis interpolation, followed by exact loss identities (Section~\ref{sec:framework}) and the seven always-valid rational-remainder chains (Section~\ref{sec:chains}). Sections~\ref{sec:search}--\ref{sec:parameter-search} treat fixed checking, five foundational searches, the unified anti-overshoot pipeline, and the joint Cauchy--H\"older algorithm, while Section~\ref{sec:benchmarks} presents our large-scale benchmark evaluation and literature comparison. In the second half (Sections~\ref{sec:examples}--\ref{sec:hard-worked}), Table~\ref{tab:case-overview} indexes all seventeen cases by method and difficulty, and Sections~\ref{sec:proof-reading}--\ref{sec:conclusion} summarize readability, Lean formalization boundaries, and open questions. Problem sources appear in Appendix~\ref{app:case-sources}, while array proofs, search details, supplementary cases, exact certificates, and run settings are organized into Appendices~\ref{app:rules}--\ref{app:evidence}.}

\section{\lang{符号约定与经典工具}{Notation and classical tools}}\label{sec:prelim}
\lang{本文的做法可以先用一句话概括：用容易作精确计算的式子控制根式，再检查这个界是否紧到足以证明原题。本节说明后文的常用记号，并逐项写出所依赖的六条经典结论；来自原根式不可约因子的结构伙伴、消根对偶伙伴、含参权族、合法组合自动枚举以及接触阶定理将在紧随其后的第~\ref{sec:defs}--\ref{sec:framework} 节给出。}{The approach is to bound radicals by expressions that admit exact calculation, then check whether the bounds are tight enough to prove the original inequality. This section introduces the recurring notation and states the six classical results term by term. Structural partners drawn from irreducible factors of the input radicands, cancellation-induced dual factors, parametric weight families, automatic enumeration of legal combinations, and the contact-order theorem follow immediately in Sections~\ref{sec:defs}--\ref{sec:framework}.}

\subsection{\lang{怎样读本文的记号}{How to read the notation}}
\paragraph{\lang{轮换不是任意置换。}{Cyclic rotation is not arbitrary permutation.}}
\lang{$x,y,z$ 或 $a,b,c$ 是题目的三个变量；常记 $S=x+y+z$，有些例子写小写 $s$。轮换求和只把三个变量依次转一格：}{The three input variables are written $x,y,z$ or $a,b,c$. We often write $S=x+y+z$, or use lowercase $s$ in some examples. A cyclic sum rotates the variables one position at a time:}
\[
 \cyc f(x,y,z)=f(x,y,z)+f(y,z,x)+f(z,x,y).
\]
\lang{例如，$\cyc x^2y=x^2y+y^2z+z^2x$，不含 $x^2z$。附录的 $\orb$ 才对所标项作所有变量置换，重复项只计一次。轮换不变的题不一定在任意交换两个变量后不变，因此不能只凭轮换性就假定 $x\le y\le z$。}{For example, $\cyc x^2y=x^2y+y^2z+z^2x$ does not include $x^2z$. In the appendices, $\orb$ instead sums all distinct variable permutations of the indicated term. Cyclic invariance does not imply invariance under swapping two variables, so it does not by itself justify assuming $x\le y\le z$.}

\paragraph{\lang{根底、不可约因子、根项与原域。}{Radicands, irreducible factors, radical terms and the original domain.}}
\lang{$F_i$ 是第 $i$ 项的实际根底，$r_i=\sqrt{F_i}$（一般 $k$ 次根时为 $F_i^{1/k}$）是该项的值；$i$ 只是项的编号，三项时 $\sum_i r_i=r_1+r_2+r_3$。平方根与偶次根一律取非负实主值。若一个非负根项写作 $g\sqrt f$，且已知 $g\ge0$，其实际根底记为 $F=g^2f$，但不能因此放弃原来的条件 $f\ge0$ 或补回原分母为零的点。将有理根底写成既约商并在有理数域上做不可约因式分解 $F_i=c_i\prod_\ell P_{i,\ell}^{\nu_{i,\ell}}$（$\nu_{i,\ell}\in\mathbb{Z}$），其中在原域上恒正的不可约多项式因子 $P_{i,\ell}$ 构成了第~\ref{sec:defs} 节构造结构伙伴的代数原子。每题的原域 $\Omega$ 以题面为准；本稿假定原分母在该域严格正，新引入的除数则必须另行核验严格正性。}{Here $F_i$ is the actual radicand of the $i$th term, and $r_i=\sqrt{F_i}$ (or $F_i^{1/k}$ for general $k$th roots) is its value. The index $i$ numbers the terms: for three terms, $\sum_i r_i=r_1+r_2+r_3$. Square and even roots are principal nonnegative real roots. If a nonnegative term is written $g\sqrt f$ with $g\ge0$, its actual radicand is $F=g^2f$, while the original condition $f\ge0$ and exclusions at zero denominators remain in force. Writing a rational radicand in lowest terms and factoring over $\mathbb{Q}$ as $F_i=c_i\prod_\ell P_{i,\ell}^{\nu_{i,\ell}}$ ($\nu_{i,\ell}\in\mathbb{Z}$) exposes the positive irreducible polynomial factors $P_{i,\ell}$ on the domain, which serve in Section~\ref{sec:defs} as the algebraic building blocks for structural partners. Each problem specifies its own domain $\Omega$; original denominators are assumed strictly positive on $\Omega$, and every newly introduced divisor requires its own positivity proof.}

\paragraph{\lang{权、伙伴、含参基与比较数组。}{Weights, partners, parametric bases and comparison arrays.}}
\lang{$w_i$ 是第 $i$ 项的辅助权，$W=\sum_i w_i$ 是权和，$w_i/W$ 是它在全组中的份额（要求 $W>0$）。权不改变题面原有的外系数。实际构权时，常把来自原根底不可约因子的\emph{结构伙伴} $\pi_i(x)$ 与带未知常数参数 $\theta=(\theta_1,\dots,\theta_m)$ 的\emph{含参基函数} $\Phi_i(x;\theta)$ 相乘（或作分式组合），先抵消通分余项中的奇异高次分母，再通过调参使放缩在取等处贴合；一旦选定参数 $\theta^*$，同一组常数必须对整个原域 $\Omega$ 有效。权、结构伙伴、消根对偶量、含参权族以及合法组合自动枚举的严格定义见第~\ref{sec:defs} 节。}{An auxiliary weight $w_i$ belongs to term $i$, with total $W=\sum_i w_i>0$ and group share $w_i/W$. Weights never alter the outer coefficients of the input inequality. In practice, $w_i$ is assembled by combining a \emph{structural partner} $\pi_i(x)$---built from positive irreducible factors of the original radicands to cancel singular or high-degree denominators---with a \emph{parametric basis} $\Phi_i(x;\theta)$ carrying unknown constants $\theta=(\theta_1,\dots,\theta_m)$ tuned to keep the relaxation tight near equality. Once $\theta^*$ is fixed, the same constants must work across the entire domain $\Omega$. Formal definitions of weights, structural partners, cancellation duals, parametric weight families, and automatic legal enumeration appear in Section~\ref{sec:defs}.}

\paragraph{\lang{排序、前缀与取等。}{Sorting, prefixes and equality.}}
\lang{$A,B$ 常表示两组待比较的根底。$A_i$ 是原来排在第 $i$ 位的数；$A_{(i)}$ 是从小到大排序后的第 $i$ 项。\emph{升序前缀和}就是最小的若干项之和。例如 $A=(6,1,4)$ 排成 $(1,4,6)$，三个前缀和为 $1,5,11$。$A,B$ 各自排序，不要求相同的置换。说两数组是同一多重集，就是说排序后逐项相同，重复项也计数。原题两端相等的点称为取等点；当构造的界也在该点取到原值时，称该界在此贴合。表~\ref{tab:notation} 汇总了贯穿后文的核心记号。}{We often write $A,B$ for two arrays of radicands. $A_i$ is the original entry at position $i$, whereas $A_{(i)}$ is the $i$th smallest entry. An \emph{increasing prefix sum} adds the smallest entries. For instance, $A=(6,1,4)$ sorts to $(1,4,6)$ with prefix sums $1,5,11$. Sort $A$ and $B$ independently. They agree as multisets if their sorted entries agree, including multiplicities. At an equality point the original two sides coincide. A bound is tight there if it also attains the value it bounds. Table~\ref{tab:notation} summarizes the core notation used throughout the paper.}

\begin{table}[ht]
\centering\small
\setlength{\tabcolsep}{5pt}
\renewcommand{\arraystretch}{1.14}
\begin{tabular}{@{}>{\raggedright\arraybackslash}p{.25\linewidth}>{\raggedright\arraybackslash}p{.71\linewidth}@{}}
\toprule
\lang{记号}{Symbol} & \lang{含义与所在章节}{Meaning and primary reference} \\
\midrule
$\Omega,\;\Omega^\circ;\;S$ &
\lang{原题定义域及其相对内部；三元坐标和 $S=x+y+z$（或 $a+b+c$）}{Problem domain and its relative interior; coordinate sum $S=x+y+z$ (or $a+b+c$)} \\
$\cyc f,\;\orb f$ &
\lang{三项轮换和 $f(x,y,z)+f(y,z,x)+f(z,x,y)$；不同变量置换轨道和（附录~\ref{app:certs}）}{Three-term cyclic sum vs.\ sum over distinct variable permutations (Appendix~\ref{app:certs})} \\
$F_i,\;r_i=F_i^{1/k};\;\mathcal{P}_+(F)$ &
\lang{第 $i$ 槽实际有理根底与非负主根值；$\Omega^\circ$ 上恒正的本原不可约因子集（定义~\ref{def:partner}）}{Actual rational radicand and principal $k$th root in slot $i$; domain-positive primitive irreducible factors (Definition~\ref{def:partner})} \\
$\pi_i\in\Pi(F),\;w_i(x;\theta)$ &
\lang{由 $\mathcal{P}_+(F)$ 组装的结构伙伴与含参总权 $w_i=\pi_i\Phi_i$，组权和 $W=\sum_i w_i>0$（第~\ref{sec:defs} 节）}{Structural partner built from $\mathcal{P}_+(F)$ and parametric weight $w_i=\pi_i\Phi_i$ with total $W=\sum_i w_i>0$ (Section~\ref{sec:defs})} \\
$E_i,\;B_i,\;T_{ij}$ &
\lang{消根恒等式唯一强制的对偶量（如 $F_i/s_i,F_i/w_i,w_i^3/F_i$）；数组比较代理 $B_i=(dw_i/W)^2$；守恒运输阵 $T_{ij}$}{Cancellation-forced dual ($F_i/s_i,F_i/w_i,w_i^3/F_i$); array proxy $B_i=(dw_i/W)^2$; transport matrix $T_{ij}$} \\
$A_{(1)}\le A_{(2)}\le A_{(3)},\;P_k$ &
\lang{独立升序重排条目与第 $k$ 阶升序前缀差 $P_k=\sum_{i\le k}(A_{(i)}-B_{(i)})$（定理~\ref{thm:weak}）}{Independently sorted entries and $k$th increasing prefix gap $P_k=\sum_{i\le k}(A_{(i)}-B_{(i)})$ (Theorem~\ref{thm:weak})} \\
$M_{\mathrm{eq}}\theta=b_{\mathrm{eq}},\;\mathcal{R}_{\mathrm{rat},j}$ &
\lang{取等与接触阶线性射流约束（零空间 $\theta=\theta_*+Nz$）与第 $j$ 条有理余项义务（第~\ref{sec:anti-overshoot} 节）}{Linear contact-jet system (nullspace $\theta=\theta_*+Nz$) and $j$th rational remainder obligation (Section~\ref{sec:anti-overshoot})} \\
\bottomrule
\end{tabular}
\caption{\lang{全文核心记号速查表。}{Quick reference for core notation used throughout the paper.}}
\label{tab:notation}
\end{table}

\subsection{\lang{控制单个根或整组根的三个经典不等式}{Three classical inequalities for bounding roots}}
\lang{先把用到的各项写全。均值不等式一次处理两个数，用来估计一个平方根；Cauchy--Schwarz 和 Hölder 则一次处理三项。以下每条公式都可以直接代数值，不必先会读求和号。经典形式参见~\cite{HLP}。}{We write out all the terms first. The mean inequality uses two numbers to bound one square root. Cauchy--Schwarz and H\"older treat three terms together. Each formula below can be used without summation notation. See~\cite{HLP} for the classical forms.}

\paragraph{\lang{二元均值不等式：一次只估计一个根。}{Two-number means: bound one root at a time.}}
\lang{对 $x,y>0$，调和平均、几何平均、算术平均依次排列：}{For $x,y>0$, the harmonic, geometric and arithmetic means satisfy}
\[
 \frac{2xy}{x+y}\le\sqrt{xy}\le\frac{x+y}{2},
 \qquad \left(\frac{x+y}{2}\right)^2-xy=\frac{(x-y)^2}{4}.
\]
\lang{右边是 AM--GM；用 $xy$ 除以右边的两个正数便得左边。两处都在 $x=y$ 时且仅在此时取等。右边对 $x,y\ge0$ 仍成立；若恰有一个数为零，左边的两项均为零。对根底 $F\ge0$，任选种子 $s>0$，令两个数为 $s$ 与其乘法对偶量 $F/s$。两者乘积恒为 $F$；改变 $s$ 只改变上下界：}{The right-hand comparison is AM--GM; dividing $xy$ by the two positive quantities in that comparison gives the left-hand one. Equality on either side holds exactly when $x=y$. AM--GM also holds for $x,y\ge0$; if just one number vanishes, both quantities in the lower comparison are zero. For a radicand $F\ge0$, choose a seed $s>0$ and pair it with its multiplicative dual $F/s$. Their product stays $F$; changing $s$ changes only the bounds:}
\[
 \boxed{\frac{2sF}{s^2+F}\le\sqrt F\le\frac{s+F/s}{2}.}
\]
\lang{当 $F>0$，两个界恰在 $s=\sqrt F$ 时贴合；当 $F=0$，只有下界贴合。例如 $F=9$、$s=2$ 给 $36/13\le3\le13/4$；改用 $s=3$，两界都等于 $3$。（对一般 $k$ 次根 $F^{1/k}$，$k$ 元加权 AM--GM/HM 同样给出有理上下包络 $F^{1/k}\le \frac{(k-1)s+F/s^{k-1}}{k}$ 与 $F^{1/k}\ge \frac{k s^{k-1}F}{(k-1)F+s^k}$。）}{For $F>0$, both bounds are tight exactly at $s=\sqrt F$; for $F=0$, only the lower bound is tight. For instance, $F=9$ and $s=2$ give $36/13\le3\le13/4$; with $s=3$, both bounds equal $3$. (For a general $k$th root $F^{1/k}$, $k$-term AM--GM/HM similarly gives the rational upper and lower envelopes $F^{1/k}\le \frac{(k-1)s+F/s^{k-1}}{k}$ and $F^{1/k}\ge \frac{k s^{k-1}F}{(k-1)F+s^k}$.)}

\paragraph{\lang{三项 Cauchy--Schwarz（及一般 $k$ 次幂组上界）：给根式和的幂找上界。}{Three-term Cauchy--Schwarz (and $k$th-power group upper bounds): an upper bound on the root sum.}}
\lang{对任意实数 $a_1,a_2,a_3,b_1,b_2,b_3$，}{For any real $a_1,a_2,a_3,b_1,b_2,b_3$,}
\[
 (a_1b_1+a_2b_2+a_3b_3)^2
 \le (a_1^2+a_2^2+a_3^2)(b_1^2+b_2^2+b_3^2).
\]
\lang{把右边减左边，展开即得三个平方：}{Subtract the left side from the right and expand to get three squares:}
\[
 (a_1b_2-a_2b_1)^2+(a_1b_3-a_3b_1)^2+(a_2b_3-a_3b_2)^2.
\]
\lang{三项同时为零时且仅在此时取等：若两组都不是零向量，它们须成比例；若有一组全零，也取等。令 $a_i=\sqrt{w_i}$、$b_i=\sqrt{F_i/w_i}$（$w_i>0$，$F_i\ge0$），每对因子相乘仍是原来的根：}{Equality holds exactly when all three squares vanish: two nonzero lists must be proportional, and a zero list also gives equality. Take $a_i=\sqrt{w_i}$ and $b_i=\sqrt{F_i/w_i}$ ($w_i>0$, $F_i\ge0$). Each pair still multiplies to the original root:}
\[
 \boxed{(\sqrt{F_1}+\sqrt{F_2}+\sqrt{F_3})^2
 \le (w_1+w_2+w_3)\left(\frac{F_1}{w_1}+\frac{F_2}{w_2}+\frac{F_3}{w_3}\right).}
\]
\lang{若有正根，取等恰在 $\sqrt{F_1}/w_1=\sqrt{F_2}/w_2=\sqrt{F_3}/w_3$ 时。零根可以参加估计，但若有正根且各权严格正，个别零根会使不等式严格。三根全零时两边都是零。（对一般 $k$ 次根，用 $k$ 组 Hölder 将 $k-1$ 份 $w_i$ 与一份 $F_i/w_i^{k-1}$ 配对，即得 $(\sum_i F_i^{1/k})^k\le (\sum_i w_i)^{k-1}(\sum_i F_i/w_i^{k-1})$。）}{If any root is positive, equality holds exactly when $\sqrt{F_1}/w_1=\sqrt{F_2}/w_2=\sqrt{F_3}/w_3$. Zero roots are allowed, but a zero root alongside a positive one makes the bound strict when every weight is positive. If all three roots vanish, both sides are zero. (For $k$th roots, $k$-factor H\"older pairing $k-1$ copies of $w_i$ with $F_i/w_i^{k-1}$ gives $(\sum_i F_i^{1/k})^k\le (\sum_i w_i)^{k-1}(\sum_i F_i/w_i^{k-1})$.)}

\paragraph{\lang{三项 Hölder：给根式和的幂找下界。}{Three-term H\"older: a lower bound on the root sum.}}
\lang{本文用到的三组等指数形式是下面这条。三组数 $a_i,b_i,c_i$ 都非负：}{The equal-exponent form used here takes three lists of nonnegative numbers $a_i,b_i,c_i$:}
\begin{multline*}
 (\sqrt[3]{a_1b_1c_1}+\sqrt[3]{a_2b_2c_2}+\sqrt[3]{a_3b_3c_3})^3\\
 \le (a_1+a_2+a_3)(b_1+b_2+b_3)(c_1+c_2+c_3).
\end{multline*}
\lang{如果有一组全零，两边都为零。否则将每组除以它自己的和。每列立方根不大于该列三个数的算术平均；把三列相加，右边恰为 $1$，再乘回各组的和。三组归一化后逐项相同，正是取等条件。现在取 $a_i=b_i=\sqrt{F_i}$、$c_i=w_i^3/F_i$（$w_i,F_i>0$），左边每列的立方根恰是 $w_i$。移项得}{If a list is all zero then both sides vanish. Otherwise divide each list by its own total. Each cube root is at most the arithmetic mean of the three entries in its column. Adding the three column means gives $1$; restore the original totals to get the inequality. The normalized lists agree entry by entry exactly at equality. Now take $a_i=b_i=\sqrt{F_i}$ and $c_i=w_i^3/F_i$ ($w_i,F_i>0$), so the cube root in column $i$ is $w_i$. Rearranging gives}
\[
 \boxed{(\sqrt{F_1}+\sqrt{F_2}+\sqrt{F_3})^2
 \ge \frac{(w_1+w_2+w_3)^3}{w_1^3/F_1+w_2^3/F_2+w_3^3/F_3}.}
\]
\lang{同样，根值与权成比例时且仅在此时取等。（一般 $k$ 次根取 $k$ 列 $F_i^{1/k}$ 与一列 $w_i^{k+1}/F_i$，即得 $(\sum_i F_i^{1/k})^k\ge (\sum_i w_i)^{k+1}/(\sum_i w_i^{k+1}/F_i)$。）如果某个 $F_i=0$，不能代入这个分式；C15 就展示了如何先处理可能为零的一项。双侧联合放缩还用到四组数，但仍只有三项。四组 $a_i,b_i,c_i,d_i$ 均非负时，有}{Again equality holds exactly when the roots are proportional to the weights. (For $k$th roots, pairing $k$ columns of $F_i^{1/k}$ with $w_i^{k+1}/F_i$ gives $(\sum_i F_i^{1/k})^k\ge (\sum_i w_i)^{k+1}/(\sum_i w_i^{k+1}/F_i)$.) Do not substitute $F_i=0$ into this fraction; C15 shows how to handle a potentially zero root separately. The joint method also uses four lists, still with just three terms. For nonnegative $a_i,b_i,c_i,d_i$,}
\begin{multline*}
 (\sqrt[4]{a_1b_1c_1d_1}+\sqrt[4]{a_2b_2c_2d_2}+\sqrt[4]{a_3b_3c_3d_3})^4\\
 \le (a_1+a_2+a_3)(b_1+b_2+b_3)(c_1+c_2+c_3)(d_1+d_2+d_3).
\end{multline*}
\lang{证明仍是先归一化，再逐列用算术--几何平均；四数的均值不等式可两两应用二元 AM--GM，再比较两组的均值。四组和均正时，取等仍要求归一化后逐项相同；任一组全零时自动取等。}{Normalize and apply AM--GM to each column as before. The four-number AM--GM inequality itself follows from the two-number case by grouping into pairs and then comparing the pair means. If all totals are positive, equality again means the normalized lists agree entry by entry. A zero list gives equality automatically.}

\subsection{\lang{比较两组根底的三个定理}{Three theorems for comparing arrays of radicands}}
\lang{下列三条规则都比较两组根底。为统一方向，目标写成}{All three rules compare two arrays of radicands. We write the desired direction as}
\[
 \sum_i\sqrt{A_i}\ge\sum_i\sqrt{B_i}.
\]
\lang{若实际根底在右侧，就把它记为 $B$。下列各规则给出充分条件，不是必要条件。}{If the actual radicands occur on the right, call them $B$. The following rules give sufficient, not necessary, conditions.}

\paragraph{\lang{初等对称函数比较。}{Elementary symmetric comparison.}}
\lang{三元数组 $A$ 的三个初等对称函数为}{The three elementary symmetric functions of a ternary array $A$ are}
\[
 e_1(A)=A_1+A_2+A_3,\quad e_2(A)=A_1A_2+A_2A_3+A_3A_1,\quad
 e_3(A)=A_1A_2A_3.
\]
\lang{不必排序。只要两组非负数满足下面三条，就能比较根和：}{No sorting is needed. For two nonnegative triples, the three tests give}
\begin{align*}
 A_1+A_2+A_3&\ge B_1+B_2+B_3,\\
 A_1A_2+A_2A_3+A_3A_1&\ge B_1B_2+B_2B_3+B_3B_1,\\
 A_1A_2A_3&\ge B_1B_2B_3
\end{align*}
\[
 \Longrightarrow\quad
 \sqrt{A_1}+\sqrt{A_2}+\sqrt{A_3}
 \ge\sqrt{B_1}+\sqrt{B_2}+\sqrt{B_3}.
\]
\lang{一般地，$e_k$ 是所有由 $k$ 个不同下标选出的乘积之和。对等长非负数组，若 $e_k(A)\ge e_k(B)$ 对每个 $k$ 成立，则 $\sum_i\sqrt{A_i}\ge\sum_i\sqrt{B_i}$；取等恰在两组根底为同一多重集时~\cite{ChenSF,Sra2017}。例如 $A=(2,4,6)$、$B=(1,4,7)$，三行分别是 $12=12$、$44>39$、$48>28$，故前一组的根和严格较大。附录定理~\ref{thm:sf} 给出证明，并说明为什么也可直接检验移位乘积 $\prod_i(t+A_i)$ 与 $\prod_i(t+B_i)$（$t>0$）。}{In general $e_k$ sums the products over all choices of $k$ distinct indices. For equal-length nonnegative arrays, $e_k(A)\ge e_k(B)$ for every $k$ implies $\sum_i\sqrt{A_i}\ge\sum_i\sqrt{B_i}$. Equality holds exactly when the arrays agree as multisets~\cite{ChenSF,Sra2017}. For instance, with $A=(2,4,6)$ and $B=(1,4,7)$, the three tests are $12=12$, $44>39$, and $48>28$, so the first triple has the larger root sum. Appendix Theorem~\ref{thm:sf} proves the rule and explains why one may also test the shifted products $\prod_i(t+A_i)$ and $\prod_i(t+B_i)$ directly for $t>0$.}

\paragraph{\lang{普通优超：总量相等，比较两个小项。}{Ordinary majorization: equal totals, compare the smaller entries.}}
\lang{两组三个非负数分别从小到大排成 $x_1\le x_2\le x_3$ 与 $y_1\le y_2\le y_3$。检查：}{Sort the two nonnegative triples separately as $x_1\le x_2\le x_3$ and $y_1\le y_2\le y_3$. Check that}
\[
 \begin{aligned}
 x_1&\ge y_1,\\
 x_1+x_2&\ge y_1+y_2,\\
 x_1+x_2+x_3&=y_1+y_2+y_3.
 \end{aligned}
 \quad\Longrightarrow\quad
 \sqrt{x_1}+\sqrt{x_2}+\sqrt{x_3}
 \ge\sqrt{y_1}+\sqrt{y_2}+\sqrt{y_3}.
\]
\lang{最后一行是\emph{等式}。例如 $(2,4,6)$ 和 $(1,4,7)$ 总和相同，最小一项和最小两项之和分别是 $2>1$、$6>5$。这就是 Karamata 不等式在平方根上的用法~\cite{Karamata1932,Kadelburg2005}。}{The last line is an \emph{equality}. For example, $(2,4,6)$ and $(1,4,7)$ have the same total, and the smallest entry and smallest two entries give $2>1$ and $6>5$. This is the square-root case of Karamata's inequality~\cite{Karamata1932,Kadelburg2005}.}
\lang{若两数组总和相等，且 $A$ 的每个升序前缀和不少于 $B$ 的对应前缀和，就称较分散的 $B$ 优超 $A$。等总和时，也可以比较大项：$B$ 的最大若干项的和不小于 $A$ 的对应和。Karamata 不等式说明，对包含全部数组值的区间上的任意凹函数 $f$，有 $\sum_i f(A_i)\ge\sum_i f(B_i)$；凸函数反向~\cite{MOA}。若 $f$ 严格凹或严格凸，等号恰是同一多重集。平方根在非负半轴严格凹，故可用于本题。}{Suppose the arrays have equal totals and every increasing prefix sum of $A$ is at least its counterpart in $B$. Then the more dispersed array $B$ majorizes $A$. With equal totals this is equivalent to asking for the largest entries of $B$ to have at least the corresponding partial sums of $A$. Karamata's inequality gives $\sum_i f(A_i)\ge\sum_i f(B_i)$ for any concave function $f$ on an interval containing the entries, with reverse direction for convex $f$~\cite{MOA}. For strict concavity or convexity, equality means the arrays agree as multisets. The square root is strictly concave on the nonnegative half-line.}
\lang{还可以把混合比例直接写出来。取九个非负数 $t_{ij}$，每行、每列各三个数之和都为 $1$，并且}{Another way is to write down the mixing proportions. Take nine nonnegative entries $t_{ij}$, with the three entries in each row and each column adding to $1$, such that}
\[
 \begin{aligned}
 x_1&=t_{11}y_1+t_{12}y_2+t_{13}y_3,\\
 x_2&=t_{21}y_1+t_{22}y_2+t_{23}y_3,\\
 x_3&=t_{31}y_1+t_{32}y_2+t_{33}y_3.
 \end{aligned}
\]
\lang{第一行就给出 $\sqrt{x_1}\ge t_{11}\sqrt{y_1}+t_{12}\sqrt{y_2}+t_{13}\sqrt{y_3}$：把右端平方，再用三项 Cauchy--Schwarz 即可。另两行同理；相加后，每个 $\sqrt{y_j}$ 的系数是对应列的和，恰为 $1$。一般凹函数的同一步是 Jensen 不等式。上面的数值例中，保持 $4$ 不变，首尾各取自身的 $5/6$ 和另一端的 $1/6$，便把 $(1,4,7)$ 混合成 $(2,4,6)$。}{The first row gives $\sqrt{x_1}\ge t_{11}\sqrt{y_1}+t_{12}\sqrt{y_2}+t_{13}\sqrt{y_3}$: square the right side and apply three-term Cauchy--Schwarz. Do the same for the other rows and add. Each $\sqrt{y_j}$ then has coefficient one by the column-sum condition. For general concave functions, this step is Jensen's inequality. In the numerical example, leave $4$ unchanged and mix $5/6$ of each endpoint with $1/6$ of the other. This takes $(1,4,7)$ to $(2,4,6)$.}

\paragraph{\lang{弱优超：最后一行也可以是不等式。}{Weak supermajorization: the last line can also be an inequality.}}
\lang{仍将两组三个非负数各自升序排列。现在允许 $x$ 的总和比 $y$ 大：}{Again sort the nonnegative triples separately. Now $x$ may have a larger total than $y$:}
\[
 \begin{aligned}
 x_1&\ge y_1,\\
 x_1+x_2&\ge y_1+y_2,\\
 x_1+x_2+x_3&\ge y_1+y_2+y_3.
 \end{aligned}
 \quad\Longrightarrow\quad
 \sqrt{x_1}+\sqrt{x_2}+\sqrt{x_3}
 \ge\sqrt{y_1}+\sqrt{y_2}+\sqrt{y_3}.
\]
\lang{例如把上例的 $(2,4,6)$ 第一项抬高到 $3$，得到 $x=(3,4,6)$ 与 $y=(1,4,7)$，升序前缀和分别为 $(3,7,13)$ 和 $(1,5,12)$。此时总和不同（$13>12$），普通优超的条件不再满足，且最大项 $6<7$ 不能逐项比较，但三条前缀检查仍全部通过。记三行的差为 $D_1,D_2,D_3$。若各分母为正，令 $h_i=1/(\sqrt{x_i}+\sqrt{y_i})$，则 $h_1\ge h_2\ge h_3>0$。将每个根差有理化，再合并同类项，便得到}{For instance, raise the first entry of $(2,4,6)$ to $3$, giving $x=(3,4,6)$ and $y=(1,4,7)$ with increasing prefix sums $(3,7,13)$ and $(1,5,12)$. Their totals now differ ($13>12$), so ordinary majorization no longer applies, and $6<7$ rules out entrywise comparison; yet all three prefix tests still pass. Call the three gaps $D_1,D_2,D_3$. With positive denominators, $h_i=1/(\sqrt{x_i}+\sqrt{y_i})$ satisfy $h_1\ge h_2\ge h_3>0$. Rationalize the root differences, then collect terms to get}
\begin{multline*}
 (\sqrt{x_1}-\sqrt{y_1})+(\sqrt{x_2}-\sqrt{y_2})+(\sqrt{x_3}-\sqrt{y_3})\\
 =(h_1-h_2)D_1+(h_2-h_3)D_2+h_3D_3\ge0.
\end{multline*}
\lang{若分母为零，删去开头两组同时为零的项，对剩下的项作同样的计算；若全为零，就直接取等。}{If a denominator vanishes, remove the common leading zeros and use the same calculation on the remaining entries. Equality is immediate if all entries vanish.}
\lang{本文所称弱优超只要求 $A$ 的每个升序前缀和不少于 $B$ 的对应前缀和，\emph{不要求总和相等}。它推出对非减凹函数的和比较 $\sum_i f(A_i)\ge\sum_i f(B_i)$~\cite{MOA}。上面的有理化恒等式最便于初等理解；附录定理~\ref{thm:weak} 改用切线加平方误差的分解，一并证明任意维数下的结论以及「等号恰是同一多重集」。}{Here weak supermajorization asks that every increasing prefix sum of $A$ be at least the corresponding prefix sum of $B$, \emph{without requiring equal totals}. It implies $\sum_i f(A_i)\ge\sum_i f(B_i)$ for nondecreasing concave functions~\cite{MOA}. The rationalized identity above gives the most elementary proof of the inequality; Appendix Theorem~\ref{thm:weak} instead uses a tangent-plus-square decomposition to prove both arbitrary-length arrays and the exact multiset equality condition in one stroke.}

\lang{下一节给出伙伴（来自原根式不可约因子的结构伙伴与消根对偶量）、含参权族及合法组合自动枚举的严格定义，并用一张对照表汇总七条证明链；随后第~\ref{sec:axis} 节通过轴插值例走完第一份完整证明。}{The next section defines structural partners from irreducible radicand factors, cancellation duals, parametric weight families, and automatic legal enumeration, summarizing all seven proof chains in one table; Section~\ref{sec:axis} then walks through a first complete proof by axis interpolation.}

\section{\lang{伙伴、含参权与合法组合的自动枚举}{Partners, parametric weights, and automatic enumeration of legal combinations}}\label{sec:defs}
\lang{在根式不等式的自动证明中，「权」如果只在通用多项式空间里盲目升次，往往会产生两个致命问题：一是原根底 $F_i$ 的分子或分母进入 Hölder 项 $w_i^3/F_i$、Cauchy 项 $F_i/w_i$ 后，通分余项次数爆炸甚至在边界出现奇异极点；二是参数空间既缺乏不可约因子结构引导，又混入大量量纲不齐、破坏局部交换对称或在原域变号的非法组合。本节将「来自原根底不可约因子的结构伙伴」「由消根恒等式唯一确定的消根对偶量」「分层含参权族」以及「合法（伙伴 $\times$ 含参权）组合的自动枚举算法」严格分开定义。}{In automated proving of radical inequalities, blindly increasing polynomial degree in a generic template space fails for two structural reasons: first, uncompensated numerators or denominators of $F_i$ enter $w_i^3/F_i$ or $F_i/w_i$ and inflate the cleared rational remainder or create boundary singularities; second, an unfiltered template pool mixes scale-mismatched, symmetry-breaking, or sign-indefinite combinations. This section strictly separates \emph{structural partners} extracted from irreducible factors of the original radicands, \emph{cancellation-induced dual quantities}, \emph{hierarchical parametric weight families}, and \emph{automatic enumeration of legal partner--weight combinations}.}

\begin{definition}[\lang{辅助权与种子}{Auxiliary weight and seed}]\label{def:weight}
\lang{给定原域 $\Omega$ 上的根式比较，\emph{辅助权}（在逐根均值规则中称\emph{种子}）是引入用来调节放缩松紧的辅助有理函数或指定实嵌入数域（及二次根式扩域）上的代数函数，\emph{绝不改变原题的外系数与原域}。按尺度作用分为三类：}{Given a radical comparison on a domain $\Omega$, an \emph{auxiliary weight} (called a \emph{seed} in slotwise mean bounds) is an auxiliary rational function, or algebraic function over a declared real-embedded number field (or quadratic radical extension), introduced to control the tightness of a bound \emph{without altering the original outer coefficients or domain}. Auxiliary weights fall into three scale classes:}
\begin{enumerate}
\item \lang{\textbf{绝对尺度敏感量：} 如逐根 AM--GM/HM 的正种子 $s_i>0$、有理包络辅助量 $u>0$，以及将组界转成有理根和端点时的尺度 $h>0$。把它们同乘正常数会直接改变所得界。}{\textbf{Scale-sensitive quantities:} such as positive slotwise AM--GM/HM seeds $s_i>0$, rational-envelope auxiliaries $u>0$, and rational-endpoint scales $h>0$. Rescaling them by a common positive constant changes the resulting bound.}
\item \lang{\textbf{同组比例不变量：} 如平方（或 $k$ 次）Cauchy 与 Hölder 的正组权 $w_i>0$，以及初等对称函数与弱优超中用于分拆目标的非负权 $w_i\ge0$（总和 $W=\sum_i w_i>0$）。同组各权共乘同一正函数不改变所得放缩。}{\textbf{Proportion-invariant group weights:} such as positive weights $w_i>0$ in squared (or $k$th-power) Cauchy or H\"older bounds, and nonnegative weights $w_i\ge0$ with $W=\sum_i w_i>0$ in symmetric-function and weak-supermajorization splits. Multiplying all weights in one group by the same positive factor leaves the bound unchanged.}
\item \lang{\textbf{守恒运输权：} 如普通优超（Karamata）中的非负运输矩阵条目 $T_{ij}\ge0$。其行和、列和分别固定为原题外权（等权情形均为 $1$），且行重心须精确配平目标节点。}{\textbf{Mass-preserving transport weights:} nonnegative matrix entries $T_{ij}\ge0$ in ordinary (Karamata) majorization whose row and column sums match the fixed outer masses of the original problem (all equal to $1$ in the unweighted case) and whose row barycenters match the target nodes.}
\end{enumerate}
\end{definition}

\begin{definition}[\lang{来自不可约因子的结构伙伴、消根对偶量与比较代理}{Irreducible-factor structural partners, cancellation duals, and comparison proxies}]\label{def:partner}\label{def:struct-partner}
\lang{设第 $i$ 个根槽含 $k$ 次主根 $F_i^{1/k}$（本文算例主要取 $k=2$，引擎支持一般整数 $k\ge2$），将有理根底在 $\mathbb{Q}[x,y,z]$ 中作既约不可约分解}{Let slot $i$ carry the principal $k$th root $F_i^{1/k}$ ($k=2$ in our worked examples; general integers $k\ge2$ in the implementation), and factor the reduced rational radicand over $\mathbb{Q}[x,y,z]$ as}
\begin{equation}\label{eq:radicand-factor}
 F_i(x)=\frac{\mathrm{numer}(F_i)}{\mathrm{denom}(F_i)}
 =c_i\prod_{\ell=1}^{L_i} P_{i,\ell}(x)^{\nu_{i,\ell}},
 \qquad c_i\in\mathbb{Q}_{>0},\quad \nu_{i,\ell}\in\mathbb{Z}\setminus\{0\},
\end{equation}
\lang{其中各 $P_{i,\ell}$ 为本原不可约多项式。本文严格区分两层互补的「伙伴」概念：}{where each $P_{i,\ell}$ is a primitive irreducible polynomial. We distinguish two complementary notions of partner:}
\begin{enumerate}
\item \lang{\textbf{来自原根底不可约因子的结构伙伴（Structural partner $\pi_i\in\Pi(F)$）：} 首先，对指数 $m$（如三次 Hölder 中 $m=3$，一般 $k$ 次根 Hölder 中 $m=k+1$），令互补指数 $\beta_{i,\ell}=(m-(\nu_{i,\ell}\bmod m))\bmod m\in\{0,\dots,m-1\}$，则\emph{最小完全幂配平骨架} $\mathrm{ine}_{2,i}=d_i\prod_\ell P_{i,\ell}^{\beta_{i,\ell}}$ 与整式（或有理）底 $Q_i=r_i\prod_\ell P_{i,\ell}^{(\nu_{i,\ell}+\beta_{i,\ell})/m}$ 满足精确恒等式 $F_i\cdot\mathrm{ine}_{2,i}=Q_i^m$，指示了为消去 $1/F_i$ 中不可约分母所需的最小因子幂次。更一般地，收集所有在原域内恒正的不可约因子集 $\mathcal{P}_+(F)=\{P_{i,\ell}: P_{i,\ell}(x)>0\text{ 于 }\Omega^\circ\}$，按复杂度由低到高生成有限\emph{结构伙伴池} $\Pi(F)$：}{\textbf{Structural partners from irreducible radicand factors ($\pi_i\in\Pi(F)$):} First, for power index $m$ (e.g.\ $m=3$ in cubic H\"older, or $m=k+1$ for $k$th roots), setting $\beta_{i,\ell}=(m-(\nu_{i,\ell}\bmod m))\bmod m\in\{0,\dots,m-1\}$ defines the \emph{minimal perfect-power skeleton} $\mathrm{ine}_{2,i}=d_i\prod_\ell P_{i,\ell}^{\beta_{i,\ell}}$ and root base $Q_i=r_i\prod_\ell P_{i,\ell}^{(\nu_{i,\ell}+\beta_{i,\ell})/m}$ satisfying $F_i\cdot\mathrm{ine}_{2,i}=Q_i^m$, which identifies the minimal irreducible factors needed to clear $1/F_i$. Collecting all domain-positive irreducible factors $\mathcal{P}_+(F)=\{P_{i,\ell}: P_{i,\ell}(x)>0\text{ on }\Omega^\circ\}$, we build the finite \emph{structural partner pool} $\Pi(F)$ in ascending complexity tiers:}
\begin{itemize}
\item \lang{\emph{(P0) 平凡单位伙伴：} $\pi_i(x)\equiv 1$；}{\emph{(P0) Trivial unit partner:} $\pi_i(x)\equiv 1$;}
\item \lang{\emph{(P1) 双根式分裂伙伴：} 当题面含两组异构根底 $(F_i,G_i)$ 时，纳入整槽根底及其互比 $\{F_i,G_i,F_i^{-1},G_i^{-1},F_i/G_i,G_i/F_i\}$；}{\emph{(P1) Dual-radical split partners:} when two distinct radical groups $(F_i,G_i)$ appear, include $\{F_i,G_i,F_i^{-1},G_i^{-1},F_i/G_i,G_i/F_i\}$;}
\item \lang{\emph{(P2) 单不可约因子及其倒数：} $P\in\mathcal{P}_+(F)$ 与 $1/P$（轮换题对首槽选 $P$ 并轮换生成 $(\pi_1,\pi_2,\pi_3)$；非轮换或三角形 Ravi 代换题按三槽独立不可约因子配成三元组 $(P_1,P_2,P_3)$ 与 $(P_1^{-1},P_2^{-1},P_3^{-1})$）；}{\emph{(P2) Single irreducible factors and reciprocals:} $P\in\mathcal{P}_+(F)$ and $1/P$ (rotated cyclically from slot 1 for cyclic inputs, or paired as slot-matched triples $(P_1,P_2,P_3)$ and $(P_1^{-1},P_2^{-1},P_3^{-1})$ for non-cyclic / Ravi inputs);}
\item \lang{\emph{(P3) 根指数匹配高次幂：} $P^r$ 与 $P^{-r}$（如 $k=3$ 取 $r=2$，$k\ge4$ 取 $r\in\{2,3\}$，非轮换取 $(P_1^{k-1},P_2^{k-1},P_3^{k-1})$）；}{\emph{(P3) Root-index-matched powers:} $P^r$ and $P^{-r}$ (with $r=2$ for $k=3$, $r\in\{2,3\}$ for $k\ge4$, and $(P_1^{k-1},P_2^{k-1},P_3^{k-1})$ in non-cyclic mode);}
\item \lang{\emph{(P4) 双不可约因子乘积与有理比：} $P_aP_b$、$(P_aP_b)^{-1}$ 与 $P_a/P_b$（$P_a\ne P_b\in\mathcal{P}_+(F)$）。}{\emph{(P4) Pairwise irreducible products and ratios:} $P_aP_b$, $(P_aP_b)^{-1}$, and $P_a/P_b$ for distinct $P_a,P_b\in\mathcal{P}_+(F)$.}
\end{itemize}
\lang{结构伙伴 $\pi_i$ 作为前置乘法骨架进入权函数 $w_i(x;\theta)=\pi_i(x)\,\Phi_i(x;\theta)$，其作用是在展开有理余项前精确约去高次或奇异的不可约因子（如算例 C2 取不可约分子伙伴 $\pi_a=41905a^2+746496bc$ 使 $w_a^3/F_a$ 完全消去分母 $N_a^2$；算例 C7 取左根底乘积伙伴消去 $1/F_x$）。}{A structural partner $\pi_i$ enters the weight ansatz multiplicatively as $w_i(x;\theta)=\pi_i(x)\,\Phi_i(x;\theta)$, canceling singular or high-degree irreducible factors before denominator clearance (as in Case C2, where $\pi_a=41905a^2+746496bc$ eliminates $N_a^2$ from $w_a^3/F_a$, and Case C7, where $\pi_x=F_x$ eliminates $1/F_x$).}
\item \lang{\textbf{由消根配平恒等式强制确定的对偶伙伴（Cancellation-induced dual partner）与比较代理：} 一旦总权 $w_i$（或种子 $s_i$）固定，经典不等式的消根恒等式便\emph{唯一强制}确定进入另一侧的配对量（后文凡不加修饰单称「伙伴」且上下文已给定 $w_i$ 或 $s_i$ 时，均指此消根对偶量）：逐根 AM--GM/HM 为 $F_i/s_i$（满足 $s_i(F_i/s_i)=F_i$）；平方 Cauchy 为 $F_i/w_i$（一般 $k$ 次为 $F_i/w_i^{k-1}$）；三次 Hölder 为 $E_i=w_i^3/F_i$（满足 $F_iE_i=w_i^3$，一般 $k$ 次为 $w_i^{k+1}/F_i$）；双伙伴四次 Hölder 给定 $w_i,\beta_i>0$ 后为 $E_i=w_i^4/(F_i\beta_i)$（满足 $F_iE_i\beta_i=w_i^4$）。对三种数组方法，权不进入乘积消根，而是通过\emph{目标和守恒} $\sum_i u_i=d$ 生成比较根 $u_i=d\,w_i/W$ 与\emph{比较代理} $B_i=u_i^2$（初等对称函数与弱优超），或通过\emph{质量与重心守恒}生成中间节点 $Y_i=\sum_j T_{ij}X_j$（普通优超）。}{\textbf{Cancellation-induced dual partners and comparison proxies:} Once the full weight $w_i$ (or seed $s_i$) is chosen, the classical bounding identity \emph{uniquely forces} the paired dual quantity (whenever $w_i$ or $s_i$ is already fixed, ``partner'' without qualification refers to this cancellation dual): $F_i/s_i$ in slotwise AM--GM/HM ($s_i(F_i/s_i)=F_i$); $F_i/w_i$ in squared Cauchy ($F_i/w_i^{k-1}$ for $k$th roots); $E_i=w_i^3/F_i$ in cubic H\"older ($F_iE_i=w_i^3$, or $w_i^{k+1}/F_i$ for $k$th roots); and $E_i=w_i^4/(F_i\beta_i)$ in two-partner quartic H\"older ($F_iE_i\beta_i=w_i^4$). In the three array methods, weights act instead through conservation laws: \emph{target-sum conservation} $\sum_i u_i=d$ defines comparison roots $u_i=d\,w_i/W$ and \emph{comparison proxies} $B_i=u_i^2$ (elementary symmetric functions and weak supermajorization), while \emph{mass and barycenter conservation} defines transported nodes $Y_i=\sum_j T_{ij}X_j$ (ordinary majorization).}
\end{enumerate}
\end{definition}

\begin{definition}[\lang{分层含参权族}{Hierarchical parametric weight family}]\label{def:param-weight}
\lang{给定结构伙伴 $\pi=(\pi_1,\pi_2,\pi_3)\in\Pi(F)$ 与有限基函数族 $\mathcal{B}$，一个\emph{含参权族} $\mathcal{W}(\pi,\mathcal{B})$ 由四项要素组成：}{Given a structural partner tuple $\pi=(\pi_1,\pi_2,\pi_3)\in\Pi(F)$ and a finite basis template $\mathcal{B}$, a \emph{parametric weight family} $\mathcal{W}(\pi,\mathcal{B})$ consists of four data:}
\begin{enumerate}
\item \lang{\textbf{参数化代数表达式：} 在原变量 $x=(a,b,c)$ 与常数参数向量 $\theta=(p,q,\dots)\in\mathbb{R}^m$ 中的显式权式}{A \textbf{parametric algebraic expression} in the problem variables $x=(a,b,c)$ and constant parameter vector $\theta=(p,q,\dots)\in\mathbb{R}^m$,}
\begin{equation}\label{eq:param-weight-ansatz}
 w_i(x;\theta)=\pi_i(x)\,\frac{\sum_{r=1}^{m_N}\theta_r\,\phi_{i,r}(x)}{D_i(x;\theta_D)},
\end{equation}
\lang{按表示能力分为六层标准基族：（i）齐次对称/轮换多项式基（$0$ 至 $4$ 次，如一次轴对称基 $\theta_1 x+\theta_2(y+z)$、轮换一次基 $\theta_1 x+\theta_2 y+\theta_3 z$、二次对称基 $\theta_1 x^2+\theta_2(y^2+z^2)+\theta_3 x(y+z)+\theta_4 yz$ 等，$D_i\equiv 1$）及非齐次题的仿射/二次非齐次基；（ii）零半定开销初等平方和正基（如 $x^2,(y-z)^2,(2x-y-z)^2,x(y-z)^2$ 等，$\theta_r\ge0$ 直接保证分子非负）及 $3\times 3$ 半正定 Gram 二次型基；（iii）由题面目标中的常数根号 $\alpha_1,\alpha_2$（如 C1 的 $\sqrt5$、C3 的 $\sqrt{527}$）自动张成的实代数扩域基 $\mathbb{Q}(\alpha_1,\alpha_2)$；（iv）有理分式与倒数权基（$D_i(x;\theta_D)=\sum_s \theta_{D,s}\psi_{i,s}(x)$，包括 C3 的倒数二次权 $1/[A(y^2+z^2)+Bx(y+z)]$ 与双侧联合的保对角有理扰动 $b_i(1+pd_i)/(1+qE)$）；（v）单二次根式扩域基 $P_i(x;\theta)+D_i(x;\theta)\sqrt{Q(x)}$ 与有理包络辅助基（含零次对称有理比 $(xy+yz+zx)/(x^2+y^2+z^2)$）；（vi）普通优超的含参双随机与加权守恒运输阵族 $T(x;\theta)$。}{organized into six hierarchical basis tiers: (i) homogeneous symmetric/cyclic polynomial bases of degree $0$--$4$ (e.g.\ $\theta_1 x+\theta_2(y+z)$, $\theta_1 x+\theta_2 y+\theta_3 z$, quadratic $\theta_1 x^2+\theta_2(y^2+z^2)+\theta_3 x(y+z)+\theta_4 yz$, with $D_i\equiv1$) and inhomogeneous affine/quadratic bases; (ii) zero-SDP elementary SOS bases (such as $x^2,(y-z)^2,(2x-y-z)^2,x(y-z)^2$, where $\theta_r\ge0$ guarantees nonnegativity directly) and $3\times3$ PSD Gram forms; (iii) exact algebraic extension bases over $\mathbb{Q}(\alpha_1,\alpha_2)$ generated automatically from constant radicals in the statement (e.g.\ $\sqrt5$ in C1, $\sqrt{527}$ in C3); (iv) rational fractional and reciprocal bases ($D_i(x;\theta_D)=\sum_s\theta_{D,s}\psi_{i,s}(x)$, including $1/[A(y^2+z^2)+Bx(y+z)]$ in C3 and diagonal-preserving perturbations $b_i(1+pd_i)/(1+qE)$ in joint bounds); (v) single-radical quadratic extensions $P_i(x;\theta)+D_i(x;\theta)\sqrt{Q(x)}$ and rational envelope auxiliaries (including degree-$0$ symmetric ratios $(xy+yz+zx)/(x^2+y^2+z^2)$); and (vi) parametric doubly stochastic and weighted moment-preserving transport matrices $T(x;\theta)$ for Karamata majorization.}
\item \lang{\textbf{参数允许域与系数域：} 声明的锥/箱约束域 $\Theta$（线性不等式、二阶锥/幂锥或半正定锥）以及精确恢复目标域 $\mathbb{K}\subseteq\mathbb{R}$（有理数域 $\mathbb{Q}$ 或指定实嵌入的有限代数数域）。}{\textbf{Admissible parameter domain and field:} a declared box/conic parameter domain $\Theta$ and exact target coefficient field $\mathbb{K}\subseteq\mathbb{R}$ ($\mathbb{Q}$ or a finite number field with a specified real embedding).}
\item \lang{\textbf{全域固定常数的量词语义} $\exists\theta\in\Theta\cap\mathbb{K}^m\;\forall x\in\Omega$：必须找到\emph{同一组}不随 $x$ 移动的精确常数 $\theta^*$，使全部权正性、守恒性与有理余项非负条件对所有 $x\in\Omega$ 同时成立（若颠倒为 $\forall x\,\exists\theta$，只需逐点令 $w_i=\sqrt{F_i(x)}$ 即可零损失，却未消去根号，不能构成证明）。}{\textbf{Global constant-parameter quantifier semantics} $\exists\theta\in\Theta\cap\mathbb{K}^m\;\forall x\in\Omega$: a \emph{single} constant tuple $\theta^*$ independent of $x$ must satisfy all domain, conservation, and remainder obligations simultaneously across $\Omega$ (reversing to $\forall x\,\exists\theta$ would allow $w_i=\sqrt{F_i(x)}$ pointwise with zero loss while eliminating no radical).}
\item \lang{\textbf{槽共享规则与独立合法性义务：} 轮换题三槽共用同一 $\theta$ 并轮换变量 $(x,y,z)$，非轮换或分组题按槽独立配参；满足取等接触方程绝不自动保证分母在 $\Omega$ 上恒正，也不自动保证全域余项非负。}{\textbf{Slot-sharing rules and independent admissibility:} cyclic templates share $\theta$ across rotated slots while non-cyclic or grouped templates parameterize slots separately; satisfying local equality equations never automatically certifies global denominator positivity or remainder nonnegativity.}
\end{enumerate}
\end{definition}

\subsection{\lang{合法（伙伴 \texorpdfstring{$\times$}{x} 含参权）组合的自动枚举}{Automatic enumeration of legal (partner \texorpdfstring{$\times$}{x} parametric weight) combinations}}\label{sec:combo-enum}
\lang{给定输入不等式后，伙伴池 $\Pi(F)$ 与六层含参基族 $\mathcal{B}$ 的笛卡尔积含有大量代数冗余或非法项。程序不靠人工逐题指定模板，而是按算法~\ref{alg:enum-combos} 自动过滤并按复杂度分层枚举合法的 $(\pi,\mathcal{B})$ 组合。}{Given an input inequality, the raw Cartesian product of the partner pool $\Pi(F)$ and the six basis tiers contains many invalid or algebraically redundant pairs. Rather than relying on hand-picked templates per problem, our proposer automatically filters and schedules legal $(\pi,\mathcal{B})$ combinations in ascending complexity via Algorithm~\ref{alg:enum-combos}.}

\begin{algorithm}[\lang{合法（结构伙伴 $\times$ 含参权基）组合的自动枚举}{Automatic enumeration of legal (structural partner $\times$ parametric basis) combinations}]\label{alg:enum-combos}
\leavevmode
\begin{enumerate}
\item \lang{\textbf{不可约分解与正伙伴池提取：} 对实际根底 $F_i$ 的分子与分母在 $\mathbb{Q}[x,y,z]$ 中做无平方与不可约因式分解~\eqref{eq:radicand-factor}，在原域采样网格 $\mathcal{S}_{\mathrm{dom}}\subset\Omega$（含对角点、单纯形内点、近边与近角探测点）上检验各不可约因子的严格正性，剔除在 $\Omega^\circ$ 内变号、恒零或三槽全同为常数的退化因子，按 (P0)$\to$(P1)$\to$(P2)$\to$(P3)$\to$(P4) 顺序组装候选伙伴池 $\Pi(F)$。}{\textbf{Irreducible factorization and positive partner extraction:} Compute the square-free and irreducible factorizations~\eqref{eq:radicand-factor} of $\mathrm{numer}(F_i)$ and $\mathrm{denom}(F_i)$ over $\mathbb{Q}[x,y,z]$. Screen irreducible factors on a domain probe grid $\mathcal{S}_{\mathrm{dom}}\subset\Omega$ (diagonal, interior, near-edge, and near-corner points), discarding factors that change sign, vanish on $\Omega^\circ$, or reduce to identical constants across slots, and assemble $\Pi(F)$ in tier order (P0)$\to$(P1)$\to$(P2)$\to$(P3)$\to$(P4).}
\item \lang{\textbf{守卫一——齐次次数与尺度不变性对齐：} 若原题齐次，记单根齐次次数为 $d_{\mathrm{rad}}=\deg(F_i)/k$。对绝对尺度敏感规则（AM--GM/HM、有理包络 $u$、端点尺度 $h$），强制齐次次数精确匹配 $\deg(\pi_i)+\deg(N_i)-\deg(D_i)=d_{\mathrm{rad}}$（非整数或负分子次数立即剪枝）；对同组比例不变规则（平方/$k$ 次 Cauchy、Hölder、初等对称函数、弱优超），允许枚举目标有效总次数 $d_{\mathrm{eff}}\in\{0,1,2,3,4\}$ 并由 $\deg(N_i)-\deg(D_i)=d_{\mathrm{eff}}-\deg(\pi_i)$ 反推所需基次数，同时自动剔除三槽相等的公因子（因其不改变 $w_i/W$）。}{\textbf{Guard 1 --- Homogeneous degree and scale alignment:} For homogeneous inputs with root degree $d_{\mathrm{rad}}=\deg(F_i)/k$, enforce exact degree matching $\deg(\pi_i)+\deg(N_i)-\deg(D_i)=d_{\mathrm{rad}}$ on scale-sensitive rules (AM--GM/HM, rational envelope $u$, endpoint scale $h$), pruning fractional or negative basis degrees immediately. For proportion-invariant rules (Cauchy, H\"older, symmetric functions, weak supermajorization), sweep target effective degrees $d_{\mathrm{eff}}\in\{0,1,2,3,4\}$ via $\deg(N_i)-\deg(D_i)=d_{\mathrm{eff}}-\deg(\pi_i)$ and prune slot-independent common factors that leave $w_i/W$ invariant.}
\item \lang{\textbf{守卫二——局部交换对称性相容过滤：} 若轮换题的首槽根底与目标满足 $(y,z)$-交换对称 $F_1(x,z,y)=F_1(x,y,z)$，在配对 $(y,z)$-对称多项式基时自动过滤破坏该对称性的偏斜伙伴 $\pi_1(x,z,y)\ne\pi_1(x,y,z)$，除非配对完整轮换非对称基以补偿偏斜。}{\textbf{Guard 2 --- Local exchange-symmetry compatibility:} When a cyclic problem's first radicand and target satisfy $(y,z)$-exchange symmetry $F_1(x,z,y)=F_1(x,y,z)$, prune skewed partners $\pi_1(x,z,y)\ne\pi_1(x,y,z)$ from $(y,z)$-symmetric basis tiers unless paired with full cyclic bases.}
\item \lang{\textbf{守卫三——域内正性、极点安全与典范签名去重：} 剔除在合法边界探测点触发零除或数值病态（$\max\pi_i/\min\pi_i>10^{12}$）的伙伴；利用精确求值向量签名（比例不变规则先按槽和归一化，单根有理上界按恒等式 $u(v)=u(F/v)$ 归并互逆对）去除等价权族，避免重复送入下游搜参与认证。}{\textbf{Guard 3 --- Domain positivity, pole safety, and canonical signature deduplication:} Reject partners that vanish or blow up on legal boundary probes ($\max\pi_i/\min\pi_i>10^{12}$), and deduplicate algebraically equivalent families by normalized evaluation signatures (merging common-factor rescalings and reciprocal-equivalent envelopes $u(v)=u(F/v)$).}
\item \lang{\textbf{守卫四——低复杂度优先的分层调度：} 按「纯多项式基（$\pi=1$，$0\to 4$ 次）$\to$ 不可约因子伙伴乘低次基（$\pi\in\Pi(F)\setminus\{1\}$）$\to$ 有理分式/倒数基 $\to$ 常数代数扩域与单二次根式扩域基」的顺序生成有序组合队列 $(\pi^{(1)},\mathcal{B}^{(1)})$, $(\pi^{(2)},\mathcal{B}^{(2)})$, $\dots$，在共享总时间预算内逐个送入第~\ref{sec:anti-overshoot} 节的参数搜索器，一旦某组合通过独立精确认证即返回最短可读证书。}{\textbf{Guard 4 --- Complexity-ordered layered schedule:} Emit surviving pairs $(\pi^{(1)},\mathcal{B}^{(1)})$, $(\pi^{(2)},\mathcal{B}^{(2)})$, $\dots$ in strict complexity order---pure polynomial bases ($\pi=1$, degrees $0\to4$), irreducible-partner polynomial bases ($\pi\in\Pi(F)\setminus\{1\}$), rational/reciprocal templates, and algebraic or quadratic-radical extensions---dispatching them under one shared root budget to the parameter search of Section~\ref{sec:anti-overshoot}.}
\end{enumerate}
\end{algorithm}

\paragraph{\lang{微型贯穿算例：结构伙伴与消根对偶量如何协同（预告算例 C2）。}{Micro-example: how structural partners and cancellation duals cooperate (previewing Case C2).}}
\lang{以算例 C2（第~\ref{sec:grotex} 节）的首项 $\frac{N_a}{(a+b+c)\sqrt{b^2+bc+c^2}}$（$N_a=41905a^2+746496bc$）为例：其实际根底因式分解为 $F_a=N_a^2\,(a+b+c)^{-2}(b^2+bc+c^2)^{-1}$。算法~\ref{alg:enum-combos} 第 1 步提取域内恒正的不可约分子因子 $N_a\in\mathcal{P}_+(F)$ 组成 (P2) 层结构伙伴 $\pi_a=N_a$；守卫一、二将其与同具 $(b,c)$-交换对称的二次含参基 $\Phi_a(a,b,c;\theta)=\theta_1 a(a+b+c)+\theta_2 bc$ 配成 $w_a=\pi_a\Phi_a$（三槽共有的 $(a+b+c)$ 因不改变组份额 $w_a/W$ 被自动剪枝）。一旦将 $w_a$ 代入三次 Hölder，消根恒等式便唯一强制出对偶量 $E_a=w_a^3/F_a=(a+b+c)^2(b^2+bc+c^2)N_a\Phi_a^3$——结构伙伴 $\pi_a=N_a$ 恰好提前约去了奇异分母 $1/N_a^2$，使通分余项保持在 $12$ 次整式而非膨胀至 $24$ 次，随后仅需边界接触比即可唯一锁定 $\theta_1:\theta_2=8:9$。}{Take the first summand $\frac{N_a}{(a+b+c)\sqrt{b^2+bc+c^2}}$ ($N_a=41905a^2+746496bc$) of Case~C2 (Section~\ref{sec:grotex}), whose actual radicand factors as $F_a=N_a^2\,(a+b+c)^{-2}(b^2+bc+c^2)^{-1}$. Step~1 of Algorithm~\ref{alg:enum-combos} extracts the domain-positive irreducible factor $N_a\in\mathcal{P}_+(F)$ as a Tier-(P2) structural partner $\pi_a=N_a$, and Guards~1--2 pair it with the $(b,c)$-symmetric quadratic basis $\Phi_a(a,b,c;\theta)=\theta_1 a(a+b+c)+\theta_2 bc$ (pruning slot-common $(a+b+c)$ factors that leave $w_a/W$ unchanged) to form $w_a=\pi_a\Phi_a$. Substituting $w_a$ into cubic H\"older uniquely forces the cancellation dual $E_a=w_a^3/F_a=(a+b+c)^2(b^2+bc+c^2)N_a\Phi_a^3$: the structural partner $\pi_a=N_a$ cancels $1/N_a^2$ before denominator clearance---keeping the polynomial remainder at degree $12$ instead of $24$---after which boundary contact immediately fixes $\theta_1:\theta_2=8:9$.}

\begin{table}[ht]
\centering\small
\setlength{\tabcolsep}{4pt}
\renewcommand{\arraystretch}{1.18}
\begin{tabular}{@{}>{\raggedright\arraybackslash}p{.13\linewidth}>{\raggedright\arraybackslash}p{.16\linewidth}>{\raggedright\arraybackslash}p{.175\linewidth}>{\raggedright\arraybackslash}p{.15\linewidth}>{\raggedright\arraybackslash}p{.115\linewidth}>{\raggedright\arraybackslash}p{.17\linewidth}@{}}
\toprule
\lang{放缩规则}{Rule} &
\lang{自由量（含结构伙伴 $\pi_i$）}{Free weight $w_i=\pi_i\Phi_i$} &
\lang{消根对偶量 / 比较代理}{Cancellation dual / proxy} &
\lang{组织恒等式}{Organizing identity} &
\lang{缩放不变}{Scale inv.} &
\lang{正根取等条件}{Positive equality} \\
\midrule
AM--GM / HM &
\lang{种子 $s_i>0$}{Seed $s_i>0$} &
\lang{对偶伙伴 $F_i/s_i$}{Dual $F_i/s_i$} &
$s_i(F_i/s_i)=F_i$ &
\lang{否}{No} &
$s_i=\sqrt{F_i}$ \\
\lang{平方 Cauchy}{Sq.\ Cauchy} &
\lang{组权 $w_i>0$}{Weight $w_i>0$} &
\lang{对偶伙伴 $F_i/w_i$}{Dual $F_i/w_i$} &
$w_i(F_i/w_i)=F_i$ &
\lang{是}{Yes} &
$w_i\propto\sqrt{F_i}$ \\
\lang{三次 Hölder}{Cubic H\"older} &
\lang{组权 $w_i>0$}{Weight $w_i>0$} &
\lang{对偶伙伴 $E_i=w_i^3/F_i$}{Dual $w_i^3/F_i$} &
$F_iE_i=w_i^3$ &
\lang{是}{Yes} &
$w_i\propto\sqrt{F_i}$ \\
\lang{四次 Hölder}{Quartic H\"older} &
\lang{$w_i>0$ 与 $\beta_i>0$}{$w_i,\beta_i>0$} &
\lang{对偶伙伴 $w_i^4/(F_i\beta_i)$}{Dual $w_i^4/(F_i\beta_i)$} &
$F_iE_i\beta_i=w_i^4$ &
\lang{各组是}{Per group} &
$w_i,\beta_i\propto\sqrt{F_i}$ \\
\lang{初等对称}{Elem.\ sym.} &
$w_i\ge0,\;W>0$ &
$u_i=dw_i/W,\;B_i=u_i^2$ &
$\sum_i u_i=d$ &
\lang{是}{Yes} &
\lang{$\{u_i\}=\{\sqrt{F_i}\}$（多重集）}{$\{u_i\}=\{\sqrt{F_i}\}$ (multiset)} \\
\lang{普通优超}{Ord.\ maj.} &
\lang{运输阵 $T_{ij}\ge0$}{Transport $T_{ij}\ge0$} &
$Y_i=\sum_j T_{ij}X_j$ &
\lang{行列和与重心}{Marginals \& moments} &
\lang{不适用}{N/A} &
\lang{各行不混异值}{No mixing of distinct nodes} \\
\lang{弱优超}{Weak super.} &
$w_i\ge0,\;W>0$ &
$u_i=dw_i/W,\;B_i=u_i^2$ &
$\sum_i u_i=d$ &
\lang{是}{Yes} &
\lang{$\{u_i\}=\{\sqrt{F_i}\}$（多重集）}{$\{u_i\}=\{\sqrt{F_i}\}$ (multiset)} \\
\lang{双侧联合}{Joint two-sided} &
\lang{左 $w_i$（或 $w_i,\beta_i$）、右 $v_j$（及 $h$）}{Left $w_i$ (or $w_i,\beta_i$), right $v_j$ (and $h$)} &
\lang{左 $w_i^3/F_i$（或 $w_i^4/(F_i\beta_i)$）、右 $G_j/v_j$}{Left $w_i^3/F_i$ (or $w_i^4/(F_i\beta_i)$), right $G_j/v_j$} &
\lang{$R_L-R_R+\ell-U$、$H-C$ 或 $H-U$}{$R_L-R_R+\ell-U$, $H-C$, or $H-U$} &
\lang{$H,H_4,C$ 是；$\ell(h),U(v_j)$ 否}{$H,H_4,C$ yes; $\ell(h),U(v_j)$ no} &
\lang{两侧零损失且余项零}{Zero loss both sides \& gap $0$} \\
\bottomrule
\end{tabular}
\caption{\lang{七条放缩链的自由调节量（由结构伙伴 $\pi_i\in\Pi(F)$ 与含参基 $\Phi_i(x;\theta)$ 组合）、消根对偶量/比较代理、组织恒等式与正根取等条件总览。零根边界注意点分述于第~\ref{sec:prelim} 节与第~\ref{sec:chains} 节。}{Summary of free weights/seeds (assembled from structural partners $\pi_i\in\Pi(F)$ and parametric bases $\Phi_i(x;\theta)$), cancellation duals/proxies, organizing identities, scale invariance, and positive-root equality conditions across the seven proof chains. Zero-root caveats are detailed in Sections~\ref{sec:prelim} and~\ref{sec:chains}.}}
\label{tab:methods-summary}
\end{table}

\subsection{\lang{均值、组界与尺度}{Means, group bounds and scale}}
\lang{对 $F\ge0$ 与 $s>0$，AM--GM 给上界 $U=(s+F/s)/2$，调和伴随下界为 $L=F/U=2sF/(s^2+F)$。两者的精确误差分别为}{For $F\ge0$ and $s>0$, AM--GM gives the upper bound $U=(s+F/s)/2$ and harmonic companion lower bound $L=F/U=2sF/(s^2+F)$. Their exact errors are}
\[
 U-\sqrt F=\frac{(s-\sqrt F)^2}{2s},
 \qquad
 \sqrt F-L=\frac{\sqrt F\,(U-\sqrt F)}{U}
 =\frac{\sqrt F\,(s-\sqrt F)^2}{s^2+F}.
\]
\lang{因此把种子 $s$ 贴近真实根 $\sqrt F$ 会使上下界损失同时变为二阶：沿任意使 $F,s$ 有正上下界的合法曲线 $t\to0$，若原题余量满足 $\Delta(t)=O(|t|^{2k})$（$k>0$），则闭合逐根均值界同样迫使 $s(t)-\sqrt{F(t)}=O(|t|^k)$；这与第~\ref{sec:framework} 节中组界的接触阶结论完全平行。在零根 $F=0$ 处，只有下界自动取等。重新以 $U$ 为种子可继续收紧：直接通分得}{Moving the seed $s$ toward the true root $\sqrt F$ therefore makes both errors quadratic. Along any legal curve $t\to0$ on which $F$ and $s$ stay bounded above and away from zero, a closing slotwise mean bound with original gap $\Delta(t)=O(|t|^{2k})$ ($k>0$) likewise forces $s(t)-\sqrt{F(t)}=O(|t|^k)$, mirroring the group-bound contact-order theorem in Section~\ref{sec:framework}. At a zero root $F=0$, only the lower bound is automatically exact. Reusing $U$ as seed tightens the upper bound: clearing denominators yields}
\[
 U-\tfrac12(U+F/U)=\frac{(s^2-F)^2}{4s(s^2+F)}\ge0.
\]
\lang{这条 Newton 更新只承诺同一根的逐点改进，不保证整个余项更易配方。Cauchy 权比例满足取等以后，若还将平方界改成有理根和上界 $(W+\sum F_i/w_i)/2$，额外损失由 $(W-\sum F_i/w_i)^2$ 控制；接触处需固定绝对尺度。类似地，将 Hölder 的 $H$ 转为有理根和下端点，还需要新的尺度 $h>0$，不能简单把 $H$ 当根和。}{This Newton update promises pointwise improvement for one root, not an easier global certificate. If a squared Cauchy bound is converted to the rational root-sum bound $(W+\sum F_i/w_i)/2$, a further loss is controlled by $(W-\sum F_i/w_i)^2$ and the absolute scale matters at contact. Converting H\"older's $H$ to a rational root-sum endpoint similarly needs an additional scale $h>0$; $H$ itself is not a bound on the unsquared sum.}

\subsection{\lang{三种数组比较：同一代理，不同的待证命题}{Three array comparisons: the same proxy, different obligations}}
\lang{以 $A$ 表示实际根底、$B$ 表示平方后的比较根。如欲从 $A$ 取得下界，固定比较根之和为目标，并使用下面的方向；上界交换 $A,B$。这些规则是充分条件，单独一个根和不等式未必推出任何一条完整规则。}{Let $A$ be the actual radicands and $B$ the squared comparison roots. For a lower bound on $A$ fix the sum of the comparison roots to the target and use the directions below. Swap $A,B$ for an upper bound. These are sufficient conditions; a root-sum comparison alone need not imply any complete rule.}
\begin{enumerate}
\item \lang{\textbf{初等对称函数。} 证明 $e_k(A)\ge e_k(B)$ 对每个 $k$ 成立。因为它们是 $\prod(t+A_i)$ 的系数，条件推出所有 $t>0$ 的移位积比较。积分公式及取等证明见附录~\ref{app:rules}。三槽可进一步直接证明实际二次移位积差在 $t>0$ 非负，不强求中间系数非负；不能将此增强记作全部初等对称函数已比较。}{\textbf{Elementary symmetric functions.} Prove $e_k(A)\ge e_k(B)$ for every $k$. These are coefficients of $\prod(t+A_i)$, so the conditions imply shifted-product order for all $t>0$. Appendix~\ref{app:rules} gives the integral and equality proof. With three slots one can instead prove the quadratic shifted-product difference nonnegative for $t>0$ without requiring a nonnegative middle coefficient. This weaker sufficient condition does not imply that all elementary-symmetric inequalities pass.}
\item \lang{\textbf{普通优超（Karamata）。} 要求 $A,B$ 总和相等，且 $A$ 的每个升序小项前缀至少与 $B$ 一样大；也即较分散的 $B$ 普通优超 $A$。更便于自动构造且免排序图的见证是构造非负运输阵 $T_{ij}\ge0$ 使 $A_i=\sum_jT_{ij} B_j$ 且各行各列和为一：Jensen 直接给 $\sqrt{A_i}\ge\sum_jT_{ij}\sqrt{B_j}$，求和即成。一般外权固定为 $a_i,b_j$ 时，行和取 $a_i$、列和取 $b_j$、行重心取 $a_i A_i$；零质量行所有条目为零，不除以零。严格凹时某一正质量行混合两种不同根底即严格。}{\textbf{Ordinary majorization (Karamata).} Require equal totals and every increasing prefix of $A$ at least the corresponding prefix of $B$; the more dispersed $B$ majorizes $A$. A chart-free constructive witness is $A_i=\sum_jT_{ij}B_j$ with $T_{ij}\ge0$ and all row and column sums one: Jensen gives $\sqrt{A_i}\ge\sum_jT_{ij}\sqrt{B_j}$, and summing closes the bound. For fixed outer masses $a_i,b_j$, use row sums $a_i$, column sums $b_j$ and row moments $a_i A_i$. A zero-mass row has only zero entries and is not divided by zero. For strictly concave functions, mixing two distinct nodes in a positive-mass row gives strictness.}
\item \lang{\textbf{弱优超。} 两边分别升序，仅要求 $A$ 的每个小项前缀不少于 $B$，不强制总和相等。对平方根可把每个根差拆为切线项和非负平方误差，再用分部求和；完整证明见附录~\ref{app:rules}。零项可用首部前缀条件一起删，排序图必须覆盖并列处。若先用有理包络稀释/提高代理，再比较前缀，必须单独证明包络回原槽的方向。}{\textbf{Weak supermajorization.} Sort each side separately and require all small-entry prefixes of $A$ at least those of $B$, without equal totals. For square roots, split each difference into its tangent term and a nonnegative square, then sum by parts; Appendix~\ref{app:rules} proves it. Leading zeros can be removed using the first prefix conditions, and sorted charts must include ties. If a rational envelope is used before the prefix test, its direction back to the actual slots is a separate obligation.}
\end{enumerate}
\lang{在同一数组上，总和相等时普通优超是弱规则的特例；对于给定平方根，允许改变代理往往比要求某个固定数组满足更强的条件有用。所有变换都要从合法的权、非负根底和实际乘子出发。在整题取等处，成功的严格凹或移位积规则迫使最终数组同多重集，匹配不能只按原标签；这是构权的约束，而不是可任意改变输入的许可。}{On the same arrays, the equal-total case is a special case of the weak rule. For the fixed square-root function, changing the proxy can be more useful than imposing stronger conditions on a fixed array. Every transformation must justify admissible weights, nonnegative radicands and actual multipliers. At equality, a closing strict concavity or shifted-product proof forces the final arrays to agree as multisets, not necessarily by their original labels. This constrains the weights; it does not permit altering the input.}

\section{\lang{入门例：从三个轴值读出权}{A first example: reading weights from axis values}}\label{sec:axis}
\lang{下面只用一条经典工具——三项 Cauchy--Schwarz——完整走过第一份证明，直观看看含参权与伙伴怎样协同工作。设 $a,b,c\ge0$、$s=a+b+c$，证明}{We now walk through a complete proof using just one classical tool, three-term Cauchy--Schwarz, to see weights and partners in action. For $a,b,c\ge0$ and $s=a+b+c$, prove}
\begin{equation}\label{eq:axis-problem}
 \cyc\sqrt{s^2+4a^2-4bc}\le(2+\sqrt5)s .
\end{equation}
\lang{这是算例 C1 的齐次形式，原题中 $s=1$。第一根的根底可写成 $5a^2+2a(b+c)+(b-c)^2$，所以非负。取平凡结构伙伴 $\pi_a=1$ 与代数扩域 $\mathbb{Q}(\sqrt5)$ 上的轮换一次含参权族 $w_a=pa+qb+rc$。第一根在三个单位轴点 $(1,0,0),(0,1,0),(0,0,1)$ 的值依次为 $\sqrt5,1,1$，由取等比例 $w_a\propto\sqrt{F_a}$ 直接读出 $p:q:r=\sqrt5:1:1$，即一次权取 $\sqrt5a+b+c$，其余两权轮换。除原点外，各权均正，权和恰为 $(2+\sqrt5)(a+b+c)$。将权与其 Cauchy 对偶伙伴 $F_a/w_a$ 代入，得}{This is the homogeneous form of Case C1, originally stated with $s=1$. The first radicand is $5a^2+2a(b+c)+(b-c)^2$, so it is nonnegative. Take the unit structural partner $\pi_a=1$ and the cyclic linear parametric family $w_a=pa+qb+rc$ over $\mathbb{Q}(\sqrt5)$. The first root takes values $\sqrt5,1,1$ at the three unit axis points $(1,0,0),(0,1,0),(0,0,1)$; the equality proportion $w_a\propto\sqrt{F_a}$ immediately fixes $p:q:r=\sqrt5:1:1$, giving $w_a=\sqrt5a+b+c$ and its rotations. Off the origin, all weights are positive and add to $(2+\sqrt5)(a+b+c)$. Substituting these weights and their Cauchy dual partners $F_a/w_a$ yields}
\begin{align*}
 \left(\cyc\sqrt{(a+b+c)^2+4a^2-4bc}\right)^2
 &\overset{\text{Cauchy}}\le (2+\sqrt5)(a+b+c)
 \cyc\frac{(a+b+c)^2+4a^2-4bc}{\sqrt5a+b+c}\\
 &\le (2+\sqrt5)(a+b+c)\cyc(\sqrt5a+b+c)\\
 &= (2+\sqrt5)^2(a+b+c)^2.
\end{align*}
\lang{第二步的逐项比较来自精确平方差恒等式：}{The second inequality follows term by term from the exact difference-of-squares identity}
\[
 (\sqrt5a+b+c)^2-\big[(a+b+c)^2+4a^2-4bc\big]
 =2(\sqrt5-1)a(b+c)+4bc\ge0.
\]
\lang{两边非负，开平方即得所求。}{Take nonnegative square roots to recover the desired bound.}
\lang{为什么不直接用等权 Cauchy？两个上界在 $(1,0,0)$ 就分出了高下：}{Why not apply equal-weight Cauchy directly? The two bounds already separate at $(1,0,0)$:}
\begin{align*}
 \text{\lang{等权}{Equal weights}}:\quad &3(5+1+1)=21>9+4\sqrt5;\\
 \text{\lang{构权}{Constructed weights}}:\quad
 &(\sqrt5+2)\bigl(5/\sqrt5+1+1\bigr)=9+4\sqrt5.
\end{align*}
\lang{轴值只告诉我们参数 $p,q,r$ 怎样配。上面的平方差恒等式才证明这组固定参数在整个原域够用：若至少两坐标为正，轮换后至少一项差严格为正。非零轴上三权正好等于三根；原点不作除法，直接取等。}{The axis values tell us how to choose the parameters $p,q,r$. The difference-of-squares identity proves that these fixed weights work throughout the domain: at least one rotated difference is positive whenever at least two coordinates are positive. On a nonzero axis the weights equal the roots. At the origin, substitute directly without dividing.}

\section{\lang{平方损失强制怎样的匹配？}{What matching does squared loss force?}}\label{sec:framework}
\lang{输入是给定原域上的三元比较：三个主平方根之和与非负目标，或带有理偏移的两组根和及其平方的比较。根底和权可为有理函数，允许指定实嵌入的精确代数系数；原分母在原域上严格正。若非负根项写成 $g\sqrt f$，$g\ge0$，则实际根底是 $g^2f$，仍须保留原分母；负号不塞进根项。设正权为 $w_i$。用 $R=\sum_i\sqrt{F_i}$ 表示根和，$W=\sum_iw_i$ 表示权和，则平方 Cauchy 上界 $C$、平方 Hölder 下界 $H$ 为}{The inputs are ternary comparisons on a stated domain: a sum of three principal square roots against a nonnegative target, or comparisons of root sums and their squares with rational offsets. Radicands and weights can be rational functions with exact algebraic coefficients in specified real embeddings; original denominators are positive on the domain. A nonnegative summand $g\sqrt f$, $g\ge0$, has actual radicand $g^2f$ with the original denominators retained; a minus sign stays outside the summand. For positive weights $w_i$, write $R=\sum_i\sqrt{F_i}$ for the root sum and $W=\sum_iw_i$ for the weight sum. The squared Cauchy upper bound $C$ and squared H\"older lower bound $H$ are}
\begin{equation}\label{eq:group-bound-def}
 R^2\le C=W\sum_i F_i/w_i,\qquad R^2\ge H=\frac{W^3}{\sum_i w_i^3/F_i} .
\end{equation}
\lang{第~\ref{sec:prelim} 节已说明两条界的来由：$C$ 容许零根，$H$ 要求各根底严格正。把所有权乘同一个正数，两条平方界均不变。}{Section~\ref{sec:prelim} derives both bounds: $C$ allows zero roots, while $H$ requires strictly positive radicands. Multiplying every weight by the same positive factor leaves both squared bounds unchanged.}

\lang{下面量化两件事：放缩损失了多少，以及权的份额与根值的份额相差多远。份额向量的距离用欧氏范数 $\|v\|_2=(\sum_i v_i^2)^{1/2}$ 衡量。写 $g(t)=O(|t|^m)$，是说在所讨论的曲线上，$t$ 足够接近零时，$|g(t)|$ 不超过某个固定常数乘 $|t|^m$；向量情形用其范数代替绝对值。}{We now quantify two things: the loss introduced by the bound, and the distance between the weight shares and the root shares. For share vectors use the Euclidean norm $\|v\|_2=(\sum_i v_i^2)^{1/2}$. Along the curve in question, $g(t)=O(|t|^m)$ means $|g(t)|$ is bounded by a fixed constant times $|t|^m$ for $t$ sufficiently close to zero. For a vector, use its norm instead of absolute value.}

\begin{theorem}[\lang{精确损失与必要接触阶}{Exact losses and necessary order of contact}]\label{thm:contact}
\lang{设原差为 $\Delta=c+A-B$，$c$ 为有理偏移。若 $\ell\le A$、$B\le u$、$E=c+\ell-u\ge0$，则}{Write the original gap as $\Delta=c+A-B$ with rational offset $c$. If $\ell\le A$, $B\le u$ and $E=c+\ell-u\ge0$, then}
\begin{equation}\label{eq:loss}
 \Delta=E+(A-\ell)+(u-B).
\end{equation}
\lang{取等当且仅当三项均零。正根处令 $q_i=\sqrt{F_i}/R$、$\alpha_i=w_i/W$，即根份额和权份额。定义 $b=\sum_i(\alpha_i-q_i)^2(\alpha_i+2q_i)/q_i^2$，则}{Equality holds exactly when all three terms vanish. At positive roots put $q_i=\sqrt{F_i}/R$ and $\alpha_i=w_i/W$, the root and weight shares, and set $b=\sum_i(\alpha_i-q_i)^2(\alpha_i+2q_i)/q_i^2$. Then}
\begin{align}
 (C-R^2)/R^2&=\sum_i(q_i-\alpha_i)^2/\alpha_i\ge\|q-\alpha\|_2^2,\label{eq:loss-c}\\
 (R^2-H)/R^2&=b/(1+b)\ge\frac{2\|q-\alpha\|_2^2}{1+2\|q-\alpha\|_2^2}.\label{eq:loss-h}
\end{align}
\lang{若在 $B=R^2$ 中用 $u=C$，或在 $A=R^2$ 中用 $\ell=H$，则取等处 $\alpha=q$。沿任何落在原域内、满足上述证书前提且各根为正的曲线 $x(t)$（$t\to0$，单侧或双侧均可），若 $R(x(t))$ 有正常数下界且 $\Delta(x(t))=O(|t|^{2k})$（$k>0$），则 $\alpha(x(t))-q(x(t))=O(|t|^k)$。}{With $u=C$ for $B=R^2$, or $\ell=H$ for $A=R^2$, equality forces $\alpha=q$. Along any curve $x(t)$ in the domain ($t\to0$, one- or two-sided) satisfying these certificate hypotheses with positive roots, if $R(x(t))$ is bounded away from zero and $\Delta(x(t))=O(|t|^{2k})$ with $k>0$, then $\alpha(x(t))-q(x(t))=O(|t|^k)$.}
\end{theorem}
\begin{proof}
\lang{加减 $\ell,u$ 直接得到 \eqref{eq:loss}。由 $\sum_i q_i=\sum_i\alpha_i=1$，把 $\sum_i(q_i-\alpha_i)^2/\alpha_i=\sum_i q_i^2/\alpha_i-2\sum_i q_i+\sum_i\alpha_i$ 展开即得 $C/R^2-1$；又 $0<\alpha_i\le1$，故得 \eqref{eq:loss-c}。对 Hölder，先改写 $R^2/H=R^2(\sum_i w_i^3/F_i)/W^3=\sum_i \alpha_i^3/q_i^2$；将恒等式 $\alpha_i^3-q_i^3-3q_i^2(\alpha_i-q_i)=(\alpha_i-q_i)^2(\alpha_i+2q_i)$ 除以 $q_i^2$ 后求和，因 $\sum_i q_i=1$ 且 $\sum_i(\alpha_i-q_i)=0$，得到 $R^2/H=1+b$，从而 $(R^2-H)/R^2=1-1/(1+b)=b/(1+b)$。由 $\alpha_i>0$ 和 $0<q_i\le1$ 知 $(\alpha_i+2q_i)/q_i^2>2/q_i\ge2$，故 $b\ge2\|q-\alpha\|_2^2$；因函数 $s\mapsto s/(1+s)$ 在 $[0,\infty)$ 严格递增，即证 \eqref{eq:loss-h}。由 \eqref{eq:loss}，每项损失都不超过 $\Delta$。令 $\varepsilon=\Delta/R^2$，则 Cauchy 情形直接给 $\|q-\alpha\|_2^2\le\varepsilon$；Hölder 情形当 $\varepsilon<1$ 时解得 $\|q-\alpha\|_2^2\le\varepsilon/[2(1-\varepsilon)]$。因 $R$ 有正下界且 $k>0$，当 $t\to0$ 时 $\varepsilon(t)=O(|t|^{2k})\to0$，故充分接近 $0$ 时满足 $\varepsilon(t)\le1/2$，从而 $\|q-\alpha\|_2^2\le\varepsilon(t)=O(|t|^{2k})$，开方即得所求阶数。}{Add and subtract $\ell,u$ for \eqref{eq:loss}. Using $\sum_i q_i=\sum_i\alpha_i=1$, expanding $\sum_i(q_i-\alpha_i)^2/\alpha_i=\sum_i q_i^2/\alpha_i-2\sum_i q_i+\sum_i\alpha_i$ gives $C/R^2-1$; since $0<\alpha_i\le1$, this proves \eqref{eq:loss-c}. For H\"older, rewrite $R^2/H=R^2(\sum_i w_i^3/F_i)/W^3=\sum_i\alpha_i^3/q_i^2$. Dividing $\alpha_i^3-q_i^3-3q_i^2(\alpha_i-q_i)=(\alpha_i-q_i)^2(\alpha_i+2q_i)$ by $q_i^2$ and summing gives $R^2/H=1+b$, because $\sum_i q_i=1$ and $\sum_i(\alpha_i-q_i)=0$. Hence $(R^2-H)/R^2=1-1/(1+b)=b/(1+b)$. Since $\alpha_i>0$ and $0<q_i\le1$, we have $(\alpha_i+2q_i)/q_i^2>2/q_i\ge2$, so $b\ge2\|q-\alpha\|_2^2$; monotonicity of $s\mapsto s/(1+s)$ on $[0,\infty)$ then yields \eqref{eq:loss-h}. By \eqref{eq:loss}, each loss is at most $\Delta$. Put $\varepsilon=\Delta/R^2$: Cauchy gives $\|q-\alpha\|_2^2\le\varepsilon$, and H\"older gives $\|q-\alpha\|_2^2\le\varepsilon/[2(1-\varepsilon)]$ whenever $\varepsilon<1$. Since $R$ is bounded away from zero and $k>0$, we have $\varepsilon(t)=O(|t|^{2k})\to0$ as $t\to0$, so $\varepsilon(t)\le1/2$ near $t=0$ and $\|q-\alpha\|_2^2\le\varepsilon(t)=O(|t|^{2k})$, giving the claimed order.}
\end{proof}
\lang{这是闭合证书的必要条件，不是全域非负性的充分条件。沿开曲线可用阶数结论而无需权在端点有定义；不能在零根处代入 Hölder 的损失式。若比较的是根和而非平方，须先说明缺口之间的换算。上述二次强迫性结论同样无缝推广至任意 $m$ 次根组界（$m\ge2$）：}{This is necessary for a closing certificate, not sufficient for global nonnegativity. The order statement can apply along an open curve without defined endpoint weights; the H\"older loss formula cannot be evaluated at a zero root. For an unsquared comparison the change of gap must be justified first. The same quadratic coercivity and contact-order law extends verbatim to arbitrary $m$th-root group bounds ($m\ge2$):}

\begin{proposition}[\lang{一般 $m$ 次根组界的精确损失下界与接触阶不变性}{Loss coercivity and contact-order invariance for $m$th-root group bounds}]\label{prop:mth-contact}
\lang{设整数 $m\ge2$，正根和 $R_m=\sum_i F_i^{1/m}>0$，正组权 $w_i>0$（$W=\sum_i w_i$），根份额 $q_i=F_i^{1/m}/R_m$，权份额 $\alpha_i=w_i/W$。记 $m$ 次幂组上界 $C_m=W^{m-1}\sum_i F_i/w_i^{m-1}\ge R_m^m$ 与组下界 $H_m=W^{m+1}/\bigl(\sum_i w_i^{m+1}/F_i\bigr)\le R_m^m$，则恒有}{For any integer $m\ge2$, positive root sum $R_m=\sum_i F_i^{1/m}>0$, and positive weights $w_i>0$ ($W=\sum_i w_i$), set $q_i=F_i^{1/m}/R_m$, $\alpha_i=w_i/W$, $C_m=W^{m-1}\sum_i F_i/w_i^{m-1}\ge R_m^m$, and $H_m=W^{m+1}/\bigl(\sum_i w_i^{m+1}/F_i\bigr)\le R_m^m$. Then}
\begin{equation}\label{eq:loss-mth}
 \frac{C_m-R_m^m}{R_m^m}\ge(m-1)\sum_i\frac{(q_i-\alpha_i)^2}{\alpha_i}\ge(m-1)\|q-\alpha\|_2^2,\qquad
 \frac{R_m^m-H_m}{R_m^m}\ge\frac{m\|q-\alpha\|_2^2}{1+m\|q-\alpha\|_2^2}.
\end{equation}
\lang{特别地，沿满足定理~\ref{thm:contact} 正根与 $R_m$ 正下界条件的合法曲线 $x(t)$（$t\to0$），只要 $m$ 次幂原差满足 $\Delta_m(x(t))=O(|t|^{2k})$（$k>0$），任何闭合的 $C_m$ 或 $H_m$ 证书均强制 $\alpha(x(t))-q(x(t))=O(|t|^k)$。}{Consequently, along any legal positive-root curve $x(t)$ ($t\to0$) with $R_m$ bounded away from zero and $m$th-power gap $\Delta_m(x(t))=O(|t|^{2k})$ ($k>0$), any closing $C_m$ or $H_m$ certificate forces $\alpha(x(t))-q(x(t))=O(|t|^k)$.}
\end{proposition}
\begin{proof}
\lang{对任意实数 $u=1+t\ge0$（即 $t\ge-1$），直接对几何级数分部展开得精确多项式恒等式 $(1+t)^m-1-mt-(m-1)t^2=(u-1)^2\sum_{r=1}^{m-2}(m-1-r)u^r\ge0$（$m=2$ 时右端空和为零）。在 $C_m$ 中令 $1+t_i=q_i/\alpha_i>0$，由 $\sum_i\alpha_i t_i=0$ 得 $C_m/R_m^m-1=\sum_i\alpha_i[(1+t_i)^m-1-mt_i]\ge(m-1)\sum_i\alpha_i t_i^2=(m-1)\sum_i(q_i-\alpha_i)^2/\alpha_i\ge(m-1)\|q-\alpha\|_2^2$。在 $H_m$ 中令 $1+s_i=\alpha_i/q_i>0$，将同一恒等式用于指数 $m+1$ 并利用 $\sum_i q_i s_i=0$，得 $R_m^m/H_m-1=\sum_i q_i[(1+s_i)^{m+1}-1-(m+1)s_i]\ge m\sum_i q_i s_i^2=m\sum_i(\alpha_i-q_i)^2/q_i\ge m\|q-\alpha\|_2^2$，再由 $s\mapsto s/(1+s)$ 单调性即得~\eqref{eq:loss-mth} 第二式及阶数结论。}{For every real $u=1+t\ge0$ ($t\ge-1$), telescoping $u^m-1=(u-1)\sum_{j=0}^{m-1}u^j$ yields the exact identity $(1+t)^m-1-mt-(m-1)t^2=(u-1)^2\sum_{r=1}^{m-2}(m-1-r)u^r\ge0$ (zero when $m=2$). Setting $1+t_i=q_i/\alpha_i>0$ in $C_m$ with $\sum_i\alpha_i t_i=0$ gives $C_m/R_m^m-1=\sum_i\alpha_i[(1+t_i)^m-1-mt_i]\ge(m-1)\sum_i\alpha_i t_i^2=(m-1)\sum_i(q_i-\alpha_i)^2/\alpha_i\ge(m-1)\|q-\alpha\|_2^2$. Setting $1+s_i=\alpha_i/q_i>0$ in $H_m$ with $\sum_i q_i s_i=0$ and applying the same identity at exponent $m+1$ gives $R_m^m/H_m-1=\sum_i q_i[(1+s_i)^{m+1}-1-(m+1)s_i]\ge m\sum_i(\alpha_i-q_i)^2/q_i\ge m\|q-\alpha\|_2^2$; monotonicity of $s\mapsto s/(1+s)$ proves~\eqref{eq:loss-mth} and the contact order.}
\end{proof}

\begin{proposition}[\lang{从根值比到参数方程}{From root ratios to parameter equations}]\label{prop:contact-rows}
\lang{在已核的正根取等点 $a$，闭合 Cauchy 或 Hölder 放缩要求 $r_kw_i=r_iw_k$，其中 $r_i=\sqrt{F_i(a)}$，$k$ 为任一参考项。若权写为含结构伙伴的 $w_i=\pi_i N_i/D_i$（直接权）或 $w_i=\pi_i D_i/N_i$（倒数权），其中正分子 $N_i$ 对参数 $p$ 仿射，正因子 $\pi_i,D_i$ 不含参数，则参数线性方程分别为}{At a verified positive-root equality point $a$, a closing Cauchy or H\"older bound requires $r_kw_i=r_iw_k$, where $r_i=\sqrt{F_i(a)}$ and $k$ is a reference term. With structural partners $\pi_i>0$, positive numerators $N_i$ affine in parameters $p$, and positive parameter-free denominators $D_i$, the equations for direct weights $w_i=\pi_i N_i/D_i$ and reciprocal weights $w_i=\pi_i D_i/N_i$ are respectively}
\begin{align}
 w_i=\pi_i N_i/D_i:\quad&r_kD_k(a)\pi_i(a)N_i(a;p)-r_iD_i(a)\pi_k(a)N_k(a;p)=0,\label{eq:fixed-contact}\\
 w_i=\pi_i D_i/N_i:\quad&r_k\pi_i(a)D_i(a)N_k(a;p)-r_i\pi_k(a)D_k(a)N_i(a;p)=0.\label{eq:recip-contact}
\end{align}
\lang{对有理参数，若系数在同一个指定实嵌入的数域中，逐有理基分量取零与原方程等价。}{For rational parameters and coefficients in one number field with a specified real embedding, setting each rational basis component to zero is equivalent to the original equation.}
\end{proposition}
\begin{proof}
\lang{定理~\ref{thm:contact} 给出比例 $r_kw_i=r_iw_k$；对直接权用正分母 $D_i(a)D_k(a)$ 通分得~\eqref{eq:fixed-contact}，对倒数权用正分母 $N_i(a;p)N_k(a;p)$ 通分即得~\eqref{eq:recip-contact}。每个数域基分量仍是有理仿射式，结论由基的线性无关性得出。}{Theorem~\ref{thm:contact} gives $r_kw_i=r_iw_k$. Clearing the actual positive denominators $D_i(a)D_k(a)>0$ and $N_i(a;p)N_k(a;p)>0$ yields~\eqref{eq:fixed-contact} and~\eqref{eq:recip-contact}. Each number-field basis component is rational affine, so the last statement follows by linear independence.}
\end{proof}
\lang{分子分母同时含参时方程可能非线性，不能直接作 LP 硬行。若取等点、零损失条件及权族假设都已证，必要方程无解才排除该权族；有解则还要证全域有理余项。}{Parametric numerators and denominators may give nonlinear equations, which cannot be used directly as hard LP rows. Inconsistency excludes a family only when the contact, zero-loss requirement and template assumptions have been justified. A solution still requires a global remainder proof.}

\section{\lang{构建一定成立的放缩与有理余项：七条统一证明链}{Constructing always-valid relaxations and rational remainders: seven proof chains}}\label{sec:chains}
\newcommand{\checkstep}{\text{\lang{待证}{check}}}
\lang{利用第~\ref{sec:defs} 节枚举出的合法组合 $(\pi,\mathcal{B})$，怎样把含根号的原不等式转化为纯粹的有理不等式？核心机制是：\textbf{把「一定成立的经典放缩步」与「需要调参使其非负的有理余项」拆成两段精确相加的差}。}{How do the legal pairs $(\pi,\mathcal{B})$ enumerated in Section~\ref{sec:defs} turn a radical inequality into pure rational obligations? The core mechanism splits the original gap into \emph{an unconditionally valid classical relaxation loss} plus \emph{a rational remainder whose nonnegativity is tuned by parameter search}.}

\begin{proposition}[\lang{恒成立放缩与有理余项归约原理}{Always-valid relaxation and rational-remainder reduction}]\label{prop:always-valid-relaxation}
\lang{设原域 $\Omega$ 上待证根式不等式写为 $\Delta_{\mathrm{orig}}(x)\ge0$。对含参权族 $\mathcal{W}(\pi,\mathcal{B})$ 中满足显式域守卫 $\mathcal{G}(x;\theta)$（如 $w_i(x;\theta)>0$，或 $w_i\ge0$ 且 $W>0$，或 $T_{ij}\ge0$ 且行列和与重心恒等）的{\upshape\textbf{任意}}参数 $\theta$，七条经典放缩链各自构造一个中间有理界（或有理比较代理），使原差精确分解为}{Let $\Delta_{\mathrm{orig}}(x)\ge0$ be a radical comparison on $\Omega$. For {\upshape\textbf{any}} parameter tuple $\theta$ in $\mathcal{W}(\pi,\mathcal{B})$ satisfying the explicit domain/conservation guards $\mathcal{G}(x;\theta)$ (such as $w_i(x;\theta)>0$, or $w_i\ge0$ with $W>0$, or $T_{ij}\ge0$ with exact marginal/moment identities), each of the seven chains constructs an intermediate rational bound or proxy decomposing the original gap into}
\begin{multline}\label{eq:relax-remainder-split}
 \Delta_{\mathrm{orig}}(x)
 =\mathcal{L}_{\mathrm{relax}}(x;\theta)+\mathcal{R}_{\mathrm{rat}}(x;\theta)\\
 (\text{\lang{或由数组充分判据 }{or via array obligations }}\mathcal{R}_{\mathrm{rat},m}(x;\theta)\ge0\Longrightarrow\Delta_{\mathrm{orig}}(x)\ge0),
\end{multline}
\lang{其中第一项放缩损失 $\mathcal{L}_{\mathrm{relax}}(x;\theta)\ge0$ 由代数平方恒等式或平方根严格凹性{\upshape\textbf{无条件恒成立}}，而有理余项义务写成有限条既约有理式 $\mathcal{R}_{\mathrm{rat},m}(x;\theta)=N_m(x;\theta)/D_m(x;\theta)\ge0$（$D_m>0$）。因此，只要选定固定常数 $\theta^*\in\mathbb{K}^m$ 后能以精确代数核验守卫 $\mathcal{G}(x;\theta^*)$ 与各分子多项式 $N_m(x;\theta^*)\ge0$，原根式不等式即获严格证明。}{where the relaxation loss $\mathcal{L}_{\mathrm{relax}}(x;\theta)\ge0$ holds {\upshape\textbf{unconditionally}} by algebraic identity or strict concavity, while the remaining obligations are finite rational expressions $\mathcal{R}_{\mathrm{rat},m}(x;\theta)=N_m(x;\theta)/D_m(x;\theta)\ge0$ with $D_m>0$. Consequently, verifying the guards $\mathcal{G}(x;\theta^*)$ and the polynomial numerators $N_m(x;\theta^*)\ge0$ at a single fixed tuple $\theta^*\in\mathbb{K}^m$ suffices to prove $\Delta_{\mathrm{orig}}(x)\ge0$ globally.}
\end{proposition}

\lang{下面设 $R=\sum_i\sqrt{F_i}$，非负有理目标为 $d\ge0$（双侧或含单二次根式目标的情形一并列出）。各链标为「待证」的步骤正是上述有理余项义务 $\mathcal{R}_{\mathrm{rat},m}(x;\theta)\ge0$：}{Below let $R=\sum_i\sqrt{F_i}$ and $d\ge0$ (extensions to two-sided or single-radical targets are noted explicitly). Steps marked ``check'' are precisely the rational remainder obligations $\mathcal{R}_{\mathrm{rat},m}(x;\theta)\ge0$:}

\paragraph{\lang{一、AM--GM / HM：种子 $s_i=\pi_i\Phi_i$ 与对偶伙伴 $F_i/s_i$。}{1. AM--GM / HM: seed $s_i=\pi_i\Phi_i$ and dual partner $F_i/s_i$.}}
\[
 \begin{gathered}
 F_i\ge0,\quad s_i(x;\theta)>0,\qquad
 U_i=\frac{s_i+F_i/s_i}{2},\qquad
 L_i=\frac{F_i}{U_i}=\frac{2s_iF_i}{s_i^2+F_i},\\
 R\overset{\text{AM--GM}}{\le}\sum_i U_i\overset{\checkstep}{\le}d
 \quad\bigl(\mathcal{R}_{\mathrm{rat}}=d-\sum_i U_i\bigr),
 \qquad
 d\overset{\checkstep}{\le}\sum_i L_i\overset{\text{HM--GM}}{\le} R
 \quad\bigl(\mathcal{R}_{\mathrm{rat}}=\sum_i L_i-d\bigr).
 \end{gathered}
\]
\lang{这里单槽放缩步 $U_i-\sqrt{F_i}=(s_i-\sqrt{F_i})^2/(2s_i)\ge0$ 与 $\sqrt{F_i}-L_i=\sqrt{F_i}(s_i-\sqrt{F_i})^2/(s_i^2+F_i)\ge0$ 对一切 $s_i>0$ 恒成立。例如 C4 对分母根式取正种子 $s_x=p(x+y+z)$，直接给出恒成立的放缩与含参有理余项：}{Here $U_i-\sqrt{F_i}=(s_i-\sqrt{F_i})^2/(2s_i)\ge0$ and $\sqrt{F_i}-L_i=\sqrt{F_i}(s_i-\sqrt{F_i})^2/(s_i^2+F_i)\ge0$ hold for every $s_i>0$. In Case C4, taking $s_x=p(x+y+z)$ yields an unconditional lower relaxation and a parametric rational remainder:}
\[
 \cyc\frac{x}{\sqrt{x^2+8yz}}
 \overset{\text{AM--GM}}{\ge}\cyc\frac{2px(x+y+z)}{p^2(x+y+z)^2+x^2+8yz}
 \overset{\checkstep}{\ge}1.
\]
\lang{对角取等迫使 $p=1$（否则在 $(1,1,1)$ 处有理余项即取负值，发生过度放缩）；全域余项见第~\ref{sec:mean} 节（C4）。}{Diagonal equality forces $p=1$ (any $p\ne1$ overshoots at $(1,1,1)$ and makes the rational remainder negative); see Section~\ref{sec:mean} (C4).}

\paragraph{\lang{二、Cauchy--Schwarz（及 $k$ 次组上界）：权 $w_i=\pi_i\Phi_i$ 与对偶伙伴 $F_i/w_i$。}{2. Cauchy--Schwarz (and $k$th-power upper bounds): weight $w_i=\pi_i\Phi_i$ and dual $F_i/w_i$.}}
\[
 \begin{gathered}
 F_i\ge0,\quad w_i(x;\theta)>0,\qquad \sqrt{F_i}=\sqrt{w_i}\sqrt{F_i/w_i},\\
 R^2\overset{\mathrm{Cauchy}}{\le}
 C(x;\theta)=\left(\sum_i w_i\right)\left(\sum_i \frac{F_i}{w_i}\right)
 \overset{\checkstep}{\le}d^2\quad\Longrightarrow\quad R\le d .
 \end{gathered}
\]
\lang{有理余项为 $\mathcal{R}_{\mathrm{rat}}(x;\theta)=d^2-C(x;\theta)$（一般 $k$ 次根为 $d^k-(\sum_i w_i)^{k-1}(\sum_i F_i/w_i^{k-1})$）。只要 $w_i>0$，$C-R^2=\sum_{i<j}(w_iF_j-w_jF_i)^2/(w_iw_j\cdot\cdots)$ 类的平方差便保证 $R^2\le C$ 恒成立；正根处零损失要求 $w_i\propto\sqrt{F_i}$（第~\ref{sec:chen} 节，C3）。}{The rational remainder is $\mathcal{R}_{\mathrm{rat}}(x;\theta)=d^2-C(x;\theta)$ (or $d^k-(\sum_i w_i)^{k-1}(\sum_i F_i/w_i^{k-1})$ for $k$th roots). Positivity $w_i>0$ alone guarantees $R^2\le C$ identically; zero loss at positive roots requires $w_i\propto\sqrt{F_i}$ (Section~\ref{sec:chen}, C3).}

\paragraph{\lang{三、Hölder：权 $w_i=\pi_i\Phi_i$ 与对偶伙伴 $E_i=w_i^3/F_i$。}{3. H\"older: weight $w_i=\pi_i\Phi_i$ and dual partner $E_i=w_i^3/F_i$.}}
\[
 \begin{gathered}
 F_i>0,\quad w_i(x;\theta)>0,\qquad E_i=\frac{w_i^3}{F_i},\qquad
 (\sqrt{F_i}\sqrt{F_i}E_i)^{1/3}=w_i,\\
 d^2\overset{\checkstep}{\le}H(x;\theta)=\frac{(\sum_i w_i)^3}{\sum_i E_i}
 \overset{\text{H\"older}}{\le} R^2\quad\Longrightarrow\quad d\le R .
 \end{gathered}
\]
\lang{有理余项为 $\mathcal{R}_{\mathrm{rat}}(x;\theta)=H(x;\theta)-d^2$（一般 $k$ 次根为 $(\sum_i w_i)^{k+1}/(\sum_i w_i^{k+1}/F_i)-d^k$）。当结构伙伴 $\pi_i$ 按定义~\ref{def:partner} 吸收了 $F_i$ 分子中的不可约因子（如 C2 中 $\pi_a=N_a$）时，$E_i$ 中的奇异分母被自动抵消，通分余项直接化为低次整式（式~\eqref{eq:grotex-gap}）。}{The rational remainder is $\mathcal{R}_{\mathrm{rat}}(x;\theta)=H(x;\theta)-d^2$ (or $(\sum_i w_i)^{k+1}/(\sum_i w_i^{k+1}/F_i)-d^k$ for $k$th roots). Choosing $\pi_i$ from Definition~\ref{def:partner} to absorb irreducible factors of $\mathrm{numer}(F_i)$ (e.g.\ $\pi_a=N_a$ in C2) cancels singular denominators in $E_i$ before clearing (see~\eqref{eq:grotex-gap}).}

\paragraph{\lang{四、初等对称函数：按权分拆目标并生成三条无排序有理余项。}{4. Elementary symmetric functions: target splitting into three sort-free rational remainders.}}
\[
 \begin{gathered}
 w_i(x;\theta)\ge0,\quad W=\sum_i w_i>0,
 \quad u_i=d\,\frac{w_i}{W},\quad A_i=F_i,\quad B_i=u_i^2,\\
 \underbrace{\mathcal{R}_{\mathrm{rat},j}(x;\theta)=e_j(B)-e_j(A)\ge0\quad(j=1,2,3)}_{\checkstep}
 \overset{\text{\lang{定理}{Thm.}~\ref{thm:sf}}}{\Longrightarrow}
 R\le\sum_i\sqrt{B_i}=\sum_i u_i=d .
 \end{gathered}
\]
\lang{下界反向取 $\mathcal{R}_{\mathrm{rat},j}=e_j(A)-e_j(B)\ge0$（或用三槽移位乘积判据核验二次式 $\prod_i(t+A_i)-\prod_i(t+B_i)\ge0$ 于 $t>0$）。比较根构造天然满足恒等式 $\sum_i\sqrt{B_i}=d$，无需对变量排序；见 C3 的二次代理~\eqref{eq:chen-sf-u}。}{Reverse to $\mathcal{R}_{\mathrm{rat},j}=e_j(A)-e_j(B)\ge0$ for a lower bound (or test the quadratic shifted-product difference on $t>0$). Target-sum conservation $\sum_i\sqrt{B_i}=d$ holds identically without sorting; see~\eqref{eq:chen-sf-u} in C3.}

\paragraph{\lang{五、普通优超（Karamata）：四类守恒运输族与免排序有理余项。}{5. Ordinary majorization (Karamata): four conservative transport families and sort-free remainders.}}
\[
 \begin{gathered}
 X_j\ge0,\quad T_{ij}(x;\theta)\ge0,\quad \sum_jT_{ij}=a_i,\quad \sum_iT_{ij}=b_j,
 \quad a_i Y_i=\sum_jT_{ij}X_j,\\
 \sum_i a_i\sqrt{Z_i}\overset{Y_i\le Z_i\;(\checkstep)}{\ge}\sum_i a_i\sqrt{Y_i}
 \overset{\mathrm{Jensen}}{\ge}\sum_{i,j}T_{ij}\sqrt{X_j}
 =\sum_j b_j\sqrt{X_j} .
 \end{gathered}
\]
\lang{工程实现中统一支持四类自动构建恒成立凹性放缩的守恒运输模板（均不改动原题外权 $a_i,b_j$）：（1）等外权 $3\times3$ 双随机运输族（\texttt{normalized\_3x3}，$a_i=b_j=1$，如 C5）；（2）带一般正有理外权 $a_i,b_j$ 的加权 $3\times3$ 运输族（\texttt{weighted\_3x3}）；（3）区间双端点弦插值族（\texttt{weighted\_chord\_2pt}），在包络区间 $[m(x;\theta),M(x;\theta)]$ 上利用凹函数弦不等式将各节点拆为两端点的重心凸组合；（4）单重心节点加权 Jensen 归约族（\texttt{weighted\_jensen\_1pt}），把整组加权根式收缩至唯一重心节点 $\bar{X}=(\sum_i a_i F_i)/(\sum_i a_i)$，直接导出单条有理余项（上界为 $d^2-(\sum_i a_i)(\sum_i a_i F_i)\ge0$）。四类模板的有理义务均为 $T_{ij}(x;\theta)\ge0$ 及节点配平余项 $Z_i-Y_i\ge0$（上界反向）。}{Our engine implements four conservative transport templates, none of which alters the input outer masses $a_i,b_j$: (1) unweighted $3\times3$ doubly stochastic matrices (\texttt{normalized\_3x3}, $a_i=b_j=1$, as in C5); (2) general outer-mass transports (\texttt{weighted\_3x3}); (3) two-endpoint chord interpolation (\texttt{weighted\_chord\_2pt}), expressing nodes in $[m(x;\theta),M(x;\theta)]$ as barycentric mixtures of the endpoints; and (4) single-barycenter weighted Jensen reduction (\texttt{weighted\_jensen\_1pt}) onto $\bar{X}=(\sum_i a_i F_i)/(\sum_i a_i)$. In every mode, the Jensen step holds unconditionally once $T_{ij}(x;\theta)\ge0$ and the rational node-domination remainders $Z_i-Y_i\ge0$ (reversed for upper bounds) hold.}

\paragraph{\lang{六、弱优超：按权分拆目标，在闭排序锥上生成前缀有理余项。}{6. Weak supermajorization: target splitting and ordered-cone prefix remainders.}}
\[
 \begin{gathered}
 w_i(x;\theta)\ge0,\quad W=\sum_i w_i>0,\quad A_i=F_i,
 \quad B_i=\left(d\,\frac{w_i}{W}\right)^2,\\
 \underbrace{\mathcal{R}_{\mathrm{rat},k}(x;\theta)=\sum_{i=1}^{k}(A_{(i)}-B_{(i)})\ge0\quad(k=1,2,3)}_{\checkstep}
 \overset{\text{\lang{定理}{Thm.}~\ref{thm:weak}}}{\Longrightarrow}
 R\ge\sum_i\sqrt{B_i}=d .
 \end{gathered}
\]
\lang{上界反向取 $\sum_{i=1}^k(B_{(i)}-A_{(i)})\ge0$；可在覆盖原域（含并列边界）的闭排序片上逐片核验有理前缀余项，或先证更强的免排序逐槽支配 $A_i-B_i\ge0$（第~\ref{sec:prefix-diagonal} 节，C6）。}{Reverse to $\sum_{i=1}^k(B_{(i)}-A_{(i)})\ge0$ for an upper bound, certifying the rational prefix remainders across closed sorting cones covering ties, or via stronger slotwise domination $A_i-B_i\ge0$ (Section~\ref{sec:prefix-diagonal}, C6).}

\paragraph{\lang{单二次根式目标或扩域余项的免分号对偶夹逼有理化。}{Sign-free dual harmonic/AM--GM bracketing for single residual quadratic radicals.}}
\lang{在链四至链六中，若题面目标本身含单个二次根式 $B=R_0(x)+C_0(x)\sqrt{Q(x)}$（如 $d=\sqrt{3(ab+bc+ca)}$ 或含 $\sqrt{Q}$ 的比较代理），直接消去主根群后仍可能留下形如 $U(x;\theta)+V(x;\theta)\sqrt{Q(x)}\ge0$（$Q\ge0$）的单根式余项，其中系数 $V(x;\theta)$ 在原域内可能变号。与其平方引入伪根或按 $V$ 的正负零切分半代数域，不如引入正辅助有理函数 $u(x;\eta)>0$（当 $\deg Q=0$ 时允许零次对称有理式如 $\eta_0+\eta_1\frac{xy+yz+zx}{x^2+y^2+z^2}$），利用恒成立双侧均值夹逼}{In Chains~4--6, when the target or quadratic-extension template carries a single radical $\sqrt{Q(x)}$ ($Q\ge0$), eliminating the main radical sum can leave an expression $U(x;\theta)+V(x;\theta)\sqrt{Q(x)}\ge0$ whose coefficient $V(x;\theta)$ changes sign on $\Omega$. Instead of squaring or splitting on $\mathrm{sign}(V)$, introduce a positive rational auxiliary $u(x;\eta)>0$ (including degree-$0$ symmetric ratios $\eta_0+\eta_1\frac{xy+yz+zx}{x^2+y^2+z^2}$ when $\deg Q=0$) and invoke the unconditional two-sided mean bracket}
\begin{equation}\label{eq:dual-bracket}
 L_{\mathrm{harm}}(Q,u)=\frac{2Qu}{Q+u^2}\le\sqrt{Q}\le\frac{Q+u^2}{2u}=U_{\mathrm{amgm}}(Q,u).
\end{equation}
\lang{因为对任意实数 $V\in\mathbb{R}$，$V\sqrt{Q}\ge\min\bigl(V\,U_{\mathrm{amgm}},\,V\,L_{\mathrm{harm}}\bigr)$ 逐点恒成立，故只需\textbf{同时证明两条纯有理余项} $U+V\,U_{\mathrm{amgm}}\ge0$ 与 $U+V\,L_{\mathrm{harm}}\ge0$，即可在不做平方、不判 $V$ 符号的前提下严格推出 $U+V\sqrt{Q}\ge0$。}{Because $V\sqrt{Q}\ge\min(V\,U_{\mathrm{amgm}},V\,L_{\mathrm{harm}})$ holds pointwise for every real $V$ regardless of sign, certifying \textbf{both pure rational remainders} $U+V\,U_{\mathrm{amgm}}\ge0$ and $U+V\,L_{\mathrm{harm}}\ge0$ immediately proves $U+V\sqrt{Q}\ge0$ without squaring or sign splitting.}

\paragraph{\lang{七、双侧联合：混合根式的 Cauchy--Hölder 联合放缩。}{7. Joint two-sided Cauchy--H\"older bounding for mixed radicals.}}\label{sec:chain-joint}
\lang{一般双侧混合比较形如 $R_L+A\ge R_R+B$，其中 $A=\sum_i\sqrt{F_i}$（$F_i>0$）与 $B=\sum_j\sqrt{G_j}$（$G_j\ge0$）为左右正根组，$R_L,R_R$ 为任意符号的有理项（不要求非负，也不要求 $A,B$ 单独可比）。对左组任选正权 $w_i>0$（或双伙伴四次 Hölder 的两组正权 $w_i,\beta_i>0$），对右组任选正权 $v_j>0$，定义}{A general two-sided mixed comparison has the form $R_L+A\ge R_R+B$, where $A=\sum_i\sqrt{F_i}$ ($F_i>0$) and $B=\sum_j\sqrt{G_j}$ ($G_j\ge0$) are the left and right positive root groups and $R_L,R_R$ are rational offsets of arbitrary sign (neither $R_L,R_R\ge0$ nor separate comparability of $A,B$ is required). Choose positive weights $w_i>0$ (or two positive families $w_i,\beta_i>0$ for quartic H\"older) on the left and $v_j>0$ on the right, and set}
\[
 \begin{gathered}
 H=\frac{(\sum_i w_i)^3}{\sum_i w_i^3/F_i}\le A^2,
 \qquad
 H_4=\frac{(\sum_i w_i)^4}{\bigl(\sum_i E_i\bigr)\bigl(\sum_i \beta_i\bigr)}\le A^2
 \quad\Bigl(E_i=\frac{w_i^4}{F_i\beta_i}\Bigr),\\
 X=\sum_j v_j,\qquad Y=\sum_j\frac{G_j}{v_j},\qquad B^2\le C=XY .
 \end{gathered}
\]
\lang{注意四次界 $H_4$ 的分母是两个伙伴和之积 $(\sum_iE_i)(\sum_i\beta_i)$，一般不等于逐项乘积之和 $\sum_i(E_i\beta_i)$。取正有理尺度 $h>0$，由精确非负损失恒等式}{Note that the denominator of the quartic bound $H_4$ is the product of two separate sums $(\sum_i E_i)(\sum_i \beta_i)$, not $\sum_i(E_i\beta_i)$. For any positive rational scale $h>0$, the exact nonnegative loss identities}
\begin{equation}\label{eq:joint-endpoints}
 \sqrt H-\frac{2hH}{H+h^2}=\frac{\sqrt H(\sqrt H-h)^2}{H+h^2}\ge0,
 \qquad
 (X+Y)^2-4XY=(X-Y)^2\ge0
\end{equation}
\lang{给出有理下端点 $\ell=2hH/(H+h^2)\le\sqrt H\le A$（$H$ 可换为 $H_4$）与有理上端点 $B\le\sqrt C\le U=(X+Y)/2$。从而只需证明单条联合有理余项 $\mathcal{R}_{\mathrm{rat}}=R_L-R_R+\ell-U\ge0$，原差恰好等于两侧恒非负放缩损失与该余项之和。依外层结构与符号，本项目的 Cauchy--Hölder 联合归约支持五类分支与等式/根式约束：}{give the rational lower endpoint $\ell=2hH/(H+h^2)\le\sqrt H\le A$ (equally valid with $H=H_4$) and rational upper endpoint $B\le\sqrt C\le U=(X+Y)/2$. Thus the single joint rational obligation $\mathcal{R}_{\mathrm{rat}}=R_L-R_R+\ell-U\ge0$ suffices for $R_L+A\ge R_R+B$, since the original gap equals this remainder plus the nonnegative losses on both sides. Depending on outer structure and signs, the joint Cauchy--H\"older reduction handles five branch patterns plus algebraic/radical constraints:}
\begin{itemize}
\item \lang{\emph{有理端点分支（\texttt{endpoints}）与左负平方分支（\texttt{negative\_left}）：} 对带正负混合根组的括号 $R_0+A-B$，上下端点为 $L=R_0+\ell_A-U_B$、$U=R_0+U_A-\ell_B$。若括号在左侧平方，须另证 $L\ge0$ 以 $L^2$ 作下界，或证 $U\le0$ 以 $U^2$ 作下界，绝不把未定号下界直接平方。}{\emph{Rational endpoints (\texttt{endpoints}) and negative-left squares (\texttt{negative\_left}):} A signed bracket $R_0+A-B$ lies in $[L,U]$ with $L=R_0+\ell_A-U_B$ and $U=R_0+U_A-\ell_B$. When squared on the left, prove $L\ge0$ to use $L^2$ or prove $U\le0$ to use $U^2$; never square an unsigned lower bound.}
\item \lang{\emph{右侧双端点平方比较：} 若右侧括号落在 $[L,U]$ 内且与目标 $Z$ 比较其平方，因为 $(R_0+A-B)^2\le\max(L^2,U^2)$，只需\emph{分别证明两条}精确有理余项 $L^2\le Z$ 与 $U^2\le Z$，无需先证括号保号。}{\emph{Two-endpoint right square comparison:} When a right-hand bracket in $[L,U]$ is squared against $Z$, $(R_0+A-B)^2\le\max(L^2,U^2)$ reduces the bound to proving \emph{both} rational obligations $L^2\le Z$ and $U^2\le Z$ separately, without fixing the sign of the bracket.}
\item \lang{\emph{免端点幂分支（\texttt{power}）：} 纯根式且无干扰有理偏移时可省去端点：根和比根和或平方比平方直接比较 $H-C\ge0$（如 C17）；平方比根和直接比较 $H-U\ge0$（如 C7）或 $H^2-C\ge0$（后式不适用于左侧平方内含变号有理偏移的情形）。}{\emph{Endpoint-free power branch (\texttt{power}):} For pure radicals without interfering rational offsets, skip endpoints and test $H-C\ge0$ for sum-vs-sum or square-vs-square (Case C17), or $H-U\ge0$ (Case C7) and $H^2-C\ge0$ for square-vs-sum (the latter does not apply when a signed rational offset sits inside the left square).}
\item \lang{\emph{排序锥共核拆号分支（\texttt{cauchy\_holder\_ordered\_v1}）：} 当题面含形如 $(x-y)\sqrt{K_{xy}}$ 等共享无平方正根核但带变号差因子的根项时，先按原式的精确置换对称群将 $S_3$ 的六种次序约化为极小代表排序锥集（$S_3$ 全对称仅需 $1$ 张排序锥，$C_3$ 轮换对称如第~\ref{sec:benchmarks} 节的 \texttt{GrotexQuiz(233)} 仅需 $a\ge b\ge c>0$ 与 $a\ge c\ge b>0$ 两张互补排序锥，无对称至多 $6$ 张）。在每张闭排序锥 $(z+u+v,z+v,z)$（$u,v\ge0,z>0$）上各差因子符号完全固定，正项自动归入左组（Hölder）、负项移至右组（Cauchy），逐锥独立搜索恒正左右权并核验清分母余项。}{\emph{Ordered-cone common-core sign split (\texttt{cauchy\_holder\_ordered\_v1}):} When terms carry alternating difference prefactors multiplying positive radical cores (such as $(x-y)\sqrt{K_{xy}}$), quotient the six coordinate orderings of $S_3$ by the input's exact permutation symmetry group into a minimal cover of ordered cones ($1$ cone under full $S_3$ symmetry, $2$ complementary cones $a\ge b\ge c>0$ and $a\ge c\ge b>0$ under $C_3$ cyclic symmetry as in \texttt{GrotexQuiz(233)} in Section~\ref{sec:benchmarks}, and up to $6$ cones without symmetry). On each closed cone $(z+u+v,z+v,z)$ ($u,v\ge0,z>0$), every difference factor has fixed sign, routing positive terms to the left (H\"older) and negated terms to the right (Cauchy) for independent per-cone weight synthesis and exact checking.}
\item \lang{\emph{单等式约束（$g(x,y,z)=0$）与正象限根式约束代换：} 在 $x,y,z>0$ 且多项式 $g=0$ 上，清去正分母 $Q>0$ 后将各分支有理余项逐条写成理想恒等式 $Q(L_{\rm lhs}-U_{\rm rhs})=S+g\widetilde{Q}$（$S\ge0$）；若等式约束含坐标主根（如 $\sqrt{x}+\sqrt{y}+\sqrt{z}=3$ 或 $\sqrt{xy}+\sqrt{yz}+\sqrt{zx}=3$），先施以正象限双射 $x_i=u_i^2$（$u_i>0$）化为无根多项式等式，再在 $u$ 坐标下归约与核验。}{\emph{Single equality constraint ($g(x,y,z)=0$) and positive-orthant radical-constraint bijection:} On $x,y,z>0$ with $g=0$, clearing $Q>0$ reduces each branch obligation to an ideal identity $Q(L_{\rm lhs}-U_{\rm rhs})=S+g\widetilde{Q}$ with $S\ge0$; if the constraint involves coordinate square roots (e.g.\ $\sum\sqrt{x}=3$ or $\sum\sqrt{xy}=3$), the positive-orthant bijection $x_i=u_i^2$ ($u_i>0$) converts it into an exact polynomial constraint before reduction.}
\end{itemize}
\lang{下面用一个四行小例看清混合有理偏移为何需要联合合算：设 $x,y,z>0$，比较}{A four-line example shows why mixed rational offsets require joint evaluation: for $x,y,z>0$, compare}
\begin{align*}
 &(x-y)+\frac{(x-z)^2}{2x}+\frac{(x-y)^2}{2y}
 +\sqrt{x^2+(x-y)^2}+\sqrt{y^2+(y-z)^2}\\
 &\qquad\ge (x-y)+\sqrt{x^2+(x-z)^2}+\sqrt{y^2+(x-y)^2}.
\end{align*}
\lang{这里仅比两侧根和并不保序：在 $(2,1,1)$ 左根和小于右根和，而在 $(1,2,1)$ 反向；$x-y$ 也随坐标变号。取左权 $w=(x,y)$、尺度 $h=x+y$，得 $H=(x+y)^3/\bigl(\frac{x^3}{x^2+(x-y)^2}+\frac{y^3}{y^2+(y-z)^2}\bigr)\ge(x+y)^2$，从而 $\ell=\frac{2hH}{H+h^2}\ge x+y$；取右权 $v=(x,y)$，得 $U=x+y+\frac{(x-z)^2}{2x}+\frac{(x-y)^2}{2y}$。保留变号项 $x-y$ 不动，联合余项即 $R_L-R_R+\ell-U=\frac{(x+y)(H-(x+y)^2)}{H+(x+y)^2}\ge0$，一次闭合。参数搜索如何防止上述七条放缩链过度放缩详见第~\ref{sec:search}--\ref{sec:parameter-search} 节；典型高难算例见 C7（第~\ref{sec:joint-long} 节、式~\eqref{eq:joint-nagel}）与 C17（第~\ref{sec:c17} 节）。}{The two radical sums alone are incomparable (left $<$ right at $(2,1,1)$, reversed at $(1,2,1)$) and $x-y$ changes sign. Taking left weights $w=(x,y)$ with scale $h=x+y$ yields $H=(x+y)^3/\bigl(\frac{x^3}{x^2+(x-y)^2}+\frac{y^3}{y^2+(y-z)^2}\bigr)\ge(x+y)^2$, so $\ell=\frac{2hH}{H+h^2}\ge x+y$; right weights $v=(x,y)$ yield $U=x+y+\frac{(x-z)^2}{2x}+\frac{(x-y)^2}{2y}$. Leaving $x-y$ untouched, the joint remainder is $R_L-R_R+\ell-U=\frac{(x+y)(H-(x+y)^2)}{H+(x+y)^2}\ge0$, closing the proof directly. Sections~\ref{sec:search}--\ref{sec:parameter-search} detail how parameter search prevents over-relaxation across all seven chains; worked hard cases appear in C7 (Section~\ref{sec:joint-long}, \eqref{eq:joint-nagel}) and C17 (Section~\ref{sec:c17}).}

\section{\lang{从候选到可核验证书}{From candidate to checkable certificate}}\label{sec:search}
\begin{algorithm}[\lang{按取等构权并固定核验}{Construct from equality, then check fixed data}]\label{alg:synth}
\leavevmode
\begin{enumerate}
\item \lang{输入原比较、原域、放缩方向、由算法~\ref{alg:enum-combos} 枚举的有限合法组合队列 $(\pi,\mathcal{B})$ 和预算。恢复实际根底及原除数。轴值路线用三个单位轴根值插值；分母含根的路线从实际根项读出不可约正分子伙伴和根分母，按第~\ref{sec:grotex} 节提出边界点及二次骨架。通用路线结合自动接触点探测、给定模板、精确样点和可选接触提示。}{Take the original comparison, domain, direction, the finite legal combination queue $(\pi,\mathcal{B})$ from Algorithm~\ref{alg:enum-combos}, and a budget. Recover actual radicands and original divisors. Interpolate from unit axis root values on the axis route. For the denominator-root route, extract positive irreducible numerator partners and radical denominators from the summands and propose a boundary contact and quadratic shape as in Section~\ref{sec:grotex}. The general route combines automatic contact discovery, supplied templates, exact samples, and optional contact hints.}
\item \lang{在原域内以主根核实接触，不能把平方后的伪根或未决提示当接触。按命题~\ref{prop:contact-rows} 在选定系数域解比例；只在组权可共同缩放时固定其尺度。对仍有自由度的模板，调用第~\ref{sec:parameter-search}--\ref{sec:anti-overshoot} 节的参数搜索器在有理余项上寻优以防止过度放缩，并回到真实非线性行、除数和严格号筛候选；样点通过仍不是证明。}{Verify contact in the original domain using principal roots; do not accept extraneous roots of a squared equation or undecided hints. Solve the ratios in the chosen field by Proposition~\ref{prop:contact-rows}; fix scale only under common-scale invariance. Where free parameters remain, invoke the parameter searches of Sections~\ref{sec:parameter-search}--\ref{sec:anti-overshoot} on the rational remainders to prevent over-relaxation, and test proposals on the actual nonlinear rows, divisors, and strict signs; passing samples is not a proof.}
\item \lang{固定精确参数，重算所有有理余项。可由无变量乘子（或严格正乘子）的对称轨道加权平方分拆直接作证，或对排序分层逐片用相邻差和最小坐标代换、按最小坐标的幂分层核验非负系数。找不到某条明证不许用其它余项补偿。}{With exact parameters fixed, recompute every rational remainder. Certify nonnegativity either by direct weighted-square identities (with unit or strictly positive multipliers) or, on sorted regions, by adjacent-difference layering and exact factorization. Another remainder cannot compensate for a missing witness.}
\item \lang{检查下述全部义务，成功才返回证书；预算或有限字典耗尽、符号未决或候选均未通过时返回未知。各阶段共享根预算。本算法不返回原题反例。}{Check the obligations below and return a certificate only on success. Return unknown on exhaustion of budget or finite dictionary, unresolved signs or rejection of all candidates. All stages share one root budget. This algorithm does not return counterexamples to the original inequality.}
\end{enumerate}
\end{algorithm}

\lang{固定数据包括实际权（或种子）、比较规则及方向、分域和覆盖、每条有理余项的符号见证。检查器由外部原式重建这些义务，不重跑候选生成。对已知正分母直接通分；若辅助分母只证非零，则原义务 $N/D\triangleright0$ 可等价核为 $ND\triangleright0$ 和 $D^2>0$，其中 $\triangleright$ 为 $\ge$ 或 $>$。辅助乘子必须严格正，严格号不能仅靠弱非负平方和。比较平方以前追踪主根与原比较的符号；回推时要求两端非负。片须覆盖原域；若只证弱不等式，也可用原域内相对稠密的片，且原差在所有遗漏合法点连续。严格结论须另核遗漏点；如题面按片定义，另核查并列相容。}{The fixed data comprise actual weights (or seeds), comparison rules and directions, regions and their coverage, and sign witnesses for each rational remainder. The checker reconstructs these obligations from the external statement without rerunning candidate generation. Clear known positive denominators directly. If an auxiliary denominator is only known to be nonzero, check $N/D\triangleright0$ via $ND\triangleright0$ and $D^2>0$, for $\triangleright$ equal to $\ge$ or $>$. Auxiliary multipliers must be strictly positive; weak nonnegativity alone cannot certify strict inequalities. Track principal roots and signs before squaring and check both sides nonnegative when reversing it. Regions must cover the domain. For a weak conclusion, a relatively dense cover suffices if the original gap is continuous at all omitted legal points. Strict conclusions require a separate check at those points. If the statement itself is piecewise, check compatibility at ties.}

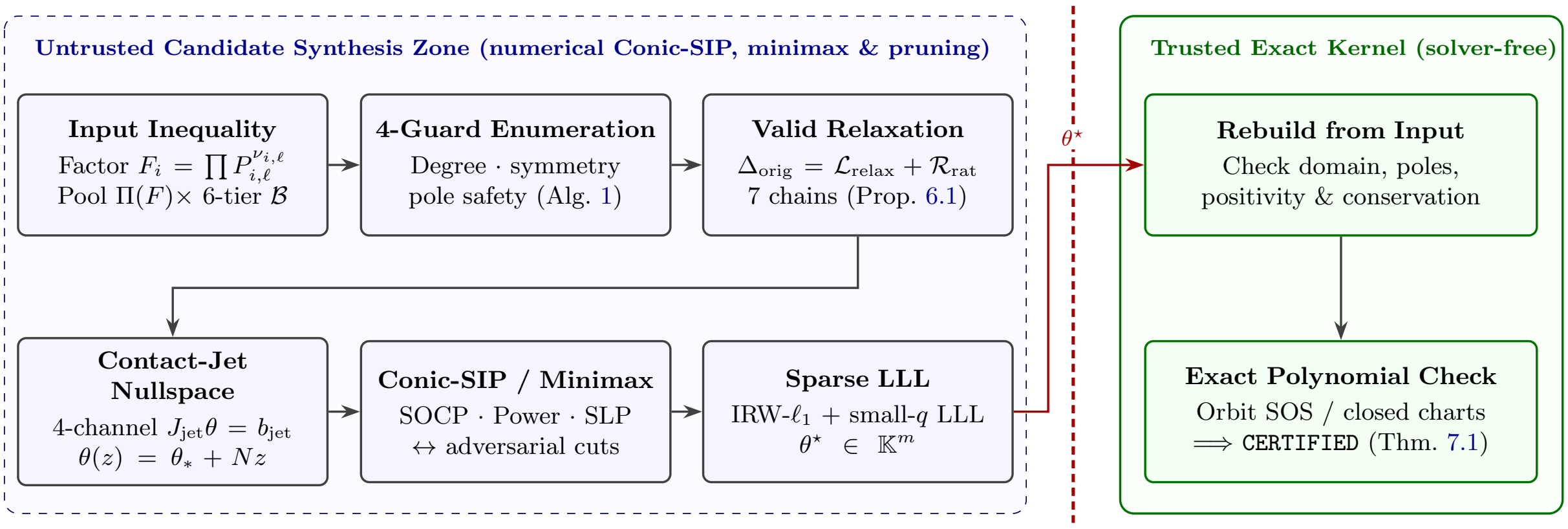
\begin{figure}[ht]
\centering
\resizebox{\linewidth}{!}{%
\begin{tikzpicture}[
  font=\footnotesize,
  box/.style={draw=black!75, rounded corners=3pt, thick, align=center, inner sep=5pt, minimum height=1.80cm, fill=white},
  synth/.style={box, fill=blue!4},
  trusted/.style={box, fill=green!5, draw=green!45!black},
  arr/.style={-{Stealth[length=2.4mm,width=1.7mm]}, thick, draw=black!75}
]
  % Zone backgrounds (ample padding for headers and both rows)
  \draw[rounded corners=5pt, fill=blue!2, draw=blue!35!black, dashed] (-0.45, 3.05) rectangle (12.60, -3.30);
  \node[anchor=north west, font=\scriptsize\bfseries, text=blue!55!black] at (-0.20, 2.90)
    {\lang{非授信候选合成区（允许数值锥规划、切平面与启发式剪枝）}{Untrusted Candidate Synthesis Zone (numerical Conic-SIP, minimax \& pruning)}};

  \draw[rounded corners=5pt, fill=green!2, draw=green!45!black, thick] (13.80, 3.05) rectangle (19.45, -3.30);
  \node[anchor=north west, font=\scriptsize\bfseries, text=green!40!black] at (14.05, 2.90)
    {\lang{授信精确核验内核（零求解器）}{Trusted Exact Kernel (solver-free)}};

  % Top row inside synthesis (y = 1.15)
  \node[synth, text width=3.60cm] (in) at (1.70, 1.15)
    {\textbf{\lang{原根式比较}{Input Inequality}}\\[2pt]
     \lang{分解 $F_i=\prod P_{i,\ell}^{\nu_{i,\ell}}$}{Factor $F_i=\prod P_{i,\ell}^{\nu_{i,\ell}}$}\\
     \lang{伙伴池 $\Pi(F)\times$ 基 $\mathcal{B}$}{Pool $\Pi(F)\times$ 6-tier $\mathcal{B}$}};

  \node[synth, text width=3.60cm] (enum) at (6.08, 1.15)
    {\textbf{\lang{四重守卫自动枚举}{4-Guard Enumeration}}\\[2pt]
     \lang{齐次度 $\cdot$ 局部对称}{Degree $\cdot$ symmetry}\\
     \lang{正性去重（算法~\ref{alg:enum-combos}）}{pole safety (Alg.~\ref{alg:enum-combos})}};

  \node[synth, text width=3.60cm] (relax) at (10.45, 1.15)
    {\textbf{\lang{恒成立放缩归约}{Valid Relaxation}}\\[2pt]
     $\Delta_{\mathrm{orig}}=\mathcal{L}_{\mathrm{relax}}+\mathcal{R}_{\mathrm{rat}}$\\
     \lang{七条经典链（命题~\ref{prop:always-valid-relaxation}）}{7 chains (Prop.~\ref{prop:always-valid-relaxation})}};

  % Bottom row inside synthesis (y = -2.00)
  \node[synth, text width=3.60cm] (jet) at (1.70, -2.00)
    {\textbf{\lang{接触射流零空间}{Contact-Jet Nullspace}}\\[2pt]
     \lang{四通道探测 $J_{\mathrm{jet}}\theta=b_{\mathrm{jet}}$}{4-channel $J_{\mathrm{jet}}\theta=b_{\mathrm{jet}}$}\\
     $\theta(z)=\theta_*+Nz$};

  \node[synth, text width=3.60cm] (sip) at (6.08, -2.00)
    {\textbf{\lang{Conic-SIP / 极小极大}{Conic-SIP / Minimax}}\\[2pt]
     \lang{SOCP $\cdot$ 幂锥 $\cdot$ 双凸/SLP}{SOCP $\cdot$ Power $\cdot$ SLP}\\
     \lang{$\leftrightarrow$ 对抗割平面更新}{$\leftrightarrow$ adversarial cuts}};

  \node[synth, text width=3.60cm] (lll) at (10.45, -2.00)
    {\textbf{\lang{稀疏 LLL 有理化}{Sparse LLL}}\\[2pt]
     \lang{IRW-$\ell_1$ $+$ 小分母 LLL}{IRW-$\ell_1$ $+$ small-$q$ LLL}\\
     $\theta^\star\in\mathbb{K}^m$};

  % Trusted kernel nodes (x = 16.62)
  \node[trusted, text width=4.65cm] (rebuild) at (16.62, 1.15)
    {\textbf{\lang{自外部原题重建义务}{Rebuild from Input}}\\[2pt]
     \lang{独立核验原域、极点、}{Check domain, poles,}\\
     \lang{权正性与守恒恒等式}{positivity \& conservation}};

  \node[trusted, text width=4.65cm] (cert) at (16.62, -2.00)
    {\textbf{\lang{精确多项式证书检验}{Exact Polynomial Check}}\\[2pt]
     \lang{对称轨道平方和 / 闭片层}{Orbit SOS / closed charts}\\
     $\Longrightarrow$ \texttt{CERTIFIED} (\lang{定理}{Thm.}~\ref{thm:fixed-sound})};

  % Trust boundary line (centered in open corridor x = 13.20)
  \draw[very thick, red!65!black, densely dashed] (13.20, 3.18) -- (13.20, -3.42);

  % Arrows (all routed through open whitespace channels)
  \draw[arr] (in) -- (enum);
  \draw[arr] (enum) -- (relax);
  \draw[arr] (relax.south) -- (10.45, -0.42) -- (1.70, -0.42) -- (jet.north);
  \draw[arr] (jet) -- (sip);
  \draw[arr] (sip) -- (lll);
  \draw[arr, thick, red!65!black] (lll.east) -- (12.88, -2.00) -- (12.88, 1.15) -- (rebuild.west);
  \node[font=\scriptsize\bfseries, text=red!65!black, fill=white, inner sep=1.5pt] at (13.20, 1.50) {$\theta^\star$};
  \draw[arr] (rebuild) -- (cert);
\end{tikzpicture}%
}
\caption{\lang{根式有理化与防过度放缩证明合成架构。红色虚线标示严格信任边界：左侧所有数值锥规划、对抗割平面与 LLL 逼近仅用于产出精确常数权 $\theta^\star$，右侧独立内核在零求解器依赖下自原题从头复核固定代数证书。}{Architecture of our radical-rationalization and anti-overshoot proof synthesis engine. The dashed vertical line marks the trust boundary: numerical Conic-SIP, adversarial cutting planes, and LLL recovery serve solely to propose exact parameters $\theta^\star$, whereas the solver-free kernel on the right reconstructs and verifies all fixed algebraic certificates from the external input.}}
\label{fig:pipeline}
\end{figure}

\begin{theorem}[\lang{固定证书的可靠性}{Soundness of fixed certificates}]\label{thm:fixed-sound}
\lang{若上述原式、原域与固定数据的全部义务经精确核验，则该证书证明原比较。}{If all the stated obligations for the original comparison, domain and fixed data hold in exact arithmetic, the certificate proves the original comparison.}
\end{theorem}
\begin{proof}
\lang{按实际正分母或非零辅助分母换算不改变所证符号；正乘子也保号。逐片由所选放缩与 \eqref{eq:loss}，或由附录~\ref{app:rules} 的数组比较规则推出原比较。非负两边的平方保序且反映次序。全覆盖时可直接合并；相对稠密时对原差取连续极限，不要求辅助权有极限，也不扩张原定义域。}{Clearing actual positive denominators or using the stated test for nonzero auxiliary denominators preserves the asserted sign, as does a positive multiplier. On each region use the chosen bound and \eqref{eq:loss}, or the applicable array rule from Appendix~\ref{app:rules}. Squaring preserves and reflects order on nonnegative sides. Combine the regions for full coverage, or use continuity of the original gap for a relatively dense cover, without requiring limiting weights or extending the original domain.}
\end{proof}
\lang{排序分层对次数 $d$ 的三元齐次多项式每片最多验 $d+1$ 层，展开后最多 $\binom{d+2}{2}$ 个系数；无对称性要验六片。这个规模计数不包含精确因式分解、代数数求根、展开或 LP 的位复杂度，也不给成功率。固定证书可以独立验收，并不意味着参考搜索与现行实现完全相同。图~\ref{fig:pipeline} 概括了从原根式分解、合法组合枚举、防过度放缩参数搜索到零求解器依赖独立核验的全流程信任边界。}{For a homogeneous ternary polynomial of degree $d$, sorted layering checks at most $d+1$ layers per region and at most $\binom{d+2}{2}$ expanded coefficients there; without symmetry it checks six regions. This size count does not bound the bit cost of exact factorization, algebraic root computation, expansion or LP, or predict success rates. Independent checking of fixed data does not make the reference search identical to the current implementation. Figure~\ref{fig:pipeline} summarizes the end-to-end architecture and the strict trust boundary separating candidate synthesis from solver-free exact verification.}

\section{\lang{有理余项上的参数搜索：五种基础机制与防过度放缩统一流水线}{Parameter search on rational remainders: five mechanisms and preventing over-relaxation}}\label{sec:parameter-search}
\lang{由命题~\ref{prop:always-valid-relaxation}，一旦选定放缩规则与合法组合 $(\pi,\mathcal{B})$，第一段经典放缩 $\mathcal{L}_{\mathrm{relax}}(x;\theta)\ge0$ 在守卫域内恒成立，全部难度集中于寻找常数参数 $\theta$（本节基础小例记为 $p$）使有理余项义务 $f_j(x;p)=\mathcal{R}_{\mathrm{rat},j}(x;p)\ge0$ 在整个原域 $\Omega$ 上成立。所谓\emph{放缩过度}（over-relaxation / overshoot），就是所选参数虽然满足权正性守卫，但在某处 $x_0\in\Omega$ 令放缩损失超过了原题本身的余量 $\mathcal{L}_{\mathrm{relax}}(x_0;p)>\Delta_{\mathrm{orig}}(x_0)$，从而导致有理余项 $f_j(x_0;p)<0$——只要原域内存在一个合法负点，下游无论用多强的多项式配方算法都绝无可能证明该余项非负。}{By Proposition~\ref{prop:always-valid-relaxation}, once a bounding rule and a legal pair $(\pi,\mathcal{B})$ are fixed, the classical relaxation step $\mathcal{L}_{\mathrm{relax}}(x;\theta)\ge0$ holds unconditionally under the domain guards; the entire task is to find a constant tuple $\theta$ (written $p$ in the elementary traces below) making the rational remainders $f_j(x;p)=\mathcal{R}_{\mathrm{rat},j}(x;p)\ge0$ throughout $\Omega$. \emph{Over-relaxation} (or \emph{overshoot}) occurs whenever an admissible parameter tuple wastes more slack than the original inequality possesses at some $x_0\in\Omega$, i.e.\ $\mathcal{L}_{\mathrm{relax}}(x_0;p)>\Delta_{\mathrm{orig}}(x_0)$, turning $f_j(x_0;p)<0$ and making any downstream SOS certificate impossible.}

\lang{本节先解释连续随机抽样为何失效，并用同一条手算余项横向对比五种基础搜参机制（系数约束、样点约束、逐次线性化与交换点、切片、递归主元）；随后在第~\ref{sec:anti-overshoot} 节系统阐述近期工程优化后的统一防过度放缩搜参流水线（四通道接触射流消元、精确锥半无限规划与非凸极小极大优化、向量化对抗割平面及稀疏 LLL 同时有理化），并在第~\ref{sec:joint-ch-alg} 节给出双侧 Cauchy--Hölder 联合搜权与两阶段认证架构。}{We first explain why random sampling fails and compare five foundational search mechanisms on a common hand-worked remainder (coefficient LP, sample LP, sequential linearization with exchange, slices, and recursive pivots). Section~\ref{sec:anti-overshoot} then details our unified anti-overshoot search pipeline (four-channel contact-jet elimination, exact conic-SIP and nonconvex minimax solvers, vectorized adversarial cutting planes, and sparse LLL rationalization), followed by the joint two-sided Cauchy--H\"older architecture in Section~\ref{sec:joint-ch-alg}.}

\subsection{\lang{为什么不只试随机数？}{Why not just try random values?}}\label{sec:search-why}
\lang{困难不一定在于参数多，而在于不发生过度放缩的可行参数集往往没有任何可供随机抽样命中的内部。考虑算例 C12（完整分片证明见附录~\ref{sec:prefix}）：在 $a,b,c>0$ 上求证 $\cyc\sqrt{a^2+b^2}\ge\sqrt2(a+b+c)$，并用弱优超模板权 $(pa,(1-3p)b,c/4)$（$0\le p\le1/3$）来分配右端目标 $\sqrt2(a+b+c)$。在取等点 $(1,1,1)$，三个原根都等于 $\sqrt2$。将三个比较根平方后加起来，与三个原根底之和比较，仅这一条就给}{The difficulty is not always the number of parameters. Often the overshoot-free parameter set has empty interior, so random draws miss it with probability one. Consider Case~C12 (proved in full in Appendix~\ref{sec:prefix}): prove $\cyc\sqrt{a^2+b^2}\ge\sqrt2(a+b+c)$ on $a,b,c>0$ by allocating $\sqrt2(a+b+c)$ under weak supermajorization with template weights $(pa,(1-3p)b,c/4)$ ($0\le p\le1/3$). At equality, $(1,1,1)$, all three original roots are $\sqrt2$. Comparing the sum of the original radicands with the sum of the squared comparison roots already gives}
\[
 6-18\frac{p^2+(1-3p)^2+1/16}{(5/4-2p)^2}
 =-\frac{156(p-1/4)^2}{(5/4-2p)^2}\ge0.
\]
\lang{因此在 $0\le p\le 1/3$ 中只有 $p=1/4$ 不发生过度放缩。连续均匀抽样命中该点的概率是零；对任何有密度的抽样分布也是如此。有理网格若未包含 $1/4$ 同样找不到。反之，取等要求三权在该点相同，解 $p=1-3p=1/4$ 就得到答案。若只允许误差 $\varepsilon$，还要注意左边对距离是二次的：离正确值已有一段距离的权也可能看起来误差很小。近似通过不能代替精确取等，更不能代替附录~\ref{sec:prefix} 的全域证明。}{Thus only $p=1/4$ avoids over-relaxation in $0\le p\le1/3$. A uniform continuous draw has probability zero of hitting it, as does any distribution with a density. A rational grid missing $1/4$ also fails. By contrast, equality forces the three weights to agree at that point, so solving $p=1-3p=1/4$ gives the answer. A numerical tolerance $\varepsilon$ is not a remedy: the gap is quadratic in the distance, so even a visibly different weight may leave only a small negative value. Approximate acceptance replaces neither exact contact nor the global proof in Appendix~\ref{sec:prefix}.}

\lang{这一现象可以推广：若 $n$ 个待定系数满足 $r$ 条独立的必要线性接触等式，解出等式后最多只剩 $n-r$ 个自由坐标。忽略取等信息，在原盒中逐坐标各试 $m$ 个值，有 $m^n$ 种组合；降维后的同类网格至多 $m^{n-r}$ 种，并要恢复原坐标后再验盒。这个计数比较的是网格规模，不是运行时间或获证率；更关键的是，新网格上的候选全都精确满足那些取等与接触阶等式。若等式右端含代数数，则必须在合适的数域内精确消元，不能把实代数参数的可行性和有理参数的可行性混为一谈。}{More generally, $r$ independent necessary linear contact equations in $n$ coefficients leave at most $n-r$ free coordinates. A grid with $m$ choices for each original coordinate has $m^n$ combinations; a corresponding grid in the free coordinates has at most $m^{n-r}$, followed by restoration and the original box check. This is a count of grid points, not a timing or success-rate claim. More importantly, each new candidate satisfies the contact equations exactly. Algebraic right-hand sides require exact elimination in the appropriate field: feasibility with real algebraic coefficients is not the same as feasibility with rational coefficients.}

\lang{五种基础方法的作用不仅是多给几个起点。系数法和主元法把「对所有原变量非负」换成带有明确证明结构的充分条件；样点法积累可行权不得违反的必要条件；交换点法从一次过度放缩的负点中学到下一轮必须检查的位置；切片法把多元关系变成较易精算的低维子问题。}{The five foundational methods do more than offer additional starting values. Coefficient and pivot methods replace a universal condition by sufficient conditions with a visible proof structure. Sample constraints collect necessary tests. Exchange steps learn where a candidate overshot from a failed point, and slices reduce the dimension of the calculations.}

\subsection{\lang{给定同一个模板，五种方法各看什么？}{Five ways to read the same template}}\label{sec:search-comparison}
\lang{下面把五种方法对准同一条余项，便于区分它们用掉的数学信息。取 $1\le p\le 2$，在 $x,y,z\ge0$ 上要求}{To see what information each method uses, apply all five to the same remainder. Seek $1\le p\le2$ such that, for $x,y,z\ge0$,}
\[
 x^2-2pxy+y^2\ge0 .
\]
\begin{enumerate}
 \item \lang{\textbf{系数 LP。} 在 $x=y+u$、$u\ge0$ 的图内，得到 $u^2+2(1-p)uy+2(1-p)y^2$；另一图交换 $x,y$。所有系数非负的条件把 $p$ 直接压到 $1$。在原坐标强求 $-2p\ge0$ 却必败。}{\textbf{Coefficient LP.} On $x=y+u$, $u\ge0$, the form becomes $u^2+2(1-p)uy+2(1-p)y^2$; interchange $x,y$ for the other chart. Coefficient nonnegativity forces $p=1$. Requiring $-2p\ge0$ in the original coordinates would fail.}
 \item \lang{\textbf{样点 LP。} 轴上点 $(1,0,0),(0,1,0)$ 给出的值都是 $1$，对 $p$ 没有限制。加合法点 $(1,1,0)$ 后，得到真正约束参数的行 $2-2p\ge0$。这里只是先找出 $p=1$；最后再展开 $(x-y)^2$ 作证。}{\textbf{Sample LP.} The axis points $(1,0,0),(0,1,0)$ both give $1$, placing no restriction on $p$. The legal point $(1,1,0)$ adds the useful row $2-2p\ge0$. This first finds $p=1$; the separate proof is the identity $(x-y)^2$.}
 \item \lang{\textbf{交换点。} 若起先只有轴点，$p=2$ 也能通过；在 $(1,1,0)$ 找到精确负值 $-2$ 后，将它加入。以 $p=2$ 为中心、半径 $1$ 的线性模型，最小裕量是 $\min(1,-2-2d)$，在 $-1\le d\le0$ 内取最大值 $0$，给 $p+d=1$。同一组样点上，实际裕量也从 $-2$ 升到 $0$。}{\textbf{Exchange.} With only the axis points, even $p=2$ passes. Add $(1,1,0)$ after finding its exact negative value $-2$. In a radius-one model at $p=2$, the minimum margin is $\min(1,-2-2d)$; on $-1\le d\le0$ it reaches its maximum $0$ at $p+d=1$. The actual margin on the enlarged sample set also rises from $-2$ to $0$.}
 \item \lang{\textbf{切片。} 固定 $y=1,z=0$，只变 $x$。沿该切片是 $x^2-2px+1$。固定候选 $p>1$，临界点 $x=p$ 合法，值为 $1-p^2<0$；若只在预先给的参数网格上试，就用它排除不同的 $p>1$，或把低次式的边界值 $p=1$ 列作候选。不是每次都需要求多元极值。}{\textbf{Slices.} Fix $y=1,z=0$ and vary only $x$. The slice is $x^2-2px+1$. For any trial $p>1$, its critical point $x=p$ is legal and gives $1-p^2<0$. This can reject a grid proposal, or the boundary value $p=1$ of the low-degree test can be proposed directly. A multivariate minimum is not needed.}
 \item \lang{\textbf{递归主元。} 将 $x$ 看作主元，另两坐标固定。配方给 $(x-py)^2+(1-p^2)y^2$，且 $x=py$ 在半轴内。于是把三元条件降低为二元非负条件 $(1-p^2)y^2\ge0$，再降为单个参数条件 $1-p^2\ge0$；固定 $p=1$ 后平方恒等式本身就是证书。}{\textbf{Recursive pivots.} Fix the other coordinates and take $x$ as the pivot. Completion of the square gives $(x-py)^2+(1-p^2)y^2$, with $x=py$ allowed on the half-line. The ternary condition thus reduces to $(1-p^2)y^2\ge0$, and then to $1-p^2\ge0$. At $p=1$ the square identity is itself a certificate.}
\end{enumerate}
\lang{此例故意让五路都到达同一个参数，以突出区别，而不是用来比较速度。系数行多不等于条件更必要，样点足够用于这一题也不意味着有限点能证明一般题。下面的各个框给出遇到有理式、非线性行和分片时的具体处理。}{The example deliberately lets all five routes reach the same parameter. It compares mechanisms, not speeds. More coefficient rows do not make the model necessary, and a decisive sample here does not make finite sampling a general proof. The individual algorithms explain what to do with rational expressions, nonlinear rows and domain covers.}

\subsection{\lang{五种基础方法怎样找到参数}{How the five foundational methods find parameters}}
\lang{在本文的 Maple 实现中，第 3、4、5 种基础搜参路线分别对应模块 \texttt{ExchangeSLP}、\texttt{FindParameter} 与 \texttt{PivotParameter}。系数 LP 与样点 LP 的关键区别是：前者在固定覆盖图上以逐系数非负给出充分条件，后者只测试有限点。逐次线性化与交换点（\texttt{ExchangeSLP}）反复线性化有限模型，并可用精确负点更新它；原域上的无限行属于半无限约束，相关离散化见~\cite{HettichKortanek1993}，这里不沿用其中任一方法的收敛结论。切片路线（\texttt{FindParameter}）用低维切片组织离散候选；可选全域判定与有限筛选应分开。递归主元（\texttt{PivotParameter}）则先降低变量层数，把结构性非负条件编译为有限参数行。}{In our Maple implementation, the third, fourth and fifth foundational search routes correspond to the modules \texttt{ExchangeSLP}, \texttt{FindParameter} and \texttt{PivotParameter}, respectively. Coefficient LP imposes sufficient conditions on covering charts; sample LP tests only finitely many points. Sequential linearization with exchange (\texttt{ExchangeSLP}) repeatedly linearizes a finite model and can update it with exact negative points. The full domain gives a semi-infinite system; see~\cite{HettichKortanek1993} for discretization (we do not assume convergence results for methods in that work). Slices (\texttt{FindParameter}) organize discrete proposals along low-dimensional lines; optional global decision and finite screening are separate steps. Recursive pivots (\texttt{PivotParameter}) reduce the number of variables first, then compile structural nonnegativity conditions into finite parameter rows.}
\lang{以下所有样点 LP 的无条件行只取对整个当前参数盒合法的点与义务。若合法性随参数变动，其余点只按候选逐点核验；已证在域外就不约束该候选，若域条件未决则不能据此接受。公共 LP 可用精确求解器；若用数值求解器，只接受恢复后经精确重算的数据，不能用浮点不可行报告排除参数。}{Unconditional sample LP rows below are used only where the point and obligation are legal throughout the current parameter box. Other points may be checked candidate by candidate: proved out-of-domain points do not constrain that candidate, and undecided domain tests do not justify acceptance. Any LP may use an exact solver. With a numerical solver, accept only exactly reconstructed and rechecked data, and do not use a floating-point infeasibility report to exclude parameters.}

\subsubsection{\lang{系数约束：直接寻找一份能展开核对的证明}{Coefficient constraints: search directly for a proof by expansion}}
\lang{这里不选原变量的样点，而是把原变量保留在多项式里。设 $q_1,\ldots,q_n$ 是消元后的自由参数。在一张覆盖图上，若某个单项式的系数为 $c_0+c_1q_1+\cdots+c_nq_n$，就把「这个系数非负」写成一条线性不等式。覆盖图上的坐标均非负，因此所有这些条件一旦成立，整张图就有了证明。也可以用固定的非负多项式作基元，额外求出它们的非负系数。这里必须区分两套未知量：权的参数和非负分拆的系数；若两者相乘，就不能再称为线性模型。}{Keep the original variables in the polynomial rather than substituting sample values. Let $q_1,\ldots,q_n$ be the free parameters after elimination. If a monomial on a covering chart has coefficient $c_0+c_1q_1+\cdots+c_nq_n$, requiring it to be nonnegative gives one linear inequality. The chart coordinates are nonnegative, so satisfying all such inequalities proves the entire chart. One can also use fixed nonnegative polynomials as basis terms and solve for their nonnegative multipliers. Distinguish the weight parameters from the multipliers in the decomposition: if these unknowns multiply one another, the model is no longer linear.}
\lang{这种方法尤其适合一看就能选定差坐标、而通分后对参数仍是仿射的余项。预算允许时可以依次换少量覆盖图或固定基元；一次失败只排除那一次选择。例如，负的交叉项可能属于一个平方，排序代换后才显出非负。C13 的 $3a+c+pb$ 则是更短的实例：差 $(3a+c+pb)^2-(9a^2+b^2+c^2+26ab+2bc-6ca)$ 的 $ab$、$bc$ 系数分别为 $6p-26$、$2p-2$；$b^2$ 系数为 $p^2-1$。前两行是线性的，最后一行在 $p>0$ 时等价于 $p\ge1$，于是可直接选最小候选 $p=13/3$。这一步只保证所需的单根上界，整题还有独立的分组余项。}{This works well when useful difference coordinates are evident and clearing denominators leaves affine dependence on the parameters. Within budget one can try a small number of covers or fixed bases; failure excludes only the choice made. A negative cross term, for instance, may belong to a square that becomes visible in ordered coordinates. C13 gives a short example: in the difference of $(3a+c+pb)^2$ and the radicand $9a^2+b^2+c^2+26ab+2bc-6ca$, the $ab$ and $bc$ coefficients are $6p-26$ and $2p-2$, while the $b^2$ coefficient is $p^2-1$. The first two rows are linear. For $p>0$ the last is equivalent to $p\ge1$, so the smallest candidate is $p=13/3$. This proves only the required bound on one root; the full problem has a separate grouped remainder.}

\begin{algorithm}[\lang{系数约束 LP}{Coefficient-constrained LP}]\label{alg:coeff}
\leavevmode
\begin{enumerate}
\item \lang{输入有限覆盖图 $x=\phi_c(y)$（$y\ge0$）和已证保号的清分母规则。对每条义务逐图拉回，记录 $P_{cj}(y;p)=\sum_\nu c_{cj\nu}(p)y^\nu$。遇到未证覆盖、未证保号或非仿射系数，本抉择不适用。}{Take finite covering charts $x=\phi_c(y)$ ($y\ge0$) and justified sign-preserving clearance. Pull back every obligation on each chart as $P_{cj}(y;p)=\sum_\nu c_{cj\nu}(p)y^\nu$. Skip this choice if coverage, clearance or affinity of the coefficients is unavailable.}
\item \lang{逐系数加入 $c_{cj\nu}\ge0$；若给定固定非负基 $B_h$，改用 $c_{cj\nu}=\sum_h\lambda_{cjh}[y^\nu]B_h$ 与 $\lambda_{cjh}\ge0$，按两边支撑并集配平。与硬约束一起求 LP。}{Impose each $c_{cj\nu}\ge0$ or, for a supplied fixed nonnegative basis $B_h$, use $c_{cj\nu}=\sum_h\lambda_{cjh}[y^\nu]B_h$ and $\lambda_{cjh}\ge0$, matching the union of the supports. Solve the LP with the hard restrictions.}
\item \lang{精确恢复并逐行重算，保留图、系数或固定基恒等式。成功交付参数和余项见证；LP 不可行只排除所选充分模型。未决或限额到即停止，不把浮点解当证据。}{Recover exactly and recompute every row; retain the charts, coefficients or fixed-basis identities. On success return parameters and residual witnesses. LP infeasibility only excludes the chosen sufficient model. Stop on unresolved data or caps; a floating-point solution is not a witness.}
\end{enumerate}
\end{algorithm}
\paragraph{\lang{手算：用固定非负基同时配出参数与证明。}{Trace: finding both parameter and proof via a fixed nonnegative basis.}}
\lang{在 $x,y,z\ge0$ 上要求 $P=x^2+y^2+z^2-p(xy+yz+zx)\ge0$，参数限制 $p\ge1$。直接按原坐标要求非负系数必败（因 $-p<0$）。给定三个固定非负平方基 $B_1=(x-y)^2$、$B_2=(y-z)^2$、$B_3=(z-x)^2$，要求 $P=\lambda_1B_1+\lambda_2B_2+\lambda_3B_3$ 且 $\lambda_h\ge0$。按六个单项式配平得到线性系统}{On $x,y,z\ge0$, seek $p\ge1$ such that $P=x^2+y^2+z^2-p(xy+yz+zx)\ge0$. Direct coefficient nonnegativity fails because $-p<0$. Supply the fixed nonnegative basis $B_1=(x-y)^2$, $B_2=(y-z)^2$, $B_3=(z-x)^2$ and impose $P=\lambda_1B_1+\lambda_2B_2+\lambda_3B_3$ with $\lambda_h\ge0$. Matching all six monomials yields the linear system}
\[
 \lambda_1+\lambda_3=\lambda_1+\lambda_2=\lambda_2+\lambda_3=1,
 \qquad 2\lambda_1=2\lambda_2=2\lambda_3=p,
\]
\lang{唯一解为 $\lambda_1=\lambda_2=\lambda_3=1/2$ 与 $p=1$，一次交付参数和精确恒等式 $P=\tfrac12[(x-y)^2+(y-z)^2+(z-x)^2]$。}{whose unique solution $\lambda_1=\lambda_2=\lambda_3=1/2$, $p=1$ returns both the parameter and the exact identity $P=\tfrac12[(x-y)^2+(y-z)^2+(z-x)^2]$.}

\subsubsection{\lang{样点约束：用必要条件定出搜索方向}{Sample constraints: let necessary conditions guide the search}}
\lang{固定一个合法点 $x_b$ 后，一条全域条件就变成一条只含参数的限制。例如，若差式是 $a(x)+b(x)p+c(x)q$，这一点就给出半平面 $b(x_b)p+c(x_b)q\ge-a(x_b)$。若系数全为零，该点不是没有信息，就是已在这个模板内给出矛盾，取决于常数项的符号。将多个合法点的半平面相交，比逐个试 $(p,q)$ 更有用：一个点的负值不是只给这一次试验打叉，而是可以排除整个半平面。若该点只对部分参数合法，则仅有条件式 $D(x_b,p)\Rightarrow f_j(x_b;p)\ge0$，不得删掉前件。}{At a legal point $x_b$, a universal condition becomes a restriction on the parameters alone. For example, a gap $a(x)+b(x)p+c(x)q$ yields the half-plane $b(x_b)p+c(x_b)q\ge-a(x_b)$. If both parameter coefficients vanish, the point either contributes nothing or gives a contradiction within this template, depending on the sign of the constant term. Intersecting the half-planes from several legal points does more than trying $(p,q)$ one pair at a time: a negative test can exclude a whole half-plane. If the point is legal only for some parameters, the restriction is conditional, $D(x_b,p)\Rightarrow f_j(x_b;p)\ge0$; the premise cannot be dropped.}
\lang{对非线性样点差 $f_b$，附录式~\eqref{eq:lp} 用切平面提示下一步：共同松弛量把各行的相对违反程度放到同一尺度，步长限制则防止在远处轻信一阶近似。找到一步后，用原来的分子、除数和非线性公式重算，而不是用切平面的数值来验收。接触模式的不同之处是先解必要的取等方程，之后每次移动都留在这个仿射解集里；接触方程不能用松弛换掉。若所谓接触只是未核线索，便只用来提出初值，不能用来排除整个族。}{For nonlinear sample gaps $f_b$, Appendix equation~\eqref{eq:lp} uses tangent planes to suggest a step. A shared slack measures violations on a common scale, and a step bound prevents trusting a first-order model far from its base point. Re-evaluate the original numerators, denominators and nonlinear expressions rather than accepting the tangent-plane values. Contact mode first solves necessary equality equations, then keeps each step in the resulting affine space; these equations cannot be bought off with slack. An unverified contact hint can suggest a starting point, but cannot exclude the entire family.}

\begin{algorithm}[\lang{样点约束 LP（可选接触行）}{Sample-constrained LP with optional contact rows}]\label{alg:sample}
\leavevmode
\begin{enumerate}
\item \lang{输入有限合法点、初值与可选的已证必要接触行。重建每个样点的真实余项与域条件。接触模式先并入仿射硬行，再消元；不支持的非线性接触不能以线性近似冒充硬等式。}{Take finite legal points, starts and optionally verified necessary contact rows. Reconstruct the true residuals and domain conditions at each point. In contact mode add affine hard rows before elimination. A linear approximation cannot serve as an exact nonlinear contact equation.}
\item \lang{若实际弱行仿射，直接求交；否则从精确可行的硬行初值 $p^0$ 建立 \eqref{eq:lp}。按附录~\ref{app:search} 规定的尺度、二分步长和真实违反量选步。无可用数据或无合格步则终止该轨迹。}{Intersect affine weak rows directly. Otherwise start at $p^0$ exactly feasible for the hard rows and build \eqref{eq:lp}. Use the scaling, halved steps and true violation measure of Appendix~\ref{app:search}. End the trajectory if the model data or an acceptable step are unavailable.}
\item \lang{对该步及恢复值重建原参数，复核硬行、实际除数、严格号及所有真实样点余项。通过则交付候选；否则用未舍入的受验步继续，直至步数或时间用尽。}{Reconstruct original parameters at the step and at recovered values. Check hard rows, actual divisors, strict signs and all true sample residuals. Return a proposal on success; otherwise iterate from the tested unrounded step until the step or time cap.}
\end{enumerate}
\end{algorithm}
\paragraph{\lang{手算：接触硬行与非线性松弛的差别。}{Trace: hard contact rows versus linearized slack.}}
\lang{在第~\ref{sec:search-why} 节的 C12 模板中，若把 $(1,1,1)$ 的取等条件写成仿射硬行 $p=1/4$、$1-3p=1/4$ 而不交给松弛变量，消元立刻定出 $p=1/4$，再由附录~\ref{sec:prefix} 补足全域证书。反之，考虑一条非线性样点行 $f(p)=p^2-1$，$1/2\le p\le1$，初值 $p^0=1/2$：在式~\eqref{eq:lp} 中 $s=1$，切线为 $-3/4+d$，最优位移 $d=1/2$ 仍留下正的线性松弛 $\sigma=1/4$；但回代原行在 $p=1$ 恰为零，真实违反量从 $9/16$ 降到零。故正的线性松弛既不能证明真实不可行，也不能替代原行复核。}{In the C12 template of Section~\ref{sec:search-why}, imposing the equality condition at $(1,1,1)$ as hard affine rows $p=1/4$ and $1-3p=1/4$ (rather than relaxing them) immediately fixes $p=1/4$, leaving Appendix~\ref{sec:prefix} for the global check. For a nonlinear sample row, take $f(p)=p^2-1$ on $1/2\le p\le1$ with start $p^0=1/2$. In \eqref{eq:lp} we have $s=1$ and tangent $-3/4+d$; the optimal displacement $d=1/2$ still requires positive linearized slack $\sigma=1/4$. Yet the actual row vanishes at $p=1$, and the true violation drops from $9/16$ to zero. Positive linearized slack neither proves infeasibility nor replaces checking the original row.}

\subsubsection{\lang{逐次线性化与交换点：从失败的权里学到什么？}{Sequential linearization and exchange: what does a failed weight teach us?}}
\lang{它和上一方法都可以用线性近似，但重点不同：这里在当前样本上提高最差的一条差，再把实际不通过的位置交给下一轮。设固定样点后有理差为 $N_b(p)/D_b(p)$。若 $D_b$ 在所考虑的参数范围内一定正，可直接用 $N_b$；若仅知非零，则用 $G_b=N_bD_b$，因为它等于原差乘以 $D_b^2$。两种选择虽保号，数值裕量却不同：一次轨迹中固定 $G_b$ 的定义，不能换了尺度再比较改善。}{Both this method and the previous one can use linear approximations, but here the aim is to improve the worst gap on the current samples, then carry a genuine failure point into the next round. For a sampled rational gap $N_b(p)/D_b(p)$, one may use $N_b$ if $D_b$ is positive throughout the parameter region considered. If only nonvanishing is known, use $G_b=N_bD_b$, the original gap times $D_b^2$. Both choices preserve sign but give different numerical margins. Keep the definition of $G_b$ fixed along a trajectory when comparing improvements.}
\lang{线性模型同时照顾所有当前样本：设要保证的预测裕量为 $m$，要求每条切平面都至少为 $m$，然后在小的步长盒内把 $m$ 尽量提高。预测只用来提议。比如只看一条 $G(p)=1/4-(p-1)^2$，在 $p=0$ 的切线为 $-3/4+2d$。允许 $0\le d\le3$ 时，线性模型建议走到 $3$，真实值却从 $-3/4$ 降到 $-15/4$；将步长减半到 $3/2$，真实值变为 $0$。这解释了为什么要回算、回溯，以及什么时候该把步长盒缩小。}{The linear model accounts for all current samples at once: ask that each tangent plane be at least $m$, then maximize $m$ in a small step box. This is a prediction, not an acceptance test. For example, for the single row $G(p)=1/4-(p-1)^2$ the tangent model at $p=0$ is $-3/4+2d$. Allowing $0\le d\le3$ suggests moving to $3$, where the actual value drops from $-3/4$ to $-15/4$. Halving the step to $3/2$ gives actual value $0$. This explains why the method evaluates the original rows, backs off when necessary, and shrinks the box if no step works.}
\lang{接下来有三种可能：固定证书闭合；发现精确负点，可以淘汰该权并在合法性允许时加入新行；或者既无证书也无负点，结果未决。第三种不等于第二种。加入新点后最差裕量可能骤降，因为是在更严格的一批问题上重新评估，而不是上一步的改善失效。C7 的联合余项还说明反馈必须来自同一对左右权，不能拿单边的损失替代整条链的差。}{There are three possible outcomes after this: a fixed certificate closes the proof; an exact negative point rejects the weights and, where legality permits, adds a new row; or neither a certificate nor a negative point is found and the result is undecided. The last two are different. A new point can sharply reduce the minimum margin because the test set has become stricter, not because an earlier step ceased to be an improvement on its old set. The joint remainder in C7 also illustrates why feedback must test the same pair of left and right weights, not a loss on just one side.}

\begin{algorithm}[\lang{逐次线性化与交换点}{Sequential linearization and sample exchange}]\label{alg:slp}
\leavevmode
\begin{enumerate}
\item \lang{输入初值、点集、信赖半径 $\rho>0$ 及可选负点反馈。重建 $G_b=N_bD_b$，保留 $D_b\ne0$ 以及其它合法性和严格行。令 $M(p)=\min_bG_b(p)$。}{Take starts, samples, a trust radius $\rho>0$ and optional negative-point feedback. Rebuild $G_b=N_bD_b$, retaining $D_b\ne0$ and other domain and strict rows. Set $M(p)=\min_bG_b(p)$.}
\item \lang{若原行尚未过样点，求 $\max m$，其中 $\|d\|_\infty\le\rho$，$p+d$ 满足硬行且 $G_b(p)+\nabla G_b(p)d\ge m$。按 $1,1/2,1/4,1/8,1/16$ 试步，只接收实际合法、$M$ 严格增加的步；否则减半 $\rho$。小分母恢复仍须回验硬行、信赖框和实际裕量不降。}{If actual sample tests fail, maximize $m$ subject to $\|d\|_\infty\le\rho$, the hard restrictions on $p+d$, and $G_b(p)+\nabla G_b(p)d\ge m$. Try step lengths $1,1/2,1/4,1/8,1/16$. Accept only legal steps strictly increasing $M$; otherwise halve $\rho$. Small-denominator recovery must preserve hard restrictions and the trust box and keep the actual margin nondecreasing.}
\item \lang{精确候选过样点后交外层。若反馈给出精确合法负点，且该点在整个当前参数盒内对该义务合法，则追加点并重算 $M$，回上一步。仅对当前候选合法的负点只拒绝该候选。无反馈的模式只交候选；停滞、半径过小、反馈未决或超出限额时停止。}{Send exact sample-feasible candidates to the outer loop. If feedback supplies an exact legal negative point that is legal for that row throughout the current box, append it, recompute $M$ and repeat. A point legal only for the current candidate only rejects that candidate. Without feedback return proposals only. Stop on stagnation, a small radius, unresolved feedback or exhausted caps.}
\end{enumerate}
\end{algorithm}
\paragraph{\lang{手算：一次交换。}{Trace: one exchange.}}
\lang{令 $G(x;p)=p^2-x$，$0\le x\le1$、$1/2\le p\le1$，另两坐标任意。初值 $p^0=1/2$ 过样点 $x=0$，但 $x=1$ 给 $-3/4$。加入该点，取 $\rho=1/2$，最小线性行是 $-3/4+d$。极大化给 $d=1/2$。真实最小裕量从 $-3/4$ 升到 $0$；在 $p=1$ 用 $1-x\ge0$ 完成全域复核。}{Let $G(x;p)=p^2-x$ for $0\le x\le1$, $1/2\le p\le1$, with the other two coordinates free. The start $p^0=1/2$ passes $x=0$, but $x=1$ gives $-3/4$. Add that point with $\rho=1/2$. The smaller linearized row is $-3/4+d$, maximized at $d=1/2$. The true minimum margin rises from $-3/4$ to $0$. At $p=1$, $1-x\ge0$ supplies the global check.}

\subsubsection{\lang{切片：让多元困难先在一条线上显露}{Slices: expose the difficulty on a line first}}
\lang{切片不是在参数盒里换一种撒点方式。它先固定原题的两个坐标，只让第三个坐标变动；轴、边和内点切片常暴露不同的失败机制。对有理切片 $n(t;p)/d(t;p)$，先确定允许的 $t$ 与原极点。固定参数后，内部极值的候选来自 $n'd-nd'=0$，其中导数对 $t$ 取；还可检查合法端点。只有能精确回代的点才用来拒绝权。开端点不当作样点，未找到临界点也不等于该切片已经获证。}{A slice is not just another way to scatter points in the parameter box. Fix two coordinates of the original problem and vary the third. Axes, faces and interior slices can expose different ways a weight fails. For a rational slice $n(t;p)/d(t;p)$, first determine the allowed $t$ and retain the original poles. With the parameter fixed, candidate interior extrema come from $n'd-nd'=0$, where derivatives are in $t$; legal endpoints can also be tested. Reject a weight only using a point that checks exactly in the original expression. An open endpoint is not a sample, and failure to find critical points does not prove the slice.}
\lang{也可以反过来固定一个原变量点，解关于自由参数的低次约束。只有一个自由参数而且行是多项式时，有限条样点行的实根把参数轴分成若干区间；在两相邻根之间，每条行的符号不变。因此可查合法根本身及区间代表，而不必在同一区间反复猜数。孤立可行值可能只出现在根上，所以不能只取开区间中点。这个符号结论只对已列出的有限行成立。本文的有限切片参考算法可只用有理网格和精确接触提议；较丰富的根或区间提议与全域量词消去不是一回事。}{Conversely, fix a point of the original domain and solve low-degree conditions in the free parameters. With one free parameter and polynomial rows, the real roots of finitely many sample rows split the parameter axis into intervals. Each row has constant sign between consecutive roots. Test admissible roots themselves as well as interval representatives instead of guessing repeatedly within one interval. An isolated feasible value may occur only at a root, so open-interval midpoints alone are insufficient. The sign conclusion applies only to the listed rows. The finite reference algorithm can use a rational grid and exact contact proposals alone; richer root or interval proposals are not full-domain quantifier elimination.}
\lang{注意区分\emph{固定样点}与\emph{随候选移动的临界点}：在第~\ref{sec:search-comparison} 节的切片 $x^2-2px+1$ 中，对 $p=3/2$ 临界点 $x=3/2$ 给出负值 $-5/4$；把固定点 $x=3/2$ 留给下一轮得到线性行 $13/4-3p\ge0$（即 $p\le13/12$），而若直接把随候选移动的临界点 $x=p$ 得到的条件 $1-p^2\ge0$ 用在整个参数盒上，就必须另证 $x=p$ 对盒中每个 $p$ 都合法。}{Distinguish a \emph{fixed sample} from a \emph{moving critical point}: in the slice $x^2-2px+1$ of Section~\ref{sec:search-comparison}, the critical point $x=3/2$ for $p=3/2$ gives $-5/4$ and carries forward the fixed linear row $13/4-3p\ge0$ ($p\le13/12$). By contrast, imposing $1-p^2\ge0$ from the moving point $x=p$ across the entire parameter box requires proving that $x=p$ stays legal for every $p$ in the box.}

\begin{algorithm}[\lang{切片搜参与反馈}{Slice proposals and feedback}]\label{alg:slice}
\leavevmode
\begin{enumerate}
\item \lang{输入有限切片、试点与参数网格。每次固定两个坐标，用指定试点及可精确求取的低次有理切片临界点扩充点集，逐点检查原域；有理式须保留原极点。}{Take finite slices, trial points and a parameter grid. Fix two coordinates at a time and add specified points and any exact low-degree rational slice critical points that are available. Check the original domain pointwise and retain the original poles.}
\item \lang{在独立的接触分支解已证仿射接触行。按固定顺序枚举恢复后的接触解、给定初值、自由坐标网格及限额内的组合。用原义务而非切片化简式筛检，并回验盒及硬行。}{Solve verified affine contact rows in a separate branch. Enumerate restored contact solutions, supplied starts, free-coordinate grid points and bounded combinations in a fixed order. Filter on original obligations rather than simplified slice expressions, and recheck the box and hard rows.}
\item \lang{交付通过点验的候选；若外层返回精确负点，按算法~\ref{alg:slp} 的合法性规则处理并筛后续候选。无反馈或反馈未决时不增加割；候选或预算耗尽则停止。}{Yield candidates that pass the tests. If the outer loop returns an exact negative point, apply the legality rule of Algorithm~\ref{alg:slp} before screening later candidates. Do not add a cut without resolved feedback. Stop when candidates or budget are exhausted.}
\end{enumerate}
\end{algorithm}
\paragraph{\lang{手算：一张切片保留哪个参数？}{Trace: which parameter survives a slice?}}
\lang{在 $0\le x\le2$、$y,z\ge0$，取 $f(x,y,z;p)=(x-p)^2+(p-1)yz$，$p\in[0,1]$，网格从 $0$ 开始按四等分递增。在 $(y,z)=(1,1)$ 的切片取点 $x=1/2$：提议 $0,1/4,1/2,3/4$ 的余项分别为 $-3/4,-11/16,-1/2,-3/16$。剩下 $p=1$；回代原式即 $(x-1)^2$。先验筛掉的只是在该点确为负的四组参数。}{On $0\le x\le2$, $y,z\ge0$, use $f(x,y,z;p)=(x-p)^2+(p-1)yz$, $p\in[0,1]$, with the grid in ascending quarter steps. On $(y,z)=(1,1)$ take $x=1/2$. The four proposals $0,1/4,1/2,3/4$ give $-3/4,-11/16,-1/2,-3/16$. The survivor is $p=1$; substitution in the original expression gives $(x-1)^2$. Only the four tuples with negative values at this point were rejected.}

\subsubsection{\lang{递归主元：先消去一个原变量，再找权}{Recursive pivots: eliminate a variable before looking for weights}}
\lang{选一个变量作主元，意思是先把另外两个看作常数，只问这个一元多项式在半轴上是否非负。对要在非负象限上证明非负的三元齐次式，可以先用最小坐标图：例如 $x=t,y=t+u,z=t+v$。在该图上，$t$ 可以独立遍历 $[0,\infty)$，所以可先处理 $t$，再处理 $u,v$。逐系数非负只是第一个模型；若一个非恒零的一元截面在正点取等，它不可能所有系数都非负，否则每项都得同时为零。这时可以先提取一个平方，或在二次截面中用下面的半轴判据。}{Taking a pivot means holding the other two variables fixed and asking whether the resulting polynomial is nonnegative on a half-line. For a homogeneous form on the nonnegative orthant, start on a minimum-coordinate chart, such as $x=t,y=t+u,z=t+v$. There $t$ ranges independently over $[0,\infty)$, so it can be handled before $u,v$. Nonnegative coefficients are only a first model. If a nonzero univariate section vanishes at a positive point, its coefficients cannot all be nonnegative: all terms would have to vanish. In that case one can first extract a square, or use the following test for a quadratic section.}

\paragraph{\lang{主元用到的半轴判据。}{The half-line test used at a pivot.}}
\lang{对固定的其余坐标，$At^2+Bt+C\ge0$ 在 $t\ge0$ 成立当且仅当 $A,C\ge0$ 且 $B\ge0$ 或 $4AC-B^2\ge0$（后两者是括号内的析取）。令 $t=0$ 并看 $t\to\infty$ 得到边系数条件。若 $B<0$，则 $A=0$ 必败；$A>0$ 时在 $t=-B/(2A)$ 检验得到判别式条件。反之，中项非负可直接求和；否则用 $4A(At^2+Bt+C)=(2At+B)^2+4AC-B^2$，且 $A=0$ 与判别式条件同时成立时必有 $B=0$。当系数是二元函数时，析取是\emph{逐点}的，不等于两个全域条件任选一个。}{For fixed remaining coordinates, $At^2+Bt+C\ge0$ on $t\ge0$ if and only if $A,C\ge0$ and either $B\ge0$ or $4AC-B^2\ge0$. Test $t=0$ and take $t\to\infty$ for the end coefficients. If $B<0$, $A=0$ is impossible; for $A>0$ test $t=-B/(2A)$. Conversely, sum the terms directly for a nonnegative middle coefficient; otherwise use $4A(At^2+Bt+C)=(2At+B)^2+4AC-B^2$. If $A=0$ and the discriminant condition holds then $B=0$. For binary coefficient functions this disjunction is \emph{pointwise}, not a choice between two global conditions.}

\lang{半轴判据给出的 $A,C,4AC-B^2$ 都可能还含两个变量。一次降维的收益是：对于齐次二元式，只需考察 $u/(u+v)$ 这一比例（$u=v=0$ 另验）。例如比例处于 $[1/3,2/3]$ 时，令 $u=(s+2r)/3$、$v=(2s+r)/3$，其中 $s,r\ge0$；反解为 $s=2v-u$、$r=2u-v$。把这些式子代回二元余项，就可以查展开系数。若在某一段只证 $B\ge0$，另一段只证 $4AC-B^2\ge0$，必须覆盖全部比例，再把两段接起来。不能把未证的区间用样点填过去。}{The half-line test leaves $A,C,4AC-B^2$ as functions of two variables. The gain is that a homogeneous binary form depends for its sign only on the ratio $u/(u+v)$, with $u=v=0$ checked separately. For example, on $[1/3,2/3]$ substitute $u=(s+2r)/3$ and $v=(2s+r)/3$ with $s,r\ge0$; the inverse is $s=2v-u$, $r=2u-v$. Expand the binary remainder in these coordinates and check its coefficients. If one interval uses $B\ge0$ and another uses $4AC-B^2\ge0$, the intervals together must cover all ratios. Samples cannot fill an unproved interval.}
\lang{平方余项的路线也能用手算看清。例如 $t^4-2qt^3+(q^2+1)t^2-2qt+1$，先取 $(t^2-qt)^2$ 消掉最高两次，余下 $t^2-2qt+1$，主元次数由四降到二。对 $0\le q\le1$，余项等于 $(t-q)^2+1-q^2$；这给出一个明确的充分参数区间，不声称区间外不可行。递归的价值正是保留这种整体平方关系，而不是要求最高次到常数项分别为正。}{A hand calculation also illustrates square remainders. In $t^4-2qt^3+(q^2+1)t^2-2qt+1$, first subtract $(t^2-qt)^2$ to remove the top two degrees. The remainder $t^2-2qt+1$ has pivot degree two instead of four. For $0\le q\le1$ it equals $(t-q)^2+1-q^2$, giving an explicit sufficient parameter interval without excluding values outside it. Recursion preserves such square identities instead of demanding nonnegativity of every original coefficient.}

\begin{algorithm}[\lang{递归主元：有限参考模型}{Recursive pivots: a finite reference model}]\label{alg:pivot}
\leavevmode
\begin{enumerate}
\item \lang{输入在非负锥上的齐次多项式义务与有限分解选择。将每条义务拉回三个最小坐标图，即 $x_i=t$、$x_j=t+u$、$x_k=t+v$，$t,u,v\ge0$。这些图含并列与边界；只有整个义务集有经验证的轮换封闭性才省图。}{Take homogeneous polynomial obligations on the nonnegative cone and finite decomposition choices. Pull back each obligation to the three minimum-coordinate charts $x_i=t$, $x_j=t+u$, $x_k=t+v$, $t,u,v\ge0$. These cover ties and boundaries. Omit charts only after verifying cyclic closure of the entire obligation set.}
\item \lang{对实际拉回式递归展开：逐次系数分支生成全部 $[t^k]P$；二次分支生成 $A,C$ 及所选 $B$ 或 $4AC-B^2$；若给定精确 $P=cQ^2+R$ 且 $c\ge0$，只递归至主元次数严格下降的 $R$。若用有限比例分段，可逐段选择二次分支，但要证覆盖并另查比例未定义的原点。各分支是不同的充分模型，不把行相交当作必要条件。}{Recurse on the actual pullback. A coefficient branch emits all $[t^k]P$; a quadratic branch emits $A,C$ and a choice of $B$ or $4AC-B^2$; with a supplied exact $P=cQ^2+R$, $c\ge0$, recurse only on the strictly lower-degree $R$. On a finite ratio cover the quadratic branch may vary by segment; check coverage and the origin separately. Alternatives are sufficient models, not necessary rows to be intersected.}
\item \lang{二元叶可在固定比例区间 $u/(u+v)\in[L,H]$ 上代入 $u=Ls+Hr$, $v=(1-L)s+(1-H)r$，以 $s,r\ge0$ 的展开系数作参数行。并入硬行：仿射模型可解 LP，非线性模型由有界候选器提议；参考版也可枚举有限有理参数网格。}{For a binary leaf on a fixed ratio interval $u/(u+v)\in[L,H]$, substitute $u=Ls+Hr$, $v=(1-L)s+(1-H)r$, and use the coefficients in $s,r\ge0$ as parameter rows. Add the hard restrictions. Use LP for affine models or a bounded proposer for nonlinear models; the reference version can enumerate a finite rational grid.}
\item \lang{恢复参数，自原式重建每图、递归恒等式和实际叶符号。全过才交付该结构见证；深度、模型、候选或时间到限即停止，任一模型未过不否定原题。}{Recover parameters and rebuild every chart, identity and leaf sign from the original expression. Return the structural witness only on success. Stop at the depth, model, proposal or time cap; failure of any model does not disprove the input.}
\end{enumerate}
\end{algorithm}
\paragraph{\lang{手算：中项可负，参数由判别式行确定。}{Trace: a negative middle term and a discriminant row.}}
\lang{在 $a,b,c\ge0$，令 $P=c^2-2pc(a-c)+(a-c)^2$、$1\le p\le2$。在 $c$ 最小的图 $(a,b,c)=(t+u,t+v,t)$，有}{On $a,b,c\ge0$, take $P=c^2-2pc(a-c)+(a-c)^2$ and $1\le p\le2$. On the chart with $c$ smallest, $(a,b,c)=(t+u,t+v,t)$, we obtain}
\[
 A=1,\quad B=-2pu,\quad C=u^2,\quad 4AC-B^2=4(1-p^2)u^2.
\]
\lang{中项非负分支不适用；判别式的二元系数行要求 $1-p^2\ge0$，盒内只剩 $p=1$。固定参数后原恒等式 $P=(2c-a)^2$ 一次验证三图，包括接缝和原点。若将义务乘 $(a-b)^2$，在 $a=b$ 上首项和中项都退化为零；平方因子作为非负权保留，无须在其零点做除法。}{The nonnegative-middle branch does not apply. The binary coefficient row from the discriminant requires $1-p^2\ge0$, leaving only $p=1$ in the box. At this value the original identity $P=(2c-a)^2$ checks all three charts, including ties and the origin. If the obligation is multiplied by $(a-b)^2$, the leading and middle coefficients on the same chart vanish at $a=b$; retain the square as a nonnegative factor without dividing by it there.}

\lang{另外两图也可沿同一路线编译：写 $c=t+v$、$a-c=h(u,v)$，其中 $h=-v$ 或 $h=u-v$，故 $A=1$、$C=(v-ph)^2+(1-p^2)h^2$，且实际判别式余量为 $4(1-p^2)h^2$。选 $p=1$ 后这些判别式行全为零，常数项可直接或按差坐标验为平方。这一轮说明编译行如何相互约束；无需假定任何负中项都是反例。}{Compile the other charts in the same way: write $c=t+v$ and $a-c=h(u,v)$, where $h=-v$ or $h=u-v$. Then $A=1$, $C=(v-ph)^2+(1-p^2)h^2$, and the discriminant remainder is $4(1-p^2)h^2$. At $p=1$ all discriminant rows vanish and the constant term is a square, checked directly or in difference coordinates. This trace shows how the compiled rows constrain the parameter without treating a negative middle term as a counterexample.}

\subsection{\lang{如何防止放缩过度：接触射流、锥半无限规划与对抗割平面的统一搜参}{Preventing over-relaxation: unified contact-jet, conic-SIP, and adversarial cutting-plane search}}\label{sec:anti-overshoot}
\lang{在大规模实测中，单纯依靠固定网格上的线性规划（LP）或局部切平面往往在三类位置发生过度放缩：（1）\emph{零阶取等失配}：原题在非对角内点或无理边界点 $x^*$ 取等（如 C2 的 $(t,1,0)$、C3 的 $(38,51,51)$），但候选权未精确命中根份额 $\alpha(x^*)=q(x^*)$，导致 $\mathcal{R}_{\mathrm{rat}}(x^*;\theta)<0$；（2）\emph{一阶切向/曲率过冲}：即便 $\mathcal{R}_{\mathrm{rat}}(x^*;\theta)=0$，若 $\nabla_x\mathcal{R}_{\mathrm{rat}}(x^*;\theta)\ne0$（内点）或边界法向导数发散，余项在 $x^*$ 邻域内立即翻负；（3）\emph{远场盆地过冲}：为迁就局部接触而扭曲高次参数后，在远离取等点的棱边、角点或另一对称盆地出现负谷。近期我们对七条放缩链的参数搜索器实施了统一工程升级（算法~\ref{alg:anti-overshoot}），将上述三类过冲分层锁死。}{In large-scale benchmarks, basic fixed-grid LP or local tangent linearization suffers from over-relaxation in three regimes: (1) \emph{zeroth-order contact mismatch}, where $\Delta_{\mathrm{orig}}(x^*)=0$ at an off-diagonal interior or irrational boundary point $x^*$ (such as $(t,1,0)$ in C2 or $(38,51,51)$ in C3) while $\alpha(x^*)\ne q(x^*)$ forces $\mathcal{R}_{\mathrm{rat}}(x^*;\theta)<0$; (2) \emph{first-order tangential overshoot}, where $\mathcal{R}_{\mathrm{rat}}(x^*;\theta)=0$ but $\nabla_x\mathcal{R}_{\mathrm{rat}}(x^*;\theta)\ne0$ turns the remainder negative immediately adjacent to $x^*$; and (3) \emph{far-field basin overshoot}, where fitting local contact creates a negative valley near another edge or corner. Our recent engineering overhaul unifies parameter synthesis across all seven chains into a four-stage anti-overshoot pipeline (Algorithm~\ref{alg:anti-overshoot}).}

\begin{algorithm}[\lang{防过度放缩的统一有理余项参数搜索与稀疏有理化}{Unified rational-remainder parameter search preventing over-relaxation}]\label{alg:anti-overshoot}
\leavevmode
\begin{enumerate}
\item \lang{\textbf{四通道取等轨迹发现与 $0$--$1$ 阶接触射流零空间投影：} 在原域 $\Omega$ 上并行探测四类候选接触通道——对角中心 $(1,1,1)$、单纯形顶点、坐标边单参数极小点以及多起点内点局部极小点。仅当原差真实满足紧接触阈值 $\Delta_{\mathrm{orig}}(x^*)\le 10^{-5}$（若能精确求得代数根则先升精至精确代数接触点；对严格不等式绝不伪造硬等式）时，才按定理~\ref{thm:contact} 与命题~\ref{prop:contact-rows} 提取零阶份额匹配与一阶切向驻定条件（接触射流矩阵 $J_{\mathrm{jet}}\theta=b_{\mathrm{jet}}$）。通过奇异值/精确高斯消元将参数限制在接触零空间 $\theta=\theta_*+N z$ 内，从源头消除零阶与一阶局部过度放缩。}{\textbf{Four-channel equality-locus discovery and $0$--$1$-order contact-jet projection:} Probe four contact channels on $\Omega$---the diagonal $(1,1,1)$, simplex vertices, 1D boundary-edge minima, and multi-start interior local minima of $\Delta_{\mathrm{orig}}$. Retain \emph{only} genuine tight contacts ($\Delta_{\mathrm{orig}}(x^*)\le10^{-5}$, refined to exact algebraic roots where available; never fabricate hard rows on strict inequalities). Assemble zeroth-order share matching and first-order tangential stationarity into the contact-jet system $J_{\mathrm{jet}}\theta=b_{\mathrm{jet}}$ (Theorem~\ref{thm:contact}, Proposition~\ref{prop:contact-rows}), and restrict the search to its nullspace $\theta=\theta_*+Nz$, eliminating local $0$th- and $1$st-order overshoot.}
\item \lang{\textbf{精确锥半无限规划（Conic-SIP）与非凸 Chebyshev 裕量最大化：} 在远离接触集的归一化活跃样点集 $\mathcal{S}^{(t)}\subset\Omega\setminus\mathcal{E}$ 上，最大化最坏有理余项裕量 $m=\min_{x\in\mathcal{S}^{(t)}}\widetilde{\mathcal{R}}_{\mathrm{rat}}(x;\theta_*+Nz)$，按各放缩链的精确几何结构分派求解器：}{\textbf{Exact Conic-SIP and nonconvex Chebyshev margin maximization:} On the active away-from-contact sample set $\mathcal{S}^{(t)}\subset\Omega\setminus\mathcal{E}$, maximize the worst-case normalized remainder margin $m=\min_{x\in\mathcal{S}^{(t)}}\widetilde{\mathcal{R}}_{\mathrm{rat}}(x;\theta_*+Nz)$ using geometry-matched solvers:}
\begin{itemize}
\item \lang{\emph{精确锥模型（免切平面漂移）：} 平方 Cauchy 的双曲约束 $(w_i,F_i/w_i)$ 直接编码为二阶锥（\texttt{SecondOrderCone}），$k$ 次 Cauchy 编码为幂锥 $\mathrm{PowerCone}(1/k)$，三次及 $k$ 次 Hölder 的 $w_i^{k+1}/F_i\le t_i$ 编码为幂锥 $\mathrm{PowerCone}(1/(k+1))$，AM--GM 上包络编码为旋转二阶锥，$3\times3$ Gram 二次型权并入半正定锥 $\mathrm{PSD}_3$，一次求出采样集上的全局锥最优裕量；}{\emph{Exact conic-SIP models (drift-free):} encode squared Cauchy via \texttt{SecondOrderCone}, $k$th-root Cauchy via $\mathrm{PowerCone}(1/k)$, cubic/$k$th-root H\"older via $\mathrm{PowerCone}(1/(k+1))$, AM--GM upper envelopes via rotated second-order cones, and $3\times3$ Gram weights via $\mathrm{PSD}_3$, solving for the exact global conic Chebyshev optimum on $\mathcal{S}^{(t)}$;}
\item \lang{\emph{非凸与双凸余项专用求解：} 对天然非凸的有理余项——AM--GM 调和下界采用凸差（DC）锥规划迭代；初等对称函数（$e_2,e_3$ 多项式非凸）、弱优超前缀、普通优超双随机/弦插值运输及分子分母同含参的有理权采用解析雅可比信赖域逐次线性规划（SLP）与光滑极小极大（log-sum-exp L-BFGS-B）联合寻优；双侧 Cauchy--Hölder 则采用左右权交替双凸包络优化与光滑极小极大精修。}{\emph{Nonconvex and biconvex solvers:} use Difference-of-Convex (DC) conic iterations for harmonic AM--GM lower bounds; analytic-Jacobian trust-region SLP coupled with smooth log-sum-exp minimax L-BFGS-B for elementary symmetric ($e_2,e_3$), weak-supermajorization prefixes, Karamata transport matrices, and rational-denominator weights; and alternating biconvex envelope optimization with smooth minimax polishing for two-sided Cauchy--H\"older.}
\end{itemize}
\item \lang{\textbf{向量化对抗割平面回路（Adversarial Cutting-Plane Oracle）：} 每轮得到候选参数 $\theta^{(t)}$ 后，启动多起点对抗极小化器在内点、三边近界与三角点盆地上主动搜寻 $\min_{x\in\Omega}\mathcal{R}_{\mathrm{rat}}(x;\theta^{(t)})$。一旦捕获 $\mathcal{R}_{\mathrm{rat}}(x_{\mathrm{adv}};\theta^{(t)})<0$ 的过冲点，立即将 $x_{\mathrm{adv}}$（连同其对称轨道代表）注入活跃集 $\mathcal{S}^{(t+1)}=\mathcal{S}^{(t)}\cup\{x_{\mathrm{adv}}\}$ 并重解第 2 步，直至全域对抗极小值非负或达到迭代上限（典型 $4$--$8$ 轮）。}{\textbf{Vectorized adversarial cutting-plane loop:} Given $\theta^{(t)}$, run a multi-start adversarial minimizer $\min_{x\in\Omega}\mathcal{R}_{\mathrm{rat}}(x;\theta^{(t)})$ across interior, near-edge, and near-vertex basins. Any overshoot witness $\mathcal{R}_{\mathrm{rat}}(x_{\mathrm{adv}};\theta^{(t)})<0$ (with its orbit representatives) is injected into $\mathcal{S}^{(t+1)}=\mathcal{S}^{(t)}\cup\{x_{\mathrm{adv}}\}$ and Step~2 is re-solved until the adversarial minimum turns nonnegative or the round cap ($4$--$8$ rounds) is reached.}
\item \lang{\textbf{重加权 $\ell_1$ 稀疏化、小分母/LLL 同时有理化与独立精确核验门：} 在保持 Chebyshev 裕量不退化的锥可行域内，用迭代重加权 $\ell_1$（IRW-$\ell_1$）压缩冗余基项；随后在接触零空间坐标上按「小分母整除优先（分母 $1\le q\le12$）$\to$ LLL 格基约减同时有理逼近」生成候选有理参数集 $\{\theta_{\mathbb{Q}}\}$，结合通分余项预期次数评分与对抗网格零违约硬筛择优，最终移交独立 Maple 精确检查器（定理~\ref{thm:fixed-sound}）完成全域代数认证。}{\textbf{IRW-$\ell_1$ sparsification, small-denominator/LLL rationalization, and exact gate:} Compress redundant basis coordinates via iteratively reweighted $\ell_1$ while preserving the Chebyshev margin, then generate exact rational candidates $\{\theta_{\mathbb{Q}}\}$ in nullspace coordinates via small-denominator priority ($1\le q\le12$) followed by simultaneous LLL lattice reduction, ranked by cleared-remainder degree score and zero adversarial violation before handing $\theta_{\mathbb{Q}}$ to the exact Maple certificate checker (Theorem~\ref{thm:fixed-sound}).}
\end{enumerate}
\end{algorithm}

\paragraph{\lang{精确锥半无限规划（Conic-SIP）上镜图形式与局部二阶防过冲机理。}{Explicit Conic-SIP epigraph formulation and second-order local non-overshoot.}}
\lang{为直观说明第 1--3 步如何协同消除切平面漂移与局部过冲，考察组比例不变规则（如 $m$ 次根 Cauchy 上界 $C_m(x;\theta)\le d(x)^m$ 或 Hölder 下界 $H_m(x;\theta)\ge d(x)^m$，$m\ge2$）上的直接多项式基 $w_i(x;\theta)=\pi_i(x)\sum_r\theta_r\phi_{i,r}(x)$（$D_i\equiv1$）。在接触零空间 $\theta(z)=\theta_*+Nz$ 中，每个固定样点 $x\in\mathcal{S}^{(t)}\subset\Omega\setminus\mathcal{E}$ 上的权和 $W(x;\theta(z))$ 可借比例不变性归一化（或在固定尺度参考下对每个样点引入锥辅助上镜图变量 $t_{x,i}>0$）：对平方 Cauchy（$m=2$），约束 $F_i(x)/w_i(x;\theta(z))\le t_{x,i}$ 与 $w_i>0$ 等价于标准旋转二阶锥 $\bigl(w_i(x;\theta(z)),\,\tfrac12 t_{x,i},\,\sqrt{F_i(x)}\bigr)\in\mathcal{K}_{\mathrm{rsoc}}$；对一般 $m$ 次根 Cauchy 与 Hölder，则利用三维幂锥 $\mathcal{K}_{\mathrm{pow}}^{\gamma}=\{(u,v,\zeta)\in\mathbb{R}_{\ge0}^2\times\mathbb{R}:u^\gamma v^{1-\gamma}\ge|\zeta|\}$ 精确编码为单一全局凸锥规划：}{To make concrete how Steps~1--3 eliminate tangent-plane drift and local overshoot on direct bases $w_i(x;\theta)=\pi_i(x)\sum_r\theta_r\phi_{i,r}(x)$ ($D_i\equiv1$), fix a scale normalization at each active point $x\in\mathcal{S}^{(t)}\subset\Omega\setminus\mathcal{E}$ and introduce epigraph variables $t_{x,i}>0$. Using the rotated second-order cone $\mathcal{K}_{\mathrm{rsoc}}$ ($m=2$) or the 3D power cone $\mathcal{K}_{\mathrm{pow}}^{\gamma}=\{(u,v,\zeta)\in\mathbb{R}_{\ge0}^2\times\mathbb{R}:u^\gamma v^{1-\gamma}\ge|\zeta|\}$ ($m\ge2$), Step~2 solves a single convex conic program in the contact-nullspace coordinates $\theta(z)=\theta_*+Nz$:}
\begin{equation}\label{eq:conic-sip-epigraph}
\begin{aligned}
 &\max_{z,\,t,\,\rho}\;\rho\qquad\text{\lang{满足}{subject to}}\\
 &\quad\text{\lang{（Cauchy）}{(Cauchy)}}\;\;
 \bigl(w_i(x;\theta(z)),\,t_{x,i},\,F_i(x)^{1/m}\bigr)\in\mathcal{K}_{\mathrm{pow}}^{1-1/m},
 \;\;\sum_i t_{x,i}+\rho\,s_C(x)\le\frac{d(x)^m}{W_{\mathrm{ref}}(x)^{m-1}},\\
 &\quad\text{\lang{（Hölder）}{(H\"older)}}\;\;
 \bigl(t_{x,i},\,F_i(x),\,w_i(x;\theta(z))\bigr)\in\mathcal{K}_{\mathrm{pow}}^{1/(m+1)},
 \;\;\sum_i t_{x,i}+\rho\,s_H(x)\le\frac{W_{\mathrm{ref}}(x)^{m+1}}{d(x)^m},
\end{aligned}
\end{equation}
\lang{其中 $W(x;\theta(z))=W_{\mathrm{ref}}(x)$（或按单槽均值直接编码 $\tfrac12(s_i+t_{x,i})$），$s_C(x),s_H(x)>0$ 为归一化权重。与局部 SLP 相比，式~\eqref{eq:conic-sip-epigraph} 无需选取初值或信赖半径，一次内点迭代即可求得当前活跃集上的精确全局最优裕量 $\rho^*$（若 $\rho^*<0$ 且无尺度截断，则直接证明该候选模板在有限点集上已不可行，可立即剪枝）。与此同时，由于 $\theta(z)=\theta_*+Nz$ 恒满足接触射流方程，任意真实内点接触 $x^*\in\mathcal{E}$ 处必有 $\mathcal{R}_{\mathrm{rat}}(x^*;\theta(z))=0$ 与切向梯度 $\nabla_{\mathcal{T}}\mathcal{R}_{\mathrm{rat}}(x^*;\theta(z))=0$；因此在 $x^*$ 邻域 $x^*+\delta v$ 处的局部泰勒主部直接退化为纯二阶二次型 $\tfrac12\delta^2 v^\top\nabla_{\mathcal{T}}^2\mathcal{R}_{\mathrm{rat}}(x^*;\theta(z))v+O(\delta^3)$。一旦某方向二阶曲率不足出现负特征值，第 3 步的对抗极小化器便会沿该负曲率特征方向捕获过冲点 $x_{\mathrm{adv}}$ 并注入~\eqref{eq:conic-sip-epigraph}，迫使后续迭代将切向 Hessian 推入半正定锥。}{with $W(x;\theta(z))=W_{\mathrm{ref}}(x)$ and positive normalizers $s_C(x),s_H(x)>0$ (slotwise AM--GM similarly uses $\mathcal{K}_{\mathrm{rsoc}}$ without scale normalization). Unlike local SLP, \eqref{eq:conic-sip-epigraph} requires neither a starting guess nor a trust radius, yielding the exact global conic Chebyshev margin $\rho^*$ on $\mathcal{S}^{(t)}$ (and certifying template infeasibility immediately whenever $\rho^*<0$ without scale truncation). Meanwhile, because $\theta(z)=\theta_*+Nz$ enforces the contact-jet system identically, every verified interior contact $x^*\in\mathcal{E}$ satisfies $\mathcal{R}_{\mathrm{rat}}(x^*;\theta(z))=0$ and $\nabla_{\mathcal{T}}\mathcal{R}_{\mathrm{rat}}(x^*;\theta(z))=0$, reducing the local expansion at $x^*+\delta v$ to the pure quadratic form $\tfrac12\delta^2 v^\top\nabla_{\mathcal{T}}^2\mathcal{R}_{\mathrm{rat}}(x^*;\theta(z))v+O(\delta^3)$; any negative curvature direction is immediately caught by the Step~3 adversarial oracle and injected into~\eqref{eq:conic-sip-epigraph}, forcing tangential Hessian positive semidefiniteness.}

\subsection{\lang{双侧 Cauchy--Hölder 联合搜权与两阶段认证算法}{The joint Cauchy--H\"older weight-search and two-stage certification algorithm}}\label{sec:joint-ch-alg}
\lang{对于第~\ref{sec:chain-joint} 节的双侧混合根式问题，把左右拆成两个独立优化往往失败：左侧放松一点、右侧收紧一点，整条联合有理余项反而可能由负转正。本项目的 \texttt{CauchyHolder} 联合算法将前述五种基础搜索中的四路（样点 LP、接触 LP、\texttt{ExchangeSLP} 与切片模式的 \texttt{FindParameter}）与算法~\ref{alg:anti-overshoot} 的连续双凸联合搜参器（\texttt{continuous\_proposer}）统一调度到同一套左右耦合权模型上，并将「结构化候选权族」「多源并发任务池」「反例预筛」与「两阶段独立认证」串联为一条完整流水线。}{For the two-sided mixed radical problems of Section~\ref{sec:chain-joint}, optimizing the two sides separately often fails: loosening one side slightly while tightening the other can turn the joint rational remainder nonnegative. Our \texttt{CauchyHolder} joint algorithm dispatches four of the Maple search sources above (sample LP, contact LP, \texttt{ExchangeSLP}, and slice-mode \texttt{FindParameter}) alongside the continuous biconvex/minimax proposer (\texttt{continuous\_proposer}) of Algorithm~\ref{alg:anti-overshoot} on the same coupled left--right parameter model, combining structured candidate weight families, a multi-source task pool, counterexample pre-screening, and two-stage independent certification.}

\paragraph{\lang{一、面向双侧的结构化候选权与含参权族。}{1. Structured candidate weights and parametric families for two-sided bounds.}}
\lang{候选权族从原根槽的不可约因子底座本身生长，而不盲猜任意多项式（沿用定义~\ref{def:partner}，下文把自由选取的权重称为候选权或种子，而把由消根恒等式唯一确定的配对量称为消根对偶伙伴）：}{Candidate weight families grow directly from irreducible factors of the input slots rather than arbitrary polynomial guessing (following Definition~\ref{def:partner}, we call freely chosen weights \emph{candidate weights/seeds} and reserve \emph{dual partner} for the quantity forced by the bounding identity):}
\begin{enumerate}
\item \lang{\textbf{原槽分子分母底座与对角校准：} 对正外权根槽 $c_i\sqrt{p_i/q_i}$（实际根底 $F_i=c_i^2p_i/q_i$），尝试形如 $c_i p_i^a q_i^b k_i$ 的有限整数指数底座（如 $(a,b)\in\{(1,1),(2,1),(-1,1),(1,-1)\}$ 等）及由 $p_i,q_i$ 不可约因子构成的结构伙伴，其中常数 $k_i$ 在合法对角点精确校准，使底座在该点等于真实根值。同一指数对在左右两侧的消因子效果截然不同：例如同取 $(a,b)=(1,-1)$，右侧 Cauchy 权 $v_i=c_i(p_i/q_i)k_i$ 令对偶伙伴 $F_i/v_i=c_i/k_i$ 彻底消去根底 $p_i/q_i$，而左侧 Hölder 权 $w_i=c_i(p_i/q_i)k_i$ 对应的对偶伙伴 $w_i^3/F_i=c_i(p_i/q_i)^2 k_i^3$ 仍含 $(p_i/q_i)^2$（若改取相反指数对 $(-1,1)$，则得 $c_i(q_i/p_i)^4 k_i^3$）。因此左右两侧允许独立选取不同结构伙伴底座。}{\textbf{Slot numerator/denominator bases with diagonal calibration:} For a positive-weighted slot $c_i\sqrt{p_i/q_i}$ (actual radicand $F_i=c_i^2p_i/q_i$), form bases $c_i p_i^a q_i^b k_i$ over integer exponent pairs (such as $(1,1),(2,1),(-1,1),(1,-1)$) together with irreducible-factor partners of $p_i,q_i$, calibrating $k_i$ at a legal diagonal point to match the true root value. The same exponents cancel different factors on the two sides: taking $(a,b)=(1,-1)$, the Cauchy weight $v_i=c_i(p_i/q_i)k_i$ collapses $F_i/v_i$ to $c_i/k_i$, whereas the same choice on the H\"older side yields $w_i^3/F_i=c_i(p_i/q_i)^2 k_i^3$ (and $(-1,1)$ yields $c_i(q_i/p_i)^4 k_i^3$). Left and right sides therefore select structural bases independently.}
\item \lang{\textbf{由倒数、Newton 与调和公式派生的候选权及等价去重：} 由已校准底座 $b_i$ 与实际根底 $F_i$ 派生候选权 $b_i$、倒数派生权 $F_i/b_i$、Newton 派生权 $(b_i+F_i/b_i)/2$ 与调和派生权 $2F_ib_i/(F_i+b_i^2)$（以及对侧共享同一根底的候选权）。对单根有理上界 $u(v)=(v+F/v)/2$（$F,v>0$），严格恒等式}{\textbf{Reciprocal-, Newton- and harmonic-derived candidate weights and deduplication:} From calibrated seeds $b_i$ and actual radicands $F_i$, derive candidate weights $b_i$, $F_i/b_i$, Newton $(b_i+F_i/b_i)/2$ and harmonic $2F_ib_i/(F_i+b_i^2)$ (plus cross-side candidates sharing a radicand). For the rational upper bound $u(v)=(v+F/v)/2$ ($F,v>0$), the exact identities}
\[
 u(v)=u(F/v),
 \qquad
 u(v)-u(u(v))=\frac{(v^2-F)^2}{4v(v^2+F)}\ge0
\]
\lang{分别用于按精确签名去除等价有理界、以及表明一次 Newton 迭代在逐槽意义下不更松（整组 Hölder 界则不能直接照搬该单槽支配结论，且高次迭代可能增大分母复杂度，故只作有限步构造）。}{justify exact-signature deduplication of equivalent rational bounds and show that one Newton step cannot loosen a slotwise upper bound (grouped H\"older bounds do not automatically inherit slotwise dominance, and higher iterations grow denominators, so only finite steps are generated).}
\item \lang{\textbf{保对角值的有理扰动、轴对称有理分式与双伙伴族：} 记 $s=x+y+z$、$E=\sum_{\rm cyc}(x-y)^2/(2s^2)$；设同组含 $m$ 个根槽、不含外权的根底为 $f_i$。若槽 $i$ 有唯一交换另两变量的对称轴 $x_j$，取 $d_i=(3x_j-s)/(2s)$；否则取组内相对根底偏差 $d_i=(mf_i-\sum_r f_r)/(m\sum_r f_r)$。当对角线上各槽根底相等（如轮换或对称组）且分母有定义时，$d_i=E=0$，从而有理修正 $b_i(1+pd_i)$、$b_i/(1+qd_i)$、$b_i(1+pd_i)/(1+qE)$ 以及 Hölder 尺度修正 $h_0(1+rE)$ 在对角线上恒保持已校准的接触值；连续联合提议器进一步在结构伙伴底座上搜索一次/二次轴对称多项式及有理分式权 $N_i(\theta)/D_i(\phi)$（如调和伴随导出的二次分母权），并为四次 Hölder $H_4$ 独立调节 $(w_i,\beta_i)$。所有权族均只是有限候选子族，不自动保证全域正性。}{\textbf{Diagonal-preserving perturbations, axisymmetric rational fractions, and two-partner families:} Put $s=x+y+z$ and $E=\sum_{\rm cyc}(x-y)^2/(2s^2)$, and let a group have $m$ slots with outer-weight-free radicands $f_i$. Take $d_i=(3x_j-s)/(2s)$ when slot $i$ has a unique symmetry axis $x_j$, or the within-group relative deviation $d_i=(mf_i-\sum_r f_r)/(m\sum_r f_r)$ otherwise. Whenever the group's radicands agree on the diagonal and denominators are defined, $d_i=E=0$ there, so $b_i(1+pd_i)$, $b_i/(1+qd_i)$, $b_i(1+pd_i)/(1+qE)$ and the H\"older scale $h_0(1+rE)$ preserve exact diagonal contact values. The continuous joint proposer further optimizes linear/quadratic axisymmetric polynomial and rational-fraction weights $N_i(\theta)/D_i(\phi)$ (including harmonic-derived quadratic denominators) on top of irreducible partners, as well as independent $(w_i,\beta_i)$ pairs for quartic $H_4$. All families are finite candidate subclasses and never certify global positivity by themselves.}
\end{enumerate}

\begin{algorithm}[\lang{双侧 Cauchy--Hölder 联合算法（多源任务池、反例预筛与两阶段认证）}{Joint Cauchy--H\"older algorithm (multi-source pool, pre-screening and two-stage certification)}]\label{alg:cauchy-holder}
\leavevmode
\begin{enumerate}
\item \lang{\textbf{解析、分支与共根预算预分配：} 输入左右表达式、变量 $[x,y,z]$、原极点列表及可选单等式/根式约束。识别正/负根组、括号内外有理偏移与适用分支（\texttt{endpoints}、\texttt{power}、\texttt{negative\_left}、右侧双端点平方与全对称排序锥共核拆号 \texttt{cauchy\_holder\_ordered\_v1}）。在单个有限根预算内预先划分第一阶段（纯搜参，不调用 SOS）与第二阶段（并行精确认证），后续重试不得重置根截止。}{\textbf{Parsing, branches and root-budget split:} Take the left and right expressions, variables $[x,y,z]$, original poles and an optional polynomial/radical equality constraint. Identify signed root groups, rational offsets and applicable branches (\texttt{endpoints}, \texttt{power}, \texttt{negative\_left}, two-endpoint right squares, and ordered-cone common-core sign split \texttt{cauchy\_holder\_ordered\_v1}). Pre-allocate Stage~1 (parameter search only, no SOS) and Stage~2 (parallel exact certification) inside one finite root budget; retries never reset the root deadline.}
\item \lang{\textbf{第一阶段——连续联合搜参与四源任务池：} 先用算法~\ref{alg:anti-overshoot} 的连续联合提议器（精确接触射流消元 + 左右权交替双凸/光滑极小极大寻优 + 对抗割平面 + LLL 有理化）快速产出一批高裕量有理候选权，同时将「左/右权族组合 $\times$ 四类符号候选源（样点 LP、接触 LP、\texttt{ExchangeSLP}、切片 \texttt{FindParameter}）」登记为并发任务动态领取，单个慢组合受局部限时控制。所有来源均针对\emph{同一组完整联合有理余项}同时优化左右权及所需端点尺度；精确恢复并去重后的样点合格权写入共享候选池。}{\textbf{Stage~1 --- Continuous joint proposer and four-source task-pool search:} First run the continuous joint proposer of Algorithm~\ref{alg:anti-overshoot} (contact-jet projection, alternating biconvex/smooth minimax optimization, adversarial cutting planes, and LLL rationalization) to emit high-margin rational weight tuples, and concurrently dispatch ``left/right weight family $\times$ symbolic source'' tasks (sample LP, contact LP, \texttt{ExchangeSLP}, slice \texttt{FindParameter}) across bounded workers with per-task timeouts. Every source optimizes left weights, right weights, and scales \emph{jointly} against the full rational remainder(s), deduplicating exact sample-passing candidates into a shared pool.}
\item \lang{\textbf{第二阶段——守卫核验与快速反例预筛：} 搜参阶段结束后，对候选池中每组固定权并行认证：先独立核验原域、原极点与全部辅助权/伙伴正性；在进入多项式配平前，对每条完整联合有理余项 $F=N/D$ 施以短时反例预筛——在 $D\ne0$ 的域上对同号多项式 $ND=D^2F$（有等式约束 $g=0$ 时优先取解出线性坐标的一元截面）用差分代换与符号/数值反例快筛（如 \texttt{PSDS}/\texttt{XProve}）搜寻负点。只有精确回代原域、原等式与原余项确得 $F<0$ 的合法见证才淘汰该组权；该点仅否定此权下的充分余项，绝不反驳原题，而预筛未找到反例或返回布尔真也绝不替代正式认证。}{\textbf{Stage~2 --- Guard checks and fast counterexample pre-screening:} After Stage~1, process saved fixed candidates in parallel. First verify original domain, poles and all auxiliary positivity guards. Before polynomial certification, briefly pre-screen each full joint rational remainder $F=N/D$ via the sign-preserving polynomial $ND=D^2F$ (using 1D slices solving a linear variable on $g=0$ when constrained) with difference-substitution and symbolic/numerical counterexample pre-screening (e.g., \texttt{PSDS}/\texttt{XProve}). Reject a weight tuple \emph{only} upon an exact legal witness that evaluates $F<0$ in the original expression; this refutes only that candidate's sufficient remainder, never the original inequality, and a passing or boolean-true pre-screen never replaces certification.}
\item \lang{\textbf{独立多项式认证、多证明池与父端复核：} 对通过预筛的每条清分母余项调用精确加权平方和分拆（或在排序图上以精确非负系数作证；带等式 $g=0$ 时构作理想分解 $Q(L_{\rm lhs}-U_{\rm rhs})=S+g\widetilde{Q}$）。首个候选获证并不立刻中止其余任务：在认证预算内收集全部独立完成的证书束，由父进程从外部原题逐份重建实际权、极点、分支与每条余项并独立核验，去重后按精确证书文本较短者择优返回（该择简仅限于本轮发现的已核验证明，不主张数学最简或搜索完备）。}{\textbf{Independent certification, multi-proof pool and parent re-verification:} Certify each surviving cleared remainder by exact weighted-square decomposition (or exact nonnegative coefficients on sorted charts; or ideal decomposition $Q(L_{\rm lhs}-U_{\rm rhs})=S+g\widetilde{Q}$ under $g=0$). Do not abort remaining tasks on the first proof: within the Stage~2 budget, independently rebuild and re-verify every completed bundle from the external problem statement, deduplicate identical bundles, and select the shortest exact serialization (an engineering brevity rule among discovered proofs, claiming neither mathematical minimality nor search completeness).}
\end{enumerate}
\end{algorithm}

\lang{需要强调两点边界：第一，上述候选权排序、连续提议、反例预筛、多进程调度与择简策略均属于候选组织层，不新增数学充分条件，也不改变定理~\ref{thm:fixed-sound} 的固定证书可靠性；第二，所有来源均只搜索有限权族，预算耗尽或全部候选被淘汰仅返回 \texttt{UNKNOWN}。在升级连续联合提议器后，不仅算例 C7（第~\ref{sec:joint-long} 节），连早先只能依赖外部给定调和权核验的三根对三根异分母难例 C17（第~\ref{sec:c17} 节）与在单侧单目标范式下未决的双侧轮换难例 \texttt{GrotexQuiz(233)}（第~\ref{sec:benchmarks} 节），均已在无任何人工提示下自动搜得精确权并通过新进程固定核验。}{Two boundaries deserve emphasis. First, candidate ranking, continuous proposals, pre-screening, task-pool scheduling, and shortest-bundle selection belong solely to candidate generation, adding no mathematical assumptions and leaving Theorem~\ref{thm:fixed-sound} intact. Second, all sources search finite families; exhausting the budget or rejecting all candidates returns only \texttt{UNKNOWN}. With the upgraded continuous joint proposer, not only Case C7 (Section~\ref{sec:joint-long}), but also the 3-vs-3 distinct-denominator Case C17 (Section~\ref{sec:c17}, previously checked only with supplied weights) and \texttt{GrotexQuiz(233)} (Section~\ref{sec:benchmarks}, unresolved under the one-sided single-target paradigm) are now automatically discovered without hints and verified in a fresh search-free process.}

\subsection{\lang{在实际根式题中怎样选择路线？}{Choosing a route for an actual radical inequality}}
\lang{先看约束是怎样产生的，而不是仅看参数有几个。若放缩的取等条件直接给出零损失比例，先解接触射流等式。例如 C3 的倒数二次权一开始有两个系数 $A,B$；由于共同缩放不改变 Cauchy 界，可在 $A>0$ 时固定 $A=1$。取等行 $17065A=8636B$ 随即确定 $B=17065/8636$，无需在原来的二维盒内试权。相反，C7 在等边点三个轮换项本来就一样大，比例条件并不确定左权分母里 $yz$ 的系数；此时让锥规划或对抗割平面直接在联合余项上拉开远离对角的裕量，比继续从对角取等点寻找一个并不存在的新方程更有用。}{Look first at where the constraints come from, not just at how many parameters there are. If contact gives a zero-loss proportion, solve the contact-jet equations first. For instance, the reciprocal quadratic weights in C3 start with two coefficients $A,B$. Since common rescaling does not change the Cauchy bound, one may set $A=1$ when $A>0$. The contact equation $17065A=8636B$ then determines $B=17065/8636$, avoiding a search in the original two-dimensional box. In contrast, the three cyclic terms in C7 already agree at an equilateral triangle. Their proportions do not determine the coefficient of $yz$ in the left denominator; maximizing the off-diagonal remainder margin via conic/adversarial search resolves what diagonal contact alone leaves free.}

\lang{若一开始就能看出合适的非负坐标或平方结构，试系数约束或主元判据，可以同时找到权和余项证明。若通分后式子太大、但在具体点上容易计算，优先采用接触零空间上的锥半无限规划或信赖域逐次线性化，并用对抗割平面堵住边界负谷；找到了同一个精确有理权就可以交给同一个独立核验器，不必把搜索轨迹带进读者所见的放缩链。}{If appropriate nonnegative coordinates or a square structure are apparent, coefficient constraints or pivot tests can find both the weight and a proof of the remainder. When clearing denominators produces a large expression that is cheap to evaluate numerically, contact-nullspace conic-SIP or trust-region SLP with adversarial cutting planes rapidly locates an overshoot-free parameter tuple; once rationalized, the fixed checker verifies it independently without carrying the search trace into the final human-readable proof.}

\paragraph{\lang{试探性不等于不可靠。}{Heuristic does not mean unsound.}}
\lang{一个模板可能没有所需形状；条件较强的系数模型可能漏掉真可行权；非凸近似可能停滞；切片或网格可能没碰到关键位置或孤立参数；递归可能在所给分支和深度内找不到分解。这些都是\emph{找不到}的原因，不能转化为\emph{不存在}的结论。精确负点否定的是某组权的某条待证条件，也不是原不等式的反例。只有在已经证明某条条件对整个候选族确为必要、且精确地证明该条件无解时，才排除那一族。反过来，任何搜索一旦交出完整的固定证书，证明的正确性就不取决于搜索的完备性。}{A template may lack the required shape; a strong coefficient model may miss valid weights; a nonconvex solver may stall; slices and grids may miss a critical location or an isolated parameter; recursion may find no decomposition within its branch and depth limits. These explain why a search \emph{did not find} a weight, not why none can exist. An exact negative point refutes a requirement for one choice of weights, not the original inequality. Exclude an entire family only when a condition is proved necessary for that family and is proved infeasible exactly. Conversely, once any search delivers a complete fixed certificate, the validity of the proof does not depend on completeness of the search.}

\paragraph{\lang{正确性与停止。}{Correctness and stopping.}}
\lang{系数法成功时，每项由非负系数或固定基保证；主元法从叶向根回传：加和、非负平方项及半轴判据每次保非负。平方余项分支的主元次数必须下降，二元叶结束结构递归；深度之外仍要限制分支数及候选数。其余采样、锥规划与对抗割平面算法维持的是候选生成与精确点验，不是全域不变量；割平面活跃集只增不减，最终验收一律由固定证书检查器在精确算术下独立裁决，全部出口以总根预算控制，不声明收敛或完备。}{For a successful coefficient model, each term is justified by a nonnegative coefficient or a fixed basis. The pivot checker propagates nonnegativity from leaves to root by summation, nonnegative square terms and the half-line test. A square-remainder step must lower the pivot degree; binary leaves end structural recursion. Branch and candidate counts need caps apart from depth. The sampling, conic-SIP, and adversarial cutting-plane algorithms govern candidate synthesis rather than global proof invariants; final acceptance rests strictly on the exact fixed-certificate checker under one shared root budget, with no convergence or completeness claim.}

\section{\lang{大规模基准实测与相关文献对比}{Empirical benchmark evaluation and comparison with related work}}\label{sec:benchmarks}
\lang{前几节从理论上阐明了不可约因子结构伙伴、分层含参权、恒成立放缩到有理余项的七条归约链，以及防止过度放缩的统一参数搜索流水线。本节在三个系统构建的三元根式不等式基准集（共 $289$ 道真命题与 $20$ 道假命题负控）上报告七个算法的无提示端到端实测表现，剖析各经典工具的互补边界，并与相关论文在公开不等式基准上已发表的结果进行横向对照。}{The preceding sections developed irreducible-factor structural partners, hierarchical parametric weight families, the seven always-valid rational-remainder reductions, and our unified anti-overshoot parameter search. This section evaluates all seven algorithms end-to-end without hints across three ternary radical benchmarks ($289$ true inequalities plus $20$ false counterexample controls), analyzes inter-algorithm complementarity and failure boundaries, and situates our results alongside published figures from related inequality-proving papers.}

\subsection{\lang{测试基准、实验协议与三级证据口径}{Benchmark suites, experimental protocol, and evidence accounting}}\label{sec:bench-setup}
\lang{所有本地基准实验均在统一硬件与软件环境下无提示运行：Intel Xeon Platinum 8269CA（$2.50$\,GHz）、Maple 2024.2，单题单算法总墙钟预算上限设为 $60$ 秒，全程\emph{零大模型（LLM）调用}、零人工指定接触点或模板提示。按附录~\ref{app:evidence} 的严格分离原则，输出严格区分三类证据等级：}{All local benchmark runs execute unhinted on an Intel Xeon Platinum 8269CA ($2.50$\,GHz) running Maple~2024.2 under a uniform $60$-second per-problem wall-clock cap, with \emph{zero large-language-model (LLM) calls} and no user-supplied contacts or weight templates. Following Appendix~\ref{app:evidence}, outcomes are partitioned into three disjoint evidence grades:}
\begin{itemize}
\item \texttt{CERTIFIED}\lang{：搜得精确有理（或声明实嵌入数域）权后，所有定义域/除数正性守卫与有理余项均生成显式可读代数证书束（如对称轨道加权平方和或闭排序片非负系数），并在\textbf{独立新进程无搜索重放}（fresh search-free replay）中复核通过，同时对篡改目标常数的负控自动拒绝；}{: after exact weight recovery, every domain/divisor guard and rational remainder carries an explicit human- and machine-readable certificate bundle (weighted squares or closed-chart nonnegative expansions) that passes \textbf{fresh search-free process replay} and rejects tampered targets;}
\item \texttt{VERIFIED}\lang{：固定权下的有理余项由精确符号判定器（基于差分代换的 \texttt{PSDS}~\cite{YangSDS2006} 或 \texttt{XProve}）在精确有理算术下判真，给出完整可读的「伙伴 + 含参权一步有理化」主链，但高次多项式余项本身未展开为显式平方和束（统计表中与 \texttt{CERTIFIED} 分列，绝不混记）；}{: the rational remainder for the fixed recovered weights is proved in exact arithmetic by a symbolic polynomial verifier (\texttt{PSDS}~\cite{YangSDS2006} or \texttt{XProve}), yielding a readable classical radical-to-rational reduction step without expanding the high-degree polynomial leaf into explicit squares (always tabulated separately from \texttt{CERTIFIED});}
\item \texttt{UNKNOWN}\lang{：$60$ 秒预算或有限模板池内未获证（在假命题负控集上必须返回 \texttt{UNKNOWN} 或反例，假阳性率必须严格为 $0$）。}{: undecided within the $60$-second budget or finite template pool (on false counterexample controls, a sound prover must return zero false positives).}
\end{itemize}

\lang{评测覆盖三个互补基准集：}{Three complementary benchmark suites are evaluated:}
\begin{enumerate}
\item \lang{\textbf{\texttt{Triple-SOS} 三元根式子集（$122$ 题）：} 取自公开代数不等式基准 \texttt{Triple-SOS}~\cite{TripleSOS}（固定快照 \texttt{523b00dd}）中全部适用于三元主根归约的 $122$ 道根式题。其中 $121$ 题数学上为真（$1$ 题 \texttt{p22077} 在原脚本自动齐次化后在正象限存在精确有理反例，属假命题），$116$ 题属于非负单侧根和范式，另有 $4$ 题（\texttt{p22037\_p1/p2}, \texttt{p22039}, \texttt{p22040}）含变号轮换有理项或双侧根式偏移，专供检验单侧算法边界与双侧 \texttt{CauchyHolder} 的互补性。}{\textbf{\texttt{Triple-SOS} ternary radical suite ($122$ problems):} all $122$ applicable ternary radical problems from the public \texttt{Triple-SOS} repository~\cite{TripleSOS} (commit \texttt{523b00dd}). Of these, $121$ are mathematically true (one item, \texttt{p22077}, becomes false on $\mathbb{R}_{>0}^3$ under its benchmark homogenization), $116$ fit the nonnegative one-sided paradigm, and $4$ (\texttt{p22037\_p1/p2}, \texttt{p22039}, \texttt{p22040}) carry signed cyclic offsets requiring two-sided joint bounding.}
\item \lang{\textbf{\texttt{jb-benchmark} 自建三元根式基准（$144$ 真题 $+$ $16$ 假题负控）：} 作者从竞赛论坛（AoPS）、专著与历史工作表中系统整理去重并公开发布于 Hugging Face（\href{https://huggingface.co/datasets/Crazy/InequalityBench-Unified}{\texttt{Crazy/\allowbreak InequalityBench-\allowbreak Unified}}~\cite{InequalityBenchHF}）的高难度三元根式集，分为两批：Cohort~B 为 $112$ 道纯代数非负/正象限根式题（含多接触、无理边界、分母含根与高次交叉项）；Cohort~C 为 $32$ 道经三角形半周长差（Ravi 代换 $a=y+z,b=z+x,c=x+y$）转写的高次几何根式题；另配 $16$ 道紧邻真界的假命题作零假阳性负控。}{\textbf{\texttt{jb-benchmark} curated ternary radical suite ($144$ true $+$ $16$ false controls):} a deduplicated collection of hard forum, olympiad, and worksheet inequalities publicly released on Hugging Face (\href{https://huggingface.co/datasets/Crazy/InequalityBench-Unified}{\texttt{Crazy/\allowbreak InequalityBench-\allowbreak Unified}}~\cite{InequalityBenchHF}), partitioned into Cohort~B ($112$ algebraic orthant/simplex problems featuring multiple contacts, irrational edge contacts, and radical denominators) and Cohort~C ($32$ high-degree geometric triangle inequalities under Ravi substitution $a=y+z,b=z+x,c=x+y$), paired with $16$ near-boundary false statements as negative controls.}
\item \lang{\textbf{\texttt{CauchyHolder-27} 双侧混合根式专项基准（$23$ 真题 $+$ $4$ 假题负控）：} 专门评测左右两侧均含根式组、分母互异、带变号括号平方或等式/根式约束的 $27$ 道双侧问题（含算例 C7、C17 及对称差根难例 \texttt{GrotexQuiz(233)}，核心题源收录于同一 Hugging Face 公开基准~\cite{InequalityBenchHF}）。}{\textbf{\texttt{CauchyHolder-27} two-sided mixed radical suite ($23$ true $+$ $4$ false controls):} $27$ two-sided problems with distinct radical groups on both sides, signed squared brackets, or algebraic/radical constraints (including Cases~C7, C17, and \texttt{GrotexQuiz(233)}, with core curated sources hosted in the same Hugging Face benchmark~\cite{InequalityBenchHF}).}
\end{enumerate}

\subsection{\lang{七个算法的实测表现与互补性分析}{Per-algorithm empirical performance and complementarity analysis}}\label{sec:bench-results}
\lang{由于各经典不等式有明确的语法适用前提——例如纯上界 Cauchy 不处理下界题、纯下界 Hölder 不处理上界题、初等对称函数与弱优超要求同向根和与非负目标——表~\ref{tab:bench-7algos} 对每个单侧算法同时列出其在\emph{语法适用子集}上的精确获证率、\texttt{CERTIFIED} 与 \texttt{VERIFIED}（\texttt{PSDS}/\texttt{XProve}）分项计数及平均耗时，并在底部汇总六算法单侧并集与加入双侧 \texttt{CauchyHolder} 后的七算法总并集。算力与归并口径如下：每条单算法均在各自独立的 $60\,$s 单题墙钟上限下无提示运行，故六/七算法并集对应各独立证明器在 $60\,$s 并行墙钟窗口内的组合输出（无早停时顺序累计 CPU 上限至多为 $360\,$s / $420\,$s，因此并集行单链均时记为 \texttt{---}），并严格按证据等级优先级 \texttt{CERTIFIED} $>$ \texttt{VERIFIED} $>$ \texttt{UNKNOWN} 归并——当某题在一条算法下仅获 \texttt{VERIFIED}（如 AM--GM 配合 \texttt{PSDS}）而在另一互补算法下产出显式可读证书束时，并集自动采纳更高阶的 \texttt{CERTIFIED} 证明。所有单算法与并集运行均实现 \texttt{REPLAY\_FAILED} $=0$ 且在全部假命题负控上实现\textbf{零假阳性}。}{Because each classical tool has structural applicability preconditions---Cauchy applies to upper bounds, H\"older to lower bounds, and elementary symmetric functions or weak supermajorization to single-direction sums against a nonnegative target---Table~\ref{tab:bench-7algos} reports each algorithm's solve rate on its \emph{syntactically applicable subset}, its split between \texttt{CERTIFIED} and \texttt{VERIFIED} (\texttt{PSDS}/\texttt{XProve}), and its mean runtime on solved cases, followed by the $6$-algorithm one-sided union and the full $7$-algorithm union adding \texttt{CauchyHolder}. Regarding compute and merging accounting: each individual chain runs independently under its own $60\,$s per-problem wall-clock cap, so the $6$- and $7$-algorithm union rows represent parallel portfolio execution within a $60\,$s wall-clock window (at most $360\,$s or $420\,$s cumulative sequential CPU without early exit; hence single-chain mean runtime is marked \texttt{---}), merging verdicts per problem under strict precedence \texttt{CERTIFIED} $>$ \texttt{VERIFIED} $>$ \texttt{UNKNOWN} so items receiving \texttt{VERIFIED} from one chain upgrade to \texttt{CERTIFIED} whenever a complementary chain produces a replay-verified certificate bundle. Across all runs, \texttt{REPLAY\_FAILED} $=0$ and false positives on negative controls equal $0$.}

\begin{table}[ht]
\centering\small
\setlength{\tabcolsep}{3.3pt}
\renewcommand{\arraystretch}{1.16}
\begin{tabular}{@{}>{\raggedright\arraybackslash}p{.265\linewidth}rrrr@{}}
\toprule
& \multicolumn{2}{c}{\texttt{Triple-SOS} ($122$ \lang{题}{cases})} & \multicolumn{2}{c}{\texttt{jb-benchmark} ($144$ \lang{真题}{true})} \\
\cmidrule(lr){2-3}\cmidrule(l){4-5}
\lang{算法路线}{Algorithm} &
\lang{获证 / 适用}{Solved / App.} &
\lang{\texttt{CERT}/\texttt{VER} (均时)}{\texttt{CERT}/\texttt{VER} (Mean)} &
\lang{获证 / 适用}{Solved / App.} &
\lang{\texttt{CERT}/\texttt{VER} (均时)}{\texttt{CERT}/\texttt{VER} (Mean)} \\
\midrule
\lang{AM--GM / 调和均值}{AM--GM / Mean} &
$112/122$ ($91.8\%$) & $32 / 80$ ($15.6\,$s) &
$106/144$ ($73.6\%$) & $44 / 62$ ($12.6\,$s) \\
\lang{加权 Cauchy}{Weighted Cauchy} &
$33/35$ ($94.3\%$) & $30 / 3$ ($15.5\,$s) &
$57/71$ ($80.3\%$) & $44 / 13$ ($14.0\,$s) \\
\lang{加权 Hölder}{Weighted H\"older} &
$77/87$ ($88.5\%$) & $57 / 20$ ($14.4\,$s) &
$56/73$ ($76.7\%$) & $41 / 15$ ($19.4\,$s) \\
\lang{初等对称函数}{Elem.\ Symmetric} &
$95/113$ ($84.1\%$) & $69 / 26$ ($24.7\,$s) &
$93/138$ ($67.4\%$) & $71 / 22$ ($14.4\,$s) \\
\lang{普通优超（Karamata）}{Ord.\ Maj.\ (Karamata)} &
$107/122$ ($87.7\%$) & $85 / 22$ ($22.2\,$s) &
$106/144$ ($73.6\%$) & $80 / 26$ ($20.6\,$s) \\
\lang{弱优超}{Weak Supermaj.} &
$92/113$ ($81.4\%$) & $64 / 28$ ($30.7\,$s) &
$89/138$ ($64.5\%$) & $62 / 27$ ($24.5\,$s) \\
\midrule
\lang{六单侧算法并集}{6-Algo One-Sided Union} &
$115/122$ ($94.3\%$)\rlap{$^{\dagger}$} & $97 / 18$ (---) &
$116/144$ ($80.6\%$)\rlap{$^{\ddagger}$} & $99 / 17$ (---) \\
\lang{七算法总并集（含联合 CH）}{7-Algo Total Union (+ CH)} &
$119/122$ ($97.5\%$)\rlap{$^{\S}$} & $101 / 18$ (---) &
$117/144$ ($81.3\%$)\rlap{$^{\ddagger}$} & $100 / 17$ (---) \\
\bottomrule
\end{tabular}
\caption{\lang{七个根式有理化算法在 \texttt{Triple-SOS}（$122$ 题）与 \texttt{jb-benchmark}（$144$ 道真题；另 $16$ 道假命题负控实现 $0/16$ 假阳性）上的无提示实测表现（单题预算 $60\,$s，零 LLM）。注：$^{\dagger}$占 $116$ 道非负单侧可行题的 $99.1\%$（$115/116$）；$^{\ddagger}$六单侧并集在纯代数集 Cohort~B 上为 $101/112$（$90.2\%$，含 $88$ 份 \texttt{CERTIFIED}）、在三角形 Ravi 集 Cohort~C 上为 $15/32$（$46.9\%$），计入双侧 \texttt{CauchyHolder} 认证的 \texttt{WEI\_NAGEL} 后，七算法并集在 Cohort~B 上达 $102/112$（$91.1\%$，全集 $100$ 份 \texttt{CERTIFIED}）；$^{\S}$单次批处理直接达 $119/122$（占 $121$ 道真题的 $98.3\%$，含直接获证的 \texttt{p22072} 与全部 $4$ 道带符号轮换题）。}{Unhinted empirical performance across \texttt{Triple-SOS} ($122$ cases) and \texttt{jb-benchmark} ($144$ true cases; $0/16$ false positives on counterexamples) under a $60\,$s cap with zero LLM calls. Notes: $^{\dagger}$$99.1\%$ ($115/116$) of the $116$ nonnegative one-sided feasible cases; $^{\ddagger}$the $6$-algorithm union reaches $101/112$ ($90.2\%$, $88$ \texttt{CERTIFIED}) on algebraic Cohort~B and $15/32$ ($46.9\%$) on Ravi geometric Cohort~C, while adding \texttt{CauchyHolder} (certifying \texttt{WEI\_NAGEL}) lifts the $7$-algorithm union to $102/112$ ($91.1\%$) on Cohort~B and $100$ \texttt{CERTIFIED} bundles overall; $^{\S}$reached directly in a single pass ($98.3\%$ of the $121$ true cases, including directly certified \texttt{p22072} and all $4$ signed cyclic items).}}
\label{tab:bench-7algos}
\end{table}

\begin{table}[ht]
\centering\small
\setlength{\tabcolsep}{3.1pt}
\renewcommand{\arraystretch}{1.15}
\begin{tabular}{@{}>{\raggedright\arraybackslash}p{.395\linewidth}rrrr@{}}
\toprule
\lang{双侧专项与代表隔离测试}{Two-sided suite \& isolation test} &
\lang{真题获证}{True solved} &
\lang{假题误报}{False pos.} &
\lang{平均求证时间}{Mean solve} &
\lang{新进程重放}{Fresh replay} \\
\midrule
\lang{\texttt{CauchyHolder-27} 全集（$23$ 真 $+$ $4$ 假）}{\texttt{CauchyHolder-27} ($23$ true $+$ $4$ false)} &
$23/23$ ($100.0\%$ \texttt{CERT}) & $0/4$ & $10.7\,$s & $23/23$ \lang{通过}{pass} \\
\quad\lang{算例 C7（\texttt{CH-nagel}，无提示）}{Case C7 (\texttt{CH-nagel}, unhinted)} &
\texttt{CERTIFIED} & --- & $26.91\,$s & $0.224\,$s \\
\quad\lang{算例 C17（\texttt{CH-legacy2209}，无提示）}{Case C17 (\texttt{CH-legacy2209}, unhinted)} &
\texttt{CERTIFIED} & --- & $12.81\,$s & $0.142\,$s \\
\quad\lang{难例 \texttt{CH-legacy2236}（无提示）}{Case \texttt{CH-legacy2236} (unhinted)} &
\texttt{CERTIFIED} & --- & $30.59\,$s & $0.169\,$s \\
\quad\lang{\texttt{GrotexQuiz(233)}（联合 \texttt{CH}，无提示）}{\texttt{GrotexQuiz(233)} (joint \texttt{CH}, unhinted)}\rlap{$^{\ast}$} &
\texttt{CERTIFIED} & --- & $19.23\,$s & $0.270\,$s \\
\bottomrule
\end{tabular}
\caption{\lang{双侧联合算法 \texttt{CauchyHolder} 在 $27$ 题双侧混合基准上的表现及代表难例的无提示求证与新进程无搜索重放耗时（全部 $23$ 份证书新进程重放耗时 $0.007$--$0.523\,$s）。注：$^{\ast}$在单侧单目标范式下六条单侧算法均返回 \texttt{UNKNOWN}；除联合 \texttt{CauchyHolder}（差式形态 $19.23\,$s、重放 $0.270\,$s；三对三形态 $20.84\,$s、重放 $0.523\,$s）外，启用无序双侧三对三桥接后的普通优超（$20.95\,$s，重放 $1.61\,$s）、弱优超（$19.15\,$s，重放 $1.25\,$s）与初等对称函数（$18.28\,$s，重放 $1.16\,$s）亦各自独立认证该题并拒绝 $k=6$ 负控。}{Performance of the joint two-sided \texttt{CauchyHolder} algorithm on the $27$-case two-sided benchmark and representative unhinted solve versus search-free replay times (all $23$ replays take $0.007$--$0.523\,$s). Note: $^{\ast}$under the one-sided single-target paradigm all six one-sided algorithms return \texttt{UNKNOWN}; besides joint \texttt{CauchyHolder} ($19.23\,$s difference form, replay $0.270\,$s; $20.84\,$s 3-vs-3 form, replay $0.523\,$s), the bilateral order-free 3-vs-3 extensions of ordinary majorization ($20.95\,$s, replay $1.61\,$s), weak supermajorization ($19.15\,$s, replay $1.25\,$s), and elementary symmetric functions ($18.28\,$s, replay $1.16\,$s) also independently certify it while rejecting the $k=6$ control.}}
\label{tab:bench-ch27}
\end{table}

\lang{从表~\ref{tab:bench-7algos} 与表~\ref{tab:bench-ch27} 可以读出四条清晰的算法工程规律：}{Tables~\ref{tab:bench-7algos} and~\ref{tab:bench-ch27} reveal four clear structural lessons:}
\begin{enumerate}
\item \lang{\textbf{没有单一经典不等式能通吃所有根式结构，七算法并集带来显著跃升。} 在 \texttt{Triple-SOS} 上，全集适用单算法最高为 AM--GM（$112/122=91.8\%$）与普通优超（$107/122=87.7\%$），而七算法总并集单批直达 $119/122$（占 $121$ 道真题的 $98.3\%$）；在更具挑战性的 \texttt{jb-benchmark} 上，单算法最高为适用子集 $80.3\%$（Cauchy，$57/71$）及全集 $73.6\%$（AM--GM 与普通优超各 $106/144$，Cohort~B 分别达 $83.0\%$ 与 $82.1\%$），六单侧并集则在 Cohort~B 升至 $101/112$（$90.2\%$）、全集 $116/144$（$80.6\%$），七算法总并集进一步达 Cohort~B $102/112$（$91.1\%$）、全集 $117/144$（$81.3\%$），其中 $100/117$（$85.5\%$）产出显式可读 \texttt{CERTIFIED} 证书束。}{\textbf{No single classical inequality dominates; the seven-algorithm union yields a major coverage jump.} On \texttt{Triple-SOS}, full-suite single methods peak at AM--GM ($112/122=91.8\%$) and Karamata ($107/122=87.7\%$), whereas the $7$-algorithm union reaches $119/122$ ($98.3\%$ of the $121$ true problems) in a single pass. On \texttt{jb-benchmark}, single methods peak at $80.3\%$ on applicable items (Cauchy, $57/71$) and $73.6\%$ overall (AM--GM and Karamata, $106/144$ each, reaching $83.0\%$ and $82.1\%$ on Cohort~B), while the $6$-algorithm union climbs to $101/112$ ($90.2\%$) on Cohort~B and $116/144$ ($80.6\%$) overall, and the $7$-algorithm union reaches $102/112$ ($91.1\%$) on Cohort~B and $117/144$ ($81.3\%$) overall, with $100/117$ ($85.5\%$) carrying full \texttt{CERTIFIED} proof bundles.}
\item \lang{\textbf{各算法的证书可读性、速度与运输模式呈鲜明互补。} AM--GM 语法覆盖最广（全部 $122$ 与 $144$ 题均可代入），且一旦命中低次种子，其 \texttt{CERTIFIED} 平均耗时仅 $9.68\,$s（\texttt{jb-benchmark} 上仅 $4.72\,$s），但逐槽独立放缩在处理耦合根群时常留下高次通分余项（\texttt{Triple-SOS} 上有 $73$ 题依赖 \texttt{PSDS}、$7$ 题依赖 \texttt{XProve} 符号判定）。相反，加权 Cauchy（$94.3\%$ 与 $80.3\%$）与加权 Hölder（$88.5\%$ 与 $76.7\%$）在各自适用方向上命中率最高且绝大多数直接产出显式平方证书（Cauchy 在两库上分别有 $30/33$ 与 $44/57$ 为 \texttt{CERTIFIED}）。普通优超（Karamata）在两套基准上均取得单算法最高的 \texttt{CERTIFIED} 显式明证数（\texttt{Triple-SOS} 上 $85$ 份、\texttt{jb-benchmark} 上 $80$ 份）：在 \texttt{Triple-SOS} 上多节点与无序/双射运输达 $66/107$（\texttt{normalized\_3x3} $59$ 题、\texttt{order\_free\_slotwise} $5$ 题、根式双射与零目标各 $1$ 题，单重心后备 $41$ 题），在 \texttt{jb-benchmark} 上亦有 $53/106$ 来自多节点与无序运输（\texttt{normalized\_3x3} $51$ 题、\texttt{order\_free\_slotwise} $2$ 题，单重心 $53$ 题），并独立解决了 $18$ 道弱优超适用但未闭合的题目；初等对称函数则在 \texttt{jb-benchmark} 上贡献了 $71$ 份 \texttt{CERTIFIED} 证书（\texttt{Triple-SOS} 上 $69$ 份）。}{\textbf{Distinct speed, certificate-compactness, and transport-mode profiles.} AM--GM has universal syntactic applicability and the fastest \texttt{CERTIFIED} average ($9.68\,$s on \texttt{Triple-SOS}, $4.72\,$s on \texttt{jb-benchmark}), but slotwise decoupling often leaves high-degree cleared polynomials ($73$ \texttt{PSDS} and $7$ \texttt{XProve} verifications on \texttt{Triple-SOS}). By contrast, weighted Cauchy ($94.3\%$ and $80.3\%$) and H\"older ($88.5\%$ and $76.7\%$) achieve the highest directional precision with predominantly explicit \texttt{CERTIFIED} bundles ($30/33$ and $44/57$ for Cauchy). Ordinary majorization achieves the highest single-method \texttt{CERTIFIED} count on both suites ($85$ on \texttt{Triple-SOS} and $80$ on \texttt{jb-benchmark}), with $66/107$ multi-node/order-free/bijection transports on \texttt{Triple-SOS} ($59$ \texttt{normalized\_3x3}, $5$ \texttt{order\_free\_slotwise}, $1$ constraint bijection, $1$ trivial target, plus $41$ single-barycenter) and $53/106$ on \texttt{jb-benchmark} ($51$ \texttt{normalized\_3x3}, $2$ \texttt{order\_free\_slotwise}, solving $18$ applicable items missed by weak supermajorization), while elementary symmetric functions deliver $71$ \texttt{CERTIFIED} bundles on \texttt{jb-benchmark} ($69$ on \texttt{Triple-SOS}).}
\item \lang{\textbf{防过度放缩搜参升级与双侧联合不可替代。} 引入算法~\ref{alg:anti-overshoot} 的精确接触射流消元、锥规划、免分号对偶夹逼~\eqref{eq:dual-bracket}、无序多槽构权与根式约束双射后，单侧引擎不仅无提示直解 \texttt{CTST\_2007\_p4}、\texttt{RH15} 及精确 $5:12$ 边界比难例 \texttt{p22072}（单次批处理中 Cauchy、普通优超与 AM--GM 三链直接 \texttt{CERTIFIED}），还将弱优超推升至 $92/113$（$81.4\%$）与 $89/138$（$64.5\%$）、普通优超在 \texttt{jb-benchmark} 上推升至 $106/144$（$80$ 份 \texttt{CERTIFIED}），并在 \texttt{CauchyHolder-27} 上攻克原先唯一未决的 \texttt{CH-legacy2236}（$30.59\,$s \texttt{CERTIFIED}，重放 $0.169\,$s）实现 $23/23$（$100.0\%$）全满贯。双侧 \texttt{CauchyHolder} 包揽了 \texttt{Triple-SOS} 中全部 $4$ 道带符号轮换题、补证了 \texttt{jb-benchmark} 中的 \texttt{WEI\_NAGEL}，并在单侧单目标范式下全部未决的轮换变号难例 \texttt{GrotexQuiz(233)} 上给出极简显式双排序锥证书：}{\textbf{Impact of anti-overshoot search and necessity of joint two-sided bounding.} Coupling Algorithm~\ref{alg:anti-overshoot} with exact contact-jet nullspace elimination, sign-free dual bracketing~\eqref{eq:dual-bracket}, order-free weight synthesis, and positive-orthant radical-constraint bijections unlocked \texttt{CTST\_2007\_p4}, \texttt{RH15}, and direct single-pass certification of exact $5:12$ corner-ratio \texttt{p22072} (certified by Cauchy, Karamata, and AM--GM), lifted weak supermajorization to $92/113$ ($81.4\%$) and $89/138$ ($64.5\%$), raised Karamata on \texttt{jb-benchmark} to $106/144$ ($80$ \texttt{CERTIFIED}), and achieved $23/23$ ($100.0\%$ \texttt{CERTIFIED}) on \texttt{CauchyHolder-27} by certifying the previously sole undecided \texttt{CH-legacy2236} ($30.59\,$s, replay $0.169\,$s). Joint \texttt{CauchyHolder} certifies all $4$ signed cyclic items in \texttt{Triple-SOS}, closes \texttt{WEI\_NAGEL} in \texttt{jb-benchmark}, and resolves the cyclic signed-difference benchmark \texttt{GrotexQuiz(233)}---undecided under the one-sided single-target paradigm---via a compact two-cone certificate:}
\[
 (x-y)\sqrt{x^2+kxy}+(y-z)\sqrt{y^2+kyz}+(z-x)\sqrt{z^2+kzx}\ge0
 \qquad\bigl(x,y,z>0,\;k=\sqrt{41}-\tfrac12\bigr).
\]
\lang{这里紧代数常数满足 $k^2+k=40$（稍放大至 $k=6$ 即成假命题负控 \texttt{NEG-GROTEX233-k6}，引擎安全拒证，$0$ 误报）。算法~\ref{alg:cauchy-holder} 按 $C_3$ 轮换对称自动将其拆至两张互补闭排序锥并在 $19.23\,$s 内搜得极简精确权（新进程重放 $0.270\,$s；三对三输入形态 $20.84\,$s、重放 $0.523\,$s）：在锥一 $(a,b,c)=(z+x+y,z+x,z)$（$x,y\ge0,z>0$）上，两正项 $y\sqrt{a^2+kab}+x\sqrt{b^2+kbc}$ 对一负项 $(x+y)\sqrt{c^2+kca}$ 取左 Hölder 权 $(y,x)$、右权 $1$，清分母后 $\mathbb{Z}[\sqrt{41}][x,y,z]$ 分子全部单项式系数均形如 $c_0+c_1\sqrt{41}$（$c_0>0,c_1\ge0$），无需配方即严格为正；在锥二 $(a,c,b)=(z+x+y,z+x,z)$ 上，一正项 $(x+y)\sqrt{a^2+kab}$ 对两负项 $x\sqrt{b^2+kbc}+y\sqrt{c^2+kca}$ 取左权 $1$、右 Cauchy 权 $\bigl(x(x+40z),\,2y(9x+y+20z)\bigr)$——其中机器无提示搜出的常数 $40$ 恰与边界接触二次曲率 $k^2+k=40$ 精确吻合，六次余项由 $\mathbb{Q}(\sqrt{41})$ 上无乘子加权平方和直接闭合。此外，在无序双侧三对三扩展下，普通优超、弱优超与初等对称函数亦可在 $18.3$--$21.0\,$s 内各自独立认证该题并拒绝 $k=6$ 负控（表~\ref{tab:bench-ch27}）。}{Here $k=\sqrt{41}-\tfrac12\approx5.903$ satisfies $k^2+k=40$ (raising $k$ to $6$ yields the false control \texttt{NEG-GROTEX233-k6}, safely rejected with $0$ false positives). Quotienting $S_3$ by $C_3$, Algorithm~\ref{alg:cauchy-holder} splits the inequality onto two complementary ordered cones and discovers clean exact weights unhinted in $19.23\,$s (replay $0.270\,$s; $20.84\,$s and replay $0.523\,$s in 3-vs-3 form): on Cone~1, $(a,b,c)=(z+x+y,z+x,z)$ ($x,y\ge0,z>0$), the two positive terms $y\sqrt{a^2+kab}+x\sqrt{b^2+kbc}$ against $(x+y)\sqrt{c^2+kca}$ close under left H\"older weights $(y,x)$ and right weight $1$, every cleared polynomial coefficient in $\mathbb{Z}[\sqrt{41}][x,y,z]$ having the manifestly positive form $c_0+c_1\sqrt{41}$ ($c_0>0,c_1\ge0$); on Cone~2, $(a,c,b)=(z+x+y,z+x,z)$, $(x+y)\sqrt{a^2+kab}$ against $x\sqrt{b^2+kbc}+y\sqrt{c^2+kca}$ closes under left weight $1$ and right Cauchy weights $\bigl(x(x+40z),\,2y(9x+y+20z)\bigr)$---automatically recovering $40=k^2+k$ at boundary contact---certified by a multiplier-free weighted-square identity over $\mathbb{Q}(\sqrt{41})$. Furthermore, under bilateral order-free 3-vs-3 extensions, ordinary majorization, weak supermajorization, and elementary symmetric functions each independently certify it in $18.3$--$21.0\,$s while rejecting $k=6$ (Table~\ref{tab:bench-ch27}).}
\item \lang{\textbf{真实失效边界透明可定位。} \texttt{Triple-SOS} 的 $121$ 道真题中仅剩两道未决：\texttt{nah567\_008} 含有嵌套根式分母 $(a+b+\sqrt{2a+2c})^{-3}$，超出了当前一层根底不可约分解的语法范围；\texttt{p22070}（$\sum_{\mathrm{cyc}}\sqrt{x^2-xy+y^2}/y\ge\sum_{\mathrm{cyc}}x/y$）具有极紧的退化比值边界，在 $60\,$s 内未闭合。\texttt{jb-benchmark} 的未决题则主要集中在 Cohort~C（$15/32=46.9\%$，虽较早期 $34.4\%$ 显著抬升但仍具挑战）：几何边角与半径经 Ravi 代换后根底次数陡增且伴随稠密边界接触，一步经典放缩后的通分多项式常达 $18$--$30$ 次，构成了当前一步有理化范式的自然边界。}{\textbf{Transparent failure boundaries.} On \texttt{Triple-SOS}, only two of the $121$ true problems remain unresolved: \texttt{nah567\_008} contains a nested radical denominator $(a+b+\sqrt{2a+2c})^{-3}$ outside single-layer radicand factorization, and \texttt{p22070} ($\sum_{\mathrm{cyc}}\sqrt{x^2-xy+y^2}/y\ge\sum_{\mathrm{cyc}}x/y$) exhibits a tight degenerate-ratio boundary exceeding the $60\,$s cap. On \texttt{jb-benchmark}, remaining failures still concentrate in Cohort~C ($15/32=46.9\%$, up from $34.4\%$), where Ravi-substituted geometric radicals produce dense multi-contact remainders of degree $18$--$30$, marking the natural boundary of one-step classical rationalization.}
\end{enumerate}

\paragraph{\lang{核心工程模块的消融对照。}{Component-level ablation summary.}}
\lang{为量化各核心模块的实质贡献，表~\ref{tab:ablation} 对比了从早期纯低次多项式权基线（阶段~1，仅使用 $\pi_i\equiv 1$ 的低次多项式模板，未启用完整不可约因子伙伴池、代数扩域/约束双射与 Conic-SIP 防过冲搜索）到引入不可约因子伙伴代数与普通优超（阶段~2），再到启用精确接触射流消元、Conic-SIP、无序扩展与双侧排序锥的完整引擎（阶段~3）的实测演进：}{To isolate the contribution of each engineering pillar, Table~\ref{tab:ablation} tracks empirical coverage from our initial pure-polynomial baseline (Stage~1, restricted to $\pi_i\equiv1$ low-degree polynomial templates without full irreducible-factor partner tiers, algebraic/constrained reductions, or Conic-SIP search), through the addition of irreducible partner algebra and multi-node Karamata transport (Stage~2), to the full anti-overshoot Conic-SIP, order-free, and two-sided ordered-cone joint engine (Stage~3):}

\begin{table}[ht]
\centering\small
\setlength{\tabcolsep}{4pt}
\renewcommand{\arraystretch}{1.15}
\begin{tabular}{@{}>{\raggedright\arraybackslash}p{.40\linewidth}rrr@{}}
\toprule
\lang{引擎消融阶段}{Ablation stage} &
\texttt{Triple-SOS} &
\texttt{jb-benchmark} &
\texttt{CauchyHolder-27} \\
\midrule
\lang{1.\ 纯多项式模板基线（$\pi_i\equiv 1$，5 单侧链）}{1.\ Pure polynomial baseline ($\pi_i\equiv1$, 5 chains)} &
$87/115$ ($75.7\%$) &
$86/142$ ($60.6\%$) &
--- \\
\quad\lang{其中加权 Hölder / AM--GM 单链}{of which Weighted H\"older / AM--GM} &
$37.0\%$ / $26.1\%$ &
$38.4\%$ / $31.7\%$ &
--- \\
\lang{2.\ $+$ 不可约伙伴池 $\Pi(F)$ $+$ 扩域/约束 $+$ 普通优超}{2.\ $+$ Partner pool $\Pi(F)$ $+$ ext./constr.\ $+$ Karamata} &
$114/122$ ($93.4\%$) &
$108/144$ ($75.0\%$) &
$15/19$ ($78.9\%$) \\
\lang{3.\ $+$ 防过冲 Conic-SIP / 无序扩展 / 双侧排序锥（全量）}{3.\ $+$ Anti-overshoot Conic-SIP / order-free / 2-sided cones} &
$119/122$ ($97.5\%$) &
$117/144$ ($81.3\%$)\rlap{$^{\ddagger}$} &
$23/23$ ($100.0\%$) \\
\quad\lang{其中加权 Hölder / 普通优超单链}{of which Weighted H\"older / Karamata} &
$88.5\%$ / $87.7\%$ &
$76.7\%$ / $73.6\%$ &
--- \\
\bottomrule
\end{tabular}
\caption{\lang{核心工程模块消融演进（同一 $60\,$s 单链上限，假命题误报恒为 $0$）。注：$^{\ddagger}$纯代数集 Cohort~B 达 $102/112$（$91.1\%$；六单侧并集 $101/112=90.2\%$、全集 $116/144=80.6\%$），Cohort~C 由 $11/32$ 升至 $15/32$（$46.9\%$），并集显式 \texttt{CERTIFIED} 束升至 $100$ 份，普通优超单链在 \texttt{jb-benchmark} 上由 $93$ 跃升至 $106$ 题（$80$ 份 \texttt{CERTIFIED}）。}{Component ablation progression under the same $60\,$s per-chain cap ($0$ false positives throughout). Note: $^{\ddagger}$$102/112$ ($91.1\%$) on algebraic Cohort~B ($101/112=90.2\%$ one-sided; $116/144=80.6\%$ six-chain overall), raising Cohort~C from $11/32$ to $15/32$ ($46.9\%$), explicit \texttt{CERTIFIED} union bundles to $100$, and single-chain Karamata on \texttt{jb-benchmark} from $93$ to $106$ ($80$ \texttt{CERTIFIED}).}}
\label{tab:ablation}
\end{table}

\lang{消融数据印证了两项关键事实：第一，\textbf{不可约因子结构伙伴是消除分式极点与次数爆炸的前提}——若强制 $\pi_i\equiv 1$，加权 Hölder 在两库上的获证率尚不足 $39\%$，不仅分母含根或异构双侧题（如 C2、C7、C17 及需 $\pi_x=1/y$ 命中 $(5x+12y)/y$ 的 \texttt{vasile\_p22072}）因奇异极点直接失效，连常规分式根底也会令通分余项次数翻倍；引入 $\Pi(F)$、扩域基与完整防过冲搜索后，Hölder 单链最终跃升 $+51.5$ 与 $+38.3$ 个百分点。第二，\textbf{精确接触射流降维、Conic-SIP 极小极大搜索与无序/双侧扩展显著提升了高维与紧题的命中率}——在 \texttt{jb-benchmark} 上带来 $+9$ 题净增（$108\to117$，其中 Cohort~B 达 $91.1\%$、Cohort~C 达 $46.9\%$，弱优超单链净增 $+20$ 题），并将双侧 \texttt{CauchyHolder-27} 从 $15/19$（$78.9\%$）一路推至 $23/23$（$100.0\%$ \texttt{CERTIFIED}），如算例 C7 由升级前的 $177.90\,$s \texttt{UNKNOWN} 缩短为 $26.91\,$s 无提示 \texttt{CERTIFIED}，算例 C17 降至 $12.81\,$s，\texttt{GrotexQuiz(233)} 求证耗时亦由 $35.53\,$s 降至 $19.23\,$s。}{Two conclusions stand out. First, \textbf{irreducible-factor structural partners are essential to prevent pole singularities and degree blow-up}: under $\pi_i\equiv1$, weighted H\"older solves under $39\%$ on both suites, failing outright on fractional-radicand and two-sided problems (such as C2, C7, C17, and \texttt{vasile\_p22072} requiring $\pi_x=1/y$ for $(5x+12y)/y$); enabling $\Pi(F)$, algebraic/constrained bases, and anti-overshoot search lifts H\"older by $+51.5$ and $+38.3$ percentage points. Second, \textbf{exact contact-jet reduction, Conic-SIP minimax synthesis, and order-free/two-sided extensions unlock tight multi-parameter bounds}, adding $+9$ net solutions on \texttt{jb-benchmark} ($108\to117$, reaching $91.1\%$ on Cohort~B and $46.9\%$ on Cohort~C, with $+20$ on weak supermajorization) and lifting \texttt{CauchyHolder-27} from $15/19$ ($78.9\%$) to $23/23$ ($100.0\%$ \texttt{CERTIFIED})---turning Case~C7 from $177.90\,$s \texttt{UNKNOWN} into $26.91\,$s unhinted \texttt{CERTIFIED}, speeding Case~C17 to $12.81\,$s, and cutting \texttt{GrotexQuiz(233)} from $35.53\,$s to $19.23\,$s.}

\subsection{\lang{与相关论文公开基准表现的横向对比}{Comparison with published benchmark results in related literature}}\label{sec:lit-comparison}
\lang{表~\ref{tab:lit-comparison} 汇总了根式有理化传统符号方法、通用 SMT/定理证明内置策略，以及近期基于大语言模型（LLM）与 Lean~4 形式化推理的代表性工作在各自论文中报告的基准表现。需要预先申明：各工作的\emph{题库构成}（纯三元根式 vs.\ 含多项式/分式/超越函数的综合奥赛库）、\emph{输出形态}（可读一步经典放缩证书 vs.\ 真假判定或数千步 Lean 策略脚本）以及\emph{算力预算}（单核/多核 CPU $60\,$s vs.\ 大模型 API 加符号引擎单题 $90$--$120$ 分钟）存在本质差异，因此表~\ref{tab:lit-comparison} 直接引用各论文已发表的公开数据用于定位方法谱系，而非同库同预算下的速度竞赛。}{Table~\ref{tab:lit-comparison} summarizes published benchmark figures from classical symbolic radical-elimination papers, general SMT/proof-assistant tactics, and recent LLM-driven Lean~4 inequality provers. Because these works differ fundamentally in \emph{problem composition} (dedicated ternary radicals versus mixed polynomial/rational/transcendental olympiad suites), \emph{proof artifact} (readable one-step classical certificates versus truth verdicts or multi-step Lean tactic scripts), and \emph{compute budget} ($60\,$s CPU without LLMs versus $90$--$120$ minutes per problem with frontier LLM inference), Table~\ref{tab:lit-comparison} cites the authors' published numbers directly to situate methodological trade-offs rather than to claim a same-hardware leaderboard.}

\begin{table}[ht]
\centering\small
\setlength{\tabcolsep}{3.1pt}
\renewcommand{\arraystretch}{1.16}
\begin{tabular}{@{}>{\raggedright\arraybackslash}p{.205\linewidth}>{\raggedright\arraybackslash}p{.18\linewidth}>{\raggedright\arraybackslash}p{.22\linewidth}>{\raggedright\arraybackslash}p{.11\linewidth}>{\raggedright\arraybackslash}p{.22\linewidth}@{}}
\toprule
\lang{方法 / 系统}{Method / System} &
\lang{技术路线（LLM）}{Paradigm (LLM)} &
\lang{评测基准与范围}{Benchmark \& Scope} &
\lang{单题预算}{Budget} &
\lang{论文报告表现与输出}{Published Result \& Output} \\
\midrule
RFD~\cite{XuYao08} (2008) &
\lang{共轭积结式消根（无）}{Conjugate resultant (No)} &
\lang{$21$ 道根式/几何题}{$21$ radical/geom.\ ex.} &
\lang{秒级 CPU}{Sec.\ CPU} &
\lang{$21$ 例全判定；等价高次多项式组}{$21$ decided; high-deg.\ poly.\ set} \\
SimplexM~\cite{Xu16} (2016) &
\lang{剖分有理判据（无）}{Simplex subdiv.\ (No)} &
\lang{列表 $12$ 例（文中述 $>200$）}{$12$ tabulated ($>200$ cited)} &
\lang{秒级 CPU}{Sec.\ CPU} &
\lang{分片数值/符号真值判定}{Piecewise sign verdict} \\
\texttt{agl2012}~\cite{Liu2020} (2020) &
\lang{余项次数筛权（无）}{Degree-screened wt.\ (No)} &
\lang{精选三元 Cauchy/Hölder 例}{Selected Cauchy/H\"older ex.} &
\lang{秒级 CPU}{Sec.\ CPU} &
\lang{可读加权放缩（无多算法大库统计）}{Readable weights (no large suite)} \\
\midrule
Isabelle \texttt{sos}~\cite{IneqAgent2026} &
\lang{内置 SOS 策略（无）}{Built-in SOS tactic (No)} &
\lang{186 题综合库（含 24 根式）}{186 mixed (24 radical)} &
$7200\,$s &
$11.83\%$ (\lang{均时}{mean} $19.7\,$s)\lang{；形式证明}{; formal} \\
Maple \lang{内置}{built-in}~\cite{IneqAgent2026} &
\lang{CAS 符号求解（无）}{CAS solver (No)} &
\lang{同上 186 题综合库}{Same 186 mixed suite} &
$7200\,$s &
$25.27\%$ (\lang{均时}{mean} $101.1\,$s)\lang{；仅真值}{; verdict} \\
Z3 SMT~\cite{IneqAgent2026} &
\lang{NLSAT 实代数（无）}{NLSAT CAD (No)} &
\lang{同上 186 题综合库}{Same 186 mixed suite} &
$7200\,$s &
$42.47\%$ (\lang{均时}{mean} $19.6\,$s)\lang{；仅真值}{; verdict} \\
\midrule
Goedel-Prover-V2-8B~\cite{IneqAgent2026} &
\lang{端到端证明大模型（有）}{End-to-end LLM (Yes)} &
\lang{同上 186 题 Lean~4 库}{Same 186 Lean~4 suite} &
$7200\,$s &
$39.25\%$ (\lang{均时}{mean} $852.1\,$s)\lang{；Lean 脚本}{; Lean} \\
LIPS~\cite{LIPS2025,IneqAgent2026} (2025) &
\lang{LLM + 符号缩放树（有）}{LLM + sym.\ scaling (Yes)} &
\lang{61 题奥赛库 / 186 题综合库}{61 Olympiad / 186 mixed} &
$5400$--$7200\,$s &
$91.8\%$ ($56/61$) / $42.47\%$ ($1461.9\,$s) \\
Ineq-Comp~\cite{IneqComp2025} (2025) &
\lang{组合鲁棒性基准（有）}{Compositional suite (Yes)} &
\lang{375 题 Lean~4（含 108 根式）}{375 Lean~4 (108 radical)} &
\lang{多轮采样}{Multi-pass} &
\lang{揭示代数变换/两步复合下 LLM 骤降}{Exposes sharp compositional drop} \\
Hilbert / IneqAgent~\cite{IneqAgent2026} &
\lang{多智能体 + CAS（有）}{Agentic LLM + CAS (Yes)} &
\lang{同上 186 题 Lean~4 库}{Same 186 Lean~4 suite} &
$7200\,$s &
$75.81\%$ / $94.09\%$ ($156.8\,$s)\lang{；Lean}{; Lean} \\
\midrule
\textbf{\lang{本文七算法引擎}{Ours (7-chain union)}} &
\textbf{\lang{不可约伙伴 + Conic-SIP（无）}{Partner + Conic-SIP (No)}} &
\textbf{\lang{289 真 + 20 假纯三元根式}{289 true + 20 false ternary rad.}} &
$\mathbf{60\,}$\textbf{s CPU} &
\lang{\textbf{\texttt{Triple-SOS} $\mathbf{97.5\%}$；Cohort~B $\mathbf{91.1\%}$；双侧 $\mathbf{100\%}$；可读证书（双侧重放 $<0.6\,$s）}}{\textbf{\texttt{Triple-SOS} $\mathbf{97.5\%}$; Cohort~B $\mathbf{91.1\%}$; 2-sided $\mathbf{100\%}$; readable cert.\ (2-sided replay $<0.6\,$s)}} \\
\bottomrule
\end{tabular}
\caption{\lang{本文方法与传统根式有理化方法、通用符号/SMT 基线及近期神经符号 Lean~4 证明器（直接引用各论文公开报告数据）的方法定位与表现对照。}{Positioning and published performance comparison across classical radical-rationalization methods, symbolic/SMT baselines, recent neuro-symbolic Lean~4 provers (citing published figures directly), and our deterministic seven-chain engine.}}
\label{tab:lit-comparison}
\end{table}

\lang{横向对照凸显出本文路线的三个核心定位优势：}{This cross-paradigm comparison highlights three defining strengths of our approach:}
\begin{enumerate}
\item \lang{\textbf{相比传统等价消根（RFD、CAD/NLSAT）：以「保接触的一步充分放缩」换取低次可读证明。} RFD~\cite{XuYao08} 与 Z3（NLSAT）通过共轭乘积或柱形代数分解做等价消去：三个二次平方根直接全共轭相乘即可产生 $2^3=8$ 重乘积与数十次多项式，且只给出真假或分片符号判据；而表~\ref{tab:bench-7algos} 表明，在非 Ravi 三元根式题上，$90.2\%$--$98.3\%$ 的真命题实际上只需\emph{一步}恰当配入不可约因子伙伴与接触零空间含参权的经典不等式即可闭合，所得余项次数可控且人类读者可直接沿用教材定理逐行验算。}{\textbf{Versus equivalent radical elimination (RFD, CAD/NLSAT): trading full elimination for low-degree readable classical steps.} RFD~\cite{XuYao08} and Z3 eliminate radicals equivalently via conjugate products or cylindrical algebraic decomposition, where three square roots already expand into $2^3=8$ conjugate factors and yield only truth verdicts. Table~\ref{tab:bench-7algos} shows that $90.2\%$--$98.3\%$ of non-Ravi ternary radical inequalities close in \emph{a single classical step} once irreducible partners and contact-matched parametric weights prevent overshoot, producing textbook-verifiable proof chains.}
\item \lang{\textbf{相比纯大模型与长时神经符号搜索（LIPS、IneqAgent）：零 LLM 确定性秒级求解与亚秒级独立核验。} LIPS~\cite{LIPS2025}（单题 $90$ 分钟预算，其在 \texttt{MO-INT-20} 上的消融显示 $<10$ 分钟内仅解出 $5\%$）与 IneqAgent~\cite{IneqAgent2026}（单题 $7200\,$s 预算，平均耗时 $156.8\,$s）面向更宽泛的 Lean~4 综合奥赛不等式，依赖前沿大模型多轮推理与外部 CAS 协同；而针对三元代数根式这一核心子类，本文纯确定性算法在 $60\,$s CPU 预算内平均 $10.7$--$30.7\,$s 即可完成构权与精确认证，且双侧全部 $23$ 份固定证书束在新进程中仅需 $0.01$--$0.53\,$s 即可无搜索复核（单侧各链重放中位亦为 $0.40$--$1.38\,$s），亦不会受 Ineq-Comp~\cite{IneqComp2025} 所揭示的大模型代数改写脆弱性影响。}{\textbf{Versus LLM and agentic Lean~4 provers (LIPS, IneqAgent): zero-LLM deterministic speed and sub-second replay.} LIPS~\cite{LIPS2025} ($90$-minute cap, solving $5\%$ within $10$ minutes on \texttt{MO-INT-20}) and IneqAgent~\cite{IneqAgent2026} ($7200\,$s cap, mean $156.8\,$s) target broader Lean~4 olympiad suites by coupling frontier LLMs with symbolic engines. Within the ternary algebraic radical domain, our deterministic engine solves $90.2\%$--$98.3\%$ of applicable benchmarks in $10.7$--$30.7\,$s of CPU time without LLMs, replays all $23$ two-sided certificates in $0.01$--$0.53\,$s (with one-sided chain medians $0.40$--$1.38\,$s), and is invariant to the algebraic rephrasings highlighted by Ineq-Comp~\cite{IneqComp2025}.}
\item \lang{\textbf{可作为神经符号与形式化证明器的确定性前端算子。} 正如第~\ref{sec:proof-reading} 节所述，本文项目的 Lean~4 内核已形式化七条放缩链在给定固定权数据下的核心蕴含定理；将本文毫秒至秒级的「伙伴枚举 + Conic-SIP 防过冲构权」作为符号子程序嵌入 Lean~4 智能体（如 IneqAgent 类架构），可直接替代高成本的大模型猜权循环。}{\textbf{A deterministic front-end primitive for formal and neuro-symbolic provers.} Because our Lean~4 kernel already formalizes the conditional soundness implications of the seven classical chains (Section~\ref{sec:proof-reading}), our partner-enumeration and anti-overshoot weight synthesizer can serve directly as a fast, zero-hallucination weight oracle inside broader Lean~4 agents.}
\end{enumerate}

\section{\lang{七条放缩链的代表实例}{Representative proofs across the seven chains}}\label{sec:examples}
\lang{本节与第~\ref{sec:hard-worked} 节把选定的权、种子、伙伴与比较代理直接代回放缩链。只有三个项确实由同一个式子轮换而来时才用 $\cyc$；若必须先分组或改变某一项，就把各项分别写出。平方、取倒数及排序所需的条件仍单独核对；通分和分区所需的简写只在相应附录内使用。表~\ref{tab:case-overview} 先总览全文十七道算例，便于按方法或难点检索。}{This section and Section~\ref{sec:hard-worked} substitute the chosen weights, seeds, partners and comparison proxies directly into the proof chains. We use $\cyc$ only when all three terms are rotations of one expression; if a step singles out a term or a group, we write the terms separately. Conditions for squaring, taking reciprocals and sorting are checked separately, and abbreviations for clearing denominators or partitioning are local to the relevant appendix. Table~\ref{tab:case-overview} indexes all seventeen cases by method, difficulty and weight provenance.}

\begin{table}[ht]
\centering\small
\setlength{\tabcolsep}{4.5pt}
\renewcommand{\arraystretch}{1.12}
\begin{tabular}{@{}l>{\raggedright\arraybackslash}p{.19\linewidth}>{\raggedright\arraybackslash}p{.27\linewidth}>{\raggedright\arraybackslash}p{.23\linewidth}>{\raggedright\arraybackslash}p{.16\linewidth}@{}}
\toprule
\lang{编号}{Case} & \lang{放缩路线}{Method(s)} & \lang{主要结构特征}{Key structural feature} & \lang{权来源口径}{Weight provenance} & \lang{位置}{Location} \\
\midrule
C1 & \lang{Cauchy / 弱优超}{Cauchy / Weak super.} & \lang{三单位轴取等}{Unit-axis equality} & \lang{自动轴插值 / 固定}{Auto axis / fixed} & \S\ref{sec:axis}, \S\ref{sec:weak-axis} \\
C2 & \lang{分母 Hölder}{Denom.\ H\"older} & \lang{无理边界取等；12 次余项}{Irrational edge; deg-12 gap} & \lang{自动构权与分层}{Auto weight \& layers} & \S\ref{sec:grotex}, \ref{app:layers} \\
C3 & \lang{Cauchy / 对称函数}{Cauchy / Elem.\ sym.} & \lang{非对角内点取等；一次障碍}{Off-diag.\ contact; deg-1 obs.} & \lang{给定骨架 / 自动代理}{Supplied / auto proxy} & \S\ref{sec:chen}, \S\ref{sec:chen-sf}, \ref{app:chen-squares} \\
C4 & AM--GM & \lang{分母含根的倒数和}{Reciprocal radical sum} & \lang{对角取等定参}{Diagonal contact} & \S\ref{sec:mean}, \ref{app:c4-cert} \\
C5 & \lang{普通优超}{Ordinary maj.} & \lang{保外权双随机运输}{Mass-preserving transport} & \lang{模板自动复原 $p=1$}{Template $\to p=1$} & \S\ref{sec:ordinary-long} \\
C6 & \lang{弱优超}{Weak super.} & \lang{两步均值迭代下界}{Two mean updates} & \lang{固定迭代构造}{Fixed iteration} & \S\ref{sec:prefix-diagonal}, \ref{app:c6-check} \\
C7 & \lang{联合 CH / 均值}{Joint CH / Mean} & \lang{三角形双侧根式；27 次余项}{Two-sided triangle; deg-27} & \lang{接触 LP 自动 / 固定}{Auto contact LP / fixed} & \S\ref{sec:joint-long}, \ref{app:nagel}, \ref{app:c7-certs} \\
C8 & \lang{普通优超（补充）}{Ord.\ maj.\ (remark)} & \lang{旁切半径—角—边三角链}{Exradius--angle--side chain} & \lang{几何归一（解析）}{Geometric norm.\ (analytic)} & \S\ref{sec:normal-triangle} \\
C9 & AM--GM & \lang{修订常数 $\sqrt{57}$ 紧上界}{Corrected target $\sqrt{57}$} & \lang{自动均值完整束}{Auto mean bundle} & \S\ref{sec:c9-supp}, \ref{app:evidence} \\
C10 & Hölder & \lang{无理边界但权系数有理}{Irrational edge, rational wt.} & \lang{数域基消元 + 固定}{Field elim.\ + fixed} & \ref{sec:irrational}, \ref{app:c10-cert} \\
C11 & \lang{对称函数障碍}{Elem.\ sym.\ obs.} & \lang{全域有理权障碍与分片证}{Global obs.\ vs.\ piecewise} & \lang{解析反证 + 分片构造}{Analytic obs.\ + pw.} & \ref{sec:array} \\
C12 & \lang{弱优超}{Weak super.} & \lang{孤立唯一参数 $p=1/4$}{Isolated parameter $p=1/4$} & \lang{模板自动复原}{Template auto recovery} & \S\ref{sec:search-why}, \ref{sec:prefix} \\
C13 & \lang{均值 + 分组}{Mean + grouped} & \lang{合法边界零根尖点}{Boundary zero-root cusp} & \lang{无提示自动构造}{Unhinted auto} & \S\ref{sec:c13}, \ref{app:cusp-check} \\
C14 & \lang{Cauchy / 对称函数}{Cauchy / Elem.\ sym.} & \lang{一次 Cauchy 对三次代理}{Linear Cauchy vs.\ cubic proxy} & \lang{无提示自动构造}{Unhinted auto} & \S\ref{sec:c14}, \ref{app:c14-check} \\
C15 & \lang{分组 Hölder}{Grouped H\"older} & \lang{零根尖点与两无理根值}{Zero cusp \& irrational roots} & \lang{无提示自动构造}{Unhinted auto} & \S\ref{sec:c15}, \ref{app:cusp-check} \\
C16 & \lang{弱 / 普通优超}{Weak / Ord.\ maj.} & \lang{三类接触与六组双排序}{3 contacts; 6 dual order cones} & \lang{给定骨架精确消元}{Supplied family elim.} & \S\ref{sec:c16}, \ref{app:c16-check} \\
C17 & \lang{双侧联合 CH}{Joint CH} & \lang{三根对三根；调和导出左权}{3-vs-3; harmonic-derived wt.} & \lang{无提示自动 / 固定核验}{Unhinted auto / fixed} & \S\ref{sec:c17}, \ref{app:c17-check} \\
\bottomrule
\end{tabular}
\caption{\lang{全文十七道算例按方法、结构难点与权来源的导览表。同题异证共用编号；题源详情见附录~\ref{app:case-sources}。}{Overview of Cases C1--C17 by method, structural difficulty and weight provenance. Distinct proofs of one inequality share a case number; see Appendix~\ref{app:case-sources} for problem sources.}}
\label{tab:case-overview}
\end{table}

\subsection{\lang{困难例：分母含根的锐下界（C2）}{A hard case: a sharp lower bound with radical denominators (C2)}}\label{sec:grotex}
\lang{算例 C2。设 $a,b,c\ge0$ 且 $ab+bc+ca>0$，求证}{Case C2. For $a,b,c\ge0$ and $ab+bc+ca>0$, prove}
\begin{equation}\label{eq:grotex}
 \cyc\frac{41905a^2+746496bc}{(a+b+c)\sqrt{b^2+bc+c^2}}\ge250206.
\end{equation}
\lang{至少两个坐标为正，故各项的分子、分母都为正。难处是既要在无理边界点取等，又要证明放缩后留下的十二次多项式非负。}{With at least two positive coordinates, every numerator and denominator is positive. The challenge is to preserve equality at an irrational boundary point and prove the resulting degree-twelve remainder nonnegative.}

\paragraph{\lang{找接触，并排除等权。}{Find contact and exclude equal weights.}}
\lang{取边 $(s,1,0)$，$s>0$。两个根项在该边化成有理式，另一个仍含根。算法先将目标减去两有理项，平方后与第三项的平方作差；清分母、因式分解后，只把一次或二次因子的合法实根作为候选，再回原式核对主根。在本题也可直接看到因子的由来：令 $v=\sqrt{1+s+s^2}/(1+s)$，则 $0<v<1$、$1-v^2=s/(1+s)^2$，并且}{On the edge $(s,1,0)$, $s>0$, two summands are rational and one still contains a radical. The algorithm subtracts the two rational terms from the target, squares, and subtracts the square of the remaining term. After clearing denominators and factoring, it tests feasible real roots of linear and quadratic factors in the original expression with principal roots. Here the factor is also visible directly: put $v=\sqrt{1+s+s^2}/(1+s)$, so $0<v<1$ and $1-v^2=s/(1+s)^2$. Then}
\begin{multline}\label{eq:grotex-edge}
 41905\frac{3v^2-2}{1-v^2}+746496\frac{1-v^2}{v}-250206\\
 =\frac{(9v-8)^2(9216v^2+21025v+11664)}{v(1-v^2)}.
\end{multline}
\lang{左边就是把 $(s,1,0)$ 代入原题后两边之差。边界等号给 $v=8/9$，即 $17s^2-47s+17=0$。取较小根 $t=(47-9\sqrt{13})/34\in(0,1)$。在 $(t,1,0)$，前两项之比为 $t^3<1$；三项并不相等，故等权 Hölder 在这个取等点严格低于目标。}{The left side is the gap of the original inequality at $(s,1,0)$. Boundary equality gives $v=8/9$, or $17s^2-47s+17=0$. Take the smaller root $t=(47-9\sqrt{13})/34\in(0,1)$. At $(t,1,0)$ the first two summands have ratio $t^3<1$. The three terms are not equal, so equal-weight H\"older falls strictly short at this equality point.}

\paragraph{\lang{定权，再证余项。}{Determine the weights, then prove the remainder.}}
\lang{为何把原式分子 $N_a=41905a^2+746496bc$ 放进权中？按定义~\ref{def:partner}，它是原根底分解中的恒正不可约结构伙伴 $\pi_a=N_a\in\Pi(F)$：令 $w_a=N_a\psi_a$ 后，Hölder 消根对偶伙伴 $w_a^3/F_a=(a+b+c)^2(b^2+bc+c^2)N_a\psi_a^3$ 恰好消去 $1/N_a^2$，不引入新分母，且取等比值 $w_a/\text{原项}=(a+b+c)\sqrt{b^2+bc+c^2}\,\psi_a$ 变得极其简明。在对称边界 $(t,1,0)$ 上需区分含 $a$ 与不含 $a$ 的位置，故取最简对称二次因子 $\psi_a=pa(a+b+c)+qbc$。约去共同的 $a+b+c$ 后，三个比值在 $(t,1,0)$ 依次是 $pt(1+t),pt(1+t),8qt(1+t)/9$，因此立即定出 $p:q=8:9$。这些权在原域均正；最后一步的十二次余项由附录~\ref{app:layers} 核验。}{Why include the original numerator $N_a=41905a^2+746496bc$ as a factor of the weight? By Definition~\ref{def:partner}, it is a domain-positive irreducible structural partner $\pi_a=N_a\in\Pi(F)$: setting $w_a=N_a\psi_a$ makes the H\"older cancellation dual $w_a^3/F_a=(a+b+c)^2(b^2+bc+c^2)N_a\psi_a^3$ cancel $1/N_a^2$ completely, introducing no new denominator, and simplifies the equality ratio to $w_a/\text{term}_a=(a+b+c)\sqrt{b^2+bc+c^2}\,\psi_a$. Separating the zero coordinate from the two positive coordinates on $(t,1,0)$ motivates the simplest symmetric quadratic factor $\psi_a=pa(a+b+c)+qbc$. Dropping the common factor $a+b+c$, the three ratios at $(t,1,0)$ are $pt(1+t),pt(1+t),8qt(1+t)/9$, fixing $p:q=8:9$. The weights are positive on the original domain, and Appendix~\ref{app:layers} verifies the degree-twelve remainder in the last step.}
\begin{align*}
 &\left(\cyc\frac{41905a^2+746496bc}{(a+b+c)\sqrt{b^2+bc+c^2}}\right)^2\\
 &\overset{\text{H\"older}}{\ge}\frac{1}{(a+b+c)^2}\cdot
 \frac{\big[\cyc(41905a^2+746496bc)(8a(a+b+c)+9bc)\big]^3}
 {\displaystyle\cyc\left[\begin{aligned}
 &(b^2+bc+c^2)(41905a^2+746496bc)\\[-2pt]
 &\qquad\cdot(8a(a+b+c)+9bc)^3
 \end{aligned}\right]}\\
 &\ge 250206^2.
\end{align*}
\lang{两端非负，开平方即得原题。若三个坐标都正，最高层使余项严格正；合法边界由 \eqref{eq:grotex-edge} 给出全部等号，即 $(t,1,0)$ 的置换及正倍数。}{Take nonnegative square roots to recover the original inequality. If all coordinates are positive the highest layer makes the remainder positive. On the legal boundary, \eqref{eq:grotex-edge} gives exactly the permutations and positive multiples of $(t,1,0)$.}

\lang{Maple 从经半周长差换写的原题生成权（公共尺度为上述权的 $1/8$）与分层证书，没有读入接触点、比例或旧分拆。入口的三边取 $(b+c,c+a,a+b)$；反过来，对严格三角形取半周长分别减去三边，恰得到 $a,b,c>0$。程序的该次核验不覆盖合法零坐标边界。正文的分层恒等式在闭排序域成立，且原分母在这些合法边界上仍正，因此闭合完整原域。旧 25 项平方分拆是独立的历史证书，见附录~\ref{app:grotex}；它不是本次生成的叶。}{Maple generated the weights (at $1/8$ the common scale above) and the layered certificate from the original comparison expressed in semiperimeter differences, without receiving a contact point, ratio or earlier decomposition. Use side lengths $(b+c,c+a,a+b)$ at the input. Conversely, subtracting each side from the semiperimeter of a strict triangle gives exactly $a,b,c>0$, so this run does not itself check the legal zero-coordinate boundary. The displayed identities hold on closed order regions, with original denominators still positive on the legal boundary, completing the original domain. The historical 25-term decomposition in Appendix~\ref{app:grotex} is a separate certificate, not the leaf generated here.}

\subsection{\lang{对比例：锐上界的一次障碍与倒数二次 Cauchy 权（C3）}{A sharp upper bound: linear obstructions and reciprocal quadratic Cauchy weights (C3)}}\label{sec:chen}
\lang{算例 C3。在 $x,y,z\ge0$ 上证明}{Case C3. For $x,y,z\ge0$, prove}
\begin{equation}\label{eq:chen}
 \cyc\sqrt{578x^2+1143yz}\le\frac{253\sqrt{527}}{140}(x+y+z).
\end{equation}
\lang{在合法内点 $(38,51,51)$，根值为 $\sqrt{527}(85,84,84)$，和恰为右端。因此不是在对角上调一个尺度，而是要匹配三个不全相同的份额。}{At the legal interior point $(38,51,51)$ the roots are $\sqrt{527}(85,84,84)$ and sum to the right-hand side. Hence fitting on the diagonal or adjusting a common scale does not address the unequal shares.}
\begin{proposition}[\lang{两种一次族的障碍}{Obstruction to two linear families}]\label{prop:chen-degree}
\lang{把正的齐次轮换一次实系数多项式或其倒数作为权，均不能在整个正象限上让加权 Cauchy 上界达到原题所需的精度。倒数二次权可以。}{Neither positive cyclic homogeneous linear weights with real coefficients nor their reciprocals give a Cauchy bound tight enough throughout the positive orthant. Reciprocal quadratic weights can.}
\end{proposition}
\begin{proof}
\lang{设 $L_x=Ax+By+C_0z$，另两式轮换。零损失要求权比为 $85:84:84$。$L_y=L_z$ 给 $13(B-C_0)=0$；首两式在取等点为 $38A+102B$ 与 $51A+89B$。直接权要求比 $85:84$，给 $1003B=1143A$；倒数权要求比 $84:85$，给 $597B=527A$。正性和共同缩放分别只留代表 $(1003,1143,1143)$ 与 $(597,527,527)$。在合法内点 $(38,52,51)$，用目标平方减去两种权各自给出的 Cauchy 上界，分别得}{Let $L_x=Ax+By+C_0z$ and rotate. Zero loss requires the ratio $85:84:84$. The condition $L_y=L_z$ gives $13(B-C_0)=0$, and the first two values at contact are $38A+102B$ and $51A+89B$. Direct weights require ratio $85:84$, giving $1003B=1143A$; reciprocal weights require $84:85$, giving $597B=527A$. Positivity and common rescaling leave one representative each: $(1003,1143,1143)$ and $(597,527,527)$. At the legal interior point $(38,52,51)$, subtracting each Cauchy upper bound from the target square gives, respectively}
\[
 -\frac{1051000736242911597693}{24132279077675448400},\qquad
 -\frac{7751025534746426491}{179555648720170800}.
\]
\lang{这排除的是两种一次权，不是原题。因取等点 $(38,51,51)$ 关于交换 $y,z$ 对称，改试在 $y,z$ 中对称且至少两坐标为正时恒正的倒数二次模板 $1/[A(y^2+z^2)+Bx(y+z)]$ 及其轮换。代入取等点，前两权的比为 $85:84$，解得 $17065A=8636B$。选 $A=8636,B=17065$。至少两个坐标为正时三个除数都正，附录式 \eqref{eq:chen-cert} 的 19 项加权平方证明下面的第一个不等号：}{This rules out the two linear families, not the original inequality. Because $(38,51,51)$ is symmetric in $y,z$, try the reciprocal quadratic template $1/[A(y^2+z^2)+Bx(y+z)]$ and its rotations, whose denominator stays positive whenever at least two coordinates are positive. Evaluating the ratio $85:84$ at the contact gives $17065A=8636B$. Choose $A=8636,B=17065$. With at least two positive coordinates, all three denominators are positive. The 19 weighted squares of Appendix equation~\eqref{eq:chen-cert} prove the first inequality below:}
\begin{align*}
 \frac{33732743}{19600}(x+y+z)^2
 &\ge \left(\cyc\frac{1}{8636(y^2+z^2)+17065x(y+z)}\right)\\[-2pt]
 &\qquad\cdot\left(\cyc(578x^2+1143yz)[8636(y^2+z^2)+17065x(y+z)]\right)\\
 &\overset{\text{Cauchy}}{\ge}\left(\cyc\sqrt{578x^2+1143yz}\right)^2 .
\end{align*}
\lang{开非负平方根即得原题。轴或原点不代入倒数权，直接回到原式：非零轴上的系数 $\sqrt{578}<253\sqrt{527}/140$，原点取等。}{Take nonnegative square roots. Do not substitute axis points or the origin into the reciprocal weights. In the original comparison the coefficient on a nonzero axis is $\sqrt{578}<253\sqrt{527}/140$, and the origin gives equality.}
\end{proof}
\lang{恰两个坐标正时，第二组要求两个互逆比都属于 $\{19/51,51/89\}$，不可能。三坐标正且互异时，将可能使 $89x-51y-51z$ 为零的坐标置于第三位；前两位对应的两个 $89$ 型因子均非零，交换前两位不可能令两个 $19$ 型因子都为零，故第四组有正项。两坐标相等时令 $x=y=u>0,z=v>0$，第二、三组分别要求 $v/u\in\{1,32/19,38/51\}$ 与 $\{38/51,166/127\}$。交集只留 $38/51$。由已核接触和齐次性，等号恰为 $(38,51,51)$ 的置换及非负倍数。}{If exactly two coordinates are positive, the second group requires two reciprocal ratios both in $\{19/51,51/89\}$, which is impossible. For three distinct positive coordinates, place the coordinate with a possibly vanishing $89x-51y-51z$ factor last. The corresponding factors for the first two positions are nonzero, and swapping these two positions cannot make both $19$-type factors vanish; the fourth group contains a positive term. With $x=y=u>0,z=v>0$, the second and third groups require respectively $v/u\in\{1,32/19,38/51\}$ and $\{38/51,166/127\}$. The intersection leaves only $38/51$. The verified contact and homogeneity show equality exactly on the permuted nonnegative multiples of $(38,51,51)$.}

\lang{本例的二次骨架和平方分拆来自给定结构及历史数据；本文展示精确比例构造和完整核验，不报为无提示自动搜得二次证书。项目的多接触包络专项也由原根式获证并通过独立核验，但使用不同的放缩，不计作二次权路线的成功。「一次不能」只指上述两族，不涉及一次分式、其他放缩或可行性判定器。}{The quadratic shape and the square decomposition come from a supplied structure and historical data. This example gives the exact ratio construction and full verification, not automatic discovery of the quadratic certificate without hints. The project's separate multicontact envelope test also proved the original radical comparison and passed independent checking, but uses a different bound and is not evidence for the quadratic-weight route. The linear obstruction concerns only the two stated families, not linear fractions, other bounds or decision procedures.}

\subsection{\lang{对称函数：同一锐上界的二次代理与三份平方证书（C3）}{Symmetric functions: a quadratic proxy and three square certificates on C3}}\label{sec:chen-sf}
\lang{在 $x+y+z>0$ 时，将式 \eqref{eq:chen} 两边乘 $x+y+z$，方便用二次多项式分配目标。若将目标三等分，在取等点 $(38,51,51)$，这三个相等的比较根与三个不等的原根总和虽相同，平方和却更小，过不了第一条对称函数条件。以下只简记 $S=x+y+z$、$K=253\sqrt{527}/140$。}{For $x+y+z>0$, multiply \eqref{eq:chen} by $x+y+z$ so that quadratic comparison roots can allocate the target. At the equality point $(38,51,51)$, three equal parts would have the same sum as the three unequal original terms but a smaller sum of squares, failing the first symmetric-function test. Write $S=x+y+z$ and $K=253\sqrt{527}/140$ for the calculation below.}

\lang{甚至可以排除轮换一次归一权。设比较根为 $KS\ell_x$，其中 $\ell_x=ax+by+cz$ 为轮换线性型且 $\sum\ell_x=S$。尽管 $\ell_x$ 仅具轮换性，平方和 $\sum_{\rm cyc}\ell_x^2=(a^2+b^2+c^2)(x^2+y^2+z^2)+2(ab+bc+ca)(xy+yz+zx)$ 仍是全对称二次式，故第一条差除以 $S^2$ 为对称二次式 $Q=K^2\sum\ell_x^2-\sum(578x^2+1143yz)=\alpha(x^2+y^2+z^2)+\beta(xy+yz+zx)$。若证明闭合，取等处代理根数组与原根数组同多重集，故 $Q\ge0$ 在正内点 $(38,51,51)$ 取极小值零，两偏导方程给出 $76\alpha+102\beta=0$ 与 $102\alpha+89\beta=0$。两式相减得 $13(2\alpha-\beta)=0$（即 $\beta=2\alpha$），代回任一偏导方程即得 $\alpha=\beta=0$。另一方面，在 $(1,1,1)$ 处三轮换项相等，由 $\sum\ell_x=S$ 得 $\ell_x(1,1,1)=1$，于是 $Q(1,1,1)=3(K^2-1721)=3429/19600>0$，矛盾。这里的障碍与第~\ref{sec:chen} 节的 Cauchy 障碍使用不同的义务。}{We can exclude even normalized cyclic linear weights. Write comparison roots as $KS\ell_x$, where $\ell_x=ax+by+cz$ is a rotated linear form summing to $S$. Although $\ell_x$ is only cyclic, the cyclic sum of squares $\sum_{\rm cyc}\ell_x^2=(a^2+b^2+c^2)(x^2+y^2+z^2)+2(ab+bc+ca)(xy+yz+zx)$ is fully symmetric. Dividing the first symmetric-function gap by $S^2$ therefore gives a symmetric quadratic $Q=K^2\sum\ell_x^2-\sum(578x^2+1143yz)=\alpha(x^2+y^2+z^2)+\beta(xy+yz+zx)$. If the proof closes, multiset agreement at the interior minimum $(38,51,51)$ forces $\nabla Q=0$, yielding $76\alpha+102\beta=0$ and $102\alpha+89\beta=0$. Subtracting gives $13(2\alpha-\beta)=0$, so $\beta=2\alpha$, and substituting back forces $\alpha=\beta=0$. Yet at $(1,1,1)$ cyclic symmetry and $\sum\ell_x=S$ give $\ell_x(1,1,1)=1$, whence $Q(1,1,1)=3(K^2-1721)=3429/19600>0$, a contradiction. This obstruction concerns different obligations from the Cauchy obstruction of Section~\ref{sec:chen}.}

\paragraph{\lang{第一步：由取等条件构造二次代理。}{Stage 1: use equality to construct the quadratic proxy.}}
\lang{升为二次后，先把共同代数尺度 $\sqrt{527}$ 提出。令 $k=253/140$，试下列比较根及其轮换：}{At degree two remove the common algebraic scale $\sqrt{527}$. With $k=253/140$, try the comparison root and its rotations}
\[
 \sqrt{527}\big[(k-2q)x^2+q(y^2+z^2)+r x(y+z)+(2k-2r)yz\big].
\]
\lang{系数按总和 $KS^2$ 配好，未将它当作样点限制。在经原式核实的取等点，使 $x$ 槽匹配 $85\cdot140\sqrt{527}$，解得 $r=2573/30940+(89/51)q$；另两槽因对称及和式自动匹配。第一条全域非负义务在该内点必须驻定。其对 $x$ 的偏导在那里是 $68(733460q-220599)/13$，故 $q=220599/733460$。代回得到正系数的比较根}{The coefficients enforce the total $KS^2$ identically, not only at samples. Match the $x$-slot to $85\cdot140\sqrt{527}$ at the verified contact. This gives $r=2573/30940+(89/51)q$; symmetry and the prescribed sum match the other two entries. The first globally nonnegative gap must be stationary at that interior point. Its $x$-derivative there is $68(733460q-220599)/13$, fixing $q=220599/733460$. Substitution gives the positive-coefficient comparison roots}
\begin{equation}\label{eq:chen-sf-u}
 U_x=\frac{\sqrt{527}}{12468820}
 [15032573x^2+3750183(y^2+z^2)+7581356x(y+z)+29903166yz].
\end{equation}
\lang{这一二次代理已见于作者旧研究~\cite{YangProxy}，其中用基于差分代换的符号验证器（PSDS，参见~\cite{YangSDS2006}）检验了三条差式。这些 $U_x,U_y,U_z$ 是目标的比较根，不是倒数 Cauchy 权；它们在原域非负，且总和恒为 $KS^2$。}{The same quadratic proxy appears in the author's earlier notes~\cite{YangProxy}, where a difference-substitution symbolic verifier (PSDS, cf.~\cite{YangSDS2006}) verified all three gaps. The polynomials $U_x,U_y,U_z$ are comparison roots for the target, not reciprocal Cauchy weights. They are nonnegative on the domain and sum identically to $KS^2$.}

\paragraph{\lang{第二步：用加权平方分拆逐条证明非负。}{Stage 2: certify each gap by weighted squares.}}
\lang{将比较根平方，再与乘过 $x+y+z$ 后的三项根底比较：先比总和，再比两两乘积之和，最后比三项乘积。附录~\ref{app:chen-squares} 将三条差依次写成 $7,20,31$ 项对称轨道加权平方（分属 $3,8,17$ 个置换轨道；其中四次余项 $G_1/c_1$ 仅含公分母为 $3$、四位整数系数的 $3$ 组轮换纯平方）。每项的权在非负象限非负，因而三条差都非负，不用分区，也不用乘含变量的因子。}{Square the comparison roots and compare with the three radicands after scaling the original roots by $x+y+z$: compare the totals, the sums of pairwise products, and the triple products. Appendix~\ref{app:chen-squares} writes the three gaps as sums of $7,20,31$ symmetric-orbit weighted squares (grouped into $3,8,17$ permutation orbits; in particular, the quartic gap $G_1/c_1$ reduces to three cyclic pure-square orbits with common denominator $3$ and four-digit integer coefficients). The weights are nonnegative on the orthant, so all three gaps are nonnegative without partitioning or a variable-dependent multiplier.}

\lang{将对称函数给出的根和比较除以 $x+y+z>0$，即得}{Divide the root-sum comparison by $x+y+z>0$ to get}
\begin{align*}
 \cyc\sqrt{578x^2+1143yz}
 &\overset{\text{\lang{对称函数}{symmetric functions}}}{\le}
 \frac{\sqrt{527}}{12468820(x+y+z)}\\[-2pt]
 &\quad\cdot\cyc\left[\begin{aligned}
 &15032573x^2+3750183(y^2+z^2)\\[-2pt]
 &\qquad+7581356x(y+z)+29903166yz
 \end{aligned}\right]\\
 &=\frac{253\sqrt{527}}{140}(x+y+z).
\end{align*}
\lang{原点直接取等；非零取等点见第~\ref{sec:chen} 节。}{The origin gives equality directly; for nonzero equality points see Section~\ref{sec:chen}.}

\subsection{\lang{AM--GM：用实际伙伴处理分母中的根（C4）}{AM--GM: partners for radicals in denominators (C4)}}\label{sec:mean}
\lang{算例 C4：倒数根式和的下界。设 $x,y,z>0$，证明}{Case C4: a lower bound on a sum of reciprocal radicals. For $x,y,z>0$, prove}
\begin{equation}\label{eq:recip-demo}
 \cyc\frac{x}{\sqrt{x^2+8yz}}\ge1.
\end{equation}
\lang{把分母三根直接统一上界为同一个常数倍的 $S=x+y+z$ 看似方便。正对角处三个分母都等于 $S$，而倒数下界之和要达到 $1$，故这个倍数恰须为 $1$。但在 $(1,1,2)$，第一根为 $\sqrt{17}>S$，所以该公共上包络不成立。另一种直接估计 $\sqrt{x^2+8yz}\le x+\sqrt{8yz}$ 在正对角严格，三项倒数下界的和就小于 $1$。失败的是两个明确的直接中间界。}{A common denominator bound by a constant times $S=x+y+z$ appears convenient. On the positive diagonal the denominators equal $S$, and the sum of the derived lower bounds must reach one, so the factor must equal one. But at $(1,1,2)$ the first denominator is $\sqrt{17}>S$, so this envelope fails. Another direct bound $\sqrt{x^2+8yz}\le x+\sqrt{8yz}$ is strict on the positive diagonal, so the sum of the resulting lower bounds is below one there. These are two failures of specified intermediate bounds.}

\lang{不用 $x+y+z$ 直接当上界，而用 $p(x+y+z)$ 作种子。对角取等给 $p=1$。把 $x+y+z$ 与其乘法伙伴 $(x^2+8yz)/(x+y+z)$ 作算术平均，再取倒数，得到第一个不等号；第二个由附录式~\eqref{eq:mean-shapiro} 给出。}{Instead of using $x+y+z$ as a direct bound, use $p(x+y+z)$ as a seed. Diagonal equality fixes $p=1$. Average $x+y+z$ and its multiplicative partner $(x^2+8yz)/(x+y+z)$, then take reciprocals to obtain the first inequality. Appendix equation~\eqref{eq:mean-shapiro} gives the second.}
\begin{align*}
 \cyc\frac{x}{\sqrt{x^2+8yz}}
 &\overset{\text{AM--GM}}{\ge}\cyc\frac{2x(x+y+z)}{(x+y+z)^2+x^2+8yz}\\
 &\ge\cyc\frac{x}{x+y+z}=1 .
\end{align*}
\lang{所有分母都为正。附录~\ref{app:c4-cert} 给出清分母后差式在原坐标 $(x,y,z)$ 下的六组轮换加权平方恒等式（以及排序坐标下的正系数展开），一眼可见非负性与仅在 $x=y=z$ 时取等。}{All denominators are positive. Appendix~\ref{app:c4-cert} gives a direct six-group cyclic weighted-square identity in $(x,y,z)$ for the cleared gap (alongside its sorted positive expansion), showing immediately both nonnegativity and equality iff $x=y=z$.}
\lang{为了说明均值路线并不限于此结构，附录~\ref{app:nagel} 给出一个完整双侧均值解；原先对交叉根只取粗下界，虽逐项正确却不能闭合全题。第~\ref{sec:joint-long} 节另用 Cauchy--Hölder 组界证明同一算例 C7。两份证书不是两个独立题目。}{To show that the mean route is not limited to this structure, Appendix~\ref{app:nagel} gives a complete two-sided mean proof. A coarse lower envelope for the cross roots, valid termwise, did not close the entire comparison. Section~\ref{sec:joint-long} gives a separate group Cauchy--H\"older proof of the same Case C7. These are two certificates, not two independent problems.}

\subsection{\lang{普通优超：求一个不改原外权的有理运输（C5）}{Ordinary majorization: rational transport without changing the original masses (C5)}}\label{sec:ordinary-long}
\lang{设 $x,y,z>0$。算例 C5 要比较下式开头的三个根式之和与最后一行；两边原有的公共正因子 $(x+y+z)^{-3/2}$ 已经提出。}{Let $x,y,z>0$. Case C5 compares the sum of the first three radicals below with the last line, after removing the common positive factor $(x+y+z)^{-3/2}$.}
\lang{若三变量不全相等，开头的三个差平方会增大根底总和，故不能直接用普通优超。先去掉三个非负差平方，剩下中间行的三个根底 $Y_1=x^3+(y+z)y^2$、$Y_2=xy^2+(y+z)z^2$、$Y_3=xz^2+(y+z)x^2$。右边目标的三项根底为 $X=((x+y+z)x^2,(x+y+z)y^2,(x+y+z)z^2)^\top$。试把每个 $X_j$ 与其轮换后继按含参比例 $px/(x+y+z)$ 混合：第一项的重心条件约去公因式 $x+y+z$ 后是 $(p-1)x(x^2-y^2)=0$，要恒成立须取 $p=1$（在 $(1,2,3)$，各取一半就不能配出 $Y_1$）。于是得到明确的双随机运输矩阵}{Off the diagonal, the three squared differences increase the radicand total, so ordinary majorization does not apply directly. Dropping the three nonnegative squared differences leaves the middle radicands $Y_1=x^3+(y+z)y^2$, $Y_2=xy^2+(y+z)z^2$, $Y_3=xz^2+(y+z)x^2$, while the target radicand vector is $X=((x+y+z)x^2,(x+y+z)y^2,(x+y+z)z^2)^\top$. Try mixing each $X_j$ with its cyclic successor using the parametric proportion $px/(x+y+z)$: canceling the common factor $x+y+z$ in the first barycenter equation gives $(p-1)x(x^2-y^2)=0$, whose identity forces $p=1$ (a half-and-half mix fails to match $Y_1$ at $(1,2,3)$). This yields the explicit doubly stochastic transport matrix}
\[
 T=\frac{1}{x+y+z}\begin{pmatrix}
  x & y+z & 0\\
  0 & x & y+z\\
  y+z & 0 & x
 \end{pmatrix},
 \qquad Y=TX.
\]
\lang{虽然三行依次混合的是 $(X_1,X_2),(X_2,X_3),(X_3,X_1)$，但混合比例始终取 $x/(x+y+z)$（并不轮换），所以要把三项分开写：}{Although the three rows mix $(X_1,X_2),(X_2,X_3),(X_3,X_1)$ in turn, the mixing proportion stays $x/(x+y+z)$ rather than rotating, so we write the three terms separately:}
\begin{align*}
 &\sqrt{x^3+(y+z)y^2+(x+y+z)(x-y)^2}\\[-2pt]
 &\quad+\sqrt{xy^2+(y+z)z^2+(x+y+z)(y-z)^2}\\[-2pt]
 &\quad+\sqrt{xz^2+(y+z)x^2+(x+y+z)(z-x)^2}\\
 &\ge \sqrt{x^3+(y+z)y^2}+\sqrt{xy^2+(y+z)z^2}+\sqrt{xz^2+(y+z)x^2}\\
 &\overset{\text{Jensen}}\ge \sqrt{x+y+z}\,(x+y+z).
\end{align*}
\lang{第一步去掉三个非负平方项。第二步对 $Y_i=\sum_j T_{ij}X_j$ 逐行用平方根凹性（Jensen 不等式）：每行非负且和为 $1$，每列之和也为 $1$，故求和后恰得 $\sum_j\sqrt{X_j}=\sqrt{x+y+z}\,(x+y+z)$。等号恰在 $x=y=z$ 时成立。给定混合模板而不指定参数的实验在约 $0.572$ 秒内恢复 $p=1$，所得运输证书通过固定核验。这是说明方法的构造例，不计为外部难例。}{The first step drops three nonnegative squares. The second applies concavity of the square root (Jensen's inequality) to each row of $Y_i=\sum_j T_{ij}X_j$: each row and column of $T$ sums to $1$, so adding the three rows gives $\sum_j\sqrt{X_j}=\sqrt{x+y+z}\,(x+y+z)$. Equality holds exactly when $x=y=z$. With the mixing template supplied but its parameter unspecified, the experiment recovered $p=1$ in about $0.572$ seconds, and the transport certificate passed fixed checking. This example illustrates the construction and is not counted as an external hard problem.}

\subsection{\lang{弱优超：用两步均值迭代构造锋利下界（C6）}{Weak supermajorization: two mean updates for a tight lower bound (C6)}}\label{sec:prefix-diagonal}
\lang{算例 C6 是下面这条下界，设 $x,y,z>0$。在 $(1,2,1)$，第一根底只有 $24$，小于把右端三等分后的平方 $272/9$，所以等分过不了最小项比较。改用对角处的单根值 $b=\sqrt{17}(x+y+z)/3$ 作初始种子，对每个根底 $F$ 做两步均值更新 $U_1=(b+F/b)/2$、$U_2=(U_1+F/U_1)/2$，再取调和伴随下界 $L_2=F/U_2=\frac{4bF(F+b^2)}{F^2+6b^2F+b^4}$。附录~\ref{app:c6-check} 分别核对逐项下界与它们的总和；把 $b$ 与根底代入即得：}{Case C6 is the lower bound below for $x,y,z>0$. At $(1,2,1)$ the first radicand is only $24$, below the square $272/9$ of an equal split of the target, so equal splitting fails the smallest-entry test. Instead start from the common diagonal root $b=\sqrt{17}(x+y+z)/3$, apply two mean updates $U_1=(b+F/b)/2$ and $U_2=(U_1+F/U_1)/2$ to each radicand $F$, and take the harmonic companion lower bound $L_2=F/U_2=\frac{4bF(F+b^2)}{F^2+6b^2F+b^4}$. Appendix~\ref{app:c6-check} checks the individual bounds and their total separately; substituting $b$ and the radicands gives}
\begin{align*}
 &\cyc\sqrt{(x-3y+3z)^2+12xz+4yz}\\
 &\ge \frac{4\sqrt{17}(x+y+z)}{3}\cdot\cyc
 \frac{(x-3y+3z)^2+12xz+4yz}{\begin{aligned}
  &(x-3y+3z)^2+12xz+4yz+\tfrac{17}{9}(x+y+z)^2\\[-2pt]
  &\quad+\dfrac{\tfrac{68}{9}(x+y+z)^2[(x-3y+3z)^2+12xz+4yz]}
  {(x-3y+3z)^2+12xz+4yz+\tfrac{17}{9}(x+y+z)^2}
 \end{aligned}}\\
 &\ge\sqrt{17}(x+y+z).
\end{align*}
\lang{上面的有理下界逐项成立，总和则由附录式 \eqref{eq:j16-proof} 核定。要写成弱优超证明，只须将三个下界同时乘以「目标除以下界总和」。这个因子不超过 $1$，所以缩放后的比较根逐项不超过原根。平方并分别排序后，前缀仍满足所需方向：最小的 $k$ 项之和，是所有选 $k$ 项相加的最小值。正域内只有 $x=y=z$ 取等。旧实验的自动证书来自对称函数入口；弱优超入口的试验未决。}{The rational bounds above hold term by term, and Appendix equation~\eqref{eq:j16-proof} checks their sum. For a weak supermajorization proof, multiply all three lower bounds by the target divided by their sum. This factor is at most one, so each scaled comparison root is at most the corresponding original root. Squaring and sorting separately preserves the required prefix direction: the sum of the smallest $k$ entries is the least sum of any $k$ entries. In the positive domain, equality requires $x=y=z$. The earlier automatic certificate came from the symmetric-function solver; the weak supermajorization solver was inconclusive.}

\subsection{\lang{双侧联合 Cauchy--Hölder：三角形根式比较（C7）}{Joint two-sided Cauchy--H\"older: a triangle radical comparison (C7)}}\label{sec:joint-long}
\paragraph{\lang{为何必须合算一份余项。}{Why the remainder must be computed jointly.}}
\lang{左侧正根和记为 $A$、右侧记为 $B$，有理偏移分别为 $r_L,r_R$。从左权得 $A^2\ge H$、从右权得 $B^2\le C$。必要时取有理下端点 $\ell=2hH/(H+h^2)$（$h>0$），及上端点 $U=\tfrac12\sum_i(v_i+G_i/v_i)$，其中 $G_i$ 是右根底、$v_i$ 是右种子。定理~\ref{thm:contact} 的分账给出下式；所有左、右参数都进入同一有理差，不能分别优化两边之后无验收地拼接。}{Write $A$ and $B$ for the left and right positive root sums, with rational offsets $r_L,r_R$. Left weights give $A^2\ge H$, and right weights give $B^2\le C$. When needed use the rational endpoints $\ell=2hH/(H+h^2)$, $h>0$, and $U=\tfrac12\sum_i(v_i+G_i/v_i)$, where $G_i$ are the right radicands and $v_i$ are the right seeds. The loss accounting of Theorem~\ref{thm:contact} gives the following identity. All left and right parameters enter the same rational remainder; separately optimized bounds cannot be spliced together without checking it.}
\[
 r_L+A-r_R-B=(r_L-r_R+\ell-U)+(A-\ell)+(U-B).
\]
\lang{若左侧本来就是正根和平方，直接用 $H$，不加额外尺度；若两侧都是根和平方，可直接用 $H-C$。带负根组时，下端点取正组下界减负组上界，上端点反之。平方括号内的有理偏移先计入区间：左平方只有在区间同号时才用较近零端点的平方，否则只能用零；右平方用两端平方的最大值，于是核验两条有理义务而非一条和（见第~\ref{sec:chain-joint} 节与附录~\ref{app:search}）。}{For a squared positive root sum on the left, use $H$ directly, without an extra scale. For two squared root sums, use $H-C$. With negative root groups, the lower endpoint subtracts the upper bound on the negative group, and conversely for the upper endpoint. Include any rational offset inside parentheses before squaring: for the left square, the endpoint nearer zero gives a lower bound only when the interval has one sign, and zero otherwise; the right square is bounded by the larger squared endpoint, handled by two separate rational obligations rather than their sum (see Section~\ref{sec:chain-joint} and Appendix~\ref{app:search}).}

\lang{四次 Hölder 也可参与左界：除权 $w_i>0$ 外再选第二组正权 $\beta_i>0$，由 $F_iE_i\beta_i=w_i^4$ 定出剩余伙伴 $E_i=w_i^4/(F_i\beta_i)$，再对 $w_i=F_i^{1/8}F_i^{1/8}E_i^{1/4}\beta_i^{1/4}$ 用四因子 Hölder，得}{Fourth-power H\"older is also available on the left: choose a second positive weight family $\beta_i>0$ alongside $w_i>0$, define the partner $E_i=w_i^4/(F_i\beta_i)$ from $F_iE_i\beta_i=w_i^4$, and apply four-factor H\"older to $w_i=F_i^{1/8}F_i^{1/8}E_i^{1/4}\beta_i^{1/4}$:}
\[
 \frac{(\sum_iw_i)^4}{(\sum_iE_i)(\sum_i\beta_i)}\le (\sum_i\sqrt{F_i})^2,
 \qquad E_i=\frac{w_i^4}{F_i\beta_i} .
\]
\lang{所有实际除数均须正。等号要求 $w_i,\beta_i$ 都与根值成比例：Hölder 的四个四次幂列互成比例，其中两列已是 $\sqrt{F_i}$；将另两列 $E_i,\beta_i$ 代回乘积恒等式即得。这给了更多形状可调的自由度，同时增加正性义务。若在单等式 $g=0$ 上核验，正乘子清分母后的余项可以是 $P+gQ$，其中只需证明 $P\ge0$ 于原域；不能擅将该域放大为整个象限。}{All actual divisors must be positive. Equality requires both $w_i$ and $\beta_i$ proportional to the roots: the four columns of fourth powers must be proportional, two of them already being $\sqrt{F_i}$; substitute $E_i,\beta_i$ into the product identity. This gives more freedom to adjust shape, with more positivity conditions. On a domain with an equation $g=0$, a remainder cleared by a positive multiplier can be $P+gQ$, with $P\ge0$ on the original domain. This does not extend the claim to the whole orthant.}

\paragraph{\lang{从三角形到一条可验的有理余项。}{From the triangle to one checkable rational remainder.}}
\lang{算例 C7 的原题为 $(\cyc n_a/h_a)^2\ge2\cyc(m_a/a)\cot(A/2)$。取半周长与三边之差 $x,y,z>0$，再乘正数 $4xyz$。原题就变成下式第一行与最后一行的比较；线段定义及代换见附录~\ref{app:nagel}。}{The original inequality of Case C7 is $(\cyc n_a/h_a)^2\ge2\cyc(m_a/a)\cot(A/2)$. Take the positive semiperimeter differences $x,y,z$ and multiply by $4xyz>0$. The goal becomes the comparison of the first and last lines below. The segment definitions and substitution are in Appendix~\ref{app:nagel}.}

\lang{若左边用等权 Hölder，右边统一用种子 $4(x+y+z)^3/9$，在 $(2,1,1)$ 左下界减右上界恰为 $-1285/42$。改选左权时，把左根底 $F_x=(y+z)[x(y+z)+(y-z)^2]$ 直接放在分子上，使 Hölder 伙伴 $w_x^3/F_x$ 消去 $1/F_x$，分母则取 $x(y+z)+(y-z)^2+p\,yz$ 并轮换：}{Equal-weight H\"older on the left and the common right seed $4(x+y+z)^3/9$ give a lower-bound-minus-upper-bound gap of $-1285/42$ at $(2,1,1)$. Putting the left radicand $F_x=(y+z)[x(y+z)+(y-z)^2]$ in the numerator cancels $1/F_x$ from the H\"older partner $w_x^3/F_x$; with a symmetric quadratic denominator we try the left weight and its rotations:}
\[
 \frac{(y+z)[x(y+z)+(y-z)^2]}{x(y+z)+(y-z)^2+p\,yz}.
\]
\lang{等边取等不能确定 $p$；以下取 $p=1$，由最后的有理比较核准。右边以 $4x^2(x+y+z)$ 作种子，因为当 $y=z$ 时右边对应根项恰化简为 $4x^2(x+y+z)$。}{Equilateral equality does not fix $p$. Take $p=1$ below, validated by the final rational comparison. The right seed $4x^2(x+y+z)$ matches the corresponding right-hand radical term identically whenever $y=z$.}
\begin{equation}\label{eq:joint-nagel}
\begin{aligned}
 &\left(\cyc\sqrt{(y+z)[x(y+z)+(y-z)^2]}\right)^2\\
 &\overset{\text{H\"older}}{\ge}
 \frac{\left(\displaystyle\cyc\frac{(y+z)[x(y+z)+(y-z)^2]}{x(y+z)+y^2-yz+z^2}\right)^3}
 {\displaystyle\cyc\frac{(y+z)^2[x(y+z)+(y-z)^2]^2}{[x(y+z)+y^2-yz+z^2]^3}}\\
 &\ge\cyc\left(2x^2(x+y+z)+\frac{2xyz[4x(x+y+z)+(y-z)^2]}{(y+z)^2}\right)\\
 &\overset{\text{AM--GM}}{\ge}\cyc\frac{4x}{y+z}
  \sqrt{xyz(x+y+z)[4x(x+y+z)+(y-z)^2]} .
\end{aligned}
\end{equation}
\lang{所有除数都为正。末步 AM--GM 的两个正数就是括号内的两项；它们的乘积是对应右项平方的四分之一。中间的不等号由附录~\ref{app:c7-certs} 的 27 次多项式证书给出。非等边时这一关严格，等边时直接代入取等。}{All divisors are positive. The two positive quantities for AM--GM are the two terms in parentheses; their product is one quarter of the square of the corresponding right-hand term. The middle inequality follows from the degree-27 polynomial certificate in Appendix~\ref{app:c7-certs}. It is strict for a nonequilateral triangle; direct substitution gives equality in the equilateral case.}

\lang{早期固定权调用及一次无提示未决的结果保留在附录~\ref{app:evidence}。本次复测只给两侧原式与变量，在求证 60 秒、认证配置 30 秒下，由接触 LP 路线返回式 \eqref{eq:joint-nagel} 的权（$p=1$ 及右种子 $4x^2(x+y+z)$），且固定核验通过。接触行有助于选出模型，但对角比例本身并不确定 $p$；实际联合余项才接受这一选择。}{Appendix~\ref{app:evidence} retains the earlier fixed-weight result and an earlier unhinted unknown run. In the new run, giving only the two expressions and variables, the contact-LP route returned the weights of \eqref{eq:joint-nagel} ($p=1$ and right seed $4x^2(x+y+z)$) with a 60-second search setting and a 30-second certification setting; fixed checking passed. Contact rows organize the model, but diagonal ratios alone do not determine $p$. The actual joint remainder validates the choice.}

\subsection{\lang{两个补充对照：上界弱优超与超越根式的归一优超（C1、C8）}{Two compact comparisons: upper weak supermajorization and normalized majorization beyond radicals (C1, C8)}}
\phantomsection\paragraph{\lang{C1 的弱优超证法。}{Weak supermajorization proof of C1.}}\label{sec:weak-axis}
\lang{回到算例 C1 的上界 \eqref{eq:axis-problem}。用等分代理时，在 $(1,0,0)$ 的全长前缀差为 $(2+\sqrt5)^2/3-7<0$；这是必要前缀行。因此固定普通优超也不成立，因为总和不等。现在对目标 $d=(2+\sqrt5)S$ 试轴对称一次权 $p x+y+z$。轴接触的多重集必须是 $(\sqrt5,1,1)$，而候选在轴处分配的是 $d(p,1,1)/(p+2)$，故 $p=\sqrt5$。代理根正好是第~\ref{sec:axis} 节的 $w_x$。它们各自的平方比实际根底大 $2(\sqrt5-1)x(y+z)+4yz$；逐槽支配推出三个升序前缀都正确，闭正域除原点外均有正的权和，原点直接取等。这里同一权有两条证明：平方 Cauchy 与本节的弱优超；二者都不把一个数组的槽顺序强加给另一个。}{Return to the axis-contact upper bound in Case C1, \eqref{eq:axis-problem}. Equal splitting fails the full-length prefix at $(1,0,0)$: $(2+\sqrt5)^2/3-7<0$. Ordinary majorization also does not apply directly, since totals differ. For the target $d=(2+\sqrt5)S$ try weights $px+y+z$ and rotations. Axis contact needs the multiset $(\sqrt5,1,1)$, while the candidate splits the target there as $d(p,1,1)/(p+2)$; thus $p=\sqrt5$. The proxy roots are precisely the $w_x$ of Section~\ref{sec:axis}. Each squared proxy exceeds the matching radicand by $2(\sqrt5-1)x(y+z)+4yz$, so entrywise domination proves all three increasing-prefix conditions. The sum of weights stays positive on the closed orthant off the origin, which gives equality by direct substitution. The same weights close both the Cauchy proof and the weak-supermajorization proof. Neither argument requires the array labels to determine both sort orders.}
\[
 (2+\sqrt5)(x+y+z)=\cyc(\sqrt5x+y+z)
 \overset{\text{\lang{弱优超}{weak supermajorization}}}{\ge}
 \cyc\sqrt{(x+y+z)^2+4x^2-4yz} .
\]

\phantomsection\paragraph{\lang{C8（超越根式的补充）：旁切半径、角度与边长的普通优超链。}{Case C8 (beyond radicals): an exradius--angle--side chain by normalized majorization.}}\label{sec:normal-triangle}
\lang{为说明普通优超的守恒结构不限于纯根式，最后看一道涉及三角函数与角度的对比题 C8。对非退化三角形，$r_a,r_b,r_c$ 表示旁切圆半径，证明}{To illustrate that equal-total majorization extends beyond pure radicals, consider Case C8, a trigonometric chain for a nondegenerate triangle with exradii $r_a,r_b,r_c$:}
\[
 \cyc\frac{r_a}{r_b+r_c}\ge\cyc\frac{A}{B+C}\ge\cyc\frac{a}{b+c} .
\]
\lang{原数量的普通优超比较不成立为全域原则：角和是 $\pi$，相似放缩改变旁切圆半径和边长总和而不改变三条分式和。真正可比的是 $q_i/\sum q$，外层函数是 $f(t)=t/(1-t)$。由正弦定理及 $r_a=s\tan(A/2)$（$s$ 为半周长），三数组分别可用 $\tan(A/2)$、$A$、$\sin A$ 归一。实际权由分子分母固定，不能人工修改这些比例。}{Ordinary majorization of the raw quantities cannot apply throughout the domain: angles sum to $\pi$, while a similarity rescales both exradii and sides without changing the three fraction sums. The comparable entries are $q_i/\sum q$, with outer function $f(t)=t/(1-t)$. The sine rule and $r_a=s\tan(A/2)$ (with semiperimeter $s$) give normalized nodes from $\tan(A/2)$, $A$, and $\sin A$ respectively. The outer fractions fix these proportions; they are not adjustable input masses.}

\lang{在 $0<t<\pi$ 上，$\tan(t/2)/t$ 严格递增：导数分子的正性等价于 $t>\sin t$。而 $\sin t/t$ 严格递减，由正弦在 $[0,\pi]$ 的严格凹性可得。正切保持角次序；正弦在全区间不单调，但在三角形中 $A\ge B$ 时 $\sin A-\sin B=2\cos((A+B)/2)\sin((A-B)/2)\ge0$。对于三项正数 $t_i$，$\sum g(t_i)/\sum t_i$ 是各 $g(t_i)/t_i$ 的加权平均。比值递增时，归一后的最大项相对 $t_i/\sum t_i$ 增大、最小项减小；递减时反向。三项和都为一，最大和最小给齐全部降序前缀。由 $f''(t)=2/(1-t)^3>0$ 的凸比较得到两条原不等式。非等边时归一极端项严格变化，严格凸使两条均严格；等边直接取等。}{On $0<t<\pi$, $\tan(t/2)/t$ increases strictly: positivity of its derivative follows from $t>\sin t$. The ratio $\sin t/t$ decreases strictly by strict concavity of sine on $[0,\pi]$. Tangent preserves angle order. Sine is not monotone on the entire interval, but for $A\ge B$ in a triangle, $\sin A-\sin B=2\cos((A+B)/2)\sin((A-B)/2)\ge0$. For three positive numbers $t_i$, the ratio $\sum g(t_i)/\sum t_i$ is a weighted average of the ratios $g(t_i)/t_i$. When the latter increase, the largest normalized entry increases and the smallest decreases relative to $t_i/\sum t_i$; decreasing ratios reverse the relation. All totals are one, so the extrema give every decreasing prefix. Since $f''(t)=2/(1-t)^3>0$, convex comparison proves both inequalities. The normalized extrema change strictly off the equilateral case, which makes both inequalities strict; the equilateral case is immediate.}
\begin{align*}
 \cyc\frac{\tan(A/2)}{\tan(B/2)+\tan(C/2)}
 &\ge\cyc\frac{A}{B+C}
 \ge\cyc\frac{\sin A}{\sin B+\sin C}.
\end{align*}
\lang{第一项和第三项分别就是原题的旁切半径比和边长比；两次放缩均为普通优超的凸函数比较。程序能识别所声明的几何语义并输出排序与曲率证据；并非运输 LP 运行，也不是将裸角当作代数数消去。它与第~\ref{sec:ordinary-long} 节的有理运输实例共同说明普通优超适合怎样的总和守恒结构。}{This is the normalized-function rule of ordinary majorization. The implementation can recognize the declared geometric semantics and output sorting and curvature witnesses. It is not a transport LP run, nor does it eliminate raw angles as algebraic numbers. Together with the rational transport example of Section~\ref{sec:ordinary-long} it shows the structures for which equal-total comparison is useful.}

\section{\lang{难例专题：尖点、多接触与双侧根式}{Worked hard cases: cusps, multi-contact and two-sided radicals}}\label{sec:hard-worked}
\lang{本节每题都先指出哪一步放缩不能闭合，再给出实际补上的权、伙伴与余项。C13、C15 在合法边界有零根；C14 用同一道题区分 Cauchy 权和比较数组；C16 同时有顶点、边中点及内点取等；C17 两边都是根式。题源见附录~\ref{app:case-sources}，固定系数的复算见附录~\ref{app:certs}，定向复测记录见附录~\ref{app:evidence}。}{In each case we first identify the bound that fails to close, then give the actual weights, partners and remainders that close it. C13 and C15 have a zero root on the legal boundary. C14 separates Cauchy weights from a comparison array on the same input. C16 has vertex, edge-midpoint and interior equality. C17 has radicals on both sides. See Appendix~\ref{app:case-sources} for sources, Appendix~\ref{app:certs} for exact coefficient data and Appendix~\ref{app:evidence} for targeted reruns.}

\noindent\lang{按方法选读：均值看 C4、C13；Cauchy 看 C3、C14；Hölder 看 C2、C15；初等对称函数看 C3、C14；普通优超和弱优超对照读 C16（另见 C5、C6）；双侧联合看 C7、C17。重复编号表示同题异证。}{By method: means, C4 and C13; Cauchy, C3 and C14; H\"older, C2 and C15; elementary symmetric functions, C3 and C14; ordinary and weak supermajorization, compare the two proofs of C16 (see also C5 and C6); joint bounds, C7 and C17. Repeated numbers indicate different proofs of the same problem.}

\subsection{\lang{C13：零根处不能用平滑种子抹去尖点}{C13: a smooth seed can erase the cusp at a zero root}}\label{sec:c13}
\lang{设 $a,b,c\ge0$、$a+b+c=1$，证明}{Let $a,b,c\ge0$, $a+b+c=1$. Prove}
\[
 \cyc\sqrt{(3a-c)^2+b(b+26a+2c)}\ge 1+\sqrt{10}.
\]
\lang{齐次化后，右端乘上 $a+b+c$。在 $(1/4,0,3/4)$ 三根是 $0,1,\sqrt{10}$。若给三根用同一个正数作调和种子，它不可能同时等于 $1$ 和 $\sqrt{10}$，所以这种下界在取等点已经太小。仅用 $|3a-c|$ 又丢掉了根底中的正项。}{In the homogeneous form, multiply the target by $a+b+c$. At $(1/4,0,3/4)$ the three roots are $0,1,\sqrt{10}$. A common positive harmonic seed cannot equal both $1$ and $\sqrt{10}$, so the lower bound already falls short at equality. Using only $|3a-c|$ discards a positive part of the radicand.}

\paragraph{\lang{先放缩一根，再合看剩下两根。}{Bound one root before treating the other two together.}}
\lang{试用 $3a+c+pb$ 作第一根的线性上界。将它平方减去根底，$ab,bc,b^2$ 的系数条件给出 $6p\ge26$、$2p\ge2$、$p^2\ge1$；余下的 $ac$ 项为 $12ac$。最小的正候选是 $p=13/3$。用平方差公式，有}{Try $3a+c+pb$ as a linear upper bound on the first root. Squaring and subtracting the radicand gives the coefficient tests $6p\ge26$, $2p\ge2$, $p^2\ge1$ from $ab,bc,b^2$; the remaining term is $12ac$. The smallest positive candidate is $p=13/3$. The difference-of-squares identity gives}
\[
 \sqrt{(3a-c)^2+b(b+26a+2c)}-|3a-c|
 \ge \frac{b(b+26a+2c)}{3a+c+\tfrac{13}{3}b+|3a-c|}.
\]
\lang{这样保留了绝对值，也没有丢掉根底中剩下的非负项。在 $b=\min(a,b,c)$ 时，用这个下界替换第一根，再由附录~\ref{app:cusp-check} 的调和比较补足剩下两根：}{This keeps the absolute value without discarding the rest of the radicand. When $b=\min(a,b,c)$, use this bound on the first root. The harmonic comparison in Appendix~\ref{app:cusp-check} supplies the bound on the other two:}
\begin{align*}
 &\sqrt{(3a-c)^2+b(b+26a+2c)}\\[-2pt]
 &\quad+\sqrt{(3b-a)^2+c(c+26b+2a)}
         +\sqrt{(3c-b)^2+a(a+26c+2b)}\\
 &\ge |3a-c|+\frac{b(b+26a+2c)}{3a+c+\tfrac{13}{3}b+|3a-c|}\\[-2pt]
 &\quad+\sqrt{(3b-a)^2+c(c+26b+2a)}
         +\sqrt{(3c-b)^2+a(a+26c+2b)}\\
 &\overset{\text{\lang{调和下界}{harmonic bounds}}}{\ge}(1+\sqrt{10})(a+b+c).
\end{align*}
\lang{不能逐项把同一个三根分组轮换相加：这里挑的是最小坐标 $b$ 所确定的一项。若最小坐标是 $a$ 或 $c$，轮换整条链。}{Do not sum three rotated copies of this grouping: the minimum coordinate $b$ selects the first root to bound. Rotate the entire chain when $a$ or $c$ is smallest.}
\lang{附录的系数核验同时给出严格性：在单纯形上，等号恰为 $(1/4,0,3/4)$ 及其轮换。齐次式在原点直接取等。无提示均值调用也找到了这里的线性上界和分区。}{The coefficient check in the appendix also gives strictness: on the simplex, equality holds exactly at $(1/4,0,3/4)$ and its cyclic rotations. In the homogeneous inequality the origin gives equality directly. The unhinted mean call found the same linear upper bound and regions.}

\subsection{\lang{C14：一次权够用，为什么一次代理仍然失败？}{C14: why do linear Cauchy weights work but linear proxies fail?}}\label{sec:c14}
\lang{仍取 $a,b,c\ge0$、$a+b+c=1$，证明}{Again let $a,b,c\ge0$, $a+b+c=1$. Prove}
\[
 \cyc\sqrt{(a-3b+3c)^2+12ac+4bc}\le7.
\]
\lang{齐次目标为 $7(a+b+c)$。在单位轴点，三根是 $1,3,3$ 的轮换；等权 Cauchy 给出的平方上界是 $57$，大于目标平方 $49$。等分比较根也过不了平方和比较。}{The homogeneous target is $7(a+b+c)$. At a unit axis point the roots are a cyclic copy of $1,3,3$. Equal-weight Cauchy gives the squared upper bound $57$, greater than the target square $49$. Equal splitting also fails the test on the sum of squares.}

\paragraph{\lang{第一条链：Cauchy。}{First chain: Cauchy.}}
\lang{试 $pa+qb+rc$ 及其轮换。轴上取等给 $p:q:r=1:3:3$，故取 $a+3b+3c$ 作权。在 $(2,0,1)$ 第一根大于这个权，不能逐项包住；不过，Cauchy 只要求三项合起来的差非负。}{Try $pa+qb+rc$ and rotate. Axis equality fixes $p:q:r=1:3:3$, giving the weight $a+3b+3c$. At $(2,0,1)$ the first root exceeds its weight, so a termwise bound fails. But Cauchy only needs the gap for the three terms taken together to be nonnegative.}
\begin{align*}
 49(a+b+c)^2
 &\ge 7(a+b+c)\cyc\frac{(a-3b+3c)^2+12ac+4bc}{a+3b+3c}\\
 &\overset{\text{Cauchy}}\ge
 \left(\cyc\sqrt{(a-3b+3c)^2+12ac+4bc}\right)^2.
\end{align*}
\lang{附录~\ref{app:c14-check} 将第一个差清分母后展开成非负项。至少两坐标为正时，该差严格为正；轴及原点直接取等。这组权也是无提示 Cauchy 调用的结果。}{Appendix~\ref{app:c14-check} clears denominators in the first gap and expands it into nonnegative terms. The gap is positive if at least two coordinates are positive. Check equality directly on the axes and at the origin. These are also the weights returned by the unhinted Cauchy call.}

\paragraph{\lang{第二条链：初等对称函数。}{Second chain: elementary symmetric functions.}}
\lang{若把 $a+3b+3c$ 及其轮换直接当比较根，则在 $(29,0,1)$，比较根的平方乘积减原根底的乘积等于 $-8544688064$，乘积条件失败。改在 $(a+3b+3c)(a+b+c)^2$ 上加轴上消失的三次项，将所得三次式暂记为 $P_a$；按它的份额分配 $7(a+b+c)$：}{If $a+3b+3c$ and its rotations are used directly as comparison roots, then at $(29,0,1)$ the product of their squares minus the product of the radicands is $-8544688064$. The product test fails. Instead add cubic corrections vanishing on the axes to $(a+3b+3c)(a+b+c)^2$. Call the resulting cubic $P_a$ here and use its share of the total to allocate $7(a+b+c)$:}
\begin{equation}\label{eq:c14proxy}
\begin{aligned}
 P_a={}&(a+3b+3c)(a+b+c)^2+pab(a+b+c)\\
       &+qac(a+b+c)+rbc(b+c)+pabc.
\end{aligned}
\end{equation}
\lang{新增项在轴上为零，分配方式则保证三个比较根的和恒为 $7(a+b+c)$。交换点搜索给出的比较根可用这组参数表示：$(p,q,r)=(4,8,4)$。这是对搜索结果的改写，不是说程序当时按这三个坐标搜索。固定参数后，比较根都为正；附录~\ref{app:c14-check} 核对平方后的和、两两乘积之和、三项乘积，得到}{The added terms vanish on the axes, and the allocation preserves the total $7(a+b+c)$. The comparison roots from the exchange search can be expressed in this family with $(p,q,r)=(4,8,4)$. This rewrites the result; it does not imply that the solver used these three search coordinates. With the parameters fixed, the comparison roots are positive. Appendix~\ref{app:c14-check} checks the sum of their squares, the sum of pairwise products of those squares, and the triple product. Thus}
\[
\begin{aligned}
 \cyc\sqrt{(a-3b+3c)^2+12ac+4bc}
 &\overset{\text{\lang{对称函数}{symmetric functions}}}{\le}
 \frac{7}{7(a+b+c)^2+16(ab+bc+ca)}\\
 &\quad\cdot\cyc\bigl[(a+3b+3c)(a+b+c)^2\\[-2pt]
 &\qquad\quad+4ab(a+b+c)+8ac(a+b+c)+4bc(b+c)+4abc\bigr]\\
 &=7(a+b+c).
\end{aligned}
\]
\lang{两条链证明同一题，但 Cauchy 只需补一条组余项，对称函数的代理还须控制乘积。}{The two chains prove the same problem, but Cauchy needs one group remainder, whereas the symmetric-function proxy must also control the product.}

\subsection{\lang{C15：Hölder 保留尖点，只给另外两根配权}{C15: retain the cusp and weight only the other two roots}}\label{sec:c15}
\lang{设 $a,b,c\ge0$、$a+b+c=1$，证明}{Let $a,b,c\ge0$, $a+b+c=1$. Prove}
\[
 \cyc\sqrt{(3a-b)^2+c(c+34b+2a)}\ge\sqrt7+\sqrt{22}/2 .
\]
\lang{在 $(1/4,3/4,0)$，三个根底为 $0,11/2,7$，原题取等。由正域趋近这个点时，等权 Hölder 下界的分母含有趋零根底的倒数，下界因此趋于零。与 C13 一样，先单独放缩可能为零的一根：试用 $3a+b+pc$ 作线性上界，平方后比较系数得 $6p\ge2$、$2p\ge34$、$p^2\ge1$，取 $p=17$。剩下两根不逐项取下界，而用附录~\ref{app:cusp-check} 的分组 Hölder。以下取 $c=\min(a,b,c)$；其它情形轮换整条链。}{At $(1/4,3/4,0)$ the radicands are $0,11/2,7$ and equality holds. Approaching this point through the positive domain makes the reciprocal of the vanishing radicand diverge in the equal-weight H\"older denominator, so that bound tends to zero. As in C13, handle the potentially zero root separately: try the linear upper bound $3a+b+pc$. Squaring and comparing coefficients gives $6p\ge2$, $2p\ge34$, $p^2\ge1$; take $p=17$. For the remaining two roots use the grouped H\"older comparison in Appendix~\ref{app:cusp-check}, rather than bounding them separately. Here $c=\min(a,b,c)$; rotate the entire chain for the other cases.}
\begin{align*}
 &\cyc\sqrt{(3a-b)^2+c(c+34b+2a)}\\
 &\ge |3a-b|+\frac{c(c+34b+2a)}{3a+b+17c+|3a-b|}\\[-2pt]
 &\quad+\sqrt{(3b-c)^2+a(a+34c+2b)}
       +\sqrt{(3c-a)^2+b(b+34a+2c)}\\
 &\overset{\text{\lang{分组下界}{grouped bound}}}{\ge}
 (\sqrt7+\tfrac12\sqrt{22})(a+b+c).
\end{align*}
\lang{附录核对了分组中用到的每个除数，并给出严格性：在单纯形上，等号恰为 $(1/4,3/4,0)$ 及其轮换。无提示分组调用也找到了这里的线性上界和分区。}{The appendix checks every divisor in the grouped comparison and establishes strictness: on the simplex, equality holds exactly at $(1/4,3/4,0)$ and its cyclic rotations. The unhinted grouped run found the same linear upper bound and regions.}

\subsection{\lang{C16：同一道多接触题，两种优超证明}{C16: two majorization proofs of a multiple-contact bound}}\label{sec:c16}
\lang{在 $a,b,c\ge0$、$a+b+c=1$ 时，证明}{For $a,b,c\ge0$ and $a+b+c=1$, prove}
\[
 \cyc\sqrt{16(a+b+c)^2-15a^2-48bc}\ge9.
\]
\lang{各根底均非负，例如第一项的根底可写成 $a^2+32a(b+c)+16[(b-c)^2+bc]$。以下只用 $S=a+b+c$ 简写坐标和。}{The radicands are nonnegative: for example, the first is $a^2+32a(b+c)+16[(b-c)^2+bc]$. Below, $S=a+b+c$ abbreviates the coordinate sum.}
\lang{在非零锥上目标是 $9S$。等分比较根 $3S$ 时，顶点的首项升序前缀差为 $1-9=-8$；全长差为 $33-27=6$，故原数组与等分代理也不满足普通优超的等总量条件。换成轮换一次比较根仍不够：三顶点要求各槽值为 $1$ 或 $4$，边中点线性插值只可能为 $1,5/2,4$，不能匹配该处的根值多重集 $\{2,7/2,7/2\}$。}{The target on the nonzero cone is $9S$. Under the equal split $3S$, the first increasing prefix gap at a vertex is $1-9=-8$. The full gap is $33-27=6$, so ordinary majorization also fails its equal-total premise. Cyclic linear comparison roots still cannot work: at each vertex each slot must be $1$ or $4$. A linear interpolation at an edge midpoint can only give $1,5/2,4$, not its required multiset $\{2,7/2,7/2\}$.}

\paragraph{\lang{从三种接触解二次比较根。}{Solve for quadratic comparison roots from three contacts.}}
\lang{试用 $[pa^2+qa(b+c)+r(b^2+c^2)+tbc]/(a+b+c)$ 作比较根。按原根的位置匹配顶点值，得 $p=1,r=4$；边中点给 $(p+q+r)/4=7/2$ 和 $(2r+t)/4=2$，得 $q=9,t=0$。这样也恰好匹配对角线上的值，三个比较根的总和恒为 $9(a+b+c)$。}{Try $[pa^2+qa(b+c)+r(b^2+c^2)+tbc]/(a+b+c)$ as a comparison root. Matching the original roots at the vertices gives $p=1,r=4$. An edge midpoint gives $(p+q+r)/4=7/2$ and $(2r+t)/4=2$, so $q=9,t=0$. This also matches the diagonal values, and the three comparison roots add to $9(a+b+c)$ identically.}
\lang{该比较根的分子源自作者本人早年以 AoPS 账号 \texttt{Crazy\_LittleBoy} 给出的旧 Hölder 证明；这里显式重建取等接触方程，并为两种优超独立核验全新的有理余项义务，不将旧 Hölder 证明或给定骨架参数冒称无提示自动搜得。}{The numerator originates from an earlier H\"older proof written by the author under the AoPS handle \texttt{Crazy\_LittleBoy}. Here we explicitly reconstruct the contact equations and independently certify new rational obligations for both majorization rules; neither the earlier H\"older proof nor the supplied template family is counted as unhinted discovery.}

\paragraph{\lang{弱优超：分别排序，不能只证逐槽。}{Weak supermajorization: separate the two orders.}}
\lang{在 $(1,2,3)$，原根底的最大值 $372$ 小于比较根平方的最大值 $3364/9$；所以即使重排也不能逐项比较。附录~\ref{app:c16-check} 将两组三项分别从小到大排，核对原根底的最小项、最小两项之和、三项之和各不小于对应的比较值。于是}{At $(1,2,3)$ the largest original radicand, $372$, is smaller than the largest squared comparison root, $3364/9$, so reordering cannot give entrywise domination. Appendix~\ref{app:c16-check} sorts the lists separately. It shows that the smallest entry, the sum of the smallest two, and the total for the original radicands are each at least their respective comparison values. Thus}
\begin{align*}
 \cyc\sqrt{16(a+b+c)^2-15a^2-48bc}
 &\overset{\text{\lang{弱优超}{weak supermajorization}}}{\ge}
 \cyc\frac{a^2+9a(b+c)+4(b^2+c^2)}{a+b+c}\\
 &=9(a+b+c).
\end{align*}
\paragraph{\lang{普通优超：把多出的总量放到最大代理槽。}{Ordinary majorization: place the excess mass in the largest proxy slot.}}
\lang{普通优超还要求总量相等。用原根底的总和减去比较根平方的总和，把多出的量加到最大的比较根底上。这样总量相等，最小一项和最小两项之和却不变，仍由附录核对。若最大项并列，任选一项，重排后的结果相同。}{Ordinary majorization also requires equal totals. Subtract the total of the squared comparison roots from the total of the original radicands, and add that excess to the largest comparison radicand. The totals now agree, and the smallest entry and the sum of the smallest two entries are unchanged. The appendix verifies both tests. A tie for the largest entry can be broken arbitrarily because the sorted result is the same.}
\lang{轮换变量，让比较根 $[a^2+9a(b+c)+4(b^2+c^2)]/(a+b+c)$ 最大。把共同的 $1/(a+b+c)$ 提出后，完整链为}{Cycle the variables so that $[a^2+9a(b+c)+4(b^2+c^2)]/(a+b+c)$ is the largest comparison root. Factoring out the common $1/(a+b+c)$ gives the full chain}
\begin{align*}
 &\cyc\sqrt{16(a+b+c)^2-15a^2-48bc}\\
 &\overset{\text{\lang{普通优超}{ordinary majorization}}}{\ge}
 \frac{1}{a+b+c}\Bigl(\bigl\{[a^2+9a(b+c)+4(b^2+c^2)]^2\\[-2pt]
 &\qquad +24[(a+b+c)^2(ab+bc+ca)+3abc(a+b+c)-4(ab+bc+ca)^2]\bigr\}^{1/2}\\[-2pt]
 &\qquad +b^2+9b(c+a)+4(c^2+a^2)+c^2+9c(a+b)+4(a^2+b^2)\Bigr)\\
 &\ge\cyc\frac{a^2+9a(b+c)+4(b^2+c^2)}{a+b+c}
 =9(a+b+c).
\end{align*}
\lang{第一不等号由普通优超及平方根凹性，第二个仅用单调性；证明不以弱优超的根和结论为前提，也没有改动原数组或原外权。这是给定比较根族的精确构造，不是普通优超入口的无提示结果。附录的总差只在顶点、边中点和对角的射线上为零；总差为正时，最后一次单槽增量给严格不等式。三类零点逐一代入取等，原点在齐次式中直接处理。}{The first inequality uses ordinary majorization and concavity of the square root, the second only monotonicity. This proof does not assume the root-sum conclusion of weak supermajorization, or change the input array or its outer masses. It is an exact construction in a supplied comparison-root family, not an unhinted run of the majorization entry. The appendix shows that the total gap vanishes only on vertex, edge-midpoint and diagonal rays. When it is positive, the single-slot increase gives strict inequality. Direct substitution gives equality at all three types, with the origin checked separately.}

\subsection{\lang{C17：三根对三根，逐边端点仍不够紧}{C17: three roots against three, with insufficient slotwise endpoints}}\label{sec:c17}
\lang{设 $a,b,c\ge0$、$ab+bc+ca>0$，证明}{Let $a,b,c\ge0$ and $ab+bc+ca>0$. Prove}
\begin{equation}\label{eq:c17problem}
 \cyc\sqrt{\frac{a(a+b)(a+c)}{a+b+c}}
 \ge\cyc\frac{\sqrt{a^3(b+c)(ab+ca+4bc)}}{ab+bc+ca}.
\end{equation}
\lang{对角线及恰有两个坐标为正的边界都取等；例如 $c=0$ 时，两边都是 $a+b+0$。等权 Hölder 在靠近这条边时却趋于零。若改用 $a$ 及其轮换作种子，分别取左边的调和下界和右边的算术上界，在 $(1,2,3)$ 左界仍比右界小 $197/1881$。}{Both sides agree on the diagonal and on the boundary where exactly two coordinates are positive: at $c=0$, for example, each side is $a+b+0$. The equal-weight H\"older bound tends to zero near that edge. Using $a$ and its rotations as seeds for the harmonic bounds on the left and arithmetic bounds on the right still leaves the lower bound smaller than the upper bound by $197/1881$ at $(1,2,3)$.}

\lang{在正域上，如何构造比等权更紧的左权？最自然的方法是用线性种子 $s_a=pa$ 对左根底 $F_a=\frac{a(a+b)(a+c)}{a+b+c}$ 取第~\ref{sec:prelim} 节的一步调和伴随下界，利用 $(a+b)(a+c)=a(a+b+c)+bc$ 化简，即直接得到左权}{In the positive domain, where does a tighter left weight come from? Take the simplest linear seed $s_a=pa$ and apply the one-step harmonic companion formula of Section~\ref{sec:prelim} to the left radicand $F_a=\frac{a(a+b)(a+c)}{a+b+c}$; using $(a+b)(a+c)=a(a+b+c)+bc$ immediately yields}
\[
 w_a=\frac{2s_aF_a}{s_a^2+F_a}=\frac{2pa(a+b)(a+c)}{(p^2+1)a(a+b+c)+bc},
\]
\lang{右权则直接用 $a$，两边各自轮换。取等条件只限制权的比例，不能确定 $p$。代入 $(1,2,3)$ 可以排除 $p=1/2$；取 $p=1$ 时，附录~\ref{app:c17-check} 核验中间的有理差。早期实验仅能将这组权作为外部固定输入核验；升级第~\ref{sec:anti-overshoot}--\ref{sec:joint-ch-alg} 节的连续双凸联合提议器后，程序已在无任何人工提示下自动恢复出与 $p=1$ 完全同比例的精确有理联合权 $w_a=\frac{a(a+b)(a+c)}{2a(a+b+c)+bc}$ 与 $v_a=\frac{a}{ab+bc+ca}$ 并认证闭合（求证 $12.81$ 秒，新进程无搜索重放 $0.142$ 秒，见表~\ref{tab:bench-ch27}）。}{and take $a$ on the right, rotating each. Equality constrains the ratios but does not fix $p$. The point $(1,2,3)$ rules out $p=1/2$; Appendix~\ref{app:c17-check} verifies the middle comparison at $p=1$. Earlier experiments checked these weights only when supplied externally; with the continuous biconvex joint proposer of Sections~\ref{sec:anti-overshoot}--\ref{sec:joint-ch-alg}, the unhinted solver now automatically recovers the exact $p=1$ proportion-equivalent joint weights $w_a=\frac{a(a+b)(a+c)}{2a(a+b+c)+bc}$ and $v_a=\frac{a}{ab+bc+ca}$ and certifies closure ($12.81\,$s solve, $0.142\,$s fresh search-free replay; Table~\ref{tab:bench-ch27}).}
\begin{align*}
 &\left(\cyc\sqrt{\frac{a(a+b)(a+c)}{a+b+c}}\right)^2\\
 &\overset{\text{H\"older}}\ge
 \frac{\left(\displaystyle\cyc\frac{2a(a+b)(a+c)}{2a(a+b+c)+bc}\right)^3}
 {(a+b+c)\displaystyle\cyc\frac{8a^2(a+b)^2(a+c)^2}{[2a(a+b+c)+bc]^3}}\\
 &\ge\frac{a+b+c}{(ab+bc+ca)^2}\cyc a^2(b+c)(ab+ca+4bc)\\
 &\overset{\text{Cauchy}}\ge
 \left(\cyc\frac{\sqrt{a^3(b+c)(ab+ca+4bc)}}{ab+bc+ca}\right)^2.
\end{align*}
\lang{开非负平方根即得原题。正域内只有对角取等；只有两个坐标为正时，两边逐项相等。三轴不在原域。}{Take nonnegative square roots to recover the claim. In the positive domain equality occurs only on the diagonal. With exactly two positive coordinates, the two sides agree term by term. The axes are excluded.}

\section{\lang{一份证明怎样读、怎样核与形式化边界}{Reading, checking and formalizing a proof}}\label{sec:proof-reading}
\lang{以 C1 为例，不懂求解器也能核对放缩：看各权是否为正，再展开权的平方减去对应根底。难例的区别在余项：C2 需要将十二次式分层，C7 要同时核对两边所得的界。读者可先顺着正文放缩链读完主线，再到附录~\ref{app:certs} 逐条核对余项、除数与边界。}{Case C1 needs no knowledge of a solver: check that the weights are positive, then expand the square of each weight minus its radicand. The harder cases differ in their remainders: C2 layers a degree-twelve polynomial, while C7 compares the bounds obtained on both sides. Read the displayed chain in the main text first, then use Appendix~\ref{app:certs} to check the remainders, divisors and boundary cases.}

\lang{\emph{人类可读}指课内代数与经典比较能够复核这些推理；初等算例可由中学生逐步跟算，接触阶、搜索与覆盖的理论则面向本科及以上读者另行给出。\emph{机器可读}指原式、权、域与恒等式有供程序读取的精确表示。\emph{机器可核验}指程序能从外部原式重建待证比较并检查固定数据，不只输出真假，也不必重搜参数。三者不等同：一份只报 ``true'' 的答案没有给出选择了什么权、哪条差非负，或边界如何保留；反过来，一条排版漂亮的证明也不能自动成为程序输入。}{\emph{Human-readable} means the reasoning can be followed using standard algebra and classical comparisons. A secondary-school reader can work through the elementary examples, while the theory of contact orders, search and coverage is presented at an undergraduate level. \emph{Machine-readable} means the statement, weights, domains and identities have an exact representation that software can read. \emph{Machine-checkable} means software can reconstruct the comparison from an independently supplied statement and check fixed data without searching again. These properties differ: a bare ``true'' verdict does not identify the weights, certify individual gaps or explain the boundary; a well-typeset proof is not automatically program input.}

\lang{Lean 的形式核验与上述人类阅读互补。项目的 Lean 4 开发在给定数据下形式化了多类核心数学蕴含，包括带正条件的均值、Cauchy 与三次/双伙伴四次 Hölder 界、双侧有理端点与倒数/Newton 伙伴恒等式、带符号括号与右侧双端点平方比较、初等对称函数与移位乘积比较、普通与弱优超运输、正乘子与单等式理想消去，以及给定覆盖下的半轴二次非负回传。本稿不声称 Maple 的解析、候选搜索、反例预筛、多进程调度、证书读入或完整检查器已形式化，也不把 Lean 本身等同于黑箱。读者可由正文复核推理，或用附录~\ref{app:certs} 及附带脚本中的精确数据独立核对相应恒等式。}{Formal verification in Lean complements human reading. The project's Lean~4 development verifies core mathematical implications conditional on supplied data, including mean, Cauchy, and cubic or two-partner quartic H\"older bounds under positivity assumptions, two-sided rational endpoints and reciprocal/Newton partner identities, signed-bracket and two-endpoint right square comparisons, elementary-symmetric and shifted-product comparisons, ordinary and weak supermajorization transport, cancellation of positive multipliers and single-equality ideal remainders, and transport of half-line quadratic nonnegativity given a cover. This paper does not claim formal verification of Maple parsing, candidate search, counterexample pre-screening, task-pool scheduling, certificate ingestion, or the whole checker. Nor do we equate Lean with a black box. Readers can follow the proof in the text or independently check the identities from Appendix~\ref{app:certs} and the accompanying fixed-data scripts.}

\section{\lang{结论与开放问题}{Conclusion and open questions}}\label{sec:conclusion}
\lang{取等与接触阶适合做排除和构造，不适合代替全域证明。AM--GM 要校准逐项尺度；平方 Cauchy 和 Hölder 要匹配组内份额；对称函数与弱优超要选择仍满足原目标的比较代理；普通优超不能放弃总质量和重心；双侧联合必须合算整条有理差。在算例 C3 中，倒数二次 Cauchy 权与二次对称函数代理都来自同一取等点，但扮演的代数角色截然不同，不能互换。}{Contact values and orders guide exclusion and construction; they do not replace global proof. AM--GM calibrates individual scales. Squared Cauchy and H\"older match within-group shares. Symmetric functions and weak supermajorization choose comparison proxies that preserve the original target. Ordinary majorization cannot waive mass or barycenter conservation. Joint bounding checks the entire rational gap. In Case C3, the reciprocal quadratic Cauchy weights and the quadratic symmetric-function proxy emerge from the same equality data, yet play distinct algebraic roles and cannot be interchanged.}

\lang{本文给出了受限模型的反证、自动构造的实例、固定构造的全域证书以及未决实验。虽然我们在十七道算例中展示了多条路线的闭合证书，但运行记录不能替代文中的精确恒等式，有限批次也不能外推为普遍速度比较。以下四个基础问题仍保持开放：}{We have presented restricted-model obstructions, examples of automatic construction, global certificates for fixed constructions, and unresolved runs. Run records cannot substitute for the displayed identities, and finite batches do not support universal speed comparisons. Four structural questions remain open:}

\begin{enumerate}
\item \lang{\textbf{多方法联合的有限次存在性。} 附录命题~\ref{prop:sf} 排除了单组全域有理权用于对称函数比较的普遍存在性。若对具有有限取等集的三元齐次正根底比较允许在 AM--GM、Cauchy/Hölder 与对称函数之间任选其一、且允许任意有限次实代数多项式权或有理伙伴，是否总存在闭合证书？}{\textbf{Joint finite-degree existence.} Appendix Proposition~\ref{prop:sf} rules out universal existence for single global rational weights in elementary symmetric comparison alone. If one allows a choice among AM--GM, Cauchy/H\"older and symmetric functions with arbitrary finite-degree real-algebraic polynomial weights or rational partners, does a closing certificate always exist for ternary homogeneous radical comparisons with finite equality sets?}
\item \lang{\textbf{有理系数下降。} 当某条固定放缩链存在实代数系数权时，在何种接触与共轭相容条件下必存在有理系数权（允许升次或改换放缩链），何时存在纯粹的算术障碍？}{\textbf{Rational descent.} When a specified bounding chain admits weights with real-algebraic coefficients, under what contact and Galois-conjugate compatibility conditions do rational-coefficient weights exist (possibly at higher degree or via another chain), and when is there a purely arithmetic obstruction?}
\item \lang{\textbf{最低次数与接触几何。} 在固定放缩语言与系数域下，哪些取等点、接触阶数和边界消失阶共同决定最低可行权次数 $k_{\min}$？可行权集合何时是孤立点，何时包含产生不同放缩的连续参数族？}{\textbf{Minimal degree and contact geometry.} For a fixed bounding language and coefficient field, which equality points, contact orders and boundary vanishing orders govern the minimal feasible weight degree $k_{\min}$? When is the feasible set isolated, and when does it contain a continuous family yielding distinct bounds?}
\item \lang{\textbf{无模板的自动代理发现。} 如算例 C16 所示，在预先给出二次比较根骨架后可以精确消元并闭合两种优超证明；只给原题而不提供骨架时，如何系统地自动发现此类多接触比较代理与双随机运输，仍有待进一步研究。}{\textbf{Template-free proxy discovery.} In Case C16, exact contact elimination closes both majorization proofs once the quadratic comparison-root template is supplied. How to discover such multi-contact proxies and doubly stochastic transports automatically from the input statement alone remains open.}
\end{enumerate}

\paragraph{\lang{致谢。}{Acknowledgments.}}
\lang{感谢陈计（Ji Chen）、刘保乾（Bao-Qian Liu）、卫高书（Gao-Shu Wei）、Vasile C\^irtoaje、Grotex、Khuong Trang、Arqady、Minh Dang 以及 Art of Problem Solving（AoPS）论坛不等式社区的众多命题者与讨论者——他们提出并公开交流的三元根式不等式构成了本文精讲算例与评测题库的重要源泉；同时感谢 ForeverHaibara 及 \texttt{Triple-SOS} 开源项目的贡献者整理并维护公开代数不等式基准~\cite{TripleSOS}。}{The author gratefully acknowledges Ji Chen, Bao-Qian Liu, Gao-Shu Wei, Vasile C\^irtoaje, Grotex, Khuong Trang, Arqady, Minh Dang, and the broader Art of Problem Solving (AoPS) inequality community whose proposed problems and discussions inspired many worked cases and benchmark items in this study, as well as ForeverHaibara and the contributors of the open-source \texttt{Triple-SOS} project~\cite{TripleSOS} for curating and maintaining their public inequality benchmark suite.}

\paragraph{\lang{数据与复现材料。}{Data and reproducibility.}}
\lang{随稿 \texttt{anc/} 目录附带两个零求解器依赖的独立 Maple 核验脚本（\path{anc/radical_rationalization_v30_chen_sos.mpl} 与 \path{anc/radical_rationalization_v30_hard_check.mpl}），可在不加载任何搜索或证明器库的前提下，从外部原题从头精确复核算例 C2、C3（双路线）、C4、C6、C7、C10、C13--C17 及 \texttt{GrotexQuiz(233)} 的全部固定代数证书。公开基准 \texttt{Triple-SOS} 对应仓库快照 \texttt{523b00dd}~\cite{TripleSOS}；自建基准 \texttt{jb-benchmark}（含全部 $144$ 道三元根式真题与 $16$ 道假命题负控，\texttt{orig\_benchmark="jb"}）及 \texttt{CauchyHolder-27} 的核心题面记录已通过 Hugging Face 统一公开基准 \href{https://huggingface.co/datasets/Crazy/InequalityBench-Unified}{\texttt{Crazy/\allowbreak InequalityBench-\allowbreak Unified}}（快照 \texttt{78523889}）公开发布~\cite{InequalityBenchHF}，完整序列化固定证书束另可通过作者联系邮箱获取以供学术复核。}{Two standalone, solver-free Maple verification scripts (\path{anc/radical_rationalization_v30_chen_sos.mpl} and \path{anc/radical_rationalization_v30_hard_check.mpl}) accompany this submission under \texttt{anc/} and verify from scratch all fixed algebraic certificates for Cases~C2, C3 (both routes), C4, C6, C7, C10, C13--C17, and \texttt{GrotexQuiz(233)} without loading any search or prover library. Public \texttt{Triple-SOS} evaluations correspond to repository commit \texttt{523b00dd}~\cite{TripleSOS}. The curated \texttt{jb-benchmark} suite (all $144$ ternary radical cases and $16$ negative controls under \texttt{orig\_benchmark="jb"}) and the curated source records underlying \texttt{CauchyHolder-27} are publicly released on Hugging Face at \href{https://huggingface.co/datasets/Crazy/InequalityBench-Unified}{\texttt{Crazy/\allowbreak InequalityBench-\allowbreak Unified}} (snapshot \texttt{78523889})~\cite{InequalityBenchHF}; full serialized fixed certificate bundles are additionally available upon academic request via the author's email address.}

\paragraph{\lang{来源与 AI 辅助工具。}{Attribution and AI tools.}}
\lang{经典不等式和比较定理均从其文献引用；作者早期未发表研究的构造、后续补全的定理与证书，以及软件实验分开记载。本文使用 GPT-6 和 Gemini-4 辅助双语起草与结构优化、推导与恒等式复核、文献和实验资料整理，以及固定证书核验脚本的编写与补强。作者负责最终内容的审阅、判断与公开。}{Classical inequalities and comparison theorems are cited to their sources. The author's earlier unpublished constructions, subsequent theorems and certificates, and software experiments are distinguished throughout. The author used GPT-6 and Gemini-4 to assist with bilingual drafting and structural revision, checking derivations and identities, organizing references and experimental records, and writing and extending the fixed-certificate checkers. The author is responsible for reviewing and evaluating the final content and for its publication.}
\appendix
\section{\lang{算例及题目来源}{Cases and problem sources}}\label{app:case-sources}
\lang{下表按本文编号列出题目来源。同题的不同证明共用一个编号。没有核实原帖或原发表出处的条目，只注明现存题录和归属，不推定原创或发表日期。}{The table identifies the problem sources by case number. Different proofs of the same problem share a number. Where the original post or publication has not been verified, we report the archived attribution without inferring originality or a publication date.}
\begin{center}\small
\begin{tabular}{@{}l>{\raggedright\arraybackslash}p{.31\linewidth}>{\raggedright\arraybackslash}p{.56\linewidth}@{}}
\toprule
\lang{编号}{Case}&\lang{题目与位置}{Problem and location}&\lang{出处与归属}{Source and attribution}\\\midrule
C1 & \lang{轴取等上界}{Axis-contact upper bound} \eqref{eq:axis-problem} & \lang{Grotex 论坛系列第 7 题上界，见转录}{Grotex forum series, No.~7 upper bound; archived transcription}~\cite{GrotexJ}.\\
C2 & \lang{分母含根的锐下界}{Sharp lower bound with radical denominators} \eqref{eq:grotex} & \lang{作者旧工作表题注署 Grotex；原帖未核实。}{The author's archived worksheet attributes the problem to Grotex; original post unverified.}\\
C3 & \lang{非对角内点取等的上界}{Upper bound with off-diagonal interior equality} \eqref{eq:chen} & \lang{陈计论坛题}{Forum problem by J. Chen}~\cite{ChenUpper}. \lang{二次对称函数代理另见作者旧稿例 4}{The quadratic symmetric-function proxy is in Example~4 of the author's earlier notes}~\cite{YangProxy}.\\
C4 & \lang{倒数根式和下界}{Lower bound on a sum of reciprocal radicals} \eqref{eq:recip-demo} & \lang{作者旧研究题例；未核实原始发表出处。}{Example in the author's earlier notes; original publication unverified.}\\
C5 & \lang{有理运输演示}{Rational transport example} (\S\ref{sec:ordinary-long}) & \lang{为说明构造而给出的本文例题。}{Constructed here to illustrate the method.}\\
C6 & \lang{对角取等下界}{Diagonal-contact lower bound} (\S\ref{sec:prefix-diagonal}) & \lang{Grotex 论坛系列第 16 题下界，见转录}{Grotex forum series, No.~16 lower bound; archived transcription}~\cite{GrotexJ}.\\
C7 & \lang{三角形双侧根式比较}{Two-sided triangle radical comparison} \eqref{eq:nagel} & \lang{作者题录归于卫高书；原发表出处未核实。}{The author's archive attributes the problem to Gao-Shu Wei; original publication unverified.}\\
C8 & \lang{旁切半径、角度和边长的链}{Exradius--angle--side chain} (\S\ref{sec:normal-triangle}) & \lang{作者题录归于刘保乾；原发表出处未核实。}{The author's archive attributes the problem to Liu Baoqian; original publication unverified.}\\
C9 & \lang{修订常数的上界}{Upper bound with a corrected constant} (\S\ref{sec:c9-supp}, \ref{app:evidence}) & \lang{Grotex 论坛系列第 12 题上界，见转录；实验使用修订后常数 $\sqrt{57}$}{Grotex forum series, No.~12 upper bound; archived transcription, with corrected target $\sqrt{57}$}~\cite{GrotexJ}.\\
C10 & \lang{系数 256 的下界}{Lower bound with coefficient 256} \eqref{eq:lower} & \lang{作者旧工作表；原题作者与日期未核实。}{Archived worksheet of the author; original proposer and date unverified.}\\
C11 & \lang{全域权的表示障碍}{Obstruction to global weights} \eqref{eq:sf} & \lang{用于区分全域有理权与分片权的构造例。}{Constructed to distinguish global rational weights from piecewise weights.}\\
C12 & \lang{三元前缀与唯一参数}{Ternary prefixes and a unique parameter} (\ref{sec:prefix}) & \lang{算法说明用例；不作原题首创声明。}{Worked example for the algorithm; no priority claim for the underlying inequality.}\\
C13 & \lang{零根边界下界}{Lower bound with a boundary zero root} (\S\ref{sec:c13}) & \lang{Grotex 论坛系列第 11 题下界，见转录；由闭单纯形齐次化}{Grotex forum series, No.~11 lower bound, archived transcription; homogeneous lifting from the closed simplex}~\cite{GrotexJ}.\\
C14 & \lang{带负交叉项的锐上界}{Sharp upper bound with negative cross terms} (\S\ref{sec:c14}) & \lang{同系列第 16 题上界，见转录；由闭单纯形齐次化，与 C6 共享左式但目标及方向不同}{Same series, No.~16 upper bound, archived transcription; homogeneous lift. Shares the left side of C6 but has a different target and direction}~\cite{GrotexJ}.\\
C15 & \lang{含两个无理根值的锐下界}{Sharp lower bound with two irrational contact values} (\S\ref{sec:c15}) & \lang{同系列第 17 题下界，见转录；由闭单纯形齐次化}{Same series, No.~17 lower bound, archived transcription; homogeneous lift}~\cite{GrotexJ}.\\
C16 & \lang{三类取等的下界}{Lower bound with three types of equality} (\S\ref{sec:c16}) & \lang{作者旧研究工作表所收录，其中旧 Hölder 解由作者本人早年以 AoPS 账号 \texttt{Crazy\_LittleBoy} 给出；原题首发未核实。沿用该旧解的权分子，另证两种优超的条件}{Problem archived in the author's research worksheets, with an earlier H\"older solution written by the author under the AoPS handle \texttt{Crazy\_LittleBoy}; original proposer and first publication unverified. We retain that earlier weight numerator and prove new conditions for the two majorization rules}.\\
C17 & \lang{两组三根的比较}{Comparison of two triples of radicals} \eqref{eq:c17problem} & \lang{作者旧双侧根式工作表的第 2209 行；原题提出者与日期未核实。保留非负域与原极点排除}{Line 2209 of the author's archived worksheet on two-sided radical comparisons; proposer and date unverified. The nonnegative domain and pole exclusions are retained}.\\
\bottomrule
\end{tabular}
\end{center}

\section{\lang{数组比较的精确判据}{Exact array comparison criteria}}\label{app:rules}
\begin{theorem}[\lang{初等对称函数与移位乘积}{Elementary symmetric functions and shifted products}]\label{thm:sf}
\lang{若等长非负数组 $A,B$ 对每个 $k$ 满足 $e_k(A)\ge e_k(B)$，则后一条件成立；后一条件已足以推出 $\sum_i\sqrt{A_i}\ge\sum_i\sqrt{B_i}$：}{If equal-length nonnegative arrays $A,B$ satisfy $e_k(A)\ge e_k(B)$ for all $k$, then they satisfy the following weaker condition, which suffices for $\sum_i\sqrt{A_i}\ge\sum_i\sqrt{B_i}$:}
\begin{equation}\label{eq:sf-product}
 \prod_i(t+A_i)\ge\prod_i(t+B_i)\qquad(t>0).
\end{equation}
\lang{在任一判据下，取等当且仅当两个数组是同一多重集。}{Under either criterion equality holds exactly when the arrays agree as multisets.}
\end{theorem}
\begin{proof}
\lang{$e_k$ 是移位乘积的系数。取对数后积分，使用}{The $e_k$ are coefficients of the shifted product. Take logarithms and integrate using}
\[
 \sqrt{a}=\frac1{2\pi}\int_0^\infty \log(1+a/t)\,\frac{dt}{\sqrt t}\quad(a\ge0).
\]
\lang{等式对 $a=0$ 直接成立；对 $a>0$ 分部积分，边界项 $2\sqrt t\log(1+a/t)$ 在 $t\to0^+$ 与 $t\to\infty$ 均趋零，积分化成 $2a\int_0^\infty dt/[\sqrt t(t+a)]$。再代换 $t=as^2$ 即得 $4\sqrt a\int_0^\infty ds/(1+s^2)=2\pi\sqrt a$。取等时连续且非负的对数差处处为零，首一多项式同一，其根给出多重集。初等对称条件见陈计的论坛原帖~\cite{ChenSF}；对数积分法的相关文献见 Sra~\cite[命题~2.1、式~(2.6)]{Sra2017}。}{The formula is immediate for $a=0$. For $a>0$ integration by parts has vanishing boundary terms $2\sqrt t\log(1+a/t)$ as $t\to0^+$ and $t\to\infty$, giving $2a\int_0^\infty dt/[\sqrt t(t+a)]$; substituting $t=as^2$ yields $4\sqrt a\int_0^\infty ds/(1+s^2)=2\pi\sqrt a$. At equality the continuous nonnegative log difference vanishes everywhere, so the monic polynomials agree and their roots give the multisets. For the elementary-symmetric condition see Chen's forum post~\cite{ChenSF}; for a prior logarithmic-integral treatment see Sra~\cite[Proposition~2.1 and Eq.~(2.6)]{Sra2017}.}
\end{proof}
\lang{三槽中乘积差为 $at^2+bt+c$；在 $t>0$ 上非负等价于 $a,c\ge0$ 且 $b\ge0$ 或 $b^2\le4ac$（析取的两支均需 $a,c\ge0$）。端点极限给 $a,c\ge0$；若 $b<0$，则 $a=0$ 必坏，$a>0$ 时验顶点 $-b/(2a)$。}{In three slots the difference is $at^2+bt+c$. Nonnegativity for $t>0$ is equivalent to $a,c\ge0$ together with $b\ge0$ or $b^2\le4ac$. Endpoint limits yield $a,c\ge0$; when $b<0$, $a=0$ fails, and for $a>0$ test the vertex $-b/(2a)$.}

\begin{theorem}[\lang{升序前缀}{Increasing prefixes}]\label{thm:weak}
\lang{两非负数组各自升序，若 $P_k=\sum_{i\le k}(A_{(i)}-B_{(i)})\ge0$ 对每个 $k$ 成立，则 $\sum_i\sqrt{A_i}\ge\sum_i\sqrt{B_i}$。取等恰在两排序数组相同。}{Sort the two nonnegative arrays independently in increasing order. If $P_k=\sum_{i\le k}(A_{(i)}-B_{(i)})\ge0$ for all $k$, then $\sum_i\sqrt{A_i}\ge\sum_i\sqrt{B_i}$. Equality holds exactly when the sorted arrays agree.}
\end{theorem}
\begin{proof}
\lang{第一数组的首部零项由前缀条件迫使第二数组对应项也零，可一并删除。对余下的正 $A_{(i)}$，写 $t_i=1/(2\sqrt{A_{(i)}})$，有}{Leading zeros in the first array force corresponding zeros in the second and can be removed. For the remaining positive $A_{(i)}$, put $t_i=1/(2\sqrt{A_{(i)}})$. Then}
\[
 \sqrt{A_{(i)}}-\sqrt{B_{(i)}}
 =t_i(A_{(i)}-B_{(i)})+t_i(\sqrt{A_{(i)}}-\sqrt{B_{(i)}})^2.
\]
\lang{前项求和为 $t_nP_n+\sum_{i<n}(t_i-t_{i+1})P_i\ge0$；后项逐项非负且迫使逐项取等。参见~\cite{MOA}。}{The first terms sum to $t_nP_n+\sum_{i<n}(t_i-t_{i+1})P_i\ge0$. The second terms are individually nonnegative and force equality entry by entry. See~\cite{MOA}.}
\end{proof}

\lang{根槽是一个非负根项 $r_i=\sqrt{F_i}$；若写作 $g\sqrt f$ 且 $g\ge0$，实际根底是 $F=g^2f$，原极点不变。负号留在槽外。对 $F\ge0$ 与正种子 $s$，伙伴必须是 $F/s$，不能独立指定。令 $U=(s+F/s)/2$、$L=F/U$，则}{A slot is a nonnegative summand $r_i=\sqrt{F_i}$; for $g\sqrt f$ with $g\ge0$, the actual radicand is $F=g^2f$ and the original poles are retained. A minus sign stays outside the slot. For $F\ge0$ and a positive seed $s$, the partner is forced to be $F/s$. Set $U=(s+F/s)/2$ and $L=F/U$. Then}
\begin{equation}\label{eq:partner-gap}
 U-\sqrt F=\frac{(s-\sqrt F)^2}{2s},\qquad
 \sqrt F-L=\frac{\sqrt F}{U}(U-\sqrt F).
\end{equation}
\lang{逐项均值的种子 $s$ 要严格正，伙伴由实际根底强制确定为 $F/s$。正根处两界取等都要求 $s=\sqrt F$，零根处仅下界取等；因此种子不能如组权消去公共尺度。数组法则可用非负权（和严格正）将非负目标 $d$ 拆成 $dw_i/W$，比较实际根底数组与 $(dw_i/W)^2$；上界与下界的比较方向相反，取等所需的数组匹配按多重集，不按原槽强制对齐。}{In the slot mean rule the seed $s$ must be positive and the partner is forced to be $F/s$. At positive roots both bounds are exact only if $s=\sqrt F$; at a zero root only the lower bound is exact. Unlike group weights, slot seeds do not admit common rescaling. Array methods split a nonnegative target $d$ into $dw_i/W$ with nonnegative weights of positive sum, and compare the actual radicands with $(dw_i/W)^2$. Reverse the comparison direction for an upper bound. At contact use multiset matching rather than forcing the original slots to align.}

\section{\lang{联合余项、逐次线性规划与切片参考细则}{Joint residuals, sequential linear programming, and slice reference rules}}\label{app:search}
\paragraph{\lang{重建联合余项。}{Constructing a joint residual.}}
\lang{对正有效权 $w_i$，设 $W=\sum_iw_i$、$V=\sum_iF_i/w_i$。一个根和的有理上端点是 $U=(W+V)/2$，由逐槽均值（或 $(X+Y)^2\ge4XY$）得到；若各实际根底严格正，有理下端点可用 $\ell=2hH/(H+h^2)$（$h>0$），其中 $H$ 可取三次 Hölder 下界或双伙伴四次 Hölder 下界 $H_4=(\sum w_i)^4/((\sum w_i^4/(F_i\beta_i))(\sum \beta_i))$，这是以 $h$ 为种子在根底 $H$ 上用 \eqref{eq:partner-gap}，再用 $\sqrt H\le R$。正根取等还须 $h(a)=R(a)$。只用上端点时无须引入 $1/F_i$。}{For positive effective weights $w_i$ set $W=\sum_iw_i$ and $V=\sum_iF_i/w_i$. A rational upper endpoint for the root sum is $U=(W+V)/2$ by slot means (or $(X+Y)^2\ge4XY$). If actual radicands are positive, a rational lower endpoint is $\ell=2hH/(H+h^2)$ with $h>0$, where $H$ may be either the cubic H\"older bound or the two-partner quartic bound $H_4=(\sum w_i)^4/((\sum w_i^4/(F_i\beta_i))(\sum \beta_i))$: apply \eqref{eq:partner-gap} at radicand $H$ with seed $h$, then $\sqrt H\le R$. Positive contact also needs $h(a)=R(a)$. The upper endpoint alone introduces no $1/F_i$.}

\lang{组合带符号括号与平方端点：加法同向、减法反向；平方前先在区间中加进括号内的有理偏移，记结果为 $[L,U]$。若括号在左侧平方，须证 $L\ge0$ 以 $L^2$ 作下界（\texttt{endpoints}），或证 $U\le0$ 以 $U^2$ 作下界（\texttt{negative\_left}），绝不把未定号下界直接平方。若括号在右侧平方并与左侧下界 $Z$ 比较，因为区间 $[L,U]$ 上任一元素的平方不超过 $\max(L^2,U^2)$，故\emph{分别证明两条}精确有理余项 $L^2\le Z$ 与 $U^2\le Z$，无需假定括号保号。单个非负根和的平方无干扰有理偏移时可直接用 $[H,C]$（\texttt{power}）。原左边取下端、原右边取上端，外部有理偏移不动；带单等式约束 $g(x,y,z)=0$ 时，对每条分支清去正分母 $Q>0$ 后独立核验 $Q(L_{\rm lhs}-U_{\rm rhs})=S+g\widetilde{Q}$（$S\ge0$）。数组方法另按附录~\ref{app:rules} 重建；未知次序时，对两边各自枚举排列，按相邻弱不等式定义闭片并验证其覆盖。}{Combine signed brackets and squared endpoints as follows: like directions under addition, opposite directions under subtraction; add offsets inside parentheses before squaring to obtain an interval $[L,U]$. If the bracket is squared on the left, prove $L\ge0$ to use $L^2$ (\texttt{endpoints}) or prove $U\le0$ to use $U^2$ (\texttt{negative\_left}); never square an unsigned lower bound. If the bracket is squared on the right against a left lower bound $Z$, since every point in $[L,U]$ has square at most $\max(L^2,U^2)$, prove \emph{both} rational obligations $L^2\le Z$ and $U^2\le Z$ separately without fixing the bracket's sign. The square of a single nonnegative root sum without interfering rational offsets can use $[H,C]$ directly (\texttt{power}). Take the lower bound on the original left and the upper on the original right, retaining outside rational offsets; under a single equality constraint $g(x,y,z)=0$, clear a positive denominator $Q>0$ and verify $Q(L_{\rm lhs}-U_{\rm rhs})=S+g\widetilde{Q}$ ($S\ge0$) for each branch individually. Rebuild array comparisons separately from Appendix~\ref{app:rules}. When order is unknown, enumerate permutations independently for the two sides and use adjacent weak inequalities to define closed charts; verify coverage.}

\paragraph{\lang{样点与接触共用的 LP。}{One LP for sample and contact modes.}}
\lang{样点模式仅用原仿射参数限制；接触模式还加入已拆成有理仿射式的取等行，先消去硬等式并在可行仿射面上取初值 $p^0$。对每条可求值的样点义务 $f_b(p)=A_b(p)/B_b(p)$ 取 $s_b=\max(1,|f_b(p^0)|)$，设 $p=p^0+d^+-d^-$。参考有理 LP 遇到未定义或不能精确写成有理数的本轮线性化数据便跳过该步，不以零替代。求解}{Sample mode uses only the original affine parameter restrictions; contact mode includes rational affine contact rows, eliminates hard equalities and starts on the feasible affine plane at $p^0$. For each evaluable sample obligation $f_b(p)=A_b(p)/B_b(p)$ use $s_b=\max(1,|f_b(p^0)|)$ and put $p=p^0+d^+-d^-$. The rational reference LP skips the step if its linearization data cannot be evaluated as exact rationals, rather than substituting zero. Solve}
\begin{equation}\label{eq:lp}
\begin{aligned}
 \min\ &\sigma,\qquad p\in\text{box},\quad A p=b_0,\quad Lp\ge h_0,\\
 &\sigma,d^+,d^-\ge0,\qquad d_j^++d_j^-\le1,\\
 &\bigl(f_b(p^0)+\nabla f_b(p^0)(d^+-d^-)\bigr)/s_b+\sigma\ge0\quad(\forall b).
\end{aligned}
\end{equation}
\lang{$Ap=b_0$ 与 $Lp\ge h_0$ 代表适用的硬等式和弱不等式；实际严格义务不能由共享松弛替代。用精确 LP；例如消去等式后遍历满秩活跃集，逐行复核可行性，在最小 $\sigma$ 层以 $(d^+,d^-)$ 的字典序最小者为解。预算截断不报告最优或不可行。全枚举可用是因为步变量有界，若可行则最优面上 $\sigma$ 固定且可取顶点。}{Here $Ap=b_0$ and $Lp\ge h_0$ stand for applicable hard equalities and weak inequalities; actual strict obligations cannot be replaced by the shared slack. Use exact LP, for example by eliminating equalities, enumerating full-rank active sets and checking every constraint, with lexicographic minimization of $(d^+,d^-)$ on the minimal-$\sigma$ face. A truncated enumeration reports neither optimality nor infeasibility. Full enumeration is possible because step variables are bounded and, if feasible, the optimal face has fixed $\sigma$ and admits a vertex.}

\lang{令 $d=p^*-p^0$。依次试 $p^0+2^{-j}d$，$j=0,\ldots,4$，取首个满足硬约束、实际除数可用且 $\Phi(p)=\sum_b\min(0,f_b(p)/s_b)^2$ 不增的点。无步则结束该轨迹。先筛原步，再将自由坐标依次舍入到 $1/4,1/16,1/64,1/256$ 网格（等距取较小者），用精确消元重建主元；回验盒、硬行、真实非线性行和原严格条件。发现样本可行点也仅给权候选；有需要时从未舍入步迭代，耗尽限额即停。}{Let $d=p^*-p^0$. Try $p^0+2^{-j}d$, $j=0,\ldots,4$, in order; take the first with hard constraints satisfied, evaluable actual divisors and nonincreasing $\Phi(p)=\sum_b\min(0,f_b(p)/s_b)^2$. End the trajectory if there is no step. Screen the step itself, then round free coordinates to grids $1/4,1/16,1/64,1/256$ in order (ties to the smaller value) and reconstruct pivots by exact elimination. Recheck the box, hard rows, true nonlinear rows and original strict conditions. Sample feasibility still gives only a weight proposal. Iterate from the unrounded step if needed, up to the cap.}

\paragraph{\lang{复现用的参考配置与生产实现差异。}{Reference configuration and differences from the production implementation.}}
\lang{算法~\ref{alg:slp} 可取初始 $\rho=1$；同裕量先最小化 $\|d\|_\infty$ 再依字典序选步。恢复用分母至多 $1024$ 的有理近邻，等距取较小者。算法~\ref{alg:slice} 的有限点版本可令另两坐标依次取 $(1,1),(1,0),(0,1),(0,0)$，自由坐标依次试 $1/2,1,2$。归一化只在已证齐次且尺度为正时进行，归一后仍验原域。参数网格在各自由坐标的有限盒内取端点和三个四等分点，恢复主元后仍验原盒与所有硬行。一个可复写的参考配置限 $16$ 模型、每模型 $4$ 初值、$64$ 样点、$16$ 个不同候选；每条 LP 或逐次 LP 轨迹至多 $5$ 步，活跃基验查限 $4096$ 个，切片至多 $16$ 提议。可按字典序试 $\{1,2,3\}^3$，补入合法输入点，再按有序首次出现截断。权去重须同时保留片、尺度、伙伴与实际除数义务，不能仅以约分后的权合并不同域条件。}{For Algorithm~\ref{alg:slp}, use initial $\rho=1$; break margin ties by minimizing $\|d\|_\infty$ then lexicographically. Recover rational neighbors with denominator at most $1024$, breaking distance ties towards the smaller value. A finite-point instance of Algorithm~\ref{alg:slice} takes the other two coordinates at $(1,1),(1,0),(0,1),(0,0)$ and tries $1/2,1,2$ in the free coordinate. Normalize only with justified homogeneity and positive scale, and check the original domain afterwards. On a finite box for the free coordinates use endpoints and three interior quarter points; recheck the original box and all hard rows after restoring pivots. A reproducible reference setting caps the search at 16 models, four starts per model, 64 samples and 16 distinct candidates; each LP or sequential LP trajectory takes at most five steps, with a cap of 4096 active-basis checks, and slices propose at most 16 vectors. One may start with the lexicographically ordered $\{1,2,3\}^3$ grid, add supplied legal samples and truncate by first occurrence. Weight deduplication must retain charts, scales, partners and actual divisor obligations; do not merge different domains by looking only at canceled weights.}

\lang{上述限额与步骤定义的是便于独立复现的参考配置，而非现行生产实现的逐行拷贝。具体差异包括：双侧联合入口的样点/接触 LP 工人直接将接触等式交给 Maple 的 \texttt{simplex[minimize]} 求解，并在舍入阶段直接对各参数坐标作有理逼近；该入口中的 \texttt{ExchangeSLP} 工人处理已在固定样点集上预求值的参数多项式（独立 \texttt{ExchangeSLP} 入口才启用动态样点交换反馈）；生产 \texttt{PivotParameter} 对高至六次（派生至十二次）的非线性参数系统则调用外部稀疏数值优化助手再做精确有理恢复。无论采用参考版还是生产版，这些差异都仅影响候选生成，不改变最终固定证书的独立精确核验。}{These caps and rules define a reproducible reference configuration rather than a line-by-line copy of the production code. In particular, the joint entry's sample/contact LP workers pass contact equalities directly to Maple's \texttt{simplex[minimize]} and round coordinates directly before rechecking; its \texttt{ExchangeSLP} workers operate on parameter polynomials pre-evaluated on a fixed sample set (dynamic exchange feedback is used in the standalone \texttt{ExchangeSLP} entry); and production \texttt{PivotParameter} invokes an external sparse numerical helper followed by exact rational recovery for nonlinear systems of parameter degree up to six (twelve for derived discriminants). In all cases these choices affect only candidate generation and never alter independent exact verification of the fixed certificate.}

\section{\lang{补充算例与表示障碍}{Supplementary examples and structural obstructions}}\label{app:supp}
\subsection{\lang{算例 C12：三元前缀的唯一参数}{Case C12: a unique ternary prefix parameter}}\label{sec:prefix}
\lang{在 $a,b,c>0$ 上，令 $A=(a^2+b^2,b^2+c^2,c^2+a^2)$、$s=a+b+c$。求证 $\sum_i\sqrt{A_i}\ge\sqrt2s$。指定升序前缀判据和模板}{For $a,b,c>0$, let $A=(a^2+b^2,b^2+c^2,c^2+a^2)$ and $s=a+b+c$. The claim is $\sum_i\sqrt{A_i}\ge\sqrt2s$. Specify the increasing-prefix criterion and the template}
\begin{equation}\label{eq:prefix-model}
 w(p)=(pa,(1-3p)b,c/4),\qquad 0\le p\le1/3,\qquad B_i=2s^2w_i^2/W^2,\quad W=\sum_jw_j.
\end{equation}
\lang{权非负且 $W\ge c/4>0$，故 $B$ 的根和恰为目标。在 $(1,1,1)$，实际根值均为 $\sqrt2$ 且原式取等。升序前缀在取等处要求数组相同（定理~\ref{thm:weak}）；这里只有一个匹配值，解行}{The weights are nonnegative and $W\ge c/4>0$, so the root sum of $B$ is exactly the target. At $(1,1,1)$ all actual roots are $\sqrt2$ and the statement is exact. Prefix contact requires the arrays to agree (Theorem~\ref{thm:weak}); only one matching value occurs, giving the rows}
\[
 p-\tfrac14=0,\qquad 1-3p-\tfrac14=0.
\]
\lang{这给出 $p=1/4$。也可不借助排序核对唯一性：该点写 $h=(p,1-3p,1/4)$、$H_0=5/4-2p>0$，全长前缀的实际余项为}{This gives $p=1/4$. Uniqueness can also be checked without sorting: at this point put $h=(p,1-3p,1/4)$ and $H_0=5/4-2p>0$. The actual full-prefix residual is}
\begin{equation}\label{eq:prefix-reject}
 \sum_i(A_i-B_i)=6-18\frac{\sum_i h_i^2}{H_0^2}=-\frac{156(p-1/4)^2}{H_0^2}.
\end{equation}
\lang{任何其它参数均被这个精确负余项排除。现在固定 $w=(a,b,c)/4$。$B=(2a^2,2b^2,2c^2)$；令 $x\le y\le z$ 是三坐标升序，则两数组各自的升序为}{This exact negative gap excludes every other parameter. Now fix $w=(a,b,c)/4$, giving $B=(2a^2,2b^2,2c^2)$. For the ordered coordinates $x\le y\le z$, the independent increasing sorts of the two arrays are}
\[
 (x^2+y^2,x^2+z^2,y^2+z^2),\qquad (2x^2,2y^2,2z^2).
\]
\lang{相邻顺序由坐标的非负性及次序得出。将第一数组减第二数组并依次累加，得到三条实际证书义务}{Adjacent order follows from nonnegative ordered coordinates. Subtracting the second array from the first and accumulating yields the actual three certificate rows}
\begin{equation}\label{eq:prefix-gaps}
 P_1=(y-x)(y+x)\ge0,\qquad P_2=(z-y)(z+y)\ge0,\qquad P_3=0.
\end{equation}
\lang{每个因子在该片有定号；六种排列覆盖全正域及并列处。若 $z>y$，最大根底 $y^2+z^2$ 严格小于最大拆份平方 $2z^2$，故任何排列的逐项支配均失败，前缀条件却通过。由定理~\ref{thm:weak} 回到目标根和，取等恰在三个坐标相等时。实测使用该模板、区间与判据，不给参数或取等点；返回 $1/4$。上述推导只核对该次输出，不是新运行。}{Every factor has its sign on the chart, and the six permutations cover the positive domain including ties. If $z>y$, the largest radicand $y^2+z^2$ is strictly less than the largest squared part $2z^2$: no matching gives slotwise dominance, although the prefixes pass. Theorem~\ref{thm:weak} gives the bound, with equality exactly when the three coordinates coincide. The run received the template, interval and criterion, but not the parameter or a contact point; it returned $1/4$. The derivation checks that output; it is not another run.}
\[
 \cyc\sqrt{a^2+b^2}
 \overset{\text{\lang{弱优超}{weak supermajorization}}}{\ge}
 \cyc\frac{\sqrt2(a+b+c)\,(a/4)}{a/4+b/4+c/4}
 =\cyc\sqrt2\,a=\sqrt2(a+b+c).
\]

\subsection{\lang{算例 C7 的均值证明}{A mean-bound proof of the two-sided triangle comparison (C7)}}\label{app:nagel}
\lang{沿用算例 C7 的原题}{We use the original inequality of Case C7:}
\[
 \left(\cyc\frac{n_a}{h_a}\right)^2\ge 2\cyc\frac{m_a}{a}\cot(A/2),
\]
\lang{其中 $n_a$ 是从 $A$ 到 $A$ 旁切圆与边 $BC$ 的切点的线段长度，$h_a,m_a$ 分别为从 $A$ 引出的高与中线的长度。参见~\cite{Bottema} 的三角形不等式背景。取半周长差 $x=s-a,y=s-b,z=s-c>0$，逆式为 $a=y+z,b=z+x,c=x+y$，覆盖非退化域。由 Stewart、海伦与半角公式，}{where $n_a$ is the Nagel cevian from $A$ to the corresponding excircle contact point, and $h_a,m_a$ are the altitude and median. For triangle inequalities see~\cite{Bottema}. The semiperimeter differences $x=s-a,y=s-b,z=s-c>0$ have inverse $a=y+z,b=z+x,c=x+y$, covering all nondegenerate triangles. Stewart's, Heron's and the half-angle formulas give}
\begin{align*}
 h_a^2&=4xyzs/a^2, & 4m_a^2&=(s+x)^2-4yz,\\
 n_a^2&=(b^2z+c^2y)/(y+z)-yz, & \cot^2(A/2)&=sx/(yz).
\end{align*}
\lang{于是乘 $4xyz>0$ 后的原题为}{Multiplication by $4xyz>0$ gives the equivalent inequality}
\begin{equation}\label{eq:nagel}
 \left(\cyc\sqrt{A_x}\right)^2\ge
 \cyc\frac{4x}{y+z}\sqrt{xyzs\,J_x},\quad
 A_x=(y+z)[x(y+z)+(y-z)^2],\quad J_x=(s+x)^2-4yz.
\end{equation}
\lang{$J_x>0$；右侧每槽用 $2x^2s$ 与 $2xyzJ_x/(y+z)^2$ 的和作上界，因为其积为相应根项平方的四分之一。左端展开后对 $\sqrt{A_xA_y}$ 取正的已有下、上端点 $K=4xyz$、$G_{xy}=xys+z(x-y)^2+z^3$：}{Here $J_x>0$. Upper-bound each right summand by the sum of $2x^2s$ and $2xyzJ_x/(y+z)^2$, whose product is one quarter of the squared summand. Expand the left square and bracket each $\sqrt{A_xA_y}$ by $K=4xyz$ and $G_{xy}=xys+z(x-y)^2+z^3$, using}
\begin{align*}
 G_{xy}^2-A_xA_y&=4z^4(x-y)^2,\\
 A_xA_y-K^2&=4xyzs[(y-z)^2+(z-x)^2]+s^2(y-z)^2(z-x)^2.
\end{align*}
\lang{因为 $(G-r)(r-K)/(G+K)=r-(r^2+GK)/(G+K)$，可用 $(A_xA_y+KG_{xy})/(G_{xy}+K)$ 下界交叉根。固定有理余项是}{Since $(G-r)(r-K)/(G+K)=r-(r^2+GK)/(G+K)$, use $(A_xA_y+KG_{xy})/(G_{xy}+K)$ to bound each cross root below. The fixed joint remainder is}
\begin{align*}
 &\cyc\left(A_x+2\frac{A_xA_y+KG_{xy}}{G_{xy}+K}
                 -2x^2s-\frac{2xyzJ_x}{(y+z)^2}\right)\\
 &\qquad=\frac{2(x-y)^2(y-z)^2(z-x)^2\,P_{12}}
 {(x+y)^2(y+z)^2(z+x)^2\prod_{\rm cyc}(G_{xy}+K)}.
\end{align*}
\lang{各分母在原域为正，$P_{12}$ 的系数见附录~\ref{app:c7-certs}。把左右两侧的界代回，这份均值证明就是：}{The divisors are positive, and Appendix~\ref{app:c7-certs} gives the coefficients of $P_{12}$. Substituting the bounds on both sides gives the mean-bound proof:}
\begin{align*}
 &\left(\cyc\sqrt{(y+z)[x(y+z)+(y-z)^2]}\right)^2\\
 &\ge\cyc\Biggl((y+z)[x(y+z)+(y-z)^2]+8xyz\\[-2pt]
 &\qquad\quad+2\frac{\begin{aligned}
  &4xyz(x+y+z)[(y-z)^2+(z-x)^2]\\[-2pt]
  &\quad+(x+y+z)^2(y-z)^2(z-x)^2
 \end{aligned}}
 {xy(x+y+z)+z(x-y)^2+z^3+4xyz}\Biggr)\\
 &\ge\cyc\left(2x^2(x+y+z)+\frac{2xyz[4x(x+y+z)+(y-z)^2]}{(y+z)^2}\right)\\
 &\overset{\text{AM--GM}}{\ge}\cyc\frac{4x\sqrt{xyz(x+y+z)[4x(x+y+z)+(y-z)^2]}}{y+z}.
\end{align*}
\lang{左侧的交叉项下界写成 $4xyz$ 加一个分式，正是上式第一步。若三坐标互异，余项正；若 $y=z$，右侧 $y$ 槽乘法配对的两项之差为 $4y^3(x-y)^2/(x+y)^2$，取等迫使 $x=y$。轮换并回代得仅等边三角形取等。这是左右端同时固定的证书。}{The cross-term lower bound in the first step is written as $4xyz$ plus a fraction. For distinct coordinates the remainder is positive. If $y=z$, the two paired terms in the right $y$-slot differ by $4y^3(x-y)^2/(x+y)^2$, so equality requires $x=y$. Rotation and substitution give equality only for equilateral triangles. This certificate fixes both sides of the comparison.}

\subsection{\lang{算例 C9：修订常数后的两步均值上界}{Case C9: two-step mean upper bound with the corrected constant}}\label{sec:c9-supp}
\lang{在闭单纯形 $a,b,c\ge0$、$a+b+c=1$ 上，考虑修订目标常数后的上界（原题录旧常数 $\sqrt{51}$ 在对角点 $(1/3,1/3,1/3)$ 即不成立）：}{On the closed simplex $a,b,c\ge0$, $a+b+c=1$, consider the upper bound with the corrected constant $\sqrt{57}$ (the archived constant $\sqrt{51}$ already fails at $(1/3,1/3,1/3)$):}
\[
 \cyc\sqrt{a^2+9b^2+9c^2-6ab+18bc+26ca}\le\sqrt{57}.
\]
\lang{齐次化至 $a,b,c\ge0$、$a+b+c>0$ 后，对三槽取同一个正种子 $s=\sqrt{57}(a+b+c)/3$。由于三个根底相加恰为恒等式 $19(a+b+c)^2$，逐槽 AM--GM 两步即闭合证明：}{After homogenizing to $a,b,c\ge0$ with $a+b+c>0$, choose the common positive seed $s=\sqrt{57}(a+b+c)/3$. Because the three radicands sum identically to $19(a+b+c)^2$, slotwise AM--GM closes the proof in two steps:}
\begin{align*}
 &\cyc\sqrt{a^2+9b^2+9c^2-6ab+18bc+26ca}\\
 &\overset{\text{AM--GM}}{\le}\frac12\cyc\left(
 \frac{\sqrt{57}}{3}(a+b+c)+
 \frac{3(a^2+9b^2+9c^2-6ab+18bc+26ca)}{\sqrt{57}(a+b+c)}\right)\\
 &=\sqrt{57}(a+b+c).
\end{align*}
\lang{各根底在非负象限均非负，例如第一项可写为 $(a-3b)^2+9c^2+18bc+26ca\ge0$；取 $a+b+c=1$ 即回到原题，对角点 $a=b=c=1/3$ 精确取等。}{Each radicand is manifestly nonnegative on the orthant---for example, the first equals $(a-3b)^2+9c^2+18bc+26ca\ge0$---and setting $a+b+c=1$ recovers the stated bound with equality at $a=b=c=1/3$.}

\subsection{\lang{算例 C10：无理边界与有理系数}{Case C10: rational coefficients at irrational boundary contact}}\label{sec:irrational}
\lang{考虑}{Consider}
\begin{equation}\label{eq:lower}
 \cyc\sqrt{\frac{x^2+256yz}{y^2+z^2}}\ge12,
 \qquad x,y,z\ge0,\quad xy+yz+zx>0.
\end{equation}
\lang{在合法边界 $(u,1,0)$ 上，$u>0$，令 $v=u+1/u$。根和 $R=v+16/\sqrt v$，且}{On the legal edge $(u,1,0)$, $u>0$, put $v=u+1/u$. The root sum is $R=v+16/\sqrt v$ and}
\[
 R-12=(\sqrt v-2)^2(\sqrt v+4)/\sqrt v.
\]
\lang{边界等号给 $u_0=2\pm\sqrt3$；因 $v'(u_0)\ne0$ 且 $R\to12$，平方缺口恰为二阶，满足定理~\ref{thm:contact} 的正根和条件。试 $w_x=x^2+pyz$ 及其轮换；接触处前三根为 $(u_0,u_0^{-1},8)$，前两权已为前两根的 $u_0$ 倍，第三权要求 $(p-8)u_0=0$。在 $u_0=2-\sqrt3$ 上，$p\in\mathbb Q$ 时对 $1,\sqrt3$ 逐基取零，得 $2(p-8)=-(p-8)=0$，即 $p=8$。}{Edge equality gives $u_0=2\pm\sqrt3$. Since $v'(u_0)\ne0$ and $R\to12$, the squared gap has order exactly two with the positive lower bound required by Theorem~\ref{thm:contact}. Try $w_x=x^2+pyz$ and rotate. At contact the roots are $(u_0,u_0^{-1},8)$, and the first two weights already equal their roots times $u_0$. The third gives $(p-8)u_0=0$. For rational $p$ at $u_0=2-\sqrt3$, equating the $1,\sqrt3$ components gives $2(p-8)=-(p-8)=0$, hence $p=8$.}

\lang{固定 $w_x=x^2+8yz$、$f_x=x^2+256yz$；原域至少两坐标正，故全部 $y^2+z^2,f_x,w_x$ 正，包括合法边界。以实际正因子 $f_xf_yf_z\cyc[(y^2+z^2)w_x^3/f_x]$ 乘 $H-144$ 得}{Fix $w_x=x^2+8yz$ and $f_x=x^2+256yz$. At least two coordinates are positive, so every $y^2+z^2,f_x,w_x$ is positive, including on the legal boundary. Multiply $H-144$ by the actual positive factor $f_xf_yf_z\cyc[(y^2+z^2)w_x^3/f_x]$ to obtain}
\begin{equation}\label{eq:lower-cert}
 (w_x+w_y+w_z)^3 f_xf_yf_z-144\cyc(y^2+z^2)w_x^3f_yf_z.
\end{equation}
\begin{align*}
 \left(\cyc\sqrt{\frac{x^2+256yz}{y^2+z^2}}\right)^2
 &\overset{\text{H\"older}}{\ge}
 \frac{(x^2+y^2+z^2+8xy+8yz+8zx)^3}
 {\displaystyle\cyc\frac{(y^2+z^2)(x^2+8yz)^3}{x^2+256yz}}\\
 &\ge 144.
\end{align*}
\lang{附录~\ref{app:c10-cert} 的四组恒等式证明最后一个不等号；开非负平方根即可。最后一组在内点严格正，故等号由边界公式给全。无理边界比值与有理系数相容，但组权的匹配不代替余项。}{The four groups of Appendix~\ref{app:c10-cert} certify nonnegativity. The last is positive in the interior, so the edge formula gives the entire equality set. Irrational contact ratios are compatible with rational coefficients, but matching does not replace the remainder.}

\subsection{\lang{算例 C11：初等对称比较的单组全域权障碍}{Case C11: an obstruction to global symmetric-function weights}}\label{sec:array}
\lang{令 $s=x+y+z>0$、$F=(xyz)^2/s^4$，$x,y,z\ge0$。考虑}{Let $s=x+y+z>0$ and $F=(xyz)^2/s^4$ for $x,y,z\ge0$. Consider}
\begin{equation}\label{eq:sf}
 \cyc\sqrt{(y-z)^2+F}\ge d=\frac{2\cyc x^3(x-z)}{x^3+y^3+z^3}+\frac{F}{2s}.
\end{equation}
\lang{由 $x^3z\le(3x^4+z^4)/4$ 求和，目标非负。用权 $w_x=|y-z|+F/(3s)$ 并轮换，和严格正且不小于 $d$：因为 $(x-z)+(y-x)+(z-y)=0$，由三角不等式每个绝对差至多为三个绝对差之和的一半（例如 $2|x-z|\le|x-y|+|y-z|+|z-x|$），故首项作为三个有向差加权均值的两倍，至多等于绝对差之和；且 $3F/(3s)\ge F/(2s)$。又 $|y-z|\le s$ 且 $F\le s^2$，故}{Summing $x^3z\le(3x^4+z^4)/4$ proves $d\ge0$. Use $w_x=|y-z|+F/(3s)$ and rotate. Their sum is positive and at least $d$: since $(x-z)+(y-x)+(z-y)=0$, the triangle inequality gives $2|x-z|\le|x-y|+|y-z|+|z-x|$ (and cyclically), so the first term of $d$---twice a weighted average of directed differences---is at most the sum of absolute differences, while $3F/(3s)\ge F/(2s)$. As $|y-z|\le s$ and $F\le s^2$,}
\[
 (y-z)^2+F-w_x^2=F\left(1-\frac{2|y-z|}{3s}-\frac{F}{9s^2}\right)\ge2F/9.
\]
\lang{归一后份额平方逐槽不超过原根底，故每个初等对称条件通过。六张闭排序片上各权有理，覆盖含并列位置的原域。此构造也容许逐槽直接相加；下述障碍问的是能否不分片而通过既定的和、积条件。}{After normalization the squared parts are bounded by the matched radicands, so every elementary-symmetric condition passes. The weights are rational on each of the six closed order regions, which cover the domain including ties. Termwise summation is also possible for these weights. The obstruction asks whether one can meet the specified sum and product conditions without partitioning.}
\begin{align*}
 &\cyc\sqrt{(y-z)^2+\frac{x^2y^2z^2}{(x+y+z)^4}}\\
 &\ge\cyc\left(|y-z|+\frac{x^2y^2z^2}{3(x+y+z)^5}\right)\\
 &\ge\frac{2}{x^3+y^3+z^3}\cyc x^3(x-z)+\frac{x^2y^2z^2}{2(x+y+z)^5}.
\end{align*}
\begin{proposition}\label{prop:sf}
\lang{式 \eqref{eq:sf} 不存在一组在整个正象限上无极点、非负且和为正的实有理权，使构造数组同时通过和与积的比较。}{No single tuple of regular nonnegative real rational weights with positive sum throughout the positive orthant can pass both sum and product tests for \eqref{eq:sf}.}
\end{proposition}
\begin{proof}
\lang{乘公共分母的平方把权改作多项式，拆份不变。沿 $(1,rt,t)$ 固定 $r>0$，$t\downarrow0$，目标 $d=2-2t+O(t^3)$，原根底和 $=2-2(r+1)t+O(t^2)$，原根底积除以 $t^2$ 趋于 $(r-1)^2$。取三权共同考虑的最低非零 $t$ 次，三个系数是非负多项式，其和只在有限个正方向可能为零。其余方向上，拆份极限的和为 $2$、平方和至多 $2$，且积为零，只能是 $(0,1,1)$ 的排列。三个首系数的积因而恒零；同一个槽在所有非例外方向趋零。}{Multiply by a common squared denominator to make the weights polynomials without changing the split. Along $(1,rt,t)$ with fixed $r>0$ and $t\downarrow0$, the target is $d=2-2t+O(t^3)$, the sum of the radicands is $2-2(r+1)t+O(t^2)$, and their product divided by $t^2$ tends to $(r-1)^2$. At the lowest nonzero power of $t$ among the weights the three coefficients are nonnegative polynomials in $r$, and their sum can vanish in only finitely many positive directions. Elsewhere the limiting parts sum to $2$, have squared sum at most $2$ and product zero, so are a permutation of $(0,1,1)$. The product of the three leading coefficients is identically zero. Thus the same slot tends to zero in all nonexceptional directions.}

\lang{该槽的份除以 $t$ 的极限 $h(r)$ 为非负有理函数，是两倍下一阶系数除以首系数和。另两份的平方和至少为 $(2-(2+h(r))t+O(t^2))^2/2$，与原根底和比较即 $h(r)\ge r-1$；由积比较则 $h(r)^2\le(r-1)^2$。故在非例外的 $r>1$ 上 $h(r)=r-1$。清分母所得多项式恒等式迫使非例外的 $0<r<1$ 也取负值，矛盾。}{The part in that slot divided by $t$ has limit $h(r)\ge0$, a rational function equal to twice the next coefficient divided by the leading sum. The other two squared parts sum to at least $(2-(2+h(r))t+O(t^2))^2/2$. Comparison with the radicand sum gives $h(r)\ge r-1$; the product test gives $h(r)^2\le(r-1)^2$. Thus $h(r)=r-1$ for nonexceptional $r>1$. Clearing denominators gives a polynomial identity that would force a negative value for nonexceptional $0<r<1$, a contradiction.}
\end{proof}
\lang{三槽移位乘积序在趋零与趋无穷极限中分别蕴含积与和比较，故同受该模型障碍。}{The zero and infinity limits of the ternary shifted-product test imply the product and sum tests respectively, so it shares this obstruction in the stated model.}

\section{\lang{按算例编号排列的精确可复核证书}{Exact verifiable certificates ordered by case number}}\label{app:certs}
\lang{本附录集中列出正文及附录~\ref{app:supp} 全部算例的精确多项式恒等式与有限系数表，按算例编号顺序排列。$\orb$ 表示对所标整个项作所有不同的变量置换，重复项只计一次。凡以整数生成公式、完整代换与非零系数统计表示的证书，均无需运行参数搜索或 SOS：按三元指数相加并在整数环内展开相减、去掉零项即可逐项复核；报告中「最小」指所有非零系数中的最小值，其余位置均为零。}{This appendix collects all exact polynomial identities and finite coefficient tables for the main text and Appendix~\ref{app:supp}, ordered by case number. Here $\orb$ denotes the sum of distinct variable permutations of the full indicated term, counting repeats once. Certificates given by integer generating formulas, explicit substitutions and nonzero coefficient statistics require no parameter search or SOS: expand and subtract in exact integer arithmetic and discard zeros; every reported minimum is over nonzero coefficients, with all other positions zero.}

\subsection{\lang{算例 C2：十二次余项的分层证书与旧 25 项分拆}{Case C2: degree-twelve layered certificate and historical 25-term decomposition}}\label{app:layers}
\lang{为复算 C2，以下简记 $S=a+b+c$、$G_a=41905a^2+746496bc$、$Q_a=b^2+bc+c^2$、$W_a=8aS+9bc$。左侧平方根和的 Hölder 下界记为 $H$。其分母严格正，清分母得到}{To check C2, write $S=a+b+c$, $G_a=41905a^2+746496bc$, $Q_a=b^2+bc+c^2$, and $W_a=8aS+9bc$. Denote the H\"older lower bound on the squared root sum by $H$. Its denominator is positive, and clearing it gives}
\begin{align}
 H-250206^2&=\frac{N_3}{S^2\cyc Q_aG_aW_a^3},\label{eq:grotex-gap}\\
 N_3&=(\cyc G_aW_a)^3-250206^2 S^2\cyc Q_aG_aW_a^3.\label{eq:grotex-cert}
\end{align}
\lang{分子是对称式，故只须验一个排序区域。对式 \eqref{eq:grotex-cert} 取排序代换 $(a,b,c)=(u+v+w,v+w,w)$，令 $u,v,w\ge0$。第零层为}{The numerator is symmetric, so one ordering suffices. In \eqref{eq:grotex-cert} set $(a,b,c)=(u+v+w,v+w,w)$ with $u,v,w\ge0$. The zeroth layer is}
\[
 512(17u^2-13uv-13v^2)^2\sum_{i=0}^{8}d_i u^{8-i}v^i .
\]
\begin{center}
\begin{tabular}{@{}rr@{\qquad}rr@{}}
\toprule
$i$&$d_i$&$i$&$d_i$\\\midrule
0&254624208625&5&1771369420993768\\
1&4208788389625&6&2138956445753272\\
2&38880313065805&7&1327285690361728\\
3&217370959563040&8&331821422590432\\
4&810576677898652&&\\\bottomrule
\end{tabular}
\end{center}
\lang{其余层的全部数据由以下有限整数公式给出，不需求解或再构权。先令 $p_{i j k}$ 为式 \eqref{eq:grotex-cert} 右端的 $a^ib^jc^k$ 系数（$i+j+k=12$）。展开这两个固定乘积即可取得它们。对 $1\le m\le12$、$0\le h\le12-m$，层 $w^m$ 中 $u^h v^{12-m-h}$ 的系数为}{The full data for the other layers are given by the following finite integer formula, with no solver or weight search. Let $p_{i j k}$ be the coefficient of $a^ib^jc^k$ on the right of \eqref{eq:grotex-cert}, where $i+j+k=12$, obtained by expanding the two fixed products there. For $1\le m\le12$, $0\le h\le12-m$, the coefficient of $u^h v^{12-m-h}$ in layer $w^m$ is}
\begin{equation}\label{eq:grotex-layer-coef}
 \sum_{i+j+k=12} p_{ijk}\binom{i}{h}\binom{i+j-h}{12-m-h} .
\end{equation}
\lang{遇 $i<h$ 该项略去，其余越界二项式取零。这是先从 $a^i$ 选 $u$，再从余下的 $(v+w)^{i+j-h}$ 选 $v$。同一公式取 $m=0$ 给出最低层，将上式的平方乘积展开即可逐系数核对。下表对每层列出全部 $13-m$ 个候选系数的最小值，它们均为正。}{Omit terms with $i<h$ and treat remaining out-of-range binomial coefficients as zero. This selects $u$ first from $a^i$, then $v$ from $(v+w)^{i+j-h}$. The same formula at $m=0$ gives the constant layer, which can be checked coefficient by coefficient against the factored product above. The table gives the minimum over all $13-m$ coefficient positions in each layer; all are positive.}
\begin{center}
\begin{tabular}{@{}rr@{\qquad}rr@{}}
\toprule
$m$&\lang{最小系数}{Minimum coefficient}&$m$&\lang{最小系数}{Minimum coefficient}\\\midrule
1&678172228232832000&7&243007152138213458935500\\
2&12093867418503510720&8&913001486012508747018285\\
3&107287604343648691200&9&1885602731564555987992272\\
4&917158479963395628888&10&2179839644639415178745787\\
5&4428961168887035301960&11&1327300505802493232508828\\
6&34880481168611466306969&12&331825126450623308127207\\\bottomrule
\end{tabular}
\end{center}
\lang{因此最低层非负，以上各层乘 $w^m$ 亦非负。最低层的平方因子正是 $17a^2-47ab+17b^2$ 在 $c=0$ 及排序代换下的像。最高层保证 $w>0$ 时严格。}{Thus the constant layer is nonnegative, as are all higher layers after multiplication by $w^m$. The squared boundary factor is exactly the image of $17a^2-47ab+17b^2$ at $c=0$ in the ordered coordinates. The highest layer ensures strict positivity when $w>0$.}

\phantomsection\paragraph{\lang{独立历史证书：25 项轨道分拆。}{Independent historical certificate: 25-term orbit decomposition.}}\label{app:grotex}
\lang{这里记 $F(a,b)=17a^2-47ab+17b^2$。各代表式中 $u=b+c$、$v=bc$，置换也作用于两者；七组大小为 $3,6,3,6,3,3,1$，共 $25$ 项。}{Here $F(a,b)=17a^2-47ab+17b^2$. Within each representative let $u=b+c$ and $v=bc$; permutations act on both. The orbit sizes are $3,6,3,6,3,3,1$, giving 25 terms.}
\begin{equation}\label{eq:grotex-orbits}
 N_3=\orb T_1+\orb T_2+\orb T_3+\orb T_4+\orb T_5+\orb T_6+T_7.
\end{equation}
\begin{align*}
 T_1={}&112774736000\,a^4\bigl[578a^4-1649a^3u+a^2(753u^2+2810v)\\
      &\qquad{}-a(145u^3+1016uv)+34u^4-190u^2v+756v^2\bigr]^2,\\[3pt]
 T_2={}&\frac{16ab^2}{214725393809}
      \bigl(109039558045704681877667a+52704540304371902864000b\bigr)\\
      &\qquad{}\times [F(a,b)-3bc+c^2]^4,\\[3pt]
 T_3={}&\frac{a^2b^2}{478193452012643}
      \bigl(5223605568992826929979369136496ab\\
      &\qquad{}+129099996075689398008661587831547c^2\bigr)\\
      &\qquad{}\times(a-b)^2[2F(a,b)-3c(a+b)+2c^2]^2,\\[3pt]
 T_4={}&\frac{14712337173166096658907124}{214725393809}\,a^2bc
      [F(a,b)-3bc+c^2]^2\\
      &\qquad{}\times [16a^2-47ab+3ac+44bc-16c^2]^2,\\[3pt]
 T_5={}&\frac{4a}{214725393809}\,(b-c)^2
      \bigl(538736933307231619738733256a^3\\
      &\qquad{}+3905362440176765235298087084a(b^2+c^2)\\
      &\qquad{}+20522454180472109428156582831vu\bigr)\\
      &\qquad{}\times[17a^3-47a^2u+17au^2+26av-16vu]^2,\\[3pt]
 T_6={}&\frac{2324845243336487008893365564}{214725393809}\,a^2bc(b-c)^2\\
      &\qquad{}\times[a^3+4a^2u-199au^2+936av+68u^3-324uv]^2,\\[3pt]
 T_7={}&\frac{abc}{478193452012643}\sum_{(i,j,k)} d_{ijk}\orb a^ib^jc^k.
\end{align*}
\begin{center}
\begin{tabular}{@{}lr@{}}
\toprule
$(i,j,k)$ & $d_{ijk}$\\\midrule
$(7,1,1)$ & $260788510275278438946251429690526408$\\
$(5,4,0)$ & $535587581509489196124434393998176432$\\
$(5,3,1)$ & $1434197389026930415851858236498786077$\\
$(5,2,2)$ & $6299473774588533063729545783623484243$\\
$(4,4,1)$ & $9034233536836442566259566589882338568$\\
$(4,3,2)$ & $10877737894548247582968645780964482221$\\
$(3,3,3)$ & $34806194673041185546256356596590822064$\\\bottomrule
\end{tabular}
\end{center}

\subsection{\lang{算例 C3：Cauchy 八次分拆与对称函数三份平方证书}{Case C3: Cauchy degree-eight decomposition and three symmetric-function certificates}}\label{app:chen-squares}
\paragraph{\lang{倒数二次 Cauchy 权的八次分拆。}{Degree-eight decomposition for the reciprocal quadratic Cauchy weights.}}
\lang{只为通分，记 $D_x=8636(y^2+z^2)+17065x(y+z)$，其余两项轮换。第~\ref{sec:chen} 节第一个差乘以正数 $19600D_xD_yD_z$ 后为}{For clearing denominators only, write $D_x=8636(y^2+z^2)+17065x(y+z)$ and rotate. Multiplying the first gap of Section~\ref{sec:chen} by $19600D_xD_yD_z>0$ gives}
\begin{multline}\label{eq:chen-cert}
 33732743(x+y+z)^2D_xD_yD_z\\
 {}-19600(D_xD_y+D_yD_z+D_zD_x)\cyc(578x^2+1143yz)D_x.
\end{multline}
\lang{它等于下列五组之和，组大小为 $6,3,1,6,3$。}{It equals the sum of the following five groups, of sizes $6,3,1,6,3$.}
\begin{align*}
 &\frac{26204112153149401291174015859}{473314567502298340000}\orb xy
 \bigl[(51x-89y+51z)\\[-2pt]
 &\qquad\times(969x^2-7862xy+5508xz+969y^2+5508yz-5261z^2)\bigr]^2,\\[3pt]
 &\frac{3152319795601592099355239835539}{845204584825532750}\orb x^2\\[-2pt]
 &\qquad\times\bigl[(y-z)(51x-19y-19z)(89x-51y-51z)\bigr]^2,\\[3pt]
 &\frac{91410943115005521367330851681}{60371756058966625}xyz(x+y+z)\\[-2pt]
 &\qquad\times\bigl[6477(x^2+y^2+z^2)-6646(xy+yz+zx)\bigr]^2,\\[3pt]
 &\frac{226138171651058336462763202523}{1419943702506895020000}\orb xy\\[-2pt]
 &\qquad\times\bigl[(19x-51y+19z)(51x-89y+51z)(89x-51y-51z)\bigr]^2,\\[3pt]
 &\frac{1}{5071227508953196500}\orb\bigl(7012478551001348840583060280045x^2z^2\\[-2pt]
 &\qquad{}+940045300585401843535833588484(x+z)y^3\\[-2pt]
 &\qquad{}+4321781928478915003119830756816xy^2z\bigr)\\[-2pt]
 &\qquad\times\bigl[(19x-51y+19z)(51x-89y+51z)\bigr]^2.
\end{align*}

\paragraph{\lang{二次对称函数代理的三份加权平方证书。}{Three weighted-square certificates for the quadratic symmetric-function proxy.}}
\lang{本段记 $D=12468820$，将式 \eqref{eq:chen-sf-u} 的方括号记为 $V_x$；两组根底分别为 $A_x=(578x^2+1143yz)(x+y+z)^2$ 和 $B_x=527V_x^2/D^2$，下标轮换成数组 $A,B$。清去正的常数分母，得到整数多项式}{Locally set $D=12468820$ and denote the bracket in \eqref{eq:chen-sf-u} by $V_x$. The radicands $A_x=(578x^2+1143yz)(x+y+z)^2$ and $B_x=527V_x^2/D^2$ give the two arrays $A,B$ by rotation. Clearing positive constant denominators gives the integer polynomials}
\[
 G_j=e_j(527V_x^2,527V_y^2,527V_z^2)
       -e_j(D^2A_x,D^2A_y,D^2A_z)
     =D^{2j}\bigl(e_j(B)-e_j(A)\bigr),\qquad j=1,2,3.
\]
\lang{令 $c_j$ 为 $G_j$ 的整数系数的正最大公因子。下表的对称轨道加权平方项直接分拆 $G_j/c_j$，不先乘任何变量多项式。}{Let $c_j$ be the positive greatest common divisor of the integer coefficients of $G_j$. The symmetric-orbit weighted squares below decompose $G_j/c_j$ directly, without multiplying it by any polynomial in the variables.}
\begin{center}\small
\begin{tabular}{@{}rrrrrr@{}}
\toprule
$j$ & \lang{次数}{Degree} & $c_j$ & \lang{$S_3$ 轨道数}{$S_3$ orbits} & \lang{展开平方项数}{Weighted squares} & \lang{最大系数位数（权分式 / 平方底）}{Max digits (wt.\ / base)}\\\midrule
1&4&5421249&3&7&$5/1$ \lang{与}{and} $4$\\
2&8&317444247&8&20&$80/59$ \lang{与}{and} $11$\\
3&12&167293118169&17&31&$165/135$ \lang{与}{and} $14$\\\bottomrule
\end{tabular}
\end{center}
\lang{特别地，第一份四次余项 $G_1/c_1$ 的完整精确恒等式仅含公分母为 $3$、四位整数系数的三组轮换纯平方（共 $1+3+3=7$ 项）：}{In particular, the full exact decomposition of the quartic gap $G_1/c_1$ consists of just three cyclic pure-square orbits ($1+3+3=7$ squares) with common denominator $3$ and four-digit integer coefficients:}
\begin{align*}
 \frac{G_1}{5421249}
 &=\frac{527}{3}\bigl[6477(x^2+y^2+z^2)-6646(xy+yz+zx)\bigr]^2\\
 &\quad+43610\cyc\bigl[102z^2-89z(x+y)-51(x^2+y^2)+178xy\bigr]^2\\
 &\quad+\frac{43610}{3}\cyc\bigl[(x-y)(51x+51y-89z)\bigr]^2.
\end{align*}
\lang{可直接手算核对：在非对角内点取等处 $(38,51,51)$ 及其三个置换上，上式三组平方底数同时精确消失。随稿附带目录中的文件 \path{anc/radical_rationalization_v30_chen_sos.mpl} 给出全部三份对称函数分拆（$7,20,31$ 项）及上一段倒数二次 Cauchy 八次分拆（式~\eqref{eq:chen-cert}，$5$ 轨道 $19$ 项）与命题~\ref{prop:chen-degree} 两种一次权排除值的完整精确数据。复核程序不加载任何求解器，从头核查比较根总和与非负系数、各平方项的正有理系数与多项式权、公因子 $c_j$、每条展开恒等式以及下述三区域替代证明。}{Direct substitution confirms that all three squared bases vanish simultaneously at every permutation of the interior equality point $(38,51,51)$. The accompanying ancillary file \path{anc/radical_rationalization_v30_chen_sos.mpl} contains the full exact data for all three symmetric-function decompositions ($7,20,31$ terms) together with the $19$-term Cauchy decomposition~\eqref{eq:chen-cert} and the exact linear-family obstruction values of Proposition~\ref{prop:chen-degree}. Without loading any solver, the script verifies the comparison roots, positive weights, exact contents $c_j$, every polynomial identity, and the alternative three-chart proof below.}

\paragraph{\lang{另一个证法：排序区域上的非负系数。}{Alternative proof: nonnegative coefficients on ordered regions.}}
\lang{也可不用平方分拆而直接检查 $G_j$ 的系数。记排序坐标为 $(x,x+d,x+e)$，其中 $0\le d\le e$。使用三个闭区域：}{An independent proof uses coefficient checks instead of the square decompositions. Write one ordering as $(x,x+d,x+e)$ with $0\le d\le e$. Use three closed regions:}
\[
\begin{array}{c|ccc}
 &x&d&e\\\hline
 1&38(u+v+w)&13u&13(u+v)\\
 2&38(u+v)&13u&13(u+v)+w\\
 3&38u&13u+v&13u+v+w
\end{array}
\qquad (u,v,w\ge0).
\]
\lang{它们依次覆盖 $e\le13x/38$、$d\le13x/38\le e$、$13x/38\le d$，逆由表中三行逐个解出，非负性正是相应的三个序条件。全对称性允许只核一种排序。在每图按 $u$ 的幂取二元系数层。除下表列出的层之外，直接查系数；对所列层先分别代 $(v,w)=(m v'+w',m w')$ 和 $(v,w)=(v',m v'+w')$，覆盖 $w\le mv$ 和 $w\ge mv$。}{They cover $e\le13x/38$, $d\le13x/38\le e$, and $13x/38\le d$, respectively. Solving each row gives a nonnegative inverse precisely under the corresponding order conditions. Symmetry permits a single ordering. On each chart collect powers of $u$ and check the binary coefficient layers directly, except for those below. For those layers substitute $(v,w)=(m v'+w',m w')$ and $(v,w)=(v',m v'+w')$, covering $w\le mv$ and $w\ge mv$.}
\[
\begin{array}{ccc|c}
\text{\lang{图}{Chart}}&j&\text{\lang{层次}{Layer}}&m\\\hline
1&1&0&1\\
2&1&1,2&2\\
2&2&5,6&1
\end{array}
\qquad
\begin{array}{c|rrr}
 &j=1&j=2&j=3\\\hline
 1&17&42&88\\
 2&19&49&88\\
 3&12&42&88
\end{array}
\]
\lang{右表列出各图的非零系数个数，所列系数均为正整数。九格中最小的系数为 $40170085552392624$。因此三条差均非负，乘以共同正尺度 $D^{2j}$ 不改变符号。}{The right table gives the post-substitution nonzero coefficient counts; every entry counted is a positive integer. The smallest coefficient over the nine cells is $40170085552392624$. Thus each of the three obligations holds; the common scale $D^{2j}>0$ does not affect its sign.}

\subsection{\lang{算例 C4：有理余项}{Case C4: the rational remainder}}\label{app:c4-cert}
\lang{为清分母，记 $D_x=(x+y+z)^2+x^2+8yz$，余两式轮换。第~\ref{sec:mean} 节第二个差乘以正数 $D_xD_yD_z$ 后为}{To clear denominators, write $D_x=(x+y+z)^2+x^2+8yz$ and rotate. Multiplying the second gap in Section~\ref{sec:mean} by $D_xD_yD_z>0$ gives}
\begin{equation}\label{eq:mean-shapiro}
 2(x+y+z)\cyc xD_yD_z-D_xD_yD_z.
\end{equation}
\lang{无需对变量排序：将式~\eqref{eq:mean-shapiro} 乘以正因子 $x+y+z>0$，在原坐标 $(x,y,z)$ 下直接恒等于以下六组一位系数因式分解轮换加权平方之和（公分母为 $12$）：}{No variable sorting is needed: multiplying~\eqref{eq:mean-shapiro} by $x+y+z>0$ yields an exact six-group cyclic weighted-square identity directly in $(x,y,z)$ with single-digit factored bases and common denominator $12$:}
\begin{align*}
 &(x+y+z)\Bigl[2(x+y+z)\cyc xD_yD_z-D_xD_yD_z\Bigr]\\
 &\quad=4\cyc x(y-z)^4(y+z)^2
  +\frac{157}{4}\cyc x^3(y-z)^2(x+y+z)^2\\
 &\qquad+\frac{47}{4}\cyc x(y-z)^2(x^2+yz)^2
  +\frac{29}{4}\cyc x(y-z)^2(xy+yz+zx)^2\\
 &\qquad+\frac{113}{6}xyz\cyc(2xy-xz-yz)^2
  +\frac{74}{3}xyz\cyc(x+y-2z)^2(x+y+z)^2.
\end{align*}
\lang{因 $x,y,z>0$，右端每项均非负，且前四组在任意两坐标不等时严格正，故非负性与等号条件 $x=y=z$ 一目了然。作为独立交叉验证，式~\eqref{eq:mean-shapiro} 在排序代换 $(u,u+v,u+v+w)$（$u>0,v,w\ge0$）上亦展开为下列五组全正项之和：}{On $x,y,z>0$ every group is nonnegative and the first four vanish only when $x=y=z$. As an independent check, on $(u,u+v,u+v+w)$ with $u>0,v,w\ge0$, \eqref{eq:mean-shapiro} also expands into the five positive groups below:}
\begin{align*}
 &792u^4(v^2+vw+w^2)\\
 &+u^3(2408v^3+3612v^2w+2724vw^2+760w^3)\\
 &+u^2(2628v^4+5256v^3w+4080v^2w^2+1452vw^3+156w^4)\\
 &+u(1192v^5+2980v^4w+2704v^3w^2+1076v^2w^3+176vw^4+8w^5)\\
 &+180v^6+540v^5w+603v^4w^2+306v^3w^3+67v^2w^4+4vw^5 .
\end{align*}

\subsection{\lang{算例 C6：两步均值与排序核验}{Case C6: two mean updates and ordered checks}}\label{app:c6-check}
\lang{仅在此处记第一根的根底为 $A_x=(x-3y+3z)^2+12xz+4yz$，种子为 $b=\sqrt{17}(x+y+z)/3$。两步所给的调和下界是}{Locally write $A_x=(x-3y+3z)^2+12xz+4yz$ for the first radicand and $b=\sqrt{17}(x+y+z)/3$ for the seed. The two-step harmonic lower bound is}
\[
 \frac{4bA_x(A_x+b^2)}{A_x^2+6b^2A_x+b^4}.
\]
\lang{分母严格正；检验该分式平方不超过 $A_x$，用的是恒等式}{Its denominator is positive. To check that its square is at most $A_x$, use}
\[
 A_x(A_x^2+6b^2A_x+b^4)^2-[4bA_x(A_x+b^2)]^2=A_x(A_x-b^2)^4.
\]
\lang{要证三项下界的和至少为 $3b$，代 $X_x=9A_x$、$C=17(x+y+z)^2$、$D_x=X_x^2+6CX_x+C^2$，除以 $b>0$，再乘正数 $D_xD_yD_z$，得到}{To prove that their sum is at least $3b$, set $X_x=9A_x$, $C=17(x+y+z)^2$, and $D_x=X_x^2+6CX_x+C^2$. Divide by $b>0$ and multiply by $D_xD_yD_z>0$ to get}
\begin{equation}\label{eq:j16-proof}
 \cyc 4X_x(X_x+C)D_yD_z-3D_xD_yD_z\ge0.
\end{equation}
\lang{对式 \eqref{eq:j16-proof} 使用 $(x,y,z)=(u,u+v,u+v+w)$ 及 $(u,u+v+w,u+v)$，$u>0,v,w\ge0$，轮换后覆盖六种排列（包括并列）。代入实际 $X_i,C,D_i$，每图均有 $88$ 个非零系数，最小 $567383304192$，无负系数，两图均含 $u^{10}v^2,u^{10}w^2$，这还给出正域内的严格性。}{For \eqref{eq:j16-proof} use $(x,y,z)=(u,u+v,u+v+w)$ and $(u,u+v+w,u+v)$, $u>0,v,w\ge0$. Their cyclic rotations cover all six orderings including ties. Substitute the actual $X_i,C,D_i$. Both charts have $88$ nonzero coefficients, minimum $567383304192$, with no negative coefficient. Both contain $u^{10}v^2$ and $u^{10}w^2$, proving strictness off the diagonal in the positive domain.}

\subsection{\lang{算例 C7：均值余项与双侧联合余项}{Case C7: triangle mean residual and joint Cauchy--H\"older remainder}}\label{app:c7-certs}
\paragraph{\lang{均值证明的十二次余项 $P_{12}$。}{Degree-twelve residual $P_{12}$ for the mean proof.}}
\lang{在附录~\ref{app:nagel} 中记 $P_{12}=\sum c\orb x^iy^jz^k$，下表给出全部系数（$17$ 轨道、$82$ 单项式）。}{In Appendix~\ref{app:nagel}, write $P_{12}=\sum c\orb x^iy^jz^k$. The table gives all coefficients (17 orbits, 82 monomials).}
\begin{center}
\begin{tabular}{@{}rr@{\qquad}rr@{}}
\toprule
$(i,j,k)$&$c$&$(i,j,k)$&$c$\\\midrule
$(10,2,0)$&1&$(7,4,1)$&173\\
$(10,1,1)$&2&$(7,3,2)$&409\\
$(9,3,0)$&6&$(6,6,0)$&30\\
$(9,2,1)$&22&$(6,5,1)$&226\\
$(8,4,0)$&16&$(6,4,2)$&665\\
$(8,3,1)$&85&$(6,3,3)$&942\\
$(8,2,2)$&142&$(5,5,2)$&750\\
$(7,5,0)$&26&$(5,4,3)$&1310\\
$(4,4,4)$&1600&&\\\bottomrule
\end{tabular}
\end{center}

\paragraph{\lang{双侧联合证明的 27 次余项。}{Degree-27 remainder for the joint Cauchy--H\"older proof.}}
\lang{只在本段简记 $S=x+y+z$，$T_x=(y+z)[x(y+z)+(y-z)^2]$，$Q_x=x(y+z)+y^2-yz+z^2$，$J_x=4xS+(y-z)^2$。将式 \eqref{eq:joint-nagel} 中间两行的有理式分别记为 $H,U$，并令}{Locally write $S=x+y+z$, $T_x=(y+z)[x(y+z)+(y-z)^2]$, $Q_x=x(y+z)+y^2-yz+z^2$, and $J_x=4xS+(y-z)^2$. Denote the two rational expressions in the middle of \eqref{eq:joint-nagel} by $H,U$, and set}
\[
 N=\cyc T_x Q_y Q_z,\qquad B=\cyc T_x^2 Q_y^3 Q_z^3,
 \qquad E=(x+y)^2(y+z)^2(z+x)^2 .
\]
\lang{$B,E$ 严格正，$H=N^3/B$。实际的 $BE(H-U)$ 是以下整数多项式：}{Both $B,E$ are positive, and $H=N^3/B$. The actual $BE(H-U)$ is the integer polynomial}
\[
 N^3E-B\cyc\left(2x^2SE+2xyz J_x(x+y)^2(z+x)^2\right).
\]
\lang{这是对称式。代 $(u,u+v,u+v+w)$ 后，次数 $27$，有 $373$ 个非零系数，全正，最小为 $4$；$u^{23}v^4$ 与 $u^{23}w^4$ 的系数都是 $746496$。这两个单项式足以证明所有非对角正点的联合余项严格为正；对角取等由原式直接复核。}{This is symmetric. Under $(u,u+v,u+v+w)$ it has degree $27$ and $373$ nonzero coefficients, all positive with minimum $4$. The coefficients of $u^{23}v^4$ and $u^{23}w^4$ are both $746496$. These two monomials give strictness at every positive point off the diagonal; check diagonal equality in the original expression.}

\subsection{\lang{算例 C10：系数 256 下界的十二次分拆}{Case C10: degree-twelve completion for the coefficient-256 lower bound}}\label{app:c10-cert}
\lang{式 \eqref{eq:lower-cert} 为下列四组之和，大小 $6,3,6,1$。}{Expression \eqref{eq:lower-cert} is the sum of the following four groups, of sizes $6,3,6,1$.}
\begin{align*}
 &32768\orb xyz^2(x^2-4xz+y^2-3yz+z^2)^4,\\[3pt]
 &\frac18\orb xy^2z^2(26803201x+807936y+807936z)\\[-2pt]
 &\qquad\times\bigl[(y-z)(2x^2-xy-xz+2y^2-8yz+2z^2)\bigr]^2,\\[3pt]
 &\frac1{128}\orb xy^2\bigl(258670592x^4z+524288x^3y^2+32768x^2y^3\\[-2pt]
 &\qquad+16610214535x^2z^3+29987153113xyz^3+2359296yz^4\bigr)\\[-2pt]
 &\qquad\times\bigl[x^2-4xy+xz+y^2-3yz+z^2\bigr]^2,\\[3pt]
 &\frac{xyz}{16}\Bigl(150175744\orb x^5y^4+202994114438\orb x^5y^2z^2\\[-2pt]
 &\qquad+69338467702\orb x^4y^4z+430838326071\orb x^4y^3z^2
   +960120874026x^3y^3z^3\Bigr).
\end{align*}

\subsection{\lang{算例 C13、C15：两根分组证明与闭域核验}{Cases C13 and C15: two-root comparison and closed-domain check}}\label{app:cusp-check}
\lang{本节的简写只用于核验两题的第二步。第一根的根底写成 $F$，另两根的根底为 $A,B$，齐次目标为 $D$。对 C13 取 $s=|3a-c|$、$L=3a+c+13b/3$、$D=(1+\sqrt{10})(a+b+c)$；对 C15 取 $s=|3a-b|$、$L=3a+b+17c$、$D=(\sqrt7+\sqrt{22}/2)(a+b+c)$。两个例子的三个根底均按各自原式的轮换顺序取值。记}{These abbreviations are local to the second step of the two proofs. Write $F$ for the first radicand, $A,B$ for the other two and $D$ for the homogeneous target. For C13 take $s=|3a-c|$, $L=3a+c+13b/3$, and $D=(1+\sqrt{10})(a+b+c)$. For C15 take $s=|3a-b|$, $L=3a+b+17c$, and $D=(\sqrt7+\sqrt{22}/2)(a+b+c)$. In each case use the three radicands in their original cyclic order. Set}
\begin{equation}\label{eq:cusp}
 Q=L+s>0,\qquad P=F+Ls,\qquad g=P/Q,\qquad T=D-g.
\end{equation}
\lang{第一根的下界正是 $g=s+(F-s^2)/(L+s)$。由 $FQ^2-P^2=(F-s^2)(L^2-F)\ge0$ 也可核对 $0\le g\le\sqrt F$。C13 若在第一项也使用调和下界，则 $2gF/(F+g^2)\ge g$，且不超过 $\sqrt F$；在 $g=0$ 时直接用零，避免除以零。两题均只需证明剩下两根之和至少为 $T$。以下分组证书检验}{The first lower bound is $g=s+(F-s^2)/(L+s)$. The identity $FQ^2-P^2=(F-s^2)(L^2-F)\ge0$ also checks $0\le g\le\sqrt F$. If a harmonic bound is used on the first term of C13 as well, $2gF/(F+g^2)\ge g$ and does not exceed $\sqrt F$; at $g=0$ use zero rather than divide. In either case the other two roots must add to at least $T$. The grouped certificate checks}
\begin{equation}\label{eq:cusprem}
 K=4AB-(T^2-A-B)^2,\qquad
 Q^4K=4ABQ^4-\big[(DQ-P)^2-(A+B)Q^2\big]^2\ge0.
\end{equation}
\lang{如果 $T\le0$，两根非负即足够；如果 $0<T\le\max(\sqrt A,\sqrt B)$，单根就够，C13 也可用 $T$ 作该根的调和种子。否则 $T^2>A,B$，由 $K\ge0$ 得 $A,B>0$（其中一个为零会迫使 $T^2=A+B$）。在这一分支取}{If $T\le0$, nonnegativity suffices. If $0<T\le\max(\sqrt A,\sqrt B)$, one root suffices, and C13 can also use $T$ as the harmonic seed for that root. Otherwise $T^2>A,B$, and $K\ge0$ implies $A,B>0$ (a zero would force $T^2=A+B$). On this branch put}
\begin{equation}\label{eq:twoweights}
 u_1=\frac{T^2+A-B}{2T},\qquad u_2=\frac{T^2+B-A}{2T},\qquad
 u_1+u_2=T,\quad A-u_1^2=B-u_2^2=\frac{K}{4T^2}.
\end{equation}
\lang{两权均正。C13 的调和下界 $2u_1A/(A+u_1^2)$ 至少等于 $u_1$，因为两者之差为 $u_1(A-u_1^2)/(A+u_1^2)$；另一个同理。C15 则用两项 Hölder：}{Both weights are positive. For C13 the harmonic lower bound $2u_1A/(A+u_1^2)$ is at least $u_1$, since the difference is $u_1(A-u_1^2)/(A+u_1^2)$; likewise for the other term. C15 uses two-term H\"older instead:}
\begin{align*}
 T^3-T^2(u_1^3/A+u_2^3/B)&=\tfrac14K(u_1/A+u_2/B)\ge0,\\
 (\sqrt A+\sqrt B)^2&\ge \frac{(u_1+u_2)^3}{u_1^3/A+u_2^3/B}\ge T^2.
\end{align*}
\lang{两条方法分别完成正文的最后一步。若 $K>0$，则 $4AB>(T^2-A-B)^2$，故两根之和严格大于 $T$；此结论也涵盖上述零界和单根分支。下面核验清分母后的式子及其零点。}{The two methods justify the final steps in the text. If $K>0$, then $4AB>(T^2-A-B)^2$, so the sum of the two roots is strictly greater than $T$. This covers the zero and single-root branches as well. We now check the cleared polynomial and its zero set.}

\paragraph{\lang{三个闭区域覆盖最小坐标的情形。}{Three closed regions cover the minimum-coordinate case.}}
\lang{取 $(X,Y,Z)=(a,c,b)$ 或 $(a,b,c)$，分别对应 C13、C15。轮换可令 $Z$ 最小；设 $(X,Y,Z)=(t+d,t+e,t)$，$t,d,e\ge0$。下表是三张非负图；最后一列给出实际 $s$。}{Take $(X,Y,Z)=(a,c,b)$ or $(a,b,c)$ for C13 and C15, respectively. Rotate so $Z$ is smallest; write $(X,Y,Z)=(t+d,t+e,t)$ with $t,d,e\ge0$. The three nonnegative charts and the actual $s$ are}
\[
\begin{array}{c|ccc|l}
 &X&Y&Z&s\\\hline
1&u+v+w&u+3w&u&2u+3v\\
2&u+v+w&u+3v+3w&u+v&2u\\
3&u+v&3u+3v+w&u&w
\end{array}\qquad (u,v,w\ge0).
\]
\lang{依次对应 $e\le3d$、$3d\le e\le3d+2t$、$e\ge3d+2t$，逆坐标分别为 $(t,d-e/3,e/3)$、$(t-(e-3d)/2,(e-3d)/2,d)$、$(t,d,e-3d-2t)$。于是覆盖整个闭锥，包括并列边界。在每图将上表的 $s$、实际 $L$ 与两个轮换根底代入式 \eqref{eq:cusprem} 右侧。两题各图均有 44 项非零系数，全部严格正；前两图只缺 $w^8$，第三图只缺 $v^8$。例如第一图的 $u^8$ 系数就是将 $(X,Y,Z)=(1,1,1)$ 代入该生成式；该定义对其余所有系数同样有效。}{The charts correspond respectively to $e\le3d$, $3d\le e\le3d+2t$, and $e\ge3d+2t$. Their inverses are $(t,d-e/3,e/3)$, $(t-(e-3d)/2,(e-3d)/2,d)$, and $(t,d,e-3d-2t)$. Thus the closed cone, including ties, is covered. Substitute $s$ from the table, the actual $L$, and the two rotated radicands into the right-hand side of \eqref{eq:cusprem}. For both problems every chart has 44 positive nonzero coefficients; the only missing monomial on the first two charts is $w^8$, and on the third it is $v^8$. For instance, the coefficient of $u^8$ in the first chart is the value at $(X,Y,Z)=(1,1,1)$ of the generating expression. The same expansion specifies every other coefficient.}

\subsection{\lang{算例 C14：Cauchy 余项和三条初等对称式}{Case C14: the Cauchy remainder and three elementary symmetric gaps}}\label{app:c14-check}
\lang{本段记 $S=a+b+c$，$w_a=a+3b+3c$，$F_a=(a-3b+3c)^2+12ac+4bc$，下标轮换。正文 Cauchy 链的第一个差除以 $7S$，再乘正数 $w_aw_bw_c$，得到}{In this subsection write $S=a+b+c$, $w_a=a+3b+3c$, and $F_a=(a-3b+3c)^2+12ac+4bc$, and rotate. Divide the first gap in the Cauchy chain by $7S$ and multiply by $w_aw_bw_c>0$ to obtain}
\[
 7S w_aw_bw_c-\cyc F_aw_bw_c=8\cyc(21a^3b+3a^3c+40a^2b^2+132a^2bc)\ge0.
\]
\lang{在下一个系数核验中，$P_a$ 是正文对称函数链方括号内的三次式。令 $Q=7S^2+16(ab+bc+ca)$。对 $j=1,2,3$，全部系数由下式直接取出，次数依次为 $6,12,18$：}{For the next coefficient check, $P_a$ is the cubic in brackets in the symmetric-function chain. Set $Q=7S^2+16(ab+bc+ca)$. For $j=1,2,3$ the full coefficients are generated by the following forms of degrees $6,12,18$:}
\[
 \sum_{|I|=j}\left(49^{j}\prod_{i\in I}P_i^2-Q^{2j}\prod_{i\in I}F_i\right),
 \qquad I\subseteq\{a,b,c\}.
\]
\lang{三组非零项数为 $25,88,187$，相应最小系数为 $448,208544,4840416$。这是实际乘 $Q^{2j}>0$ 的差，不把三条差互相抵消。}{The counts are $25,88,187$, with minimum nonzero coefficients $448,208544,4840416$. These are the actual gaps multiplied by $Q^{2j}>0$; none of the gaps is traded against another.}

\subsection{\lang{算例 C16：两组排序的六个区域}{Case C16: six regions for the two orders}}\label{app:c16-check}
\lang{为写排序表，记 $F_a=16(a+b+c)^2-15a^2-48bc$、$P_a=a^2+9a(b+c)+4(b^2+c^2)$，其余按轮换取值。再记 $S=a+b+c$，用 $\delta$ 表示原根底总和减去比较根平方的总和。由对称性取 $(a,b,c)=(u+v+w,v+w,w)$。用四个线性式}{For the ordering table, write $F_a=16(a+b+c)^2-15a^2-48bc$ and $P_a=a^2+9a(b+c)+4(b^2+c^2)$, and rotate. Set $S=a+b+c$, and denote the total of the original radicands minus the total of the squared comparison roots by $\delta$. By symmetry take $(a,b,c)=(u+v+w,v+w,w)$. Use the four linear forms}
\[
 5u+10v-6w,\quad 5u-11v-6w,\quad u+2v-w,\quad u-2v-w .
\]
\lang{前两式乘 $-3u,-3(u+v)$ 分别为 $F_a-F_b,F_a-F_c$；后两式乘同一对因子为 $P_a-P_b,P_a-P_c$。另外 $F_b-F_c=3v(16u+11v+6w)$，$P_b-P_c=3v(3u+2v+w)$。因 $P_i\ge0$，平方不改其次序。下表以 $1,2,3$ 表示 $a,b,c$，给出各闭符号锥的生成射线和两组升序。}{Multiplying the first pair by $-3u,-3(u+v)$ gives $F_a-F_b,F_a-F_c$; multiplying the second pair by the same factors gives $P_a-P_b,P_a-P_c$. Also $F_b-F_c=3v(16u+11v+6w)$ and $P_b-P_c=3v(3u+2v+w)$. Since $P_i\ge0$, squaring preserves their order. The table uses $1,2,3$ for $a,b,c$ and lists the generators of each closed sign cone and both increasing orders.}
\[
\begin{array}{c|cc|l}
\text{\lang{符号}{Signs}}&F&P&\text{\lang{射线}{Rays}}\\\hline
++++&132&132&(1,0,0),(6,0,5),(11,5,0)\\
+-++&312&132&(2,1,0),(6,0,5),(11,5,0),(22,1,20)\\
+-+-&312&312&(0,1,0),(0,3,5),(2,1,0),(22,1,20)\\
--++&321&132&(1,0,1),(6,0,5),(22,1,20)\\
--+-&321&312&(0,1,2),(0,3,5),(1,0,1),(22,1,20)\\
----&321&321&(0,0,1),(0,1,2),(1,0,1)
\end{array}
\]
\lang{覆盖可在 $u+v+w=1$ 上核对：向量非负，符号锥截面为闭凸多边形；其顶点必在两条边界直线的交点。逐对联立坐标平面及四条符号平面，保留满足该行符号与非负条件的射线，得到表中列表。对全部 16 种符号同样取交；未列的锥只可能为空或没有三条线性无关射线，因而没有内点。任一并列点也属于所列六个闭锥中的至少一个：可用避开四个平面的正点逼近，再取满足同一符号的子列。任何边界点是有限个闭全维锥之一中的极限。每个多边形可用其顶点三角形覆盖，所以对该行任取三条不同射线 $r_1,r_2,r_3$，代 $(u,v,w)=r_1U+r_2V+r_3W$（$U,V,W\ge0$），这些图合起来覆盖该行。}{For coverage, intersect with $u+v+w=1$. Each nonnegative sign cone cuts out a closed convex polygon whose vertices meet two boundary lines. Intersect pairs of coordinate and sign planes, retaining rays that satisfy the row's signs and nonnegativity; this gives the displayed lists. Checking all 16 sign patterns in this way leaves other patterns empty or without three linearly independent rays, hence without interior. Boundary points are limits in one of the finitely many closed full-dimensional cones. Each polygon is covered by triangles with its vertices, so taking all triples of distinct rays $r_1,r_2,r_3$ and substituting $(u,v,w)=r_1U+r_2V+r_3W$, $U,V,W\ge0$, covers the row.}
\lang{按两列指定的序分别对 $S^2F_i,P_i^2$ 取前 $k$ 项并相减，逐图展成四次式；每种 $k$ 的最小非零系数依次为 $8,16,48$（遍历全表）。可独立核总差的零点：}{For each $k$, subtract the first $k$ reordered $P_i^2$ from the first $k$ reordered $S^2F_i$ and expand on each chart. The smallest nonzero coefficients across all charts are $8,16,48$ for $k=1,2,3$. The zeros of the full gap can be checked separately:}
\[
 S^2\delta=24(S^2E+3Sabc-4E^2)
 =24\bigl[u^3(v+2w)+u^2(v^2+5vw+2w^2)
 +uvw(3v+2w)+2v^2w(v+w)\bigr],
\]
\lang{其中 $E=ab+bc+ca$；零点恰是 $u,v,w$ 中至多一个为正，即轴、边中点及正对角。}{where $E=ab+bc+ca$. The zeros are exactly the points with at most one of $u,v,w$ positive, giving the axes, edge midpoints, and positive diagonal.}

\subsection{\lang{算例 C17：联合差而非逐项端点差}{Case C17: the joint gap rather than slotwise endpoint gaps}}\label{app:c17-check}
\lang{在 $(1,2,3)$，直接端点差为 $-197/1881$。若把中间两行的有理界记为 $H,C$，则 $p=1/2$ 给 $H-C=-443618003/2590526609$，$p=1$ 给 $2943997/5611199$。一个正值不能代替全域证书。现固定 $p=1$，简记 $S=a+b+c$、$E=ab+bc+ca$、$L_a=(a+b)(a+c)$、$D_a=2aS+bc$，并令}{At $(1,2,3)$ the direct endpoint gap is $-197/1881$. Write $H,C$ for the two rational bounds in the middle of the chain. At this point $p=1/2$ gives $H-C=-443618003/2590526609$, whereas $p=1$ gives $2943997/5611199$. One positive value cannot replace a global certificate. Fix $p=1$, write $S=a+b+c$, $E=ab+bc+ca$, $L_a=(a+b)(a+c)$, $D_a=2aS+bc$, and set}
\[
 W=\cyc 2aL_a D_bD_c,\qquad V=\cyc 8a^2L_a^2(D_bD_c)^3,
 \qquad J=\cyc a^2(b+c)(E+3bc).
\]
\lang{实际 $H= W^3/(SV)$、$C=SJ/E^2$，正乘子为 $SVE^2$。得到}{The actual bounds are $H=W^3/(SV)$, $C=SJ/E^2$ and the positive multiplier is $SVE^2$. Thus}
\[
 SVE^2(H-C)=E^2W^3-S^2VJ\ge0 .
\]
\lang{按对称性只需代 $(a,b,c)=(u+v+w,v+w,w)$。右端为 25 次，含 286 个正整数系数。分别令 $(u,v,w)=(1,0,1),(0,1,1)$，该多项式严格为正。这就验证了仅用 $u,w$ 或仅用 $v,w$ 的正项都存在，因而在 $w>0$ 且 $u+v>0$ 时严格。}{By symmetry use $(a,b,c)=(u+v+w,v+w,w)$. The right side has degree 25 with 286 positive integer coefficients. Its values at $(u,v,w)=(1,0,1),(0,1,1)$ are both positive. Thus it contains positive terms supported on $u,w$ and on $v,w$, respectively, proving strictness whenever $w>0$ and $u+v>0$.}

\section{\lang{运行配置、状态口径与证据范围}{Run settings, status conventions and scope of the evidence}}\label{app:evidence}
\lang{统一 $60$ 秒协议下的七算法大规模基准实测已集中呈现在正文第~\ref{sec:benchmarks} 节；本附录专门保留正文十七道算例的历次求证配置与定向复测记录。这些单题时间来自具体调用配置，找权时间与拿到权之后核验证明的时间分开记录。程序输出采用三类互不混同的状态标签：}{Section~\ref{sec:benchmarks} reports our uniform $60$-second multi-algorithm benchmark evaluation; this appendix retains the per-case run settings and targeted reruns for Cases C1--C17. Time spent finding weights is reported separately from time spent checking a proof with those weights fixed. Software outcomes use three distinct status labels:}
\begin{itemize}
\item \texttt{CERTIFIED}\lang{：全部定义域条件、分母正性与有理余项均产出可独立复核的显式明证束；}{: all domain conditions, denominator positivity obligations and rational remainders carry explicit independently checkable certificates;}
\item \texttt{VERIFIED}\lang{：符号验证器（如基于差分代换的 PSDS）精确判真，但未必产出完整可读证书束（不与 \texttt{CERTIFIED} 混用）；}{: an exact symbolic verifier (such as difference-substitution PSDS) confirms validity without necessarily producing a complete human-readable proof bundle (never conflated with \texttt{CERTIFIED});}
\item \texttt{UNKNOWN}\lang{：在给定预算或受限模板内未决，既不证明原题成立也不否定原题。}{: undecided within the stated budget or template; proves neither validity nor falsity.}
\end{itemize}

\paragraph{\lang{C2 与第~\ref{sec:examples} 节代表算例的复测。}{Targeted reruns for C2 and the representative cases of Section~\ref{sec:examples}.}}
\lang{本稿复测式 \eqref{eq:grotex} 使用 Maple 2024.2，Intel Xeon Platinum 8269CA 2.50\,GHz，以及本地 Maple 实现（内部版本快照 \texttt{8deee03}）；公开三角形入口按严格三角形域、方向 $\ge$、禁用外部后端，求证和新进程核验各设 30 秒。输入给原式、目标、变量及入口设置，不给权、取等点、分拆或证书。计时从公开调用到返回，不含 Maple 启动、加载及存档；求证包含搜索、精确恢复和该入口的内验。实测求证 $0.817$ 秒，新进程固定证书核验 $0.661$ 秒；用同一证书把目标改为 $250207$ 时不获证。选中的路线是分母 Hölder，实际权为正文的 $1/8$ 倍；规范化后的十二次余项使用对称排序分层叶。原域边界的理由在正文单列。没有对等权基线填造运行时间：其失败由原题的精确边界接触证明，在正内点靠近该边界时亦因连续性失败。}{The rerun of \eqref{eq:grotex} used Maple 2024.2 on an Intel Xeon Platinum 8269CA 2.50\,GHz, with a local Maple implementation (internal snapshot \texttt{8deee03}). The public triangle entry used strict triangles, direction $\ge$ and no external backend, with 30 seconds each for solving and a new-process check. Input comprised the original expression, target, variables and entry settings, with no weights, contact points, decomposition or certificate. Times run from the public call to return, excluding Maple startup, loading and serialization; solving includes search, exact recovery and the entry's internal verification. The observed times were $0.817$ seconds for solving and $0.661$ for fixed checking in the new process. The same certificate did not pass with target $250207$. The selected route was denominator H\"older; the weights are $1/8$ times those displayed and the normalized degree-twelve numerator uses symmetric sorted layers. Coverage of the original legal boundary is established separately in the text. No runtime is imputed to the equal-weight baseline: an exact legal boundary contact disproves this certificate condition, and continuity gives failure at nearby interior points as well.}

\lang{下表列出其余代表算例的复测结果；同样使用 Maple 2024.2、同一本地实现和上述计时口径。各行配置不同，不作相对速度排名。固定核验与自动构造分开记。}{The table below lists targeted reruns for the remaining representative cases, using Maple 2024.2, the same local implementation and the same timing convention. Settings differ across rows, so the table is not a speed ranking. Fixed verification and automatic construction are distinguished.}
\begin{center}\small
\begin{tabular}{@{}llrl@{}}
\toprule
\lang{题目}{Input}&\lang{路线}{Route}&\lang{秒}{Seconds}&\lang{结果}{Outcome}\\\midrule
C3 & \lang{二次代理构造}{Quadratic proxy construction} & 91.828 & \lang{恢复接触点及代理}{Contact and proxy recovered}\\
C7 & \lang{固定权联合}{Joint, supplied weights} & 3.003 & \texttt{CERTIFIED}\\
C7 & \lang{无提示联合（早期基线）}{Joint, unhinted (pre-upgrade)} & 177.902 & \texttt{UNKNOWN}\\
C7 & \lang{无提示联合（升级后 $60\,$s 协议）}{Joint, unhinted (upgraded $60\,$s)} & 26.910 & \texttt{CERTIFIED} (\lang{重放}{replay} $0.224\,$s)\\
C1 & \lang{固定前缀权}{Prefixes, supplied weights} & 3.010 & \texttt{CERTIFIED}\\
C1 & \lang{含参前缀}{Prefixes, parameter template} & 16.589 & \texttt{UNKNOWN}\\
C5 & \lang{给模板、恢复参数}{Template, parameter recovered} & 0.572 & \texttt{CERTIFIED}\\
C8 & \lang{归一化普通优超}{Normalized majorization} & 0.080 & \texttt{CERTIFIED}\\
\bottomrule
\end{tabular}
\end{center}
\lang{算例 C3 的代理构造预算为 180 秒。从原式自动恢复的接触点和代理与第~\ref{sec:chen-sf} 节的推导一致。三份加权平方分拆作为固定证书列于附录~\ref{app:chen-squares} 及随稿附带脚本。固定前缀证书和上述两份普通优超证书也通过固定数据核验。C1 固定前缀为 45 秒，含参为 35 秒；运输与归一化比较的求证预算分别为 30 和 15 秒。另复测 C9 的修正版上界 $\sqrt{57}$（两步解析证明见附录~\ref{sec:c9-supp}）：将闭单纯形题齐次化后，均值搜索在 60 秒总额、30 秒明证子额度下用 $0.920$ 秒返回 \texttt{VERIFIED} 与完整束，固定核验通过。旧目标 $\sqrt{51}$ 是另一题面且不成立。C4 的无提示运行仅返回 \texttt{VERIFIED}；全域非负证明见附录~\ref{app:c4-cert}。}{The proxy construction for Case C3 had a 180-second budget. The contact and proxy recovered automatically from the original expression agree with the derivation in Section~\ref{sec:chen-sf}. The three weighted-square decompositions are given as fixed certificates in Appendix~\ref{app:chen-squares} and the accompanying file. Fixed checking also passed for the supplied prefix weights and both ordinary-majorization certificates above. Solve budgets for the supplied and parametric C1 prefix runs were 45 and 35 seconds; the transport and normalized comparisons had budgets of 30 and 15 seconds. We also reran Case C9 with the corrected upper target $\sqrt{57}$ after homogeneous lifting from the closed simplex (see Appendix~\ref{sec:c9-supp} for the two-step proof). Mean search with a 60-second overall budget and a 30-second certificate allocation returned \texttt{VERIFIED} with a full bundle in $0.920$ seconds, and fixed checking passed. The older target $\sqrt{51}$ is a different and false statement. The unhinted C4 run returned only \texttt{VERIFIED}; see Appendix~\ref{app:c4-cert} for a global nonnegativity proof.}

\paragraph{\lang{难例专题（C13--C17）的定向复测与附带核验脚本。}{Targeted reruns for C13--C17 and accompanying checker.}}
\lang{在 Maple 2024.2 与 Intel Xeon Platinum 8269CA 上，从对应原题的齐次根底和目标重新求证。C13、C14 的 Cauchy 路线、C15 只给原题数据，分别得到正文的线性上界、三轴权和分组下界；求证总额 60 秒、认证配置 30 秒，调用报告约 $0.893,1.250,1.743$ 秒。C14 的对称函数自动模式在 60 秒设置下约 $24.776$ 秒返回正文所列代理，实际入口使用移位积判据；正文的三条初等对称差另以固定精确系数验证。C14 的经典弱优超无提示试验未决，不能据此说弱优超不适用。C7 的联合调用由接触 LP 在 $26.91$ 秒内无提示获证（重放 $0.224$ 秒）；C17 早期以固定权求证（总额 45 秒、认证配置 30 秒），在升级连续双凸联合提议器后亦于 $60$ 秒无提示协议下以 $12.81$ 秒自动恢复出与 $p=1$ 同比例的精确调和左权并获证（新进程无搜索重放 $0.142$ 秒），正域程序结果与正文边界代入分开。上述结果均由新进程重建同一题面、调用固定证书检查器，并拒绝改动后的目标。C16 是给定骨架的精确接触消元和固定系数核验，不是专用入口的自动搜参实验。随稿附带文件 \path{anc/radical_rationalization_v30_hard_check.mpl} 在不加载任何搜索库的前提下，完整复核 C2（分层最小系数表与 25 项轨道分拆）、C4（六组轮换加权平方恒等式）、C6（两步调和恒等式与双图 88 项系数）、C7（17 轨道均值余项 $P_{12}$ 与 27 次双侧联合余项）、C10（四组十二次分拆）、C13--C17（含 C16 全部 16 种符号锥穷举）以及第~\ref{sec:benchmarks} 节 \texttt{GrotexQuiz(233)} 排序锥正系数分子的精确固定数据。}{Targeted reruns in Maple 2024.2 on an Intel Xeon Platinum 8269CA used the homogeneous radicands and targets. C13, C14's Cauchy route, and C15 started with problem data alone and recovered the displayed linear upper bound, axis weights, and grouped lower bound respectively. With a 60-second solve budget and a 30-second certification allocation, the reported call times were about $0.893,1.250,1.743$ seconds. The automatic symmetric-function mode for C14 returned the displayed proxy at about $24.776$ seconds under a 60-second setting. It used the shifted-product test; this paper separately checks the three elementary gaps by exact coefficients. The unhinted classical weak-supermajorization run for C14 was unresolved, not an obstruction to that rule. C7's unhinted joint call succeeded via contact LP in $26.91\,$s (replay $0.224\,$s). C17 was initially checked with supplied weights (45-second solve, 30-second certification) and is now solved automatically without hints in $12.81\,$s ($0.142\,$s fresh search-free replay), recovering the exact $p=1$ harmonic-companion left weights; the positive-domain program result remains separate from direct boundary verification in the text. All returned certificates were replayed in a fresh process against independently supplied statements, and a changed target was rejected. C16 uses exact contact elimination in a supplied family and fixed coefficient checks, not an automatic-search experiment with a dedicated entry. Without loading any search library, the accompanying ancillary file \path{anc/radical_rationalization_v30_hard_check.mpl} checks all fixed certificate data across C2 (both layered minima and the 25-term orbit decomposition), C4 (six-group cyclic weighted squares), C6 (two-step harmonic identity and 88-coefficient charts), C7 (17-orbit mean residual $P_{12}$ and degree-27 joint remainder), C10 (four-group degree-12 decomposition), C13--C17 (including exhaustive checking of all 16 sign patterns in C16), and Cone~1 of \texttt{GrotexQuiz(233)} from Section~\ref{sec:benchmarks}.}

\paragraph{\lang{历史批次记录（不与上述复测合并）。}{Separate historical batches (not pooled with the reruns above).}}
\lang{以下为不同的历史运行，不代表本次复测或通用参考搜索的性能；不得合并。两个单例用 Maple 2024.2，返回数据另用新进程绑定原式核对，各分配 30 秒。轴插值求证根额度 60 秒，明证配置 20 秒；前缀找参额度 30 秒。下述批次未与两例合并。}{The following are separate historical runs, not reruns or performance measurements of the general reference search. Do not pool their results. The two individual runs used Maple 2024.2, with a fresh process and 30 seconds allotted per check against the original statement. For axis interpolation the root solve budget was 60 seconds and the certificate allocation 20 seconds. The prefix run had a 30-second solve budget. The batches below are not pooled with these runs.}

\lang{四十题由三元齐次二次根底与正目标组成，二十下界、二十上界，域是闭单纯形。弱优超每题求证限额 60 秒，在正象限求证，再由原差连续性延至闭单纯形；未给权和取等点。独立核验通过 $28$ 题（下界的移位乘积与经典前缀各 $8,4$，上界各 $11,5$）；$10$ 题正常结束但未获证，$2$ 题无结果；没有幂前缀证书。成功求证时间 $0.115$ 至 $51.657$ 秒，中位 $10.055$ 秒。负控把目标齐次式 $d(a+b+c)$ 改为 $d(a+b+c)+1$，不重搜权，原证书均被拒绝。}{The forty comparisons have homogeneous quadratic radicands and positive targets, twenty lower and twenty upper bounds on the closed simplex. The weak-supermajorization run used 60 seconds per input, on the positive orthant with extension by continuity, with neither weights nor contacts supplied. Independent checking accepted $28$ proofs: shifted-product and classical-prefix proofs numbered $8,4$ for lower bounds and $11,5$ for upper bounds. Ten runs ended without proofs and two gave no result; there were no power-prefix proofs. Successful solve times were $0.115$ to $51.657$ seconds, median $10.055$. Changing $d(a+b+c)$ to $d(a+b+c)+1$ without searching for new weights caused every original certificate to be rejected.}

\lang{等权筛查独立于全域认证。设 $u=d^2/9$；上界分别查 $d^2-3\sum_iF_i$、$e_k(u,u,u)-e_k(F)$ 与 $ku-\sum_{i\le k}F_{(i)}$。下界用 $27/\sum_i(1/F_i)-d^2$（仅正根底）并反转后两项。分母 $60$ 的重心网格有 $1711$ 内点和 $180$ 不同边界点；60 位十进制工作精度，部分浮点细化。下界初筛对非正根底用极小正数；Hölder 跳过边界。归一差低于 $-10^{-12}$ 标记；三组均标记同五个上界，未标记不证明全域符号。}{Equal-weight screening is separate from global certification. With $u=d^2/9$, the three upper tests are $d^2-3\sum_iF_i$, $e_k(u,u,u)-e_k(F)$ and $ku-\sum_{i\le k}F_{(i)}$. For lower bounds use $27/\sum_i(1/F_i)-d^2$ for positive radicands and reverse the last two tests. The denominator-60 barycentric grid has 1711 interior and 180 distinct boundary points. Evaluation used 60-digit working precision with some floating-point refinement. The lower-bound screen substituted tiny positive values for nonpositive radicands; H\"older skipped the boundary. Normalized gaps below $-10^{-12}$ were flagged; all three screens flagged the same five upper bounds. Absence of a flag proves no global sign.}

\lang{分别运行的其它批次：Cauchy 上界 $20/20$，求证与核对各 $300$ 秒，明证配置 $120$ 秒；单题同配置仅切换轴包络，启用与禁用分别为 $3.670$、$17.383$ 秒，均获证。初等对称函数批次在 $300$ 秒求证配置下有 $39$ 题完整；目标为 $\sqrt{57}$ 的题另在 $60$ 秒配置中通过（求证 $13.243$ 秒、核对额度 $30$ 秒），不合成一次全过。Hölder 九个难下界在 $60/30$ 秒求证/核对配置中获五个和式、四个分组证明；另十一份证明不在同一计时批次。均值另有四十份通过，固定、正尺度、分片调和配对分别为 $15,14,11$，求证、明证配置与核对额度依次为 $60,30,60$ 秒。配置、预算不同，不据此排序。}{Separate batches were as follows. Cauchy obtained $20/20$ upper bounds with 300 seconds each for solve and check and a 120-second certificate allocation. Switching only the axis envelope on one input gave checked proofs in $3.670$ and $17.383$ seconds, enabled and disabled respectively. A 300-second elementary-symmetric batch obtained 39 complete proofs; the $\sqrt{57}$ target passed in a separate 60-second run (solve $13.243$ seconds, check budget 30 seconds), not as one all-success batch. Nine hard H\"older lower bounds with 60-second solve and 30-second check yielded five sum and four grouped proofs; eleven other proofs were outside that timed batch. A separate mean batch checked 40 proofs, split into 15 fixed, 14 positive-scale and 11 piecewise harmonic pairs, with solve, certificate allocation and check budgets of $60,30,60$ seconds. These settings and budgets differ and do not support a ranking.}

\end{document}